\documentclass[11pt,a4paper,oneside,reqno]{amsart}
\usepackage[T1]{fontenc}
\usepackage{lmodern}
\usepackage{amsmath,amssymb,mathtools}
\usepackage[a4paper,textwidth=156mm,textheight=226mm,top=30mm,hmarginratio=1:1,footskip=27pt]{geometry}
\usepackage{microtype}
\usepackage{needspace}
\usepackage{enumitem}
\usepackage[unicode,hidelinks,
  bookmarksnumbered=true,bookmarksdepth=2,bookmarksopen=true,bookmarksopenlevel=1]{hyperref}
\hypersetup{pdftitle={Holomorphic functions, limits and deformation finiteness
for noncollapsed K\"ahler manifolds},
  pdfauthor={Jiwei Dai and Gang Liu},
  pdfsubject={Interior holomorphic separation, analytic structure, scalar curvature, compactification and deformation finiteness}}
\AtBeginDocument{\hyphenation{noncompact K\"ahler quasiprojective}}
\allowdisplaybreaks[2]
\numberwithin{equation}{section}
\newtheorem{theorem}{Theorem}[section]
\newtheorem{proposition}[theorem]{Proposition}
\newtheorem{lemma}[theorem]{Lemma}
\newtheorem{corollary}[theorem]{Corollary}
\theoremstyle{remark}
\newtheorem*{remark}{Remark}
\theoremstyle{plain}

\newcommand{\C}{\mathbb C}
\newcommand{\R}{\mathbb R}
\newcommand{\PP}{\mathbb P}
\newcommand{\OO}{\mathcal O}
\newcommand{\OZ}{\mathcal O_Z}
\newcommand{\HH}{\mathcal H}
\newcommand{\JJ}{\mathcal J}
\newcommand{\II}{\mathcal I}
\newcommand{\DD}{\mathcal D}
\newcommand{\LL}{\mathcal L}
\newcommand{\aaI}{\mathfrak a}
\newcommand{\bbI}{\mathfrak b}
\newcommand{\jjI}{\mathfrak j}
\newcommand{\wh}{\widehat}
\newcommand{\wt}{\widetilde}
\newcommand{\sm}{\mathrm{sm}}
\newcommand{\loc}{\mathrm{loc}}
\newcommand{\eps}{\varepsilon}
\newcommand{\ddc}{dd^c}
\newcommand{\dbar}{\bar\partial}
\newcommand{\ii}{\mathrm i}
\newcommand{\ind}{\mathbf{1}}
\newcommand{\dV}{\,dV}
\newcommand{\dl}{\,d\lambda}
\newcommand{\dm}{\,d\mu}
\newcommand{\gh}{\xrightarrow{\mathrm{pGH}}}
\newcommand{\norm}[1]{\lVert #1\rVert}
\newcommand{\arxivref}[1]{\href{https://arxiv.org/abs/#1}{\mbox{arXiv:#1}}}
\DeclareMathOperator{\Ric}{Ric}
\DeclareMathOperator{\Vol}{Vol}
\DeclareMathOperator{\dist}{dist}
\DeclareMathOperator{\diam}{diam}
\DeclareMathOperator{\supp}{supp}
\DeclareMathOperator{\ord}{ord}
\DeclareMathOperator{\av}{av}

\newcommand{\Reg}{\mathcal R_{\rm met}}
\newcommand{\sing}{\mathrm{sing}}
\DeclareMathOperator{\Aut}{Aut}
\DeclareMathOperator{\Stab}{Stab}
\DeclareMathOperator{\id}{id}

\newcommand{\Q}{\mathbb Q}
\newcommand{\Z}{\mathbb Z}
\newcommand{\cB}{\mathcal B}
\newcommand{\cC}{\mathcal C}
\newcommand{\cE}{\mathcal E}
\newcommand{\cF}{\mathcal F}
\newcommand{\cK}{\mathcal K}
\newcommand{\cM}{\mathcal M}
\newcommand{\cP}{\mathcal P}
\newcommand{\cV}{\mathcal V}
\newcommand{\cW}{\mathcal W}
\newcommand{\cX}{\mathcal X}
\newcommand{\cY}{\mathcal Y}
\newcommand{\kah}{K\"ahler}

\newcommand{\psh}{plurisubharmonic}
\newcommand{\ideal}{\mathfrak j}
\newcommand{\dual}{^{\vee\vee}}
\DeclareMathOperator{\codim}{codim}
\DeclareMathOperator{\Div}{div}
\DeclareMathOperator{\Cl}{Cl}
\DeclareMathOperator{\Pic}{Pic}
\DeclareMathOperator{\im}{im}
\DeclareMathOperator{\Supp}{Supp}
\DeclareMathOperator{\Proj}{Proj}
\DeclareMathOperator{\IC}{IC}

\title[Limits and deformation finiteness for K\"ahler manifolds]
  {Holomorphic functions, limits and deformation\\
   finiteness for noncollapsed K\"ahler manifolds}
\author{Jiwei Dai}
\address{Jiwei Dai}
\email{\href{mailto:jiweidaimath@gmail.com}{jiweidaimath@gmail.com}}
\author{Gang Liu}
\address{Gang Liu}
\email{\href{mailto:gliu@math.ecnu.edu.cn}{gliu@math.ecnu.edu.cn}}
\date{}

\makeatletter
\let\originalsettitle\@settitle
\def\@settitle{\global\topskip18pt\relax\originalsettitle}
\makeatother

\begin{document}
\begin{abstract}
\advance\leftskip by -10pt\relax
\advance\rightskip by -10pt\relax
On relatively compact K\"ahler balls close to metric cones, a Ricci lower
bound and noncollapse suffice to separate points at a prescribed scale by
holomorphic functions. No completeness or polarization is required.
Noncollapsed pointed Gromov--Hausdorff limits of complete K\"ahler manifolds
with Ricci curvature bounded below admit normal complex analytic structures
of klt type. The scalar curvature measures converge weakly to a measure
determined by the limit metric. In fixed dimension, lower Ricci and volume
bounds and an upper diameter bound give finiteness of complex deformation
classes and oriented diffeomorphism types for compact K\"ahler manifolds.
We also prove uniqueness of tangent cones under two-sided Ricci bounds,
describe noncollapsing Calabi--Yau degenerations and establish quasiprojectivity
under positive Ricci curvature and Euclidean volume growth.
\end{abstract}
\maketitle
\thispagestyle{plain}
\begingroup
\linespread{0.875}\footnotesize
\vspace{-16pt}
\vbox{\tableofcontents\unskip}
\endgroup
\clearpage

\linespread{1.04}\selectfont
\section{Introduction}\label{sec:intro}

How much of the geometry of a K\"ahler manifold can one detect by
holomorphic functions on a metric ball? Even on a Ricci-flat manifold, a ball
arbitrarily close to a cone ball may contain compact complex
subvarieties. Every holomorphic function is constant on each
connected component of such a subvariety. Our first theorem gives a
quantitative answer when the ball is close to a metric cone. One
can prescribe in advance the scale at which the functions must
distinguish points. The functions are defined on the original
smooth manifold, and no polarization is required.

This distinction between separating points at a fixed scale and
separating all points also arises in a global question. How many
complex deformation classes can occur under a lower Ricci bound,
an upper diameter bound and a lower volume bound? A sequence can
lose entire compact subvarieties in the limit. We first describe
the complex space that remains and then show how to recover the
smooth manifolds in finitely many families
(Theorems~\ref{thm:main} and~\ref{fin:thm:main}).

\begin{theorem}[Holomorphic functions near a metric cone]\label{thm:onecone}
Given $n\ge1$, $v>0$ and $0<\eta<1/2$, there exist
$0<b<1/4$, $\delta,c>0$ and $N\in\mathbb N$ with the following
property. Let $B_1(p)\Subset M^n$ be a relatively compact ball in a
possibly incomplete K\"ahler manifold. Assume $\Ric\ge-g$ on $B_1(p)$
and $\Vol B_1(p)\ge v$. Suppose that
$\overline B_1(p)$ is $\delta$-close in pointed Gromov--Hausdorff
distance to the closed unit ball centered at the vertex of a metric
cone. Then there is a holomorphic tuple $H:B_{2b}(p)\to\C^N$ of generic rank $n$
with $H(p)=0$, $|H|\le1$, and
\[
 |H(x)-H(y)|\ge c\quad
 (x,y\in\overline B_b(p),\ d(x,y)\ge\eta b).
\]
\end{theorem}

\begin{remark}
The examples of Hein and Naber reported in \cite[\S~6, p.~1772]{HeinNaber}
show that even in the Ricci-flat case there is no uniform control on
the topology of inner neighborhoods.
The product of the Eguchi--Hanson resolution with the identity on $\C$
is a proper holomorphic map whose exceptional locus $\PP^1\times\C$
is not relatively compact.
\end{remark}

Cheeger and Colding \cite[Theorem~5.2, p.~432]{CC} proved that tangent cones of
noncollapsed limits with a lower Ricci bound are metric cones.
In the K\"ahler case, Cheeger, Colding and Tian \cite[Theorem~9.1]{CCT} showed that
the maximal Euclidean factor has even real dimension. Donaldson and Sun
\cite[Theorem~1.2]{DS1} proved that compact noncollapsed limits of
polarized K\"ahler manifolds with two-sided Ricci bounds are homeomorphic
to normal projective varieties. Liu and Sz\'ekelyhidi
\cite[Theorem~1.1]{LS1} removed the upper Ricci bound.
They constructed holomorphic coordinates on almost Euclidean balls
and, in the polarized case, near cones splitting off $\R^{2n-2}$
\cite[Theorem~1.4 and Proposition~3.2]{LS1}. We prove the latter
result without a polarization, assuming noncollapse only at the basepoint.

\begin{theorem}[Holomorphic coordinates near a product cone]\label{intro:chart}
Given $n\ge1$ and $v>0$, there exist $0<b<1$ and $\delta>0$ with
the following property. Let $B_1(p)\Subset M^n$ be a relatively compact
ball in a K\"ahler manifold with $\Ric\ge-g$ on $B_1(p)$ and
$\Vol B_1(p)\ge v$. Suppose that
$\overline B_1(p)$ is $\delta$-close in pointed Gromov--Hausdorff
distance to the closed unit ball centered at the vertex of
\[
              \R^{2n-2}\times C_\beta,\qquad 0<\beta\le1,
\]
where $C_\beta$ is the flat two-dimensional cone of angle $2\pi\beta$.
Then $B_b(p)$ is biholomorphic to a domain in $\C^n$.
\end{theorem}

Both ball theorems use ambient distances. The constants in
Theorem~\ref{intro:chart} are uniform in $\beta$. Theorem~\ref{charts}
also gives convergence of the charts to the model coordinates. This
control near the cone axis will be essential in
the study of scalar curvature.

For applications to pointed limits we impose completeness in the
following standing hypotheses. Neither ball theorem requires this assumption.

Let $(M_i,g_i,J_i,p_i)$ be a sequence of complete K\"ahler
manifolds of fixed complex dimension $n\ge1$. Suppose that for fixed $\Lambda\geq 0$
and $v>0$,
\begin{equation}\label{eq:hyp}
 \Ric(g_i)\geq-\Lambda g_i,\qquad
 \Vol_{g_i}B_1(p_i)\geq v,\qquad (M_i,d_{g_i},p_i)\gh (Z,d,p).
\end{equation}
Here pGH denotes pointed Gromov--Hausdorff convergence. Both the
manifolds and their limit may be noncompact. We put $m=2n$ and
normalize $\mu=\HH^m$ to agree with Riemannian volume on a smooth
manifold. Write $\nu_m$ for the Euclidean unit ball volume.
In \eqref{eq:hyp} we impose no polarization or growth assumption
at infinity.

\subsection{Uniqueness of tangent cones}
A longstanding conjecture in metric geometry asserts that every point
of a noncollapsed Gromov--Hausdorff limit of Einstein manifolds with
uniformly bounded Einstein constants has a unique tangent cone
(see \cite[\S~5.3]{SunBub}).

\Needspace{6\baselineskip}
In the K\"ahler setting, Donaldson and Sun \cite[Theorem~1.3]{DS2}
proved this conjecture for polarized K\"ahler--Einstein limits without
assuming that the link is smooth. For noncollapsed K\"ahler limits
with two-sided Ricci bounds, Liu and Sz\'ekelyhidi
\cite[Corollary~2]{LS2} showed that all tangent cones at a given point
have the same holomorphic spectrum.

For complete noncompact Ricci-flat K\"ahler manifolds with Euclidean
volume growth, Sun and Zhang \cite[Theorem~1.1(2), p.~2]{SZ} proved uniqueness
of the tangent cone at infinity.

We prove local uniqueness at every point of a noncollapsed K\"ahler
limit with two-sided Ricci bounds, without assuming a polarization.
In particular, this settles the local uniqueness conjecture for
noncollapsed limits of K\"ahler--Einstein manifolds with uniformly
bounded Einstein constants.

\begin{theorem}[Uniqueness of tangent cones]\label{intro:unique}
Assume \eqref{eq:hyp} and $|\Ric(g_i)|_{g_i}\le\Lambda$. At each
$x\in Z$ the tangent cone is unique up to pointed isometry.
For any two cones obtained by rescaling the same limit complex
structure on $Z$, there is a graded biholomorphic isometry between
them.
\end{theorem}

In the Riemannian setting, Cheeger and Tian \cite{ChT} had already
proved uniqueness at infinity under quadratic curvature decay and an
integrability hypothesis. Colding and Minicozzi
\cite[Theorems~0.2 and~0.3]{CMcones} proved both the local and the
asymptotic assertions when one tangent cone has smooth cross-section.
In particular this covers quadratic decay $|\mathrm{Rm}|\le Cr^{-2}$
at infinity, since rescaled annuli then have bounded curvature and
smooth subsequential limits by noncollapse and Einstein regularity.
Under two-sided Ricci bounds, Cheeger and Naber \cite[Theorem~1.4, p.~1095]{CN}
proved that the singular set has codimension at least four.
In real dimension $m\ge4$, uniqueness holds at
$\HH^{m-4}$-almost every singular point
(see \cite[Theorem~1.15, p.~6]{JiangNaber} and \cite[Theorem~1.16, p.~415]{CJN}). In dimension five, Huang and Ozuch
\cite[Theorems~1.11 and~1.13, p.~6]{HO} obtained uniqueness when one
cone splits off a line, both locally and at infinity in the
Ricci-flat setting above.

For related uniqueness results, see Fu \cite[Theorem~1.1, p.~2]{Fu} for polarized Calabi--Yau
varieties with crepant singularities and Karmakar
\cite[Theorem~1.1]{Karmakar} for conical K\"ahler--Einstein pairs
with coefficients in a fixed finite rational set under the
uniform bounds imposed there.

With only a lower Ricci bound, local uniqueness can fail even for
noncollapsed limits of polarized K\"ahler surfaces, as shown by
Karmakar \cite[Theorem~1.2]{Karmakar}. For every $n\ge2$, Dai and Zhang
\cite[Theorem~1.1 and Corollary~6.6]{DZ} constructed a complete
K\"ahler metric on $\C^n$ with at least two nonisometric tangent
cones at infinity. Their metrics have nonnegative Ricci curvature,
Euclidean volume growth and quadratic curvature decay.
Even in the Ricci-flat case the volume assumption is essential.
Hattori \cite[Theorem~1.2]{Hattori} constructed a complete
hyper-K\"ahler four-manifold with sub-Euclidean volume growth
and nonisometric pointed blow-down limits.

\subsection{Weak convergence of scalar curvature measures}
In order to generalize the Cohn--Vossen inequality to higher
dimensions, Yau \cite[Problem~9, p.~278]{Yau} proposed bounds on the growth
of integrals of the elementary symmetric functions $\sigma_k$ of the
Ricci eigenvalues. We focus here on the integral of scalar curvature
$S_g=\sigma_1$. In this case Yau's conjecture asks whether, on a
complete noncompact Riemannian $m$-manifold with $\Ric\ge0$,
the quantity
\[
              r^{2-m}\int_{B_r(p)} S_g\,dV_g
\]
remains bounded as $r\to\infty$ for each fixed $p$
(see also \cite[Question~1.1]{Yang}).

Counterexamples with zero asymptotic volume ratio were constructed
in dimension three by Hao and Zhu \cite[Theorem~1.1 and Proposition~1.3, p.~2]{HZ} and Xu \cite[Theorem~1.1, p.~3]{XuCollapse},
and in every dimension $m\ge4$ by Cheng \cite{Cheng}.
Xu also constructed collapsing metrics on $S^3$ with positive
Ricci curvature for which the scalar curvature integrals over unit
balls tend to infinity. Thus the local version of the conjecture
\cite[Conjecture~3.5, p.~8]{Naber} also fails under collapse.

Under a lower sectional curvature bound, Petrunin
\cite[Theorem~1.1]{Petr} bounded the scalar curvature integral on
unit balls even under collapse. Under noncollapse, Xu
\cite[Theorem~1.1, p.~1]{Xu} proved that on a
complete Riemannian $m$-manifold, $m\ge3$, the integral over
$B_1(p)$ is bounded by $C(m,v)$ if
$\Ric\ge0$ on $B_2(p)$ and $\Vol B_1(p)\ge v>0$. By rescaling,
this proves the scalar curvature bound conjectured by Yau for
manifolds of Euclidean volume growth.

For a general lower Ricci bound, Jiang and Liu \cite[Theorem~1.1, p.~2]{JL}
proved the K\"ahler case of the noncollapsing form of Yau's scalar
curvature conjecture \cite[Problem~9, p.~278]{Yau}, as stated in Naber's survey
\cite[Conjecture~2.18, p.~6]{Naber}. Qin \cite[Theorem~A, p.~2]{Qin} proved
the three-dimensional case. Hu, Huang and Liu \cite[Theorem~A, p.~2]{HHL}
subsequently established the bound in every dimension $m\ge3$.
In particular, under the Ricci and volume bounds in \eqref{eq:hyp},
\[
      \sup_i\int_{B_R(p_i)} |S_{g_i}|\,dV_{g_i}
                     \le C(m,\Lambda,v,R),\qquad R>0 .
\]

The scalar curvature measures therefore admit locally weakly
convergent subsequences. It is natural to ask whether they converge
along the full sequence whenever the manifolds converge in the
pointed Gromov--Hausdorff sense. This question is part of Naber's
proposed energy identity \cite[Conjecture~2.20, p.~6]{Naber}.
Under a lower sectional curvature bound, Lebedeva and Petrunin
\cite[Corollary~1.2]{LP} proved that the measures converge weakly
to a measure determined by the limit metric. With only a lower
Ricci bound, Hu, Huang and Liu \cite[Theorems~D and~E(i), p.~5]{HHL} showed that
different subsequences can give different measures on the same
metric limit.

The sharp contrast with the K\"ahler case is already visible on
a single metric cone. For $m=2n\ge4$ and $0<\beta<1$, let
\[
 Z=\R^{m-2}\times C_\beta,\qquad
 A=\R^{m-2}\times\{o\},\qquad p=(0,o).
\]
Rescaling the three-dimensional examples of Hu, Huang and Liu
at a point of the singular circle and taking Euclidean products
gives Riemannian approximations of $(Z,p)$ with $\Ric\ge0$
realizing every weak limit
\[
       c\,\HH^{m-2}\big|_A,\qquad
       4\pi(1-\beta)\le c\le 2\pi(\beta^{-1}-\beta).
\]
Fix a continuous cutoff $0\le\chi\le1$ of compact support in
$[0,\infty)$ with $\chi=1$ near zero. Alternating the two endpoint
sequences gives two distinct subsequential limits of
\[
      \int_{M_i}\chi\big(d_{g_i}(p_i,x)\big)\,S_{g_i}(x)\,dV_{g_i}(x).
\]
Indeed, their difference is
$2\pi(1-\beta)^2\beta^{-1}\int_A\chi(d(p,x))\,d\HH^{m-2}(x)>0$.
We give the construction in Section~\ref{sec:realcontrast}.

In the K\"ahler case the
scalar curvature measures \emph{do converge weakly along the full
sequence}. On the same cone only $c=4\pi(1-\beta)$ occurs
(Propositions~\ref{sc:cone} and \ref{sc:buffer}). In general the limiting measure
depends only on the metric, even when different subsequences
induce different complex structures.

\begin{theorem}[Weak convergence of scalar curvature measures]\label{intro:scalar}
Under \eqref{eq:hyp} there is a signed Radon measure $\mathsf S_Z$
determined by $(Z,d)$ alone with the following property. Let
$\varphi\in C_c(Z)$ and $\varphi_i\in C_c(M_i)$ be supported in
balls of a common fixed radius about the basepoints. If $\varphi_i$
converge to $\varphi$ locally uniformly in the given pointed
Gromov--Hausdorff identifications, then along the full sequence
\[
        \lim_{i\to\infty}\int_{M_i}\varphi_i\,S_{g_i}\,dV_{g_i}
                 =\int_Z\varphi\,d\mathsf S_Z .
\]
\end{theorem}

Theorem~\ref{sc:main} strengthens Theorem~\ref{intro:scalar} by
identifying the measure on the entire metric singular set.

We also prove a uniform comparison for matched cutoffs
(Theorem~\ref{sc:localuniform}) and give an independent proof of the
local integral bound of Jiang and Liu \cite[Theorem~1.1, p.~2]{JL}
in Proposition~\ref{sc:massbound}. Even on the metric regular set,
the scalar curvature measure can be singular with respect to volume
(Section~\ref{sc:cantor}).

\subsection{Compactification under positive Ricci curvature}

Yau's uniformization conjecture \cite[\S~9(b), p.~45]{Yau82} asserts that every complete
noncompact K\"ahler manifold of complex dimension $n$ with strictly
positive holomorphic bisectional curvature is biholomorphic to $\C^n$.
OpenAI has claimed a proof of this conjecture in \cite[Theorem~1.1]{OAI}.

For positive Ricci curvature, Yau \cite[Problem~71, p.~304]{Yau} asked whether
every complete noncompact K\"ahler manifold with positive
Ricci curvature is biholomorphic to the complement of a closed
analytic subset of a compact K\"ahler manifold.
Without a volume growth assumption, the answer is negative in every
complex dimension $n\ge3$. Liu and Zhu
\cite[Corollaries~1.5 and~1.6, p.~3]{LZ} constructed examples with infinite
third Betti number. These manifolds admit no analytic compactification
and hence no algebraic compactification.

\Needspace{14\baselineskip}
Under the assumption of Euclidean volume growth, we prove that a
smooth projective compactification exists in every complex dimension.

\begin{theorem}[Projective compactification]\label{cp:positive}
Let $(X^n,g,\omega)$ be a complete noncompact K\"ahler
manifold with $\Ric>0$ and Euclidean volume growth.
Then $X$ is biholomorphic to a quasiprojective variety.
\end{theorem}

Mok \cite[Main Theorem, p.~373]{Mok} proved quasiprojectivity under the additional
assumptions of quadratic scalar curvature decay and finiteness of
the integral of the top power of the Ricci form. W.-K.~To \cite[Main Theorem]{To}
gave a related embedding criterion involving a comparison between
bisectional and Ricci curvature. Liu \cite[Theorem~1.1(III)]{LiuComp}
proved quasiprojectivity assuming quadratic decay of the full
curvature tensor. Theorem~\ref{cp:positive} removes this decay assumption.

In the Ricci-flat case with
Euclidean volume growth, Sun and Zhang \cite[Theorem~1.1, p.~2]{SZ}
obtain a projective crepant resolution of an affine variety.

In Theorem~\ref{inf:qp} we give an alternative proof of
quasiprojectivity in the Ricci-flat case. Starting from the local lifts
of Proposition~\ref{prop:smoothlift}, we recover the global approximation
of Sun and Zhang \cite[Theorem~2.8, p.~10]{SZ}. A finite family of
polynomial growth functions then gives a proper bimeromorphic map
to a normal affine variety.

In Section~\ref{cp:cones} we relate the integral of the top power of
the Ricci form to the scalar curvature measures of the tangent cones
at infinity.

\subsection{Analytic structure and the metric singular set}
For polarized K\"ahler--Einstein limits, Donaldson and Sun
\cite[Theorem~1.2]{DS2} showed that each tangent cone is a normal
affine variety. Under a lower Ricci bound and without a polarization,
Liu and Sz\'ekelyhidi \cite[Theorem~1]{LS2} showed that each tangent
cone is homeomorphic to a normal affine variety. They asked whether
the complex structure extends to the limit space itself
\cite[\S~1]{LS2}. We answer this question affirmatively.

For sufficiently small
$\eps=\eps(n)>0$, put
\begin{equation}\label{eq:R}
 R=\left\{x\in Z:\lim_{r\downarrow0}
       \frac{\mu(B_r(x))}{\nu_m r^m}>1-\eps\right\},\qquad S=Z\setminus R.
\end{equation}
After passage to a subsequence, the holomorphic charts of Liu and
Sz\'ekelyhidi \cite[Theorem~1.4 and Proposition~2.4]{LS1} give $R$ the
structure of a complex manifold. We fix the resulting atlas. For every
open $U\subset Z$ define
\begin{equation}\label{eq:sheaf}
 \OZ(U)=\{h\in C(U,\C): h|_{U\cap R}\text{ is holomorphic}\}.
\end{equation}

\begin{theorem}[Complex structure of the limit]\label{thm:main}
Assume \eqref{eq:hyp} and fix a subsequence defining the atlas on $R$.
\begin{enumerate}
\item[\textup{(i)}] The ringed space $(Z,\OZ)$ of \eqref{eq:sheaf} is
a normal complex analytic space of pure dimension $n$.
\item[\textup{(ii)}] The metric singular set is exactly a countable
increasing union of closed complex analytic subsets of $Z$.
\end{enumerate}
\end{theorem}

Here metric singularity means that the point has a non-Euclidean
tangent cone. The metric regular set need not be open.
For limits of K\"ahler--Einstein Fano manifolds, Tian
\cite[Theorem~1.6]{TianC0} showed that the singular set is a
projective subvariety. Donaldson and Sun \cite[Proposition~4.14, p.~93]{DS1}
identified the metric and analytic singular sets for polarized
K\"ahler--Einstein limits. Liu and Sz\'ekelyhidi
\cite[Theorem~1.3]{LS1} proved part~\textup{(ii)} for compact
polarized limits under a lower Ricci bound.

Theorem~\ref{sing} proves part~\textup{(ii)} using the Lelong numbers of a
positive closed current on the smooth locus. Under two-sided Ricci bounds
the metric and analytic singular sets coincide (Corollary~\ref{smooth}).
Together with part~\textup{(i)}, this proves Sun's conjecture for
K\"ahler--Einstein limits \cite[Conjecture~5.9]{SunBub}. Under the same
two-sided bounds, Sun, Wang and Zhang \cite[Corollary~1.4, p.~2]{SWZ} proved
that polarized limits are klt. Corollary~\ref{cor:twosidedklt} removes the
polarization. With only a lower Ricci bound, Theorem~\ref{thm:klt} gives
the klt conclusion at $\Q$-Gorenstein germs and a threefold example
where this hypothesis fails.

\subsection{Noncollapsing limits of Calabi--Yau metrics}
Let $X$ be a fixed compact Calabi--Yau manifold. As a K\"ahler
class approaches a nef and big class, the limiting distance is
known in the projective case of a crepant resolution by work of Rong
and Zhang \cite[Theorem~1.2, pp.~4--5]{RZ} and in general by Collins and Tosatti
\cite[Theorem~1.6, pp.~4--5]{CT}. Tosatti \cite[Conjecture~3.8, p.~10]{T1} proposed
an identification of this metric completion with a normal compact
K\"ahler space and a codimension bound for its singular set. He
also asked, immediately after the conjecture, whether the tangent
cone at each singular point is unique. See also
\cite[Question~4.3 and Theorem~4.5, p.~20]{T2}. For the projective case
with a semiample line bundle see Song \cite[Corollary~1.1, p.~4]{Song}. For polarized
singular K\"ahler--Einstein spaces admitting approximation by
constant scalar curvature K\"ahler metrics, see Sz\'ekelyhidi
\cite[Theorem~4]{SzeRCD}.

\Needspace{16\baselineskip}
\begin{theorem}[Variation of the K\"ahler class]\label{intro:cy}
Let $X^n$ be a compact K\"ahler manifold with $c_1(X)=0$
in real cohomology. Let $a_i$ be K\"ahler classes converging to a
nef and big real $(1,1)$-class $a$, and let $d_{a_i}$ be the
distances of the Ricci-flat representatives. There is a
bimeromorphic holomorphic contraction $\pi:X\to Y$ onto a normal
compact K\"ahler space with $a=\pi^*[\eta]$ for a K\"ahler class
$[\eta]$ on $Y$. The spaces $(X,d_{a_i})$ converge in the
Gromov--Hausdorff sense to a space $Z_a$ biholomorphic to $Y$
via the identification off the null locus. For the resulting
distance $d_Y$,
\[
  \sup_{x,y\in X}\big|d_{a_i}(x,y)-d_Y(\pi x,\pi y)\big|\longrightarrow 0 .
\]
The metric and analytic singular sets coincide and have real
Hausdorff codimension at least four. Every point of $Z_a$ has a
unique metric tangent cone.
\end{theorem}

The contraction in \cite[Conjecture~3.6, p.~9]{T1} is supplied by
the transcendental base-point-free theorem of Hacon and Xie
\cite[Theorem~1.4]{HX}. Combining this input with
Corollary~\ref{cy} and Proposition~\ref{marked} proves
Theorem~\ref{intro:cy} and gives the assertions of
\cite[Conjecture~3.8, p.~10]{T1} in its noncollapsing setting. No
rationality of $a$ is needed. Independently of the contraction,
Theorem~\ref{rate} gives the quantitative estimate
\[
  d_{\rm GH}(Z_a,Z_b)\le C(X,B,v)\,\|a-b\|^{2/(2n+1)}
\]
for nef and big classes $a,b$ in a compact set $B\subset
H^{1,1}(X,\R)$ with both top self-intersections at least $v>0$.
This bound concerns the unmarked spaces.

\subsection{Deformation finiteness}
Let $n$ be a positive integer and let $D,v>0$. We consider compact connected
\kah{} manifolds $(X,\omega)$ of complex dimension $n$ satisfying
\begin{equation}\label{fin:eq:metric}
 \Ric(\omega)\geq-\omega,\qquad
 \diam_\omega X\leq D,\qquad \Vol_\omega X\geq v .
\end{equation}
We use the volume form $\omega^n/n!$. Deformation equivalence is the
equivalence relation on compact complex manifolds generated by pairs
of fibers of proper holomorphic submersions over connected complex
manifolds. Intermediate fibers need not satisfy \eqref{fin:eq:metric}.

\begin{theorem}[Deformation finiteness]\label{fin:thm:main}
For fixed $n\ge1$ and $D,v>0$, the compact connected K\"ahler manifolds
of complex dimension $n$ satisfying \eqref{fin:eq:metric} belong to
finitely many complex deformation classes.
\end{theorem}

\begin{corollary}\label{fin:cor:main}
For fixed $n,D,v$ the manifolds in Theorem~\ref{fin:thm:main} have only
finitely many oriented diffeomorphism types, with the orientations
induced by their complex structures.
\end{corollary}

Finiteness theorems have a long history in Riemannian geometry.
For closed manifolds of real dimension $m$ with the diameter and
volume bounds in \eqref{fin:eq:metric}, Cheeger's finiteness theorem
\cite{CheFin}, in the form proved by Peters \cite{PetersFin}, gives
diffeomorphism finiteness under a two-sided sectional curvature bound. Anderson and Cheeger
\cite{ACFin} obtained the same conclusion under a two-sided Ricci
bound and an $L^{m/2}$ bound on the curvature tensor. In dimension
four, Cheeger and Naber \cite[Theorem~1.12, p.~1096]{CN} removed the integral
curvature assumption, resolving a conjecture of Anderson. More
recently, Jiang and Wei \cite[Theorem~1.1, p.~2]{JW} removed the
upper Ricci bound in the Anderson--Cheeger theorem. For K\"ahler
surfaces, they showed that an $L^2$ bound on the scalar curvature
suffices \cite[Theorem~1.2, p.~2]{JW}.

In general Riemannian geometry the bounds in \eqref{fin:eq:metric}
alone do not even imply homotopy finiteness. Indeed, Perelman
\cite[p.~157]{Perelman} constructed metrics of positive Ricci curvature on
the connected sums $\#_k\mathbb{CP}^2$ with diameter one and a uniform
positive lower volume bound. Their second Betti numbers equal $k$.
Taking products with fixed round spheres gives analogous examples in
every even real dimension greater than four.

In the K\"ahler setting, Theorem~\ref{fin:thm:main} establishes the
stronger conclusion of deformation finiteness in arbitrary complex
dimension, without any upper Ricci bound, integral curvature bound
or polarization assumption. The local ingredient that permits us
to deform the limit is Proposition~\ref{fin:prop:klt}. Even when $K_Z$ is not
$\Q$-Cartier, there is locally an effective rational divisor $\Delta$
such that $(Z,\Delta)$ is Kawamata log terminal. In particular,
$Z$ is Cohen--Macaulay, so finite projections onto smooth spaces of
the same dimension are flat. We use this flatness to deform the
multiplication tables of the local algebras. Sections~\ref{fin:sec:contract}
and~\ref{fin:sec:family} explain how these local deformations fit together.

\subsection{Notation and conventions}

K\"ahler manifolds are assumed to be connected.
For later changes of basepoint let $V_\kappa(s)$ be the volume of a ball
of radius $s$ in the simply connected $m$-dimensional space form
of curvature $\kappa=-\Lambda/(m-1)$. For $d_{g_i}(x_i,p_i)\le L$ we have
$B_1(p_i)\subset B_{L+1}(x_i)$. Bishop--Gromov comparison gives
\begin{equation}\label{eq:pointedbg}
 \Vol_{g_i}B_s(x_i)\ge v\frac{V_\kappa(s)}{V_\kappa(L+1)}
 \ge c_Ls^m,\qquad c_L=\frac{v\nu_m}{V_\kappa(L+1)},\quad 0<s\le1.
\end{equation}
This bound is uniform on each bounded region. In the compact case
a diameter bound and a positive lower bound for total volume suffice
by the same comparison.
We use $d^c=\frac{\ii}{2}(\dbar-\partial)$, so that
$\ddc=\ii\partial\dbar$. We write $d\lambda$ for coordinate Lebesgue
measure and absorb fixed volume normalization factors in metric
determinants. A plurisubharmonic function is always taken in its upper
semicontinuous representative. Constants denoted by $C$ may change from
line to line. Here $\mathrm i=\sqrt{-1}$. Statements about neighborhoods of a compact fiber
allow shrinking the base. We normalize Lelong numbers by
$\nu(\log|z|^2,0)=1$. For a current $\ddc u$ we use the number of
its potential $u$ in this convention.

\medskip
\noindent\textbf{Use of AI.}\enspace The authors directed this research and used AI to develop and test arguments, identify gaps in proofs, and prepare the manuscript. The authors take responsibility for the mathematical content of the paper.

\par
\linespread{1.06}\selectfont
\section{Ideas of the proofs}\label{sec:ideas}

\pdfbookmark[2]{Holomorphic functions and local coordinates}{idea.lift}
\noindent\textbf{Idea of the proof of Theorems~\ref{thm:onecone}
and~\ref{intro:chart}.}
Rescale relatively compact balls so that the available radii tend to
infinity and the limit is a cone $C$ with vertex $o$. Compact curves may
obstruct strict plurisubharmonicity. We solve $\Delta P_i=2n$ with
$P_i$ close to $r^2/2$ and work with compactly supported tests on larger
interior balls. We first lift functions on product cones. The resulting
charts give the capacity estimate for general cones. Peak functions and
the characters of the rotation group then give a finite homogeneous
tuple $f$ separating the prescribed pairs, with $f^{-1}(0)=\{o\}$.

The existence of such functions on the cone alone does not supply
approximations on the smooth balls \cite[Remark~14]{LS2}.
Appendix~\ref{sec:interior} gives harmonic approximations $f_i$.
Put $D=\dbar$. On a fixed ball we have
$\delta_i=\sum_j\|Df_{ij}\|_{L^P}\to0$ for $P=2n+2$.
Adjoin exterior generators $e_j$ of degree $-1$ and set
\[
 \DD_i=D+\iota_{f_i},\qquad \DD_i^2 e_j=Df_{ij},
 \qquad \LL_i T=[\DD_i,T].
\]
We correct the derivation $\DD_i$ so that its square tends to zero.
The estimate required at each step must hold on the \emph{same} ball.
Indeed, a fixed loss of radius at each step would leave no domain
on which to take the limit.

On the expanding balls we use the maximal Dolbeault complex with
its Hilbert adjoint. The Bochner--Kodaira--Nakano inequality applied
after an interior cutoff gives approximate primitives. An interior
estimate for $D+D^*$ improves the integrability of the primitives and
errors as we descend in form degree. To recover the entire working
ball we use the lower bound for $|f_i|$ on an annulus about the
vertex. There we put
\[
 h_i=|f_i|^{-2}\sum_j\overline{f_{ij}}e_j,\qquad
 b_i=h_i(1+Dh_i)^{-1}.
\]
The inverse is a finite sum and $\DD_i b_i$ differs from $1$ by a
term controlled by $\delta_i$. We use $b_i$ first to cut off the
data and then to correct the error left on the outer annulus.
Proposition~\ref{prop:linear} gives an approximate inverse for
$\LL_i$ whose error on $R$ is bounded by
$\theta\|R\|_*+C_\theta\|\LL_iR\|_*$.

To obtain functions, introduce $z\in\C^N$ and put
\[
 a_0=-\iota_z,\quad Q_k=\DD_i+a_k,\quad R_k=Q_k^2,\quad
 a_{k+1}=a_k-U_k,
\]
where $U_k$ is the approximate solution of $\LL_i U_k=R_k$.
Since $[Q_k,R_k]=0$, the last term in the error estimate is
controlled by $\|a_k\|_\rho\|R_k\|_\rho$ in the weighted coefficient
norm. Taking first $\rho$ small and then $i$ large gives
$\|R_k\|_\rho\le2^{-k}\delta_i$. The component of $Q_k e_j$ of ordinary
form degree zero is $F_{kj}=f_{ij}-z_j+u_{kj}$. Solve
$F_k(x,g_{ik}(x))=0$ on a smaller ball. On this graph all terms
containing $F_k$ vanish, so
\[
 \|Dg_{ik}\|_{L^P}\le C\|R_k\|_\rho .
\]
Letting $k$ tend to infinity with $i$ fixed gives a holomorphic
tuple within $C\delta_i$ of $f_i$. Dilation gives the approximation
on expanding balls.

For $\R^{2n-2}\times C_\beta$ we lift the $n-1$ flat coordinates
and the transverse coordinate $w=s^{1/\beta}e^{\ii\theta}$. Counting
preimages off the axis gives a proper modification over a smaller
target ball. If $W_i$ denotes its volume density and $u_i$ a potential
for the pushforward of the K\"ahler form, the Ricci bound makes
$-\log W_i+\eps_i u_i$ plurisubharmonic, with $\eps_i\to0$.
A critical value forces a Lelong number at least one. Volume
convergence and Fatou's lemma bound the Lelong numbers of any limit
by $1-\beta$. Upper semicontinuity excludes critical values in the
interior, giving the asserted coordinates.

\medskip
\Needspace{6\baselineskip}
\pdfbookmark[2]{Normality and the metric singular set}{idea.normal}
\noindent\textbf{Idea of the proof of Theorem~\ref{thm:main}.}
Fix $x\in Z$. The lifts on rescalings of $Z$ give a proper continuous
surjection $F:U\to Y$ onto a normal complex space with
\[
 F_*(\OZ|_U)=\OO_Y,\qquad F^{-1}(F(x))=\{x\}.
\]
A nearby fiber can be larger than the neighborhoods on which we can
separate its points by holomorphic functions. We explain how to
replace a holomorphic function by a cutoff whose Levi form is
controlled, and how to read off its value from the target.

A finite projection of $Y$ and the Schwarz lemma bound the diameter
of preimages near $F(x)$ by a power of the radius. On a resolution
$\pi:X\to Y$, this estimate makes the potentials of the limiting
K\"ahler current finite along the central fiber. To obtain control
over neighboring fibers, we first prove that the transported volume
density on $X$ belongs locally to $L^{1+\delta}$ for some $\delta>0$.
We define the exceptional set intrinsically by failure of
\eqref{eq:good}. If this set were nonempty, Baire's theorem would give
uniform estimates for holomorphic separation on a relatively open
part of it. With $q$ and $\psi$ as in \eqref{eq:psi}, consider the
ideal $(\JJ(\psi):q)$. The separation estimate controls the volume
of tubes about its zero set. Combining this bound with strong
openness and H\"older's inequality in \eqref{eq:threefactors} gives
$q\in\JJ(\psi)_a$ at every point over the center. This gives
\eqref{eq:good} there, a contradiction. Principalizing one multiplier ideal
then bounds the Jacobian orders needed to compare the resolutions
constructed at different centers. Negativity of exceptional divisors
gives a point of finiteness on each nearby fiber. Exactness on the
resolved components and connectedness of the fiber then give
finiteness on the entire fiber.

Suppose $F(z_1)=F(z_2)=y$ and $z_1\ne z_2$. The separating tuple at
$z_1$ gives a cutoff $\eta=\chi(|H|^2)$ supported away from $z_2$,
with $\eta(z_1)=1$ and $-C\omega\le\ddc\eta\le C\omega$ on $R$.
Transport it to the resolution where the map is invertible. For a
local potential $u$, the two functions $u\pm c\eta$ extend as
plurisubharmonic functions $u^\pm$ for sufficiently small $c>0$.
Their sum restricts to a finite pluriharmonic function on each
resolved fiber component. Thus $(u^+-u^-)/(2c)$ is constant on the
connected fiber over $y$. Comparing with a resolution centered at
each $z_j$ identifies this constant with $\eta(z_j)$, a contradiction.
The sheaf identity now identifies the local structures on overlaps.

Finally, at an analytically smooth but metrically singular point the
determinant estimate of Section~\ref{sec:singular} gives
$\lambda(z(B_r))\le Cr^{2n+\gamma}$ in holomorphic coordinates.
Noncollapse and Skoda's theorem force a positive Lelong number for
$-\log W+\Lambda u$, where $W$ is the volume density and $\ddc u$
the limiting K\"ahler current. Almost Euclidean charts give zero
Lelong number at metric regular points. The analyticity theorem for
Lelong level sets and extension across the analytic singular locus
give part~\textup{(ii)}.

\medskip
\Needspace{6\baselineskip}
\pdfbookmark[2]{Uniqueness of tangent cones}{idea.unique}
\noindent\textbf{Idea of the proof of Theorem~\ref{intro:unique}.}
Filter holomorphic germs by their orders of vanishing. For $t$
outside the common discrete holomorphic spectrum, equality at slope
$t$ in the three-ball inequality on a cone would produce a homogeneous
function of degree $t$. Compactness thus gives a strict implication
between successive growth ratios at all small scales. Taking limits
of bases adapted to the filtration and lifting prescribed homogeneous
functions in the opposite direction identify the dimensions of its
graded pieces with those on each cone.

The dimensions alone lose the multiplication law. We write the
multiplication maps up to a fixed degree in orthonormal bases varying
continuously with scale. The resulting tensors have a connected
cluster set. Choose a cone with minimal graded automorphism group
dimension. Choose a cutoff large enough for the uniform rank bound
and for the generators and relations of this cone. On a transverse
slice, reductivity and the stabilizer dimension bound put all nearby
limiting tensors in the same complex orbit. The relations and the
rank bound extend each truncated isomorphism to a graded isomorphism.
Metric uniqueness \cite[Proposition~4.8]{DS2} then gives a graded
holomorphic isometry. Since it preserves the unit ball inner products,
the corresponding tensors are in the same unitary orbit. Its intersection
with the cluster set is open by translating the local argument and
closed by compactness. Connectedness gives one unitary orbit for all limits.
Section~\ref{sec:infty} uses the growth filtration of global functions
for the analogous argument at infinity.

\medskip
\Needspace{6\baselineskip}
\pdfbookmark[2]{Variation of the K\"ahler class}{idea.cy}
\noindent\textbf{Idea of the proof of Theorem~\ref{intro:cy}.}
After normalizing their volumes, two Ricci-flat metrics in classes
$a,b$ have the same volume form. If $\lambda_j$ are their relative
eigenvalues, then $\prod_j\lambda_j=1$. An intersection calculation
bounds $\|\max_j|\sqrt{\lambda_j}-1|\|_2$ by $C\delta$ for
$\delta=\|a-b\|$. The segment inequality applied to pairs of small
sets bounds the averaged length error by $C\delta r^{(1-2n)/2}$.
Balancing this with the endpoint error $Cr$ gives the exponent
$2/(2n+1)$ in Theorem~\ref{rate}.

To retain the identification of points, let $\pi:X\to Y$ be the
contraction given by the transcendental base-point-free theorem.
The Chern--Lu inequality gives a Lipschitz map $Z_a\to Y$ in the
limit. Local potentials descending to $Y$ pull back to strictly
plurisubharmonic potentials on $Z_a$, excluding holomorphic discs
in the fibers. The map is finite and bimeromorphic, hence an
isomorphism by normality. Compactness now gives uniform convergence
of the distances on $X\times X$.

\medskip
\Needspace{6\baselineskip}
\pdfbookmark[2]{Weak convergence of scalar curvature measures}{idea.scalar}
\noindent\textbf{Idea of the proof of Theorem~\ref{intro:scalar}.}
There are two difficulties. Scalar curvature can concentrate along
a set of real codimension two. Even near a metric regular point,
different subsequences can give different complex structures and
the limiting measure need not be absolutely continuous.

We first obtain a local $L^1$ estimate independently of the
normality theorem. Put $m=2n$. On a unit ball let
$\xi_i=\mathbf 1_{B_1}(S_i+m\Lambda)dV_i$. If the masses diverge,
rescale at a ball nearly maximizing
$s^{2-m}\xi_i(B_s(q))$ for $0<s\le1$ and normalize by this supremum.
The resulting measures have a nonzero limit absolutely continuous
with respect to $\HH^{m-2}$. We can therefore rescale a second time
at a point of its support with a tangent cone
$\R^{m-2}\times C_\beta$, allowing $\beta=1$. At each fixed scale
we take the original index so large that the unnormalized rescaled
mass still tends to infinity. This contradicts the integral estimate
in the product charts of Theorem~\ref{intro:chart}.

In those charts the transverse volume density of the cone is
$W_C=\beta^2|w|^{-2(1-\beta)}$. In the scalar curvature integral it
cancels the inverse conformal factor in the normal direction, leaving
\[
             -\Delta_{\R^2}\log W_C=4\pi(1-\beta)\delta_0.
\]
Lemma~\ref{sc:productmass} permits passage to this identity from
the smooth manifolds. The local mass bound discards the exceptional
set of zero $\HH^{m-2}$ measure. Differentiation on the rectifiable
stratum gives \eqref{sc:sing}.

Now compare two charts $x,y$ about a metric regular point. Write
$F=y\circ x^{-1}$, $G_x$ for the real metric matrix in $x$, and
$D_x,D_y$ for the volume densities. The real coordinate functions
are harmonic, so we can compute their mixed gradient pairings using
only the common metric measure Laplacian,
\[
 C_{ab}=\tfrac12\Delta_Z(x^a y^b),\qquad DF=C^tG_x .
\]
Integration by parts with the divergence-free gradients shows that
both complex structures $I,J$ are parallel for the same weak
connection. Decompose by the eigenvalues of $-(IJ+JI)/2$. On the
$\pm1$ summands the transition is holomorphic or antiholomorphic.
On the remaining summand the commutator $IJ-JI$ gives holomorphic
symplectic forms. Taking their top powers expresses the corresponding
volume terms in the two charts separately. It follows that
$\log D_x-\log D_y$ has a harmonic representative on the whole
neighborhood. First take $\varphi=\chi\circ y$ with $\chi$ smooth
and compactly supported in a smaller coordinate image. Lift $y$
harmonically on both sequences. The chain rule and the gradient
estimate give uniformly bounded Laplacians for the resulting tests.
Passing to the limit as in \eqref{sc:diffmeasure} gives
\[
 \int\varphi\,d(\sigma_x-\sigma_y)
       =-\int(\log D_x-\log D_y)\Delta_Z\varphi\,d\mu=0.
\]
Uniform approximation on compact subcharts and local bounds on
total variation give equality against all continuous tests of
compact support there. The formula on the metric singular set
then proves uniqueness.

\medskip
\Needspace{6\baselineskip}
\pdfbookmark[2]{Projective compactification}{idea.projective}
\noindent\textbf{Idea of the proof of Theorem~\ref{cp:positive}.}
For a curve the conclusion follows from uniformization and the
Liouville theorem for positive harmonic functions, as explained in
Section~\ref{cp:growth}. Suppose henceforth that $n\ge2$.
Let $L=K_X^{-1}$ with the metric $h$ induced by the K\"ahler form.
To change the metric it suffices to solve the scalar equation $\Delta u=S$. The
renormalized Green integral \eqref{cp:potential} gives such a function
with bounded mean oscillation. The curvature of $h_0=h e^u$ has
zero trace. With the metric $h^{-a}\otimes h_0^b$ on
$K_X^a\otimes L^b$, the logarithm of the squared norm of a
holomorphic section is subharmonic. The sections of growth at most
$d$ form a space $V_{a,b}(d)$ of dimension at most $C(1+d)^n$.

We need a bound for the order of a nonzero section $s$ at
\emph{every} point. For $M(t)=\sup_{B_t}\log|s|^2$ in this metric,
choose arbitrarily large powers $R$ of four such that
\[
                 M(4R)-M(R)\le 2d\log4+1 .
\]
These radii may depend on $s$. The weak Harnack inequality and the
John--Nirenberg inequality give \eqref{cp:ell} for the normalized
logarithm $\ell_R$. On the domains of Proposition~\ref{cp:domain}
we solve a weighted $\dbar$ equation for a cutoff of $\ell_R/T$,
where $T=A(1+b+d)$. A convex weight controls the derivative of the
cutoff on its transition region. Choose a solution $H$ satisfying
the limiting weighted estimate in \eqref{cp:l2}. The estimate and
\eqref{cp:ell} make the mean of $|1-F|$ small for
$F=\chi(\ell_R/T)-H$ when $A$ is large. Since $F$ is holomorphic,
the mean value inequality gives $|F|\ge1/2$ on an inner ball.
Near each zero of $s$ in this ball we have $H=-F$, so the weighted
estimate gives local integrability of $|s|^{-2/T}$.
Thus $\ord_xs<nT$. The inner balls exhaust $X$.

To prescribe first jets, choose local sections with the desired
jets, cut them off and solve for the error with logarithmic poles
of coefficient $n+1$ at the prescribed points. Positivity of the
Ricci form absorbs the cutoff errors after taking a sufficiently
high power of $L$. The correction is integrable in squared norm
against $|z|^{-2(n+1)}$ and therefore vanishes to order at least
two. This gives local coordinates by ratios of sections at every
point. The dimension estimate makes the quotient
field a finite extension of a rational function field. On a first
smooth projective model $Y$ we identify the image of a smaller
open set by studying integrable twisted bicanonical sections.
Their poles lie on finitely many divisors, and extension from
complete intersection curves detects the missing points
(Lemma~\ref{cp:poles}).

There is still a finiteness problem since the tuples giving local
coordinates may depend on the point in a noncompact space. Restrict
$\ord_x$ to the quotient field and denote the resulting divisorial
valuation by $v_x$. The formula $A_x=n+\ord_x\zeta_X$ for its log
discrepancy and the order estimate show that only finitely many
vectors $(A_x,v_x(D_1),\ldots,v_x(D_h))$ occur for the boundary
divisors. Fix one such vector. For a Jacobian $J$, clearing poles
as in \eqref{cp:jetorder} converts $J(x)=0$ into a closed contact
condition on jets of $Y$. The closures of transverse jets realizing
$v_x$ have codimension at most $A_x$ at every level.
For each irreducible set $T$ of jets still under consideration,
choose a point $x$ with the fixed vector and jet closure in $T$, if one
exists, and a Jacobian nonzero at $x$. After raising the jet level,
the contact condition cuts out a proper closed subset of the inverse
image of $T$. Each of its components has strictly larger codimension.
This process terminates even though the jet levels need not
be bounded in advance. The finitely many resulting tuples give a
second projective model to which we apply the pole argument on
each chart.

\medskip
\Needspace{6\baselineskip}
\pdfbookmark[2]{Deformation finiteness}{idea.finite}
\noindent\textbf{Idea of the proof of Theorem~\ref{fin:thm:main}.}
Take a sequence $X_i$ satisfying \eqref{fin:eq:metric} and pass to
a Gromov--Hausdorff limit $Z$. If the $X_i$ were themselves fibers
of a proper flat deformation of $Z$ at parameters approaching the
origin, we could pass to a smooth irreducible base germ as in
Lemma~\ref{fin:lem:parameters} and restrict to the open set of
smooth fibers. The difficulty is that every lift of a local holomorphic
function is constant on any compact connected curve in its domain.
To keep track of these curves we construct proper bimeromorphic maps
\begin{equation}\label{fin:eq:factor}
             X_i\xrightarrow{\,g_i\,}V_i\xrightarrow{\,h_i\,}Y_i,
             \qquad f_i=h_i g_i ,
\end{equation}
where the ambient diameters of the fibers of $f_i$ tend uniformly
to zero, $Y_i$ deforms $Z$, and $V_i$ is the relative anticanonical
model of $X_i$ over $Y_i$. We describe how to pass from a family
of the $Y_i$ to finitely many families containing the $X_i$.

Choose a finite projection $p:U\to B$ at $x\in Z$ with central
fiber $\{x\}$. To deform $U$ by deforming its multiplication table,
we need $p_*\OO_U$ to be locally free. The canonical class of
$U$ may have no rational Cartier index. Write
$\eta=p^*(dz_1\wedge\cdots\wedge dz_n)$, $|\eta|^2=J\,d\mu$ and
$\ddc w=p_*T$. The trace estimate \eqref{eq:trace-decay} gives
$w(0)>-\infty$. On the unramified sheets
$\psi=\log J+\Lambda w\circ p$ is plurisubharmonic.
The negative power estimate \eqref{eq:good} implies integrability
of $e^{-M\psi/(M-1)}|\eta|^2$ for large $M$. In the space with
weight $e^{-M\psi}|\eta|^2$, the Ohsawa--Takegoshi theorem gives a
lower bound for the evaluation kernel. Taking a Gaussian linear
combination of an orthonormal basis gives a holomorphic function
$G$ for which
\[
 \Delta=\frac{\Div G}{M-1}-\Div\eta\ge0,\qquad
                 \int |G|^{-2/(M-1)}|\eta|^2<\infty .
\]
Divisibility along the ramification divisor gives the first assertion.
The second gives precisely the klt inequalities on a log resolution.
Rationality and the Cohen--Macaulay property follow, as does the
required local freeness.

We next lift the projection and a basis of $p_*\OO_U$ to the $X_i$.
Here the tuples $H_j$ on rescaled balls have already been made
holomorphic by Appendix~\ref{sec:appendix}. Consequently
$(\dbar+\iota_{H_j-z})^2=0$. Iterating the approximate solution
on the same ball and substituting $z=H_j$ gives an exact local
$\dbar$ estimate. This lifts arbitrary holomorphic germs. Over
smaller polydiscs the connected components of the fibers of each
lifted projection shrink uniformly in diameter. A component meeting
an inner overlap lies in the larger domain of the other projection,
which is constant on this compact connected component. Applying
this in both directions identifies the local Stein factorizations.
To prove convergence of the multiplication tables we keep the full
fiber algebras, including the nilpotents at branch values.
In Section~\ref{fin:sec:family} we interpolate the tables and the
changes of charts over a single Banach analytic space. A Koszul
resolution verifies the hypothesis of Douady's theorem, which places
$Y_i$ and $Z$ in a finite-dimensional proper flat family.

Near a fiber of $f_i$ we take a potential for the trace of
$\omega_i$ under the lifted projection and pull it back. Its Levi
form dominates $\omega_i$. The finiteness of the limiting trace
potential at the center allows us to make the multiplier ideal
trivial for any prescribed fixed multiple when $i$ is large.
Vanishing gives local projectivity. If a contracted curve had
positive canonical degree, the boundary of
Lemma~\ref{fin:lem:boundary} with $b=2n+2$ and the length bound
for extremal rays would give a rational curve $C$ satisfying
\[
  2n\ge -(K_{X_i}+b\Delta_{X_i})\cdot C
             >(b-1)K_{X_i}\cdot C\ge 2n+1 .
\]
Thus $-K_{X_i}$ is $f_i$-nef. Relative base-point-freeness gives \eqref{fin:eq:factor}
with $K_{X_i}=g_i^*K_{V_i}$.

The exceptional divisors of $h_i$ may have centers of different
dimensions. On a fixed family of modifications $W_i\to Y_i$, let
$C_E$ be the center of such a divisor $E$ and $k_E$ the order of
the Jacobian ideal of $f_i$ on its strict transform in $X_i$.
Pairing the current of this ideal with a mixed product of degrees
$n-1-d$ and $d$ gives
\[
              \sum_{\dim C_E=d} k_E\int_{C_E}\eta_W^d\le C .
\]
For the upper bound we use the Ricci integral estimate and the
Khovanskii--Teissier inequalities. For the lower bound on a general
fiber over $C_E$ we use the integral degree of the relatively ample
bundle $\OO_{V_i}(-mK_{V_i})$, where here $m$ is a tensor exponent
depending only on $n$.
On $Y_i$ this bounds the number and orders of the divisors.
On successive modifications it gives compactness of the cycles
representing their centers. Blowing up a center of codimension at
least two lowers the discrepancy by at least one, and the initial
discrepancy on a smooth model is bounded by $k_E$. We thus extract
the divisors in a family after finitely many steps and recover the
$V_i$ by relative anticanonical sections.

Finally, a Cartier divisor pulled back from $V_i$ has degree zero
on every curve contracted by $g_i$. To distinguish small crepant
models we use local Weil divisor classes, obtained by tracking the
class of $\omega_i$ on the common isomorphism locus.
The key point is finite local monodromy on
$H^2$ of the smooth parts of nearby fibers of a deformation of a
rational singularity. On the link, induction gives finite monodromy
on the quotient in \eqref{fin:eq:edge}. A power of monodromy could
still act by a unipotent extension. Transport compact two-cycles
from the smooth part of the central link over the entire disc and
let $P$ be evaluation on these cycles. For monodromy $T$ we have
$PT=P$, and $P\iota$ is injective on the central cohomology. Thus
\[
             (T^N-1)H^2(L_t^*)\subset\im\iota\cap\ker P=0.
\]
After changes of base the local classes can be expressed in terms of
Weil divisors on the total space, with Cartier differences on overlaps.
Finiteness of relative ample models now gives finitely many families.
The discrepancy comparison in Section~\ref{fin:sec:proof} identifies
each selected $X_i$ with an actual fiber of one of them. Infinitely
many such fibers lie in one proper holomorphic submersion over a
connected base. This proves deformation finiteness, and Ehresmann's
theorem gives Corollary~\ref{fin:cor:main}.

\addtocontents{toc}{\protect\vspace{2pt}}
\section{Holomorphic charts and the limiting K\"ahler form}\label{sec:charts}

The limit is a proper geodesic space, in particular complete and
second countable. By \eqref{eq:pointedbg} and volume convergence
\cite[Theorem~5.9, p.~434]{CC}, the Riemannian measures converge locally to $\mu$, with
uniform small-ball bounds on bounded subsets. We use local
Poincar\'e and Sobolev inequalities and the structure theory of
noncollapsed Ricci limits \cite{CC,CJN} on such subsets.

Relative volume comparison and continuity of ball volumes at fixed
radius give openness of $R$. To choose one atlas, exhaust $R$ by
$K_j=\overline B_j(p)\cap\{x:\dist(x,S)\ge 1/j\}$, taking the distance
to the empty set to be infinite. At each point of $R$, volume
convergence and almost Euclidean volume rigidity give a scale on which
\cite[Theorem~1.4 and Proposition~2.4]{LS1} apply with room to shrink.
Cover each $K_j$ by finitely many inner charts. A diagonal subsequence
realizes convergence of all these charts and their inverses on compact
subcharts. Transition maps converge locally uniformly in both directions,
hence with all derivatives in coordinates. Further local extractions
retain this atlas.

\begin{lemma}\label{lem:thin}
For every compact $K\subset Z$ and all sufficiently small $s>0$,
\begin{equation}\label{eq:tube}
 \mu(K\cap T_s(S))\le C_K s^2,\qquad
 \HH^{m-2}(K\cap S)<\infty ,
\end{equation}
where $T_s$ denotes the open $s$-neighborhood. The set $S$ has locally
zero $2$-capacity. If $U$ is open and connected, then $U\cap R$ is
connected. Every $h\in\OZ(U)$ is weakly harmonic and locally Lipschitz.
\end{lemma}

\begin{proof}
There are $\eta>0$ and $r_0>0$, uniform for centers in a bounded part of
$S$, such that at no scale $0<r<r_0$ is a ball at such a center
$\eta r$-close to the ball about the vertex of a cone splitting off $\R^{m-1}$.
Indeed, otherwise take scales and relative errors tending to zero.
The rescalings have a noncollapsed Ricci limit by a diagonal choice of
smooth approximants. Its unit ball has the same splitting. By the absence of a codimension one stratum
\cite[Theorem~6.1, p.~435]{CC}, the center is regular. The cone ball is therefore Euclidean.
Volume convergence and Bishop--Gromov comparison contradict
\eqref{eq:R} at the original centers. After rescaling a bounded
collection of balls we can apply \cite[Theorem~1.7, p.~413]{CJN} to the
quantitative $(m-2)$-stratum. This proves the first estimate in
\eqref{eq:tube}. A packing by disjoint balls, using noncollapse, proves
the second.

Write $t=d(\,\cdot\,,S)$ and take $\chi_s$ equal to zero for $t\le s^2$,
equal to one for $t\ge s$, and affine in $\log t$ between these values.
Summing over dyadic annuli gives
\begin{equation}\label{eq:capacity}
 \int_K|\nabla\chi_s|^2\dm\le C_K/|\log s|.
\end{equation}
If $U\cap R$ were separated, a function taking the values zero and one
on the two open parts, multiplied by $\chi_s$, would have energy tending
to zero on compact subsets of $U$. The local Poincar\'e inequality on
balls and a chain of overlapping balls force its limit to be constant
almost everywhere. Each nonempty open part has positive measure.

On relatively compact subcharts, a holomorphic function is harmonic by
transporting its coordinate expression to the smooth charts and using
stability of harmonic functions under measured convergence
\cite[Theorem~4.4]{AH}. Apply the Caccioppoli inequality to its real and imaginary
parts with cutoff $\xi\chi_s$, where $\xi$ has compact support in $U$.
Local boundedness and \eqref{eq:capacity} give finite energy up to $S$.
Multiplication by $\chi_s$ and weak compactness give membership in
$W^{1,2}_{\loc}(U)$. Testing with $\chi_s$ times a Lipschitz test function
and letting $s\downarrow0$ proves weak harmonicity on $U$.
The local gradient estimate for harmonic functions on Ricci limits
gives the Lipschitz assertion. Equivalently, one can apply harmonic
approximation \cite[Corollary~4.12]{AH} and the interior gradient
estimate on the smooth balls.
\end{proof}

In particular, locally uniformly bounded families in $\OZ$ are locally
precompact for uniform convergence. The assertion about the limit follows
from the fixed charts on $R$.

\begin{proposition}\label{prop:metric}
There is a positive closed $(1,1)$-current $\omega$ on $R$ with locally
integrable coefficients. On every sufficiently small chart it admits a
continuous potential $u$, and its coefficient matrix $g$ satisfies
\begin{equation}\label{eq:metric}
 g\ge c I,\qquad d\mu=\det g\dl,\qquad
 -\log\det g+\Lambda u\ \text{is plurisubharmonic}.
\end{equation}
Locally $\det g\in L^{1+\delta}$ for some $\delta>0$. In the converging
charts, after extraction, the coefficients of $\omega_i^j$ converge
in $L^1_{\loc}$ to those of $\omega^j$ for $1\le j\le n$.
If $h\in\OZ(U)$ is Lipschitz on a ball with constant $L$, then
$|dh|_g\le C(n,\Lambda)L$ almost everywhere in its intersection with
$R$, for balls of radius at most one.
\end{proposition}

\begin{proof}
Work on a fixed Euclidean ball contained in the images of the smooth
charts for all large $i$. By \cite[Theorem~1.4]{LS1} there are uniformly
bounded potentials $\ddc u_i=\omega_i$. Since $\Delta u_i$ is a
dimensional constant $c_n$, apply the interior gradient estimate to
$u_i-c_nt^2/2$ on the product with a real interval, using
$\Delta=\operatorname{div}\nabla$. On smaller charts we obtain
$u_i\to u$ uniformly. The gradient estimates for the coordinate
functions give $g_i\ge c I$. Set
\[
 v_i=-\log\det g_i+\Lambda u_i.
\]
The Ricci lower bound makes $v_i$ plurisubharmonic. These functions
are locally uniformly bounded above and $\int e^{-v_i}\dl$ is uniformly
bounded on smaller balls. Compactness of plurisubharmonic functions
and Fatou's lemma yield a subsequence converging in $L^1_{\loc}$ and
almost everywhere to $v$, with $e^{-v}$ locally integrable. The possibility
of convergence to $-\infty$ is excluded by the same integral bound.
By the strong openness theorem \cite[Theorem~1.1, p.~2]{GZ} and then semicontinuity of
complex singularity exponents \cite[Theorem~0.2]{DK}, $e^{-v_i}$ is
uniformly bounded in $L^{1+\delta}$ on a smaller ball, for some
$\delta>0$. Consequently
\[
 D_i=\det g_i\longrightarrow D=\exp(-v+\Lambda u)
       \quad\text{in }L^1_{\loc},\qquad D>0\ \text{a.e.}
\]

We include a direct argument for convergence of the matrices. For
$0\le\chi\in C_c^\infty$ in the coordinate ball, concavity of
$\log\det$ gives
\begin{equation}\label{eq:concave}
 0\le\int\chi\left(\det\frac{g_i+g_k}{2}-\sqrt{D_iD_k}\right)\dl
 \longrightarrow 0\qquad(i,k\to\infty).
\end{equation}
Indeed $\sqrt{D_i}\to\sqrt D$ in $L^2_{\loc}$. To compare the integral
of the first determinant with $\int\chi D_i\dl$, factor the difference
of the top exterior powers and integrate $\ddc((u_k-u_i)/2)$ by parts
onto $\chi$. The remaining mixed products have uniformly bounded local
mass by the Chern--Levine--Nirenberg inequality. The difference is at
most $C_\chi\norm{u_i-u_k}_\infty$ in absolute value.
On $cI\le g_i,g_k\le LI$ and $|g_i-g_k|\ge a>0$, strict concavity gives
a uniform positive lower bound for the difference in parentheses in
\eqref{eq:concave}. Since $|g_i|\le C D_i$, the measure of the
complement of the upper matrix bound tends to zero uniformly as
$L\to\infty$. Thus $g_i$ is Cauchy in measure. Denote its limit by $g$.

Every minor of $g_i$ has absolute value bounded by $C D_i$, by the lower
bound on its eigenvalues. The Vitali convergence theorem gives the claimed convergence
of exterior powers. The limit of the first powers is $\ddc u$.
The convergence of volume measures in the charts gives
$d\mu=D\dl$. This proves \eqref{eq:metric}. The holomorphic changes of
coordinates identify the limits on overlaps.

For the last assertion, take a ball of radius $r$ compactly contained
in the chart and in the domain of the Lipschitz bound. Transport the
coordinate expression of $h$ to the smooth charts. Its oscillation on
a slightly smaller ball is at most $2Lr+o_i(1)$. The harmonic gradient
estimate there gives $C L+o_i(1)/r$. Pass to the almost everywhere
matrix limit for fixed $r$ and use a countable covering. The resulting
bound is independent of the chart radius.
\end{proof}

\begin{lemma}\label{lem:cln}
Let $H$ be a tuple of sections of $\OZ$ on $B_{2r}(x)$, with $r\le1$.
Suppose that $v=\varphi\circ H$, where $\varphi$ is smooth and
plurisubharmonic on a neighborhood of the image, and that $0\le v\le L$.
Then
\begin{equation}\label{eq:cln}
 \int_{B_r(x)\cap R}\omega\wedge(\ddc v)^{n-1}
          \le C r^2 L^{n-1}.
\end{equation}
The constant is independent of the derivatives of $\varphi$ and $H$.
\end{lemma}

\begin{proof}
On fixed interior balls Proposition~\ref{prop:metric} gives
$|dv|_g+|\ddc v|_g\le C_v$ almost everywhere. For $1\le j\le n-1$
put $P=(\ddc v)^{j-1}\wedge\omega^{n-j}$. First take a nonnegative
$\eta\in C^\infty_c(R)$ supported in the ball. Integration by parts with $\eta^2 v$ and then with $\eta^2$
gives
\begin{align}
 \int\eta^2 dv\wedge d^cv\wedge P
   &\le 4L^2\int d\eta\wedge d^c\eta\wedge P,\label{eq:cacc}\\
 \int\eta^2\ddc v\wedge P
   &\le 4L\int d\eta\wedge d^c\eta\wedge P.\label{eq:clnstep}
\end{align}
For the first inequality, the term with $\eta^2v\,\ddc v$ has favorable
sign and the mixed term is estimated by Cauchy--Schwarz. The second
inequality follows by using the first in the mixed term.

We explain the use of these inequalities for distance cutoffs, since
the limiting metric has only measurable coefficients. Take
$\eta=\xi\chi_s$, with $\xi$ a piecewise linear function of distance
to $x$ and $\chi_s$ as in \eqref{eq:capacity}. For fixed $s$ cover the
support by finitely many charts in $R$ and use a smooth partition of
unity $\rho_\alpha$ compactly supported in the charts. In each smooth
approximating chart transport the coordinate expressions of
$\rho_\alpha$ and $H$. Use the corresponding distances on $M_i$ for
$\xi$ and the distances to finite nets converging to the relevant
compact portion of $S$ for $\chi_s$. These cutoffs converge uniformly
on compact subcharts and their slopes on the transition regions have
the prescribed bounds.

Perform the integrations with $\rho_\alpha\eta^2 v$ and
$\rho_\alpha\eta^2$ on the smooth charts. Lipschitz cutoffs suffice
there. Terms involving $d\rho_\alpha$ have no derivatives of the
cutoffs. Their limits sum to zero by Proposition~\ref{prop:metric} and
$\sum_\alpha d\rho_\alpha=0$. For the other terms apply Cauchy--Schwarz
to the sum of the integrals with weights $\rho_\alpha$. Bound
$d\eta\wedge d^c\eta$ on the smooth charts by a dimensional constant
times the squared slope times $\omega_i$. The resulting bounds involve
only products covered by Proposition~\ref{prop:metric}. One may enlarge
each transition region slightly before passing to the limit. This
justifies \eqref{eq:cacc}--\eqref{eq:clnstep} with their right sides
estimated by the squared slopes. The contribution of $d\chi_s$ is
$O_v(1/|\log s|)$ by \eqref{eq:tube}, since the other forms are bounded
relative to $g$ for fixed $v$. Let $s\downarrow0$ at each step.

Use nested balls between $B_r$ and $B_{2r}$ with successive gaps
comparable to $r/n$. Starting with $j=n-1$, each use of
\eqref{eq:clnstep} costs $C_nL/r^2$ and replaces one factor $\ddc v$
by $\omega$. Volume comparison gives \eqref{eq:cln}.
\end{proof}

The same partition of unity justifies Stokes' formula for $\omega$ wedged
with pullbacks of fixed smooth forms by tuples of sections of $\OZ$.
For one integration by parts the error near $S$ is bounded by a constant
times the local $L^1$ norm of $d\chi_s$, which tends to zero.

\section{Proper holomorphic maps and descent of functions}\label{sec:maps}

Before proving Theorem~\ref{thm:main}, we call a continuous map from an
open subset of $Z$ to a complex space holomorphic if in local embeddings
its coordinate functions belong to $\OZ$. All resolutions below are
taken on complex spaces already known to be analytic.

\begin{proposition}\label{prop:lift}
Fix $x\in Z$ and $r_j\downarrow0$. After passage to a subsequence,
$(Z,r_j^{-1}d,x)$ converges to a tangent cone $(C,o)$ with a homogeneous
holomorphic embedding $f:C\to\C^N$, $f(o)=0$. For every $A<\infty$ there
are holomorphic maps
\[
 H_j:B_{A r_j}(x)\longrightarrow\C^N
\]
converging locally uniformly to $f$ under this convergence. On a collection
of convergent holomorphic charts covering the metric regular points of
$C$, the convergence in coordinates holds with all derivatives on compact
subcharts.
\end{proposition}

The proof is given in Appendix~\ref{sec:appendix}. Only the first
derivatives on one small chart will be needed for the degree computation.

\begin{corollary}\label{cor:sep}
For each $x\in Z$ there are $r_x,c_x>0$ and $N_x\in\mathbb N$ such that
for every $0<r<r_x$ there is a holomorphic map
$H:B_{2r}(x)\to\C^{N_x}$ with
\begin{equation}\label{eq:separation}
 H(x)=0,\quad |H|\le1,\qquad
 |H(z)|\ge c_x\quad\text{if }\ r/3<d(z,x)<r.
\end{equation}
\end{corollary}
\begin{proof}
Otherwise take counterexamples with $r_x=c_x=1/j$ and $N_x=j$.
Apply Proposition~\ref{prop:lift} at the offending radii on a ball of
rescaled radius three. The embedding is bounded on the closed ball of
radius two and has a positive minimum norm on the closed annulus with
radii $1/3$ and $1$. Subtract the central values of the approximations,
multiply by a fixed constant and append zero coordinates. This contradicts
the choice of radii.
\end{proof}

\begin{proposition}\label{prop:proper}
Every $x\in Z$ has arbitrarily small connected neighborhoods $U$ with a
proper surjective holomorphic map $F:U\to Y$ onto an irreducible normal
complex space of dimension $n$. Write $o=F(x)$. Then
\begin{equation}\label{eq:descent}
 F^{-1}(o)=\{x\},\qquad
 F^*:\OO_Y(V)\xrightarrow{\ \sim\ }\OZ(F^{-1}(V))
            \quad(V\subset Y\text{ open}).
\end{equation}
All fibers are connected. There is a dense open $Y^\circ\subset Y_{\sm}$
such that $U^\circ=F^{-1}(Y^\circ)$ lies in $R$ and maps biholomorphically
onto $Y^\circ$. Its complement in $U$ is $\mu$-null, and
$Y_{\sm}\setminus Y^\circ$ has zero coordinate volume.
\end{proposition}

\begin{proof}
Use Proposition~\ref{prop:lift} at sufficiently small scale $s$, and
subtract the value at $x$ from the resulting map $H$. We choose $s$ at
the outset so that $B_{2s}(x)$ is in the prescribed neighborhood and
$2s<r_x/2$. Since $f$ is an embedding with $f(o)=0$, its norm has
a positive minimum on the closed cone annulus of radii $1/2$ and $1$.
Choose $\eta$ smaller than half this minimum. By convergence $|H|\ge\eta$
on the corresponding annulus at scale $s$ for all sufficiently small
chosen scales. The component $U$ of $\{|H|<\eta\}\cap B_s(x)$ containing
$x$ lies in $B_{s/2}(x)$ and contains a ball of radius a fixed positive
multiple of $s$. Its closure is compact by properness of $Z$, and $U$
is open by local path connectedness. For each compact $K\subset B_\eta(0)$,
$U\cap H^{-1}(K)$ is closed in $\overline U$ since components are
relatively closed in the sublevel set. Thus $H:U\to B_\eta(0)$ is proper.

On a converging chart in the inner ball in the cone, the injective
holomorphic map $f$ has a point of rank $n$. Choose a linear projection
of the target to $\C^n$ whose differential there is invertible. On a
smaller convex coordinate ball the projected differential is uniformly
close to this invertible linear map. The same holds for the approximations
by the Cauchy estimates. Integration along segments gives injectivity
on that ball. The cone embedding separates the closure of a still smaller
ball from the compact set outside the first ball. Thus a nonempty open
piece of $U\cap R$ maps with full rank and with no other preimages in $U$.

The set $H(S\cap U)$ is relatively closed and has locally finite
$\HH^{m-2}$ measure by Lemma~\ref{lem:thin}, properness and the local
Lipschitz estimates. Off this set Remmert's proper mapping theorem
gives an analytic image. It is pure $n$-dimensional, since full-rank
points are dense in the connected manifold $U\cap R$. Each full-rank
piece has points mapping outside $H(S\cap U)$. It follows that the
closure of the image so obtained is $H(U)$. By
\cite[Theorem~4.7]{Sh}, the closure is analytic, since the omitted
closed set has zero $\HH^{2n-1}$ measure. The identity theorem on
$U\cap R$ gives irreducibility. We give the image its reduced structure.

Let $\nu:Y\to H(U)$ be the normalization. The map on $U\cap R$ lifts
holomorphically by the universal property of normalization. For
$z\in S\cap U$, the cluster set of the lift at $z$ is a nested intersection
of compact connected sets, by Lemma~\ref{lem:thin} applied to small
balls and the finiteness of $\nu$. It lies in $\nu^{-1}(H(z))$, hence
is a singleton. This gives a continuous extension $F$ and $\nu F=H$.
Properness of $H$ implies properness of $F$. Its image contains the
dense subset where $\nu$ is an isomorphism and is closed. The coordinates
of $F$ are sections of $\OZ$ and are locally Lipschitz.

Set $A=F(S\cap U)$. This set is relatively closed, with locally finite
$\HH^{m-2}$ measure in embeddings. The smooth locus of $Y$ remains
connected after removing $A$, since a closed set of zero $\HH^{m-1}$
measure cannot disconnect a connected $m$-manifold. Over $Y_{\sm}\setminus A$
we have a proper holomorphic map of manifolds. Its critical values form
a proper analytic subset. Removing them leaves a connected open set
$Y^\circ$ over which the map is a covering. The piece constructed above
meets this set and gives degree one. The complement of $U^\circ$ is
$\mu$-null by Proposition~\ref{prop:metric}, the rank theorem on countably
many charts, and the fact that the rank-deficient locus on $R\cap U$ is
a proper analytic set.

For $h\in\OZ(F^{-1}(V))$, transport $h$ to $V\cap Y^\circ$. The resulting
function is locally bounded up to the omitted set by properness. Extend
first across the critical values, then across $A$ in the smooth locus,
and finally across the singular set by normality. For the middle extension
one may cover the exceptional set by balls with arbitrarily small sum of
the $(m-1)$st powers of their radii and test the distributional
$\dbar$ equation with cutoffs. The pullback of the extension agrees
with $h$ by density and continuity. This proves the sheaf assertion
in \eqref{eq:descent}.

A holomorphic function defined on a neighborhood of an entire fiber is
therefore constant on that fiber, since properness permits shrinking
the base. A disconnection of a fiber would give a locally constant
function with distinct values on two disjoint neighborhoods, which
is impossible. Finally let $a=\max_{z\in F^{-1}(o)}d(x,z)$. If $a>0$,
apply \eqref{eq:separation} at $x$ with $r=3a/2$. The map is defined
near the whole fiber and separates $x$ from a farthest point, a
contradiction. This proves the remaining assertion.
\end{proof}

We will repeatedly use the following consequence. For $z\in U$ take
another map $P_z:W_z\to V$ as in Proposition~\ref{prop:proper}, with
$W_z\Subset U$, $P_z(z)=v$ and $P_z^{-1}(v)=\{z\}$. By taking $W_z$
small and descending the coordinates of $F$, we obtain
\begin{equation}\label{eq:factor}
 F|_{W_z}=h\circ P_z,\qquad h:V\to Y\ \text{holomorphic}.
\end{equation}
The set $h^{-1}(Y^\circ)$ is dense and open. Indeed the inverse image
under $P_z$ of every nonempty open set meets $U^\circ$. Surjectivity of
$P_z$ and uniqueness of the fibers over $Y^\circ$ give injectivity of
$h$ on $h^{-1}(Y^\circ)$. In particular $h$ is generically of full rank.
We will not need $h$ to be proper.

\section{A distance estimate from a finite projection}\label{sec:distance}

Fix $F$ as in Proposition~\ref{prop:proper}. Choose a local embedding
of $Y$ near $o$, with coordinates $y$ vanishing at $o$. By the local
parametrization theorem we may shrink the representative and take a
finite linear projection
\[
 l:Y\longrightarrow D\subset\C^n,\qquad l^{-1}(0)=\{o\},
\]
of degree $d_0$, where $D$ is a ball. Whenever we shrink the base
we take its full inverse image under $F$. Write $D_s(b)$ for a Euclidean
ball. Let $V_s(y_0)$ be the component of $l^{-1}(D_s(l(y_0)))$
containing $y_0$. For $p_0\in F^{-1}(y_0)$ put
\[
 R_s(p_0)=\sup\{d(z,p_0):z\in F^{-1}(V_s(y_0))\}.
\]

\begin{lemma}\label{lem:distance}
If $F^{-1}(y_0)=\{p_0\}$, then for sufficiently small $s$,
\begin{equation}\label{eq:holder}
 R_s(p_0)\le C s^\alpha
\end{equation}
for some $\alpha>0$. The constants and the initial scale can be chosen
uniformly on compact sets of such $p_0$ for which the constants in
Corollary~\ref{cor:sep} are uniform.
\end{lemma}

\begin{proof}
First $R_s(p_0)\to0$ uniformly on the indicated compact sets. Otherwise
take a convergent sequence of centers and take a Hausdorff limit of the
closures of the corresponding preimages as $s\downarrow0$. These are
connected compact sets in a common compact region. Here we use that a
proper surjection with connected fibers has connected inverse images
of connected open sets. Their limit maps by $F$ into a finite fiber
of $l$ and thus to a single point. The fiber at the limiting center
is a singleton, a contradiction.

Put $a=R_s(p_0)>0$ and take \eqref{eq:separation} at $p_0$ with radius
$3a/2$. For $s$ small this gives a bounded map defined near
$F^{-1}(V_s(y_0))$. Descend it by \eqref{eq:descent}. If $g$ is one
of the descended components, form on the unbranched locus
\[
 Q_b(T)=\prod_{\substack{w\in V_s(y_0)\\ l(w)=b}}(T-g(w)).
\]
The finite map on this component is onto the ball. Its degree is at most
$d_0$, and the bounded holomorphic coefficients of $Q_b$ extend across
the branch set. All fiber values are roots by continuity. If
$|b-l(y_0)|<\theta s$, $0<\theta<1/2$, the Schwarz lemma applied to
the coefficients gives
\[
 |Q_{l(y_0)}(g(w))|\le C(d_0)\theta,\qquad l(w)=b.
\]
Each such value is within $C(d_0)\theta^{1/d_0}$ of some root of the
central polynomial. The connected set $g(V_{\theta s}(y_0))$ contains
zero. It lies in one connected component of the union of at most $d_0$
discs of this radius. Its diameter is thus at most
$2d_0 C(d_0)\theta^{1/d_0}$. This argument allows distinct central roots.

Choose $\theta$ so small that the norm of the entire tuple on this
component is less than $c_{p_0}$. By \eqref{eq:separation} no point of
its full preimage can have distance greater than $a/2$ from $p_0$,
since all those distances are at most $a$. Hence
$R_{\theta s}(p_0)\le R_s(p_0)/2$. Iteration gives \eqref{eq:holder}
with $\alpha=\log 2/\log(1/\theta)$ and proves the uniform assertion.
\end{proof}

Two consequences will be useful. Every component of $l^{-1}(D_s(0))$
maps onto $D_s(0)$ and hence contains a point of $l^{-1}(0)$. There is
only one such component. Since $l$ is linear in the chosen embedding,
\begin{equation}\label{eq:center}
 F^{-1}\{|y|\le t\}\subset B_{Ct^\alpha}(x).
\end{equation}
Next let $\pi:X\to Y$ be any resolution. In a relatively compact
coordinate ball on $X$, take $a_0$ with $\pi(a_0)=F(p_0)$ and
$F^{-1}(F(p_0))=\{p_0\}$. The line segment from $a_0$ to $a$ maps by
$l\pi$ into a ball of radius $C|a-a_0|$ centered at $l\pi(a_0)$. Its
image under $\pi$ stays in the same component over that ball. Thus
\begin{equation}\label{eq:moving}
 d(z,p_0)\le C'|a-a_0|^\alpha
      \quad \text{for every }z\in F^{-1}(\pi(a)).
\end{equation}
Only the fiber at the reference point $p_0$ must be a singleton.

\section{Positive currents on a resolution}\label{sec:currents}

We assume $n\ge2$ until the end of Section~\ref{sec:injective}. Fix
$F:U\to Y$ and $o=F(x)$ as above. In an ambient embedding of $Y$ put
\begin{equation}\label{eq:TY}
 T_Y(\eta)=\int_{U\cap R}\omega\wedge F^*\eta
\end{equation}
for compactly supported smooth forms $\eta$ of bidegree $(n-1,n-1)$.
This is a positive closed current of bidimension $(n-1,n-1)$ by
Proposition~\ref{prop:metric} and the integration by parts following
Lemma~\ref{lem:cln}. Its coefficients on $Y_{\sm}$ are absolutely
continuous. Indeed the integral can be taken over $U^\circ$, since
the complement there has zero volume and the differentials are locally
bounded in the metric. The measure $F_*\mu$ is likewise determined on
$Y^\circ$.

We specify the resolutions used in the argument. Over a smaller Stein
representative of $Y$, take a projective resolution $\pi:X\to Y$ given by
a sequence of blowups of coherent ideals. Principalize the maximal ideal
at $o$ and arrange that $E_o=\pi^{-1}(o)_{\mathrm{red}}$ and the
exceptional set are contained in a simple normal crossings divisor $E$,
with $E_o$ a union of its components. We may simultaneously principalize
finitely many further ideals and include the resulting divisors in $E$,
by resolution of singularities and principalization
\cite[Theorems~1.6 and~1.10, pp.~215--216]{BM}.

There is an effective integral divisor $B$ containing the exceptional
divisors and $E_o$ in its support such that $-B$ is relatively very
ample. In fact the pullback of the center ideal of a blowup defines
an effective Cartier divisor whose negative is relatively ample.
At the next stage add the new divisor to a sufficiently large multiple
of the total transform of the preceding one. Relative ampleness for
compositions, followed by taking a multiple, gives the assertion.
We arrange $\supp B\subset E$ by retaining the total transforms in
the resolution. After shrinking the base we have an embedding
\begin{equation}\label{eq:projective}
 X\hookrightarrow Y\times\PP^M,\quad
 (\pi,[H_0:\cdots:H_M]),\qquad
 (H_0,\ldots,H_M)\OO_X=\OO_X(-B).
\end{equation}
Indeed the sections of $\OO_X(-B)\subset\OO_X$ used for the relative
embedding descend as functions on $Y$ since $\pi_*\OO_X=\OO_Y$. In the
projective coordinates the common local equation of $B$ is canceled.

\begin{proposition}\label{prop:current}
On the locus where $\pi$ is an isomorphism over $Y_{\sm}$, transport
$T_Y$ to $X$. Its trivial extension $T_X$ across the omitted analytic
set is positive and closed with absolutely continuous coefficients.
If $\ddc u=T_X$ locally near $a\in E_o$, then
\begin{equation}\label{eq:finite}
 u(a)>-\infty,\qquad
 u|_P\ \text{is pluriharmonic for each component }P\subset E_o.
\end{equation}
After shrinking $Y$ the real de Rham class of $T_X$ vanishes.
\end{proposition}

We prove Proposition~\ref{prop:current} using the coefficient
estimates of Proposition~\ref{prop:metric}.

\subsection{Local mass and trivial extension}

Let $P$ be an exceptional prime divisor, $A_P=\pi(P)$, $d=\dim A_P$,
and $k=n-1-d$. Work first at a general point of $P$ over the smooth
locus of $A_P$. Choose $H_0$ in \eqref{eq:projective} nonzero there
after cancellation. With a choice of local coordinate $w_1$ we have
$P=\{w_1=0\}$ and $H_0\circ\pi=w_1^b$, $b\ge1$.
For an integer $L>b$ let
\[
 \jjI=(H_0,\ldots,H_M)+\II_{A_P}^{\,L}
\]
on $Y$, and extend its generators to the ambient space, adding the
defining equations of $Y$. Its zero set is $A_P$. The added generators
from $\II_{A_P}^{\,L}$ pull back to multiples of $w_1^L$. We use the
Euclidean norm of a finite tuple of generators for $|\jjI|$.

The differential of $\pi|_P$ has rank $d$ at the point in question.
By \eqref{eq:projective}, $d$ of the ambient coordinates $y$, $k$
of the ratios $H_\ell/H_0$, and $w_1$ form coordinates on $X$ there.
The corresponding blocks of the Euclidean form in these coordinates
are controlled, off $P$, by constant multiples of the pullbacks of
\[
 \beta=\ddc |y|^2,\qquad
 \gamma=\ddc\log|\jjI|^2,\qquad
 \kappa=\ddc |H_0|^{2/b},
\]
respectively. For the second block, divide the generators by $H_0$
and use the Fubini--Study form on a bounded affine chart. For the last
block the pulled back potential is $|w_1|^2$. Expand the $(n-1)$st
power of the coordinate form before making these comparisons. By the
ranks of the blocks each resulting term contains at most $k$ factors
of $\gamma$ and at most one factor of $\kappa$.

To bound the corresponding masses downstairs set $T_0=T_Y$ and
\[
 T_j=\ddc(\log|\jjI|^2\,T_{j-1}),\qquad 1\le j\le k.
\]
Inductively $T_{j-1}$ has bidimension $(n-j,n-j)$, with $n-j\ge d+1$.
On compact sets the Lelong monotonicity formula bounds its mass in
a ball of radius $s$ by $Cs^{2(n-j)}$. Covering the smooth part of
$A_P$ in a smaller chart by $O(s^{-2d})$ balls gives an $O(s^2)$
bound in the $s$-neighborhood. The \L ojasiewicz inequality and dyadic
summation give the required integrability of $\log|\jjI|^2$.
Decreasing regularization by $\log(|\jjI|^2+\epsilon)$ gives positivity
and closedness of $T_j$. The continuous plurisubharmonic potential of
$\kappa$ allows one more product, by applying $\ddc$ to its product
with $T_j$. All comparisons of forms are made off $\{H_0=0\}$, where
these multipliers are smooth. This proves local finiteness of mass at
general points of the exceptional divisors.

The excluded loci in each divisor lie in proper analytic subsets,
by the rank conditions, the singular loci of the images and the
intersections of the divisors. Apply the Skoda--El Mir extension theorem
on the part where the mass bound holds. The remaining analytic set has
codimension at least two in $X$, hence zero $\HH^{2n-3}$ measure.
The Harvey--Polking theorem gives the extension there as well
\cite[Theorems~6.4.1 and~6.4.4]{DiS}. Both extensions assign zero mass
to the omitted set. This gives the asserted absolute continuity of $T_X$.

\subsection{Estimates near the central fiber}

Fix $a\in E_o$ and choose normal crossings coordinates $w$ centered at
$a$. For $t=(t_1,\ldots,t_n)$ define
\[
 A_t=\{e^{-t_j-1}<|w_j|<e^{-t_j+1},\ 1\le j\le n\},\qquad
 \beta_t=\sum_{j=1}^n e^{2t_j}\ii\,dw_j\wedge d\bar w_j .
\]
For fixed $D_0>1$ and $T\le t_j\le D_0T$ we claim that
\begin{equation}\label{eq:annmass}
 \int_{A_t}T_X\wedge\beta_t^{n-1}
    \le C_{D_0}(1+T)^{n-1}e^{-2\alpha T}
\end{equation}
for all large $T$, where $\alpha$ is from \eqref{eq:center}.

Choose a projective denominator $H_0$ nonzero at $a$ after cancellation.
By the embedding \eqref{eq:projective}, each $w_j$ is the restriction
of a holomorphic function of $y$ and the ratios $H_\ell/H_0$. Take
its Taylor polynomial $P_j$ of degree $L>D_0+1$ at the image of $a$.
In coordinates $W_k=e^{t_k}w_k$, the functions $e^{t_j}P_j$ converge
in $C^1$ to $W_j$ on the rescaled annuli. Indeed the errors in the
original coordinates are $O(e^{-(L+1)T})$ for the functions and
$O(e^{-LT})$ for their first derivatives. Put $h=H_0^L$ and
$h_j=hP_j$, which are holomorphic functions on the base after clearing
denominators. In these coordinates $H_0\circ\pi$ is a monomial times
a unit, so $|h\circ\pi|\ge e^{-C_{D_0}T}$ on $A_t$.

For a sufficiently large fixed $K$ put
\[
 v_t=\log\left(|h|^2+\sum_{j=1}^n e^{2t_j}|h_j|^2+e^{-KT}\right).
\]
Its oscillation on a fixed smaller representative is at most
$C_{D_0}(1+T)$. Factoring out $|h|^2$ on $A_t$ gives the Fubini--Study
form in the bounded ratios $e^{t_j}P_j$ and $e^{-KT/2}/h$.
The first $n$ ratios have uniformly invertible rescaled differential.
Thus $\pi^*\ddc v_t\ge c\beta_t$ there. Since $|y\circ\pi|\le Ce^{-T}$,
\eqref{eq:center} places all corresponding source points in
$B_{Ce^{-\alpha T}}(x)$. Apply Lemma~\ref{lem:cln} on the double ball
to $v_t\circ F$ after subtracting its lower bound. Change variables on
the common isomorphism locus. The complement carries no mass of $T_X$,
and \eqref{eq:annmass} follows.

Let $u$ be a local plurisubharmonic potential of $T_X$. Its circular
average in each variable defines
\[
 \phi(t)=\av_{\theta\in[0,2\pi]^n}
             u(e^{-t_1+\ii\theta_1},\ldots,e^{-t_n+\ii\theta_n}).
\]
It is convex and nonincreasing in each variable by plurisubharmonicity.
Convolve in $t$ with a smooth nonnegative product kernel of integral
one supported in $(-1/2,1/2)^n$, and denote the result by $\Phi$.
Distributionally, $\partial^2_{t_j}\phi$ is the angular average of
$4|w_j|^2 u_{j\bar j}$. This follows first for a smooth potential and
then by regularization on a larger annulus. On $A_t$, the change to
logarithmic polar coordinates and \eqref{eq:annmass} bound the trace of
the Hessian of $\Phi$. Convexity therefore gives
\begin{equation}\label{eq:hess}
 \norm{\nabla^2\Phi(t)}\le
 C_{D_0}(1+T)^{n-1}e^{-2\alpha T},\qquad T\le t_j\le D_0T.
\end{equation}

Along the diagonal $\nabla\Phi(s\mathbf1)$ converges to a vector $A$,
with an integrable error in $s$. For each fixed vector $v$ with strictly
positive entries, apply \eqref{eq:hess} along the segment from
$s\mathbf1$ to $sv$, with a suitable fixed ratio of largest to smallest
coordinate. We get $\nabla\Phi(sv)\to A$. On the other hand, keeping
the other variables fixed gives
\[
 \lim_{t_j\to\infty}\partial_j\Phi(t)=0 .
\]
Indeed averaging in the other variables with the smooth annular weights
gives a subharmonic function of $w_j$ whose Laplacian has no atom at
zero, by absolute continuity of $T_X$. Jensen's formula gives the
limit, which persists under the remaining convolution. For each fixed
$t'$ in the domain, convexity yields
\[
 A\cdot v=\lim_{s\to\infty}\Phi(sv)/s\ge\nabla\Phi(t')\cdot v .
\]
Let $v$ approach the $j$th coordinate vector and then send $t'_j$ to
infinity. We obtain $A_j\ge0$, whence $A=0$ by monotonicity. The
integrable error on the diagonal now implies that $\Phi(s\mathbf1)$
has a finite limit. The sub-mean inequality and upper semicontinuity
identify this limit with $u(a)$. This proves finiteness at every point
of $E_o$.

\subsection{Restriction of potentials to the fiber}

At a general point of a component of $E_o$, choose $H_0\circ\pi=w_1^b$
as before. On the product of $e^{-s-1}<|w_1|<e^{-s+1}$ with a fixed
smaller tangential polydisc, consider the pullback of
\[
 \log(1+e^{2bs}|H_0|^2)
 +\log\left(\sum_{\ell=0}^M|H_\ell|^2+e^{-Ks}\right)+|y|^2,\qquad K>2b.
\]
The first term controls the form $e^{2s}\ii\,dw_1\wedge d\bar w_1$.
For the tangential directions use \eqref{eq:projective} and divide
the argument of the second logarithm by $|H_0|^2$. The ratios
$H_\ell/H_0$ and $e^{-Ks/2}/H_0$ are bounded on the annulus, so the
Fubini--Study form in these variables dominates a fixed multiple
of the Euclidean form. Together with $\ddc|y|^2$ this controls the
tangential form. The oscillation is $O(1+s)$, and
$|y\circ\pi|\le Ce^{-s}$ since the central component maps to $o$.
The argument of \eqref{eq:annmass} gives an upper bound
$C(1+s)^{n-1}e^{-2\alpha s}$ for the tangential trace mass averaged
with normalized area over the normal annulus.

The same normal averages of $u$ converge pointwise to $u(0,w')$,
by subharmonicity in the normal variable. They are bounded below by
this restriction and above by a local constant. The restriction is
finite and plurisubharmonic, hence locally integrable. Thus the averages
converge in $L^1_{\loc}$ in the tangential variables. The trace estimate
implies $\ddc(u|_P)=0$ on this open part of the component $P$.
Any remaining positive closed $(1,1)$-current on $P$ is supported in
a proper analytic subset and is a sum of nonnegative divisorial currents
by the support theorem \cite[Chapter~III]{Dem}. A positive coefficient
would force a logarithmic pole by the Poincar\'e--Lelong formula, contrary
to finiteness at every point. This proves \eqref{eq:finite}.

\subsection{A primitive for the current near the central fiber}

Take a finite cover of $E_o$ by small normal crossings polydiscs with
potentials $u_\alpha$. We can subtract real parts of holomorphic
functions so that each $u_\alpha$ vanishes on $E_o$. To see this, on
each coordinate hyperplane belonging to the fiber choose a holomorphic
function with prescribed real part $u_\alpha$ and with imaginary part
zero at the center. Such functions agree on intersections. If the
hyperplanes have indices in $I$, denote by $p_J$ the projection setting
the coordinates in $J$ to zero, and by $f_J$ the common restriction on
their intersection. Then
\[
 \sum_{\varnothing\ne J\subset I}(-1)^{|J|+1}f_J\circ p_J
\]
has the required restrictions.

On an overlap write $u_\alpha-u_\beta=\operatorname{Re} b_{\alpha\beta}$,
initially as germs along the fiber. The difference has a smooth
pluriharmonic representative and the equality of potentials holds
pointwise by uniqueness of plurisubharmonic representatives. Normalize
the imaginary part at each point of the fiber to be zero. The holomorphic
germ then vanishes on each local branch of the fiber through the point,
so the germs agree and
$b_{\alpha\beta}+b_{\beta\gamma}+b_{\gamma\alpha}=0$.
These identities hold on an actual neighborhood after shrinking.
Indeed, first take smaller charts whose closures lie in the original
ones. Cover the intersections of their closures with the fiber by
finitely many representatives of the germs. Uniqueness gives equality
near the compact intersections, and the same argument applies on triple
overlaps. Properness then allows a single shrinking of the base.

By a smooth partition of unity choose real functions $s_\alpha$ with
$s_\alpha-s_\beta=\tfrac12\operatorname{Im} b_{\alpha\beta}$. Since
$d^c\operatorname{Re} b=\tfrac12 d\operatorname{Im} b$ for holomorphic
$b$, the currents
\begin{equation}\label{eq:primitive}
 d^cu_\alpha-ds_\alpha
\end{equation}
agree on overlaps. Their exterior derivative is $T_X$. This completes
the proof of Proposition~\ref{prop:current}. The same formula gives
a primitive after holomorphic pullback whenever the composed local
potentials are not identically $-\infty$ on any open component.
Here one composes the functions before differentiating.

\section{Integrability of the volume density}\label{sec:volume}

On $X$ let $W\dl$ denote the measure transported from $F_*\mu$ on
the isomorphism locus of $\pi$ and extended with zero mass on the
complement. In local coordinates $W>0$ almost everywhere and
$W\in L^1_{\loc}$. For the finite projection $l$ of
Section~\ref{sec:distance} set
\begin{equation}\label{eq:psi}
 q=\det d(l\circ\pi),\qquad
 \psi=\log |q|^2-\log W+\Lambda u,\qquad \ddc u=T_X.
\end{equation}

\begin{lemma}\label{lem:psi}
The function $\psi$ in \eqref{eq:psi} has a plurisubharmonic representative
on each chart. On overlaps the representatives differ by pluriharmonic
functions.
\end{lemma}

\begin{proof}
Work first on the isomorphism locus over $Y^\circ$.
In a chart on $R$ write $\omega=\ddc \varphi$. On the corresponding
chart on $X$ let $\gamma=(F|_{U^\circ})^{-1}\pi$, expressed in
these coordinates. Equation~\eqref{eq:metric} gives
\[
 \psi=\log|q|^2+
 (-\log\det g+\Lambda\varphi)\circ\gamma
 -\log|\det d\gamma|^2+\Lambda(u-\varphi\circ\gamma).
\]
The last two terms are pluriharmonic. This gives a plurisubharmonic
representative even along the ramification divisor $\{q=0\}$ of
$l\pi$ in this region. That divisor can occur where $F$ is a local
biholomorphism. Almost everywhere $|q|^2/W=J_{l\circ F}\circ\gamma$,
where $J_{l\circ F}$ is the squared Jacobian relative to $\mu$.
This is locally bounded above up to the omitted set by
Proposition~\ref{prop:metric} and properness. Thus $\psi$ has a
locally uniform upper bound since $\Lambda\ge0$ and $u$ is locally
bounded above.

Off $E$, we work via the isomorphism with an open subset of $Y_{\sm}$.
First extend across the critical values of $F$ in the complement of
$A=F(S\cap U)$. They are analytic there by the construction of $Y^\circ$
in Proposition~\ref{prop:proper}. To extend across $A$, work in a
coordinate chart and truncate from below by $\max(\psi,-L)$. For each
fixed direction, almost every complex line parallel to that direction
meets $A$ in a locally finite set. Indeed, on each compact subchart
$K$ the slicing inequality for orthogonal projection onto the complex
hyperplane perpendicular to the chosen direction gives
\[
 \int \#(K\cap A\cap L_\zeta)\,d\lambda_{2n-2}(\zeta)
      \le C_n\HH^{2n-2}(K\cap A)<\infty ,
\]
where $L_\zeta$ is the line above $\zeta$. The bounded subharmonic restrictions extend on those
lines. Fubini's theorem gives nonnegative distributional complex second
derivative in every fixed direction. Take the plurisubharmonic
representative, then let $L$ increase to infinity. The decreasing limit
agrees with the original function off $A$. Finally extend across $E$
using the upper bound. On overlaps $W$ and $|q|^2$ acquire the same
squared coordinate Jacobian, and only the pluriharmonic change of $u$
remains.
\end{proof}

Our convention is that $f\in\JJ(\varphi)$ if $|f|^2e^{-\varphi}$ is
locally integrable. We use coherence of multiplier ideals, Skoda's
integrability theorem \cite{Dem}, and the strong openness theorem \cite[Theorem~1.1, p.~2]{GZ}.

\begin{proposition}\label{prop:volume}
For every $F$ as in Proposition~\ref{prop:proper} and every resolution
as in Section~\ref{sec:currents}, after shrinking about $o$ there is
$\delta>0$ such that
\begin{equation}\label{eq:volume}
 W\in L^{1+\delta}_{\loc},\qquad
 |q|^2 e^{-(1+\delta)\psi}\in L^1_{\loc}.
\end{equation}
\end{proposition}

We begin with two observations about exponents. If $u(a)>-\infty$, the
Lelong number of $u$ at $a$ is zero, so $e^{-C u}$ is integrable in
a neighborhood of $a$ for every fixed $C>0$. The neighborhood may
depend on $C$. If $W\in L^{1+\tau}$ near $a$ for some $\tau>0$, then
\begin{equation}\label{eq:expone}
 \int |q|^2e^{-\psi}\dl
 =\int W e^{-\Lambda u}\dl
 \le \norm W_{1+\tau}
       \left(\int e^{-(1+\tau)\Lambda u/\tau}\dl\right)^{\tau/(1+\tau)}
 <\infty
\end{equation}
on a smaller neighborhood. Strong openness applied to $q$ now gives
the second assertion of \eqref{eq:volume} for a new exponent $\delta$.
Conversely the identity
\begin{equation}\label{eq:weighted}
 W^{1+\delta}|q|^{-2\delta}
   =|q|^2 e^{-(1+\delta)\psi} e^{(1+\delta)\Lambda u}
\end{equation}
and the local upper bounds for $u$ and $|q|$ give the first assertion.
In particular the passage through \eqref{eq:expone} does not require
$\delta=\tau$.

\subsection{Local integrability of negative powers of the Jacobian}

For an $n$-tuple $f$ of sections of $\OZ$ define $J_f$ on $R$ by
$f^*d\lambda=J_f\,d\mu$. In a holomorphic coordinate chart this means
$J_f=|\det df|^2/\det g$. Define a closed set $\mathcal B\subset Z$ by
declaring that $p\notin\mathcal B$ if for some neighborhood $U_p$, some
$f$ on $U_p$, and some $\tau>0$ one has
\begin{equation}\label{eq:good}
 \int_{U_p\cap R} J_f^{-\tau}\dm<\infty .
\end{equation}
Taking coordinate functions and using Proposition~\ref{prop:metric}
shows $\mathcal B\subset S$.

\begin{lemma}\label{lem:intrinsic}
If $p\notin\mathcal B$, any $n$-tuple $f'$ generically of rank $n$
near $p$ satisfies \eqref{eq:good} after decreasing the exponent and
the neighborhood. For a fixed $F$, if $F^{-1}(y)$ is disjoint from
$\mathcal B$, then $W$ belongs locally to $L^{1+\tau}$ near
$\pi^{-1}(y)$ for some $\tau>0$.
\end{lemma}

\begin{proof}
Choose $f$ satisfying \eqref{eq:good}. Use a proper map as in
Proposition~\ref{prop:proper} centered at $p$, with domain so small that
both tuples descend. On a resolution of this new target write $W_p$
for the corresponding density and $q_f$ for the coordinate Jacobian
of the descended $f$ composed with the resolution. On the common set
of full measure, $J_f=|q_f|^2/W_p$. Thus on corresponding measurable
pieces the change of variables is
\begin{equation}\label{eq:jacchange}
 \int J_f^{-\tau}\dm=\int W_p^{1+\tau}|q_f|^{-2\tau}\dl .
\end{equation}
Since $q_f$ is locally bounded, $W_p$ belongs to $L^{1+\tau}$ on
smaller charts. The function $q_{f'}$ is holomorphic and not identically
zero. H\"older's inequality with exponents $(1+\tau)/(1+\tau')$ and
$(1+\tau)/(\tau-\tau')$ reduces the same assertion for $f'$ in
\eqref{eq:jacchange} to
\[
 |q_{f'}|^{-2\tau'(1+\tau)/(\tau-\tau')}\in L^1_{\loc}.
\]
This holds for sufficiently small $\tau'>0$. A finite covering of the
compact central fiber and properness allow a common exponent.

For the second assertion use the first at each point of $F^{-1}(y)$
with $f'=l\circ F$. This tuple has generic full rank on every nonempty
open set, by Proposition~\ref{prop:proper} and finiteness of $l$.
Take a finite subcover of the fiber, shrink the base by properness, and
apply \eqref{eq:jacchange} on the resolution of the original $Y$.
This argument permits positive diameter fibers.
\end{proof}

\subsection{Uniform separation estimates at points of \texorpdfstring{$\mathcal B$}{B}}

Suppose $\mathcal B\ne\varnothing$. For each integer $j\ge1$ take
the set $\mathcal B_j$ of points of $\mathcal B$ where
\eqref{eq:separation} holds for every $r<1/j$ with $N_x=j$ and
$c_x=1/j$. It is relatively closed. In fact, for a convergent sequence
of centers and any fixed such $r$, the maps admit a locally uniform
subsequential limit on the open ball of radius $2r$ about the limiting
center, by Lemma~\ref{lem:thin}. The lower bound persists on the open
annulus, and the limit vanishes at the center. The subsequence may
depend on $r$. The sets $\mathcal B_j$ cover $\mathcal B$ by
Corollary~\ref{cor:sep}. Since $\mathcal B$ is closed in the complete space $Z$,
the Baire category theorem gives $x\in\mathcal B$ and a neighborhood
$U_0$ with $\mathcal B\cap U_0\subset\mathcal B_j$ for one $j$.
We may take $U_0$ relatively compact.

Choose $F:U\to Y$ centered at this $x$ with $U\subset U_0$ and
$\diam U<1/(2j)$. Every fiber meeting $\mathcal B$ is a singleton.
Indeed, if $p_0$ belongs to that intersection and the largest distance
in the fiber from $p_0$ is $a>0$, use \eqref{eq:separation} at $p_0$
with radius $3a/2$. The resulting tuple is defined near the whole fiber
and separates $p_0$ from a farthest point, contradicting
\eqref{eq:descent}. Thus \eqref{eq:moving} holds uniformly with these
points as reference points over any compact subset of the base. The
compactness required in Lemma~\ref{lem:distance} follows from properness
and closedness of $\mathcal B$.

\subsection{The multiplier ideal}

\begin{proof}[Proof of Proposition~\ref{prop:volume}]
Continue with the map just chosen under the assumption
$\mathcal B\ne\varnothing$. Fix $a\in E_o$ and work in a coordinate
neighborhood of $a$. Put
\begin{equation}\label{eq:colon}
 \bbI=(\JJ(\psi):q),\qquad L=V(\bbI).
\end{equation}
The ideal $\bbI$ is the kernel of multiplication by $q$ from $\OO$
to $\OO/\JJ(\psi)$, hence coherent. It is the unit ideal at points
where $\psi$ is finite, by Skoda's integrability theorem. Our aim is to show
$q\in\JJ(\psi)_a$. If this fails, $a\in L$. Shrink the chart so that
all irreducible components of $L$ under consideration contain $a$.

By Proposition~\ref{prop:current}, $u(a)>-\infty$. On each of these
components the restriction of $u$ is finite on a dense set, as is seen
by pulling back to a resolution of the component. If $a'$ is such a
finite point and $F^{-1}(\pi(a'))$ misses $\mathcal B$, then
Lemma~\ref{lem:intrinsic} and \eqref{eq:expone} give
$q\in\JJ(\psi)_{a'}$, a contradiction. Since $F$ is proper,
$F(\mathcal B\cap U)$ is relatively closed. Hence on this chart
\begin{equation}\label{eq:badimage}
 \pi(L)\subset F(\mathcal B\cap U).
\end{equation}

In a smaller chart, if $\dist(w,L)<t$, take $a_0\in L$ with
$|w-a_0|<2t$. By \eqref{eq:badimage} the fiber of $F$ over $\pi(a_0)$
consists of a single point $p_0\in\mathcal B$. By \eqref{eq:moving},
every point of $F^{-1}(\pi(w))$ is within $Ct^\alpha$ of $p_0$.
Uniformity holds by the preceding subsection. Here the singleton
condition is used at $a_0$ only. In particular the subset of $U^\circ$
transported to this tube lies in the $Ct^\alpha$-neighborhood of
$\mathcal B\subset S$ in a fixed compact region. The remaining source
points have zero $\mu$-measure. Thus \eqref{eq:tube} gives
\[
 \int_{\{\dist(\cdot,L)<t\}} W\dl\le Ct^{2\alpha}.
\]
For a finite tuple of generators of $\bbI$, the \L ojasiewicz
inequality gives $|\bbI|\ge c\,\dist(\cdot,L)^N$ for some $N>0$.
Dyadic summation gives, for $0<\sigma<2\alpha/N$,
\begin{equation}\label{eq:neg}
 \int W|\bbI|^{-\sigma}\dl<\infty .
\end{equation}
On the other hand $q\bbI\subset\JJ(\psi)$. Strong openness for the
finitely many generators gives $\epsilon>0$ such that, near $a$,
\begin{equation}\label{eq:pos}
 \int |q|^2|\bbI|^2 e^{-(1+\epsilon)\psi}\dl<\infty .
\end{equation}

Put $D_0=4+2\sigma+\sigma\epsilon$ and
$\delta_a=\sigma\epsilon/D_0$. The numbers $4/D_0,2\sigma/D_0,\delta_a$
sum to one. Almost everywhere
\begin{equation}\label{eq:threefactors}
\begin{aligned}
 |q|^2 e^{-(1+\delta_a)\psi}
 &= (W|\bbI|^{-\sigma})^{4/D_0}
    (|q|^2|\bbI|^2e^{-(1+\epsilon)\psi})^{2\sigma/D_0}\\
 &\qquad{}\cdot
       (|q|^2 e^{-4\Lambda u/(\sigma\epsilon)})^{\delta_a}.
\end{aligned}
\end{equation}
Indeed $W=|q|^2e^{-\psi+\Lambda u}$, so the ideal powers and the terms
in $u$ cancel. The first two bases are integrable by \eqref{eq:neg}
and \eqref{eq:pos}. The last one is integrable near $a$ by finiteness of
$u(a)$ and Skoda's integrability theorem. H\"older's inequality gives the improved exponent and
in particular $q\in\JJ(\psi)_a$ by the local upper bound for $\psi$.
This contradicts $a\in L$.

Thus the second assertion of \eqref{eq:volume} holds near the central
fiber by a finite subcover (at the points already outside $L$ use
the strong openness theorem). Applying \eqref{eq:weighted} and \eqref{eq:jacchange}
with $f=l\circ F$ gives \eqref{eq:good} at $x$, a contradiction.
It follows that $\mathcal B=\varnothing$. For an arbitrary map $F$
centered at any point, Lemma~\ref{lem:intrinsic} now gives the first
integrability assertion near the central fiber. Use \eqref{eq:finite},
\eqref{eq:expone}, and the strong openness theorem as above to obtain both assertions
with a common positive exponent.
\end{proof}

\section{A resolution determined by a multiplier ideal}\label{sec:orders}

Keep the map $F$ and the resolution $\pi$ fixed. Choose an integer
$M>1$ so large that $M/(M-1)<1+\delta$, with $\delta$ as in
Proposition~\ref{prop:volume}. Define
\[
 \aaI=\JJ(M\psi).
\]
By Lemma~\ref{lem:psi} the local ideals agree on overlaps. Demailly's
approximation inequality gives, on smaller charts,
\begin{equation}\label{eq:berg}
 \log|\aaI|^2\ge M\psi-C_M .
\end{equation}
Indeed, take $\varphi=\psi/2$ in \cite[Theorem~4.2, equations~(4.2.4)--(4.2.5)]{DK}. The weighted Bergman kernel for $e^{-M\psi}$
is bounded below by $c_M e^{M\psi}$ and bounded above on smaller charts
by a constant times a finite sum of squares of generators. Changing
the generating tuple changes the bound by a local constant. It follows
from \eqref{eq:berg} and \eqref{eq:volume} that
\begin{equation}\label{eq:idealint}
 |q|^2|\aaI|^{-2/(M-1)}
 \le C_M |q|^2 e^{-M\psi/(M-1)}\in L^1_{\loc}.
\end{equation}

Take a log resolution $b:\wh X\to X$ of $\aaI$, the divisor of $q$,
and the original divisor $E$. Include all exceptional divisors of $b$
in the simple normal crossings divisor, whose components are denoted
by $E_i$. In local coordinates put
\begin{equation}\label{eq:orders}
 \begin{aligned}
 a_i&=\ord_{E_i}(b^{-1}\aaI\cdot\OO_{\wh X}),&
 q_i&=\ord_{E_i}(q\circ b),\\
 k_i&=\ord_{E_i}\det db,&
 \lambda_i&=1+k_i+q_i-\frac{a_i}{M-1}.
 \end{aligned}
\end{equation}
These orders are independent of coordinate choices. The pullback of
\eqref{eq:idealint} has weight $|t_i|^{2(\lambda_i-1)}$ in a local
equation $t_i$ for $E_i$. Thus $\lambda_i>0$.

If $E_i$ and $E_j$ intersect and $\lambda_i+\lambda_j\le1$, blow up
their entire intersection. For each new divisor the orders of $\aaI$
and $q$ are the sums of the corresponding two orders. The Jacobian
order is $k_i+k_j+1$. Consequently the new weight is
$\lambda_i+\lambda_j$, and the two old strict transforms are disjoint.
This operation terminates over a smaller representative. To see this,
multiply the weights by $M-1$. The resulting numbers are positive
integers. Each new number is at most $M-1$ and is a sum of two strictly
smaller numbers. Over a relatively compact base there are initially
only finitely many components meeting the relevant compact set. A pair
can be used at most once, and each blowup gives only finitely many
components there by properness and local finiteness. Induction on the
integer gives termination. Relabel the resulting map and components
by the same letters. We have
\begin{equation}\label{eq:sums}
 E_i\cap E_j\ne\varnothing,\quad i\ne j
       \quad\Longrightarrow\quad \lambda_i+\lambda_j>1.
\end{equation}

Put $\wh\pi=\pi b$. Construct $\wh T$ afresh on $\wh X$ by transporting
$T_Y$ on the isomorphism locus and taking the trivial extension.
The morphism $\wh\pi$ satisfies the hypotheses of
Proposition~\ref{prop:current}, including principalization of the
central ideal. Hence $\wh T$ has absolutely continuous coefficients and
a primitive of the form \eqref{eq:primitive} after shrinking $Y$.
This construction uses no identification of $\wh T$ with $b^*T_X$.
The functions $\psi$ and $W$ in \eqref{eq:psi} remain on $X$.

\begin{proposition}\label{prop:divisors}
Let $h:V\to Y$ be any map obtained in \eqref{eq:factor}. For each prime
divisor $P$ in $V_{\sm}$ the lift $G$ of $h$ to $\wh X$ is defined and
locally biholomorphic at a general point of $P$.
\end{proposition}

\begin{proof}
Use the projective realization \eqref{eq:projective} for $\wh\pi$.
The pullbacks under $h$ of its homogeneous coordinate functions on
$Y$ are not all identically zero, since $h$ has generic rank $n$.
Divide by their common divisorial factor locally on $V_{\sm}$.
The residual common zero set has codimension at least two. Elsewhere
the resulting lift $G$ takes values in $\wh X$ by closedness and
agreement over the isomorphism locus. In particular $G$ is holomorphic
near a general point of $P$. Put $g=bG$. Both maps have generic
rank $n$.

In a small coordinate neighborhood of a general point of $P$, put
\[
 k=\ord_P\det dg,\qquad e=\ord_P(q\circ g).
\]
Choose a coordinate ball $D_2$ around the image in $X$ with generators
$f$ of $\aaI$ satisfying $|f|^2e^{-M\psi}\in L^1(D_2)$.
Take a coordinate ball $D_1$ about the source point with coordinates
$\xi$ extending past its closure and $g(\overline{D_1})\Subset D_2$.
Let $Y_0\subset Y^\circ$ be obtained by deleting a proper analytic
subset so that $\pi$ and $\wh\pi$ are isomorphisms over $Y_0$.
Write $V^\circ$ for the open set of Proposition~\ref{prop:proper}
for $P_z$, and set
\[
 D_* = D_1\cap V^\circ\cap h^{-1}(Y_0)\cap\{\operatorname{rank} dh=n\}.
\]
This open set has full coordinate measure. Indeed $h^{-1}(Y_{\mathrm{sing}})$
and the rank drop over $Y_{\sm}$ are null by generic full rank.
On countably many charts covering the rest, $h$ is locally
biholomorphic, so $h^{-1}(Y_{\sm}\setminus Y_0)$ there is null.
Also $V_{\sm}\setminus V^\circ$ is null by Proposition~\ref{prop:proper}.
On $D_*$ the map $g$ is locally biholomorphic and injective since
$\pi g=h$ and $h$ is injective on $h^{-1}(Y^\circ)$ by \eqref{eq:factor}.

For $w\in D_*$ write $t=(P_z|_{P_z^{-1}(V^\circ)})^{-1}(w)$.
The equality $lF=(l\pi)gP_z$, the definition of $W$ and the chain
rule give almost everywhere
\begin{equation}\label{eq:chain}
 e^{\psi(g(w))-\Lambda u(g(w))}
  =J_{l\circ F}(t)
  =|(q\circ g)(w)\det dg(w)|^2\,J_{\xi\circ P_z}(t).
\end{equation}
The determinant of $dg$ uses $\xi$ and the coordinates defining $q$.
By properness of $P_z$, the set $P_z^{-1}(\overline{D_1})$ is compact.
Lemma~\ref{lem:thin} and Proposition~\ref{prop:metric} bound the
differentials of $\xi\circ P_z$ almost everywhere there relative
to the metric. Thus $J_{\xi\circ P_z}$ is bounded above. Since
$\Lambda\ge0$ and $u$ is locally bounded above,
\begin{equation}\label{eq:psig}
 \psi\circ g\le \log |(q\circ g)\det dg|^2+C
 \qquad\text{almost everywhere}.
\end{equation}

Changing variables on $D_*$ alone gives, for each generator,
\begin{equation}\label{eq:nonproper}
 \int_{D_1}|f\circ g|^2e^{-M\psi\circ g}|\det dg|^2\dl
   =\int_{g(D_*)}|f|^2 e^{-M\psi}\dl
   \le\int_{D_2}|f|^2 e^{-M\psi}\dl .
\end{equation}
All densities here are defined almost everywhere. This argument
requires no properness of $g$. By \eqref{eq:psig} and
\eqref{eq:nonproper} the meromorphic function
\[
 \frac{f\circ g}{(q\circ g)^M(\det dg)^{M-1}}
\]
is locally square integrable on $D_1$. Indeed its squared modulus is
bounded by a constant times the first integrand of
\eqref{eq:nonproper}. It is holomorphic. A pole of integral order
$j\ge1$ along a divisor would require local integrability of
$|t|^{-2j}$ in a transverse variable $t$, which is impossible.
After cancellation of divisorial factors holomorphicity follows
from normality, or directly from unique factorization of holomorphic
germs on the smooth domain. Taking orders gives
\begin{equation}\label{eq:orderineq}
 \ord_P(g^{-1}\aaI\cdot\OO_V)\ge Me+(M-1)k=(M-1)(e+k)+e .
\end{equation}

Let $E_1,\ldots,E_r$ be the components through the image of a
general point of $P$, and put $m_i=\ord_P G^*E_i\ge1$.
Write $k'=\ord_P\det dG$. The ideal $\aaI\OO_{\wh X}$ is locally principal and
its divisor, as well as the divisors of $q\circ b$ and $\det db$,
is supported on the chosen simple normal crossings divisor. Thus
\[
 k=k'+\sum_i k_i m_i,\qquad e=\sum_i q_i m_i,\qquad
 \ord_P(g^{-1}\aaI\cdot\OO_V)=\sum_i a_i m_i.
\]
By \eqref{eq:orders} and \eqref{eq:orderineq},
\begin{equation}\label{eq:kprime}
k'+\sum_{i=1}^r(\lambda_i-1)m_i+\frac{e}{M-1}\le0.
\end{equation}
If $r=0$ this already gives $k'=0$. Suppose $r\ge1$ and take
coordinates $z_1,\ldots,z_n$ on $\wh X$ with $E_i=\{z_i=0\}$
for $i\le r$. Use coordinates $(t,w_2,\ldots,w_n)$ with $P=\{t=0\}$
at a general point of $P$. For $i\le r$ we have
\[
 z_i\circ G=t^{m_i}v_i,\qquad
 d(z_i\circ G)=t^{m_i-1}(m_i v_i\,dt+t\,dv_i),
\]
with $v_i$ units. At most one of these differentials can contribute
a $dt$ term in the top exterior product. Hence
\[
 \sum_{i=1}^r m_i-1\le k'\le
 \sum_{i=1}^r m_i-\sum_{i=1}^r\lambda_i m_i-\frac{e}{M-1}.
\]
In particular $\sum_i\lambda_i m_i+e/(M-1)\le1$.
By positivity and \eqref{eq:sums} this excludes $r\ge2$.

For $r=1$, write $\ell=m_1$. The same inequalities give
$\ell-1\le k'<\ell$, hence $k'=\ell-1$. The coefficient of $t^{\ell-1}$ in
the Jacobian at a general point of $P$ is then nonzero. Up to
a nonzero factor it equals
\[
 \left.\det\frac{\partial(z_2\circ G,\ldots,z_n\circ G)}
                      {\partial(w_2,\ldots,w_n)}\right|_{t=0}.
\]
Taking a local holomorphic root $v_1^{1/\ell}$, we obtain source coordinates
$(t v_1^{1/\ell},z_2\circ G,\ldots,z_n\circ G)$.
In these coordinates $G$ has the form $(s,w')\mapsto(s^\ell,w')$.
If $\ell>1$, take a small polydisc invariant under the rotation
$T(s,w')=(e^{2\pi\ii/\ell}s,w')$. The full-measure injectivity set
used for the change of variables and its inverse image under $T$
intersect off $s=0$. Such a point and its rotation have the same
image under $G$, a contradiction. Thus $\ell=1$ and $k'=0$.
\end{proof}

The choices of $M$, $\aaI$ and $\wh X$ were made before $z$ and $P_z$
were chosen. Proposition~\ref{prop:divisors} therefore applies to
all the local maps with this same target $\wh X$.

\section{Injectivity of the proper map}\label{sec:injective}

\subsection{Comparison on a common resolution}

Fix $z\in U$, put $y=F(z)$, and use $P_z:W_z\to V$ and $v=P_z(z)$
from \eqref{eq:factor}. Resolve $V$ and the indeterminacy of the lift
to obtain morphisms
\begin{equation}\label{eq:common}
 \rho:V'\longrightarrow V,\qquad G':V'\longrightarrow\wh X,\qquad
 \wh\pi G'=h\rho .
\end{equation}
For instance, use the projective coordinate functions of $\wh\pi$,
blow up their image ideal under pullback to $V$, and resolve the graph.
Principalize the maximal ideal of $v$ and take a further resolution as
in Section~\ref{sec:currents}. Shrink $V$ about $v$ when necessary.

Apply Proposition~\ref{prop:current} independently to $P_z$ and $\rho$.
Let $T_{V'}$ be the resulting trivial extension. We have
\begin{equation}\label{eq:classes}
 [T_{V'}]=0,\qquad [(G')^*\wh T]=0
       \quad\text{in } H^2_{\mathrm{dR}}(V',\R).
\end{equation}
For the first equality the singleton fiber used is $P_z^{-1}(v)=\{z\}$.
For the second use \eqref{eq:primitive}. Since $G'$ has generic full
rank, the composed potentials are not identically $-\infty$ on any
open set.

\begin{lemma}\label{lem:equal}
On a neighborhood of $\rho^{-1}(v)$ one has
\begin{equation}\label{eq:equal}
 (G')^*\wh T=T_{V'} .
\end{equation}
\end{lemma}

\begin{proof}
Let $C_0=\{\det dG'=0\}$ in $V'$. On the common full measure
set where $P_z,F,\rho,\wh\pi$ are locally biholomorphic,
both currents are transports of $\omega$ from the same open part
of $W_z\cap R$ by \eqref{eq:factor} and \eqref{eq:common}.
As in the proof of \eqref{eq:chain}, null sets are pulled back only
on countably many open sets of local biholomorphy. Off $C_0$ both
currents have absolutely continuous coefficients. They therefore
agree there as currents. Since $T_{V'}$ has absolutely continuous
coefficients on all of $V'$, it gives $C_0$ zero mass. As measures
with coefficients in $(1,1)$-forms we obtain
\[
 (G')^*\wh T-T_{V'}=\ind_{C_0}(G')^*\wh T\ge0 .
\]
Closedness follows from the left hand side. The support theorem for
positive closed currents of bidegree $(1,1)$ gives
\[
 (G')^*\wh T=T_{V'}+[D],\qquad D\ge0,
\]
where $D$ is an effective real divisor. If a component of $D$ maps to
a divisor on $V$, normality implies that $\rho$ is an isomorphism at
its general point. Proposition~\ref{prop:divisors} then makes $G'$
locally biholomorphic there, a contradiction. Hence $D$ is
$\rho$-exceptional.

For completeness we give the negativity argument. Choose $B'\ge0$
containing every exceptional component in its support, with $-B'$
relatively very ample, as in Section~\ref{sec:currents}. Over a smaller
representative there are finitely many components to consider. If
$D\ne0$, set $t=\max d_i/b'_i>0$, using the coefficients of $D,B'$
along the exceptional components. Then $tB'-D\ge0$ has coefficient
zero on some component $P$ of $D$. The general fiber of $P$ over its
image is positive dimensional. Take a compact curve $C$ in such a fiber
through a point outside $\supp(tB'-D)$, cutting by relative hyperplanes
if necessary. Then
\[
 D\cdot C\le tB'\cdot C<0 .
\]
But \eqref{eq:classes} gives $[D]=0$ and hence $D\cdot C=0$, by pairing
the smooth representative of the divisor class with $C$. This avoids
restricting a singular potential to a curve in its pole set. Thus $D=0$.
\end{proof}

\begin{corollary}\label{cor:fibers}
Every local potential of $\wh T$ is finite along $\wh\pi^{-1}(y)$
for every $y$ in the chosen neighborhood of $o$. Its pullback to a
resolution of each irreducible component of that fiber is pluriharmonic.
\end{corollary}

\begin{proof}
For any $a'\in\rho^{-1}(v)$, a local potential of $T_{V'}$ is finite
at $a'$ by \eqref{eq:finite}. By \eqref{eq:equal} it differs from the
composition of a local potential of $\wh T$ with $G'$ by a smooth
pluriharmonic function. Thus $\wh\pi^{-1}(y)$ contains a point
$G'(a')$ of finiteness.

Take a positive-dimensional irreducible component of this compact
projective fiber containing such a point and resolve it projectively.
Write $\nu:N\to\wh X$ for the resulting map, with $\dim N=d$.
The functions $u_\alpha\circ\nu$ obtained from potentials of $\wh T$
are plurisubharmonic. Indeed if one were identically $-\infty$ on
some open set, the pluriharmonic transition differences and
connectedness would propagate this property, contrary to the finite
point. By \eqref{eq:primitive} the local currents
\[
 d^c(u_\alpha\circ\nu)-d(s_\alpha\circ\nu)
\]
patch to a primitive of the positive current with potentials
$u_\alpha\circ\nu$. For a K\"ahler form $\kappa_N$ on $N$, pairing
this current with $\kappa_N^{d-1}$ gives zero by Stokes' theorem.
Positivity forces the current to vanish. The pulled back potentials
are pluriharmonic and finite everywhere. A zero-dimensional component
requires no argument. The fibers of a proper bimeromorphic map onto
a normal space are connected by Stein factorization. Propagating
finiteness along the finitely many intersecting components proves the
claim.
\end{proof}

\Needspace{8\baselineskip}
\subsection{Separation of points in a fiber}

\begin{proof}[Proof of Theorem~\ref{thm:main}\textup{(i)}]
Suppose $z_1\ne z_2$ and $F(z_1)=F(z_2)=y$. Use
Corollary~\ref{cor:sep} at $z_1$ with $B_{2r}(z_1)\Subset U$ disjoint
from $z_2$. Choose a smooth function $\chi$ valued in $[0,1]$, equal
to one near zero and vanishing on $[c_{z_1}^2,\infty)$. Define
\[
 \eta(z)=
 \begin{cases}
  \chi(|H(z)|^2),& d(z,z_1)<2r/3,\\
  0,&d(z,z_1)\ge2r/3.
 \end{cases}
\]
By \eqref{eq:separation} this is continuous on $U$ and smooth on
$U\cap R$. We have $\eta(z_1)=1$, $\eta(z_2)=0$, and
\begin{equation}\label{eq:cutlevi}
 -C\omega\le\ddc\eta\le C\omega\qquad\text{on }U\cap R.
\end{equation}
Indeed only first derivatives of the holomorphic functions occur
in the Levi form, and they are bounded relative to $g$ by
Proposition~\ref{prop:metric}.

Where $\wh\pi$ is an isomorphism over $Y^\circ$ put
$\eta^\circ=\eta\circ(F|_{U^\circ})^{-1}\circ\wh\pi$. For local
potentials $u_\alpha$ of $\wh T$ and a fixed $0<c<1/(1+C)$, both
$u_\alpha+c\eta^\circ$ and $u_\alpha-c\eta^\circ$ are plurisubharmonic
by \eqref{eq:cutlevi}. They are locally bounded above.
Off the exceptional locus, first extend through the analytic critical
values away from $A$ and then apply the slicing argument of
Lemma~\ref{lem:psi} across $A$ in base coordinates. Now extend
across the exceptional analytic set on $\wh X$ by local boundedness
above. This uses no Hausdorff measure estimate for $\wh\pi^{-1}(A)$.
Write $u_\alpha^\pm$ for the extensions. Uniqueness of
plurisubharmonic representatives gives
\[
 u_\alpha^++u_\alpha^-=2u_\alpha,\qquad
 u_\alpha-c\norm\eta_\infty\le u_\alpha^\pm\le
 u_\alpha+c\norm\eta_\infty .
\]
The transition differences for each sign are those of $u_\alpha$.

Restrict to the resolutions of the components of $\wh\pi^{-1}(y)$.
By Corollary~\ref{cor:fibers} the sum of the two restricted potentials
is finite and pluriharmonic. Both summands are therefore pluriharmonic.
The difference $(u_\alpha^+-u_\alpha^-)/(2c)$ gives a global function
on the fiber. It is constant on each compact connected component
resolution, and connectedness gives the same constant $b_y$ on the
whole fiber.

We check its value at each $z\in F^{-1}(y)$ using \eqref{eq:common}
for this particular $z$. Fix $a'\in\rho^{-1}(v)$. For almost every
$w$ near $a'$ there is a unique $t(w)$ on the common open set with
\[
 P_z(t(w))=\rho(w),\qquad
 F(t(w))=\wh\pi G'(w),\qquad
 \eta^\circ(G'(w))=\eta(t(w)).
\]
Here we use the same full measure set as in Lemma~\ref{lem:equal}.
For any neighborhood $O$ of $z$ in $W_z$, the set $P_z(W_z\setminus O)$
is closed and misses $v$, by properness and $P_z^{-1}(v)=\{z\}$.
Thus $t(w)\to z$ as $w\to a'$ within this set. For each
$\epsilon>0$, continuity of $\eta$ gives almost everywhere in a
sufficiently small neighborhood of $a'$
\[
 u_\alpha\circ G'+c(\eta(z)-\epsilon)
 \le u_\alpha^+\circ G'\le
 u_\alpha\circ G'+c(\eta(z)+\epsilon).
\]
Inequalities between plurisubharmonic functions valid almost everywhere
hold at every point by taking limits of ball averages. Evaluate at
$a'$, where the potentials are finite by Corollary~\ref{cor:fibers},
and let $\epsilon\downarrow0$. Since $u_\alpha^++u_\alpha^-=2u_\alpha$,
\[
 b_y=\frac{(u_\alpha^+-u_\alpha^-)(G'(a'))}{2c}
     =\frac{(u_\alpha^+-u_\alpha)(G'(a'))}{c}=\eta(z).
\]
Applying this to $z_1$ and $z_2$ gives $b_y=1$ and $b_y=0$,
a contradiction.

As a proper continuous bijection $F$ is a homeomorphism.
By \eqref{eq:descent} all these local models induce the same sheaf
\eqref{eq:sheaf} on overlaps. Their transition maps are therefore
biholomorphic. This proves the assertion for $n\ge2$.

For $n=1$ the set $S$ is locally finite by \eqref{eq:tube}.
In Proposition~\ref{prop:proper} arrange $U\cap S\subset\{x\}$.
The central fiber is a singleton. The other fibers are compact and
discrete by nonconstancy on $U\cap R$, hence singletons by connectedness.
Equation~\eqref{eq:descent} gives the result as above.
\end{proof}

\section{Holomorphic functions and charts on smooth approximants}\label{sec:near}
We record first the lifting statement for complete sequences used in
the applications to \eqref{eq:hyp}. Proposition~\ref{prop:interior-lift}
gives the interior version needed for the two ball theorems.

\begin{proposition}\label{prop:smoothlift}
Let $(M_i,g_i,p_i)$ be complete K\"ahler manifolds of complex dimension $n$ with
$\Ric(g_i)\ge-\eps_i g_i$, $0\le\eps_i\to0$, and $\Vol B_1(p_i)\ge v>0$,
converging on every fixed ball to a metric cone $(C,o)$.
Fix convergent holomorphic charts covering a full measure subset of
$C$. Let $f=(f_1,\ldots,f_N)$ be locally Lipschitz, harmonic componentwise
on $C$ and holomorphic in these charts. Assume each component is
homogeneous of positive degree and $f^{-1}(0)=\{o\}$. After extraction
there are holomorphic tuples $F_i$ on $B_{A_i}(p_i)$, with $A_i\to\infty$,
converging locally uniformly to $f$.
\end{proposition}

\begin{proof}
Apply Appendix~\ref{app:start}--\ref{app:large} to this tuple.
The estimate \eqref{eq:harmonic} uses holomorphicity only on the
retained charts. Lemma~\ref{cp:fixedlift} yields genuine
holomorphic functions at each fixed $i$. The slow dilation in
Appendix~\ref{app:large} gives the expanding domains. No extension
of holomorphic functions from a smaller ball is required.
\end{proof}

\begin{proof}[Proof of Theorem~\ref{thm:onecone}]
Suppose that for fixed $n,v,\eta$ the assertion fails. Take counterexamples with
$b_j=1/j$, $\delta_j=j^{-3}$, $N_j=j$ and $c_j=1/j$ for $j>4$. Multiply distances
by $j$. On the relatively compact balls of radii $T_j=j/2$ the new Ricci lower
bound is $-j^{-2}g_j$, where $g_j$ denotes the rescaled metric. Relative volume
comparison at the original center bounds the new unit volumes below in terms of
$n,v$.

On each fixed ball the comparison error tends to zero, since $j\delta_j=j^{-2}$.
Restrict the correspondences with a margin and project radially at the boundary.
Packing on rescaled balls of radius two gives uniform total boundedness of the
comparison links in chordal distance. A subsequence of the links converges, and
the cone cosine formula identifies the pointed limit on every fixed ball with a
single metric cone $(C,o)$. This argument takes place at the testing scale. For
points in a fixed rescaled ball, a minimizing segment exists in the larger
relatively compact ball for all large $j$, since competitors leaving that ball
have length tending to infinity.

Apply Proposition~\ref{prop:interior-lift} to this sequence. It gives holomorphic
tuples $F_j$ on expanding balls converging to a finite tuple $f$ of rank $n$ at
some chart point in $B_1(o)$. The minimum of $|f(x)-f(y)|$ on pairs in $\overline
B_1(o)$ at distance at least $\eta$ is positive. By compactness half this lower
bound works on the smooth closed unit balls for all large $j$. Cauchy convergence
in the rank chart gives rank $n$ somewhere on $B_2(p_j)$, hence generically.
Subtract $F_j(p_j)$, divide by a common positive bound on $B_2(p_j)$ and pad with
zeros. The separation still exceeds $1/j$ for large $j$, a contradiction after
rescaling back.
\end{proof}

For a prescribed embedding tuple in Proposition~\ref{prop:smoothlift},
the largest fiber diameter on any fixed inner closed ball tends to zero
by compactness and injectivity of the limit. In Theorem~\ref{thm:onecone}
each nonempty $H^{-1}(z)\cap\overline B_b(p)$ has diameter $<\eta b$.
Both $b$ and $\delta$ may depend on $\eta$.

For $D=B_{c/2}(0)\subset\C^N$, the restriction
$H:B_b(p)\cap H^{-1}(D)\to D$ is proper, since $|H|\ge c$ on
$\partial B_b(p)$ and $\overline B_b(p)$ is compact.

\begin{corollary}\label{cor:smallfiber}
Under \eqref{eq:hyp}, fix $p_i'\to x\in Z$ and $\eta>0$. For each
sufficiently small fixed $r>0$ and all sufficiently large $i$ depending
on $r$, there is a holomorphic tuple on $B_{2r}(p_i')$ of generic rank $n$
whose fibers intersect $\overline B_r(p_i')$ in sets of diameter $<\eta r$.
\end{corollary}
\begin{proof}
If the conclusion fails, there are radii $r_j\downarrow0$ at each
of which it fails for arbitrarily large $i$. Choose such indices
$i(j)$ so that, after rescaling distances by $r_j^{-1}$, the pointed
GH errors on balls of radius $j$ are less than $1/j$.
By \eqref{eq:pointedbg} we may pass to a tangent cone. Its embedding
from Appendix~\ref{app:pass} and the preceding proposition give the
required tuples on this subsequence, a contradiction.
\end{proof}

This statement makes no assertion about approximation of an arbitrary
preassigned germ on a prescribed domain.

\subsection{The real codimension two case}
Let $C_\beta$ have metric $ds^2+\beta^2s^2d\theta^2$,
$\theta\in\R/2\pi\mathbb Z$, $0<\beta\le1$. Its holomorphic coordinate
is $w=s^{1/\beta}e^{i\theta}$. Set
\[
           C=\C^{n-1}\times C_\beta,\qquad f=(z',w).
\]
Use orthogonal complex coordinates on the flat factor, allowing the
choice of orientation of the cone. In the Euclidean case choose the
whole orthogonal complex frame freely.

\begin{theorem}\label{charts}
Let $B_{T_i}(p_i)\Subset M_i^n$ be K\"ahler balls with $T_i\to\infty$,
$\Ric_i\ge-\varepsilon_i g_i$ there, $\varepsilon_i\to0$ and $\inf_i\Vol
B_1(p_i)>0$. Suppose they converge on fixed balls to the product cone above. After
extraction choose the frame compatible with the limiting complex structure. There
exist holomorphic tuples converging to $f$ on all fixed balls, and any such
sequence of tuples gives charts on every fixed inner ball for large $i$. In
particular Theorem~\ref{intro:chart} holds with constants uniform in $\beta$.
\end{theorem}

For the polarized counterpart, see \cite[Proposition~3.2]{LS1}.

\noindent\emph{Idea of the proof.}\enspace
The interior lifts of the product coordinates give a proper map of
degree one over a smaller target ball.
To rule out exceptional fibers we work on the target, where the
pushforward of the K\"ahler form has a local potential. The Ricci
lower bound allows us to use this potential to correct the negative
logarithm of the volume density. At a critical value the resulting
plurisubharmonic function has Lelong number at least one. The cone
density bounds the limiting Lelong number by $1-\beta$. Since
$\beta>0$, upper semicontinuity excludes such critical values on
compact subsets.

\begin{proof}[Proof of Theorem~\ref{charts}]
We use Appendix~\ref{sec:interior} only through the lifting criterion in
Section~\ref{int:8}. In particular this proof is independent of the capacity
assertion for general cones. On the flat complement of the axis the complex
structure is parallel by Section~\ref{int:5}. Indeed, on each flat subball
differences of the local Poisson solutions give harmonic lifts $x_i^a$ of affine
coordinates. Their Hessians tend to zero in interior $L^2$. The ordinary Gram
matrices converge to the identity, and Poincar\'e gives constant limits for the
pairings $\langle J_i\nabla x_i^a,\nabla x_i^b\rangle$. The chart equations
identify these constants on overlaps with the same parallel complex structure.

For $\beta<1$, parallel transport around the axis acts by a nontrivial rotation on
its normal plane, with fixed space precisely the Euclidean factor. Both subspaces
are invariant under the complex structure. With compatible coordinates and
transverse orientation the map
\[
 (z',s,\theta)\longmapsto (z',s^{1/\beta}e^{\ii \theta})
\]
is holomorphic off the axis and extends to a homeomorphism of the cone onto
$\C^n$. For $\beta=1$ take any compatible orthogonal complex frame. The components
are homogeneous of degrees $1,\ldots,1,1/\beta$ and their only common zero is the
vertex.

On bounded sets the transverse $h$-tube of the axis has volume $O(h^2)$. The
logarithmic cutoff between transverse radii $a^2$ and $a$ consequently has energy
$O(1/|\log a|)$. The same bound holds on the smooth balls by using distances to a
finite net of the bounded axis, as detailed in Section~\ref{int:8}. The criterion
there gives the desired holomorphic lifts. Volume convergence on these balls
follows from Section~\ref{int:4}. For any such tuple $F_i$ subtract $F_i(p_i)$.

Fix an inner metric ball and choose a Euclidean ball $D$ in the
target containing the image of its closure. Choose a larger source
ball containing $f^{-1}(\overline D)$ in its interior.
Then over $D$ the restricted maps are proper by uniform convergence.
On any connected component of the inverse image the map has generic
full rank, by analytic continuation from a regular subchart in the
connected larger ball. Every component therefore surjects by the
proper mapping theorem. Choose a point of $D$ off the image of the
axis whose inverse under $f$ lies in the interior of a retained
regular subchart. By convergence to $f$, all its preimages under
$F_i$ lie in this subchart for large $i$.
There the maps converge in holomorphic coordinates with derivatives
to a local isomorphism, giving a single simple preimage. This proves
that the domain over $D$ is connected and
$F_i:U_i\to D$ is a proper modification. Write $E_i$ for its critical
value set. The fibers are connected by Stein factorization and
normality. At any $y\in E_i$ every point of the fiber is critical,
since a regular preimage would be isolated in the fiber.

Writing $\omega_i$ for the K\"ahler forms and $d\lambda$ for
Lebesgue measure in the target, put
\[
            S_i=(F_i)_*\omega_i,\qquad
            W_i\,d\lambda=(F_i)_*dV_{g_i}.
\]
The critical preimage has zero volume. The $S_i$ are positive closed
currents of locally bounded mass uniformly in $i$, by
\[
 \int_{U_i}\omega_i\wedge(F_i^*\ddc|z|^2)^{n-1}
                \le C\Vol(U_i)\le C'
\]
using the harmonic gradient estimate with the outer margin. Similarly
$W_i\ge c>0$ off $E_i$ and $\int_D W_i\,d\lambda\le C'$.

On a smaller target neighborhood write $S_i=\ddc u_i$ with $u_i$ psh
and uniformly bounded in $L^1$. To see this locally solve the trace
equation by the Newton potential of the cutoff trace measure.
This has bounded $L^1$ norm. The closed remainder after taking its
$\ddc$ is trace free, hence coefficientwise harmonic by closedness.
Its distributional bounds give smooth interior bounds, and the smooth
local $\partial\bar\partial$ Poincar\'e formula on a smaller polydisc
gives bounded potentials. This construction can be made on a
neighborhood of any proposed accumulation point of critical values.
Off $E_i$ the function
\[
                        \psi_i=-\log W_i+\eps_i u_i
\]
is psh by the Ricci bound. It extends as a psh function by local upper
boundedness, since $W_i\ge c$. Its local $L^1$ norm is bounded because
$\log^+W_i\le W_i$.

We claim that at every exceptional value $y\in E_i$ in this neighborhood,
\begin{equation}\label{eq:excweight}
\nu(\psi_i,y)\ge 1.
\end{equation}
Indeed restrict to a generic line $y+t\xi$ meeting $E_i$ only at $0$
as a germ. Its inverse off $0$ lifts to a holomorphic arc at $0$.
Take the strict transform and normalize its dominating curve germ.
The proper projection has degree one, hence is an isomorphism there.
In source coordinates along this arc,
\[
 -\log W_i(y+t\xi)
        =\log|\det_{\C}dF_i|^2-\log(\text{smooth positive density})
        \ \le\ \log|t|^2+O_{i,\xi}(1)
\]
because the limiting preimage is critical. The term $\eps_i u_i$
is bounded above locally. Average over directions after division
by the negative number $\log|t|^2$. Subtract a local upper bound first
and apply Fatou's lemma. The spherical mean formula for the Lelong
number proves \eqref{eq:excweight} without any uniform bound on the constants of the arcs.

Take a subsequence with $\psi_i\to\psi$ in $L^1_{\rm loc}$ and almost
everywhere by psh compactness. Also $\eps_i u_i\to0$ almost
everywhere after extraction. By noncollapsed volume convergence and
$F_i\to f$, on $D$ we have
\[
 W_i\,d\lambda\rightharpoonup W_C\,d\lambda,\qquad
             W_C=c_\beta|w|^{-2(1-\beta)}.
\]
Indeed the cone coordinate substitution is $s=|w|^\beta$.
Testing against nonnegative continuous functions and using Fatou's lemma gives
$e^{-\psi}\le W_C$ almost everywhere. Consequently
\begin{equation}\label{eq:maxweight}
\psi\ \ge\ (1-\beta)\log|w|^2-\log c_\beta,
             \qquad \nu(\psi,y)\le 1-\beta<1.
\end{equation}
The lower bound holds in the psh representatives by ball averages.
There is no need to assert strong convergence of the densities.
If $y_i\in E_i$ converge to an interior $y$, upper semicontinuity
of Lelong numbers for weakly converging positive closed currents gives
$\nu(\psi,y)\ge\limsup_i\nu(\psi_i,y_i)\ge1$. Equivalently, apply
the monotonicity formula at fixed continuity radii first, then let
the radii decrease. This contradicts \eqref{eq:maxweight}. Hence over compact inner
target sets the maps are eventually isomorphisms. This proves the
first assertion, on the smooth manifolds themselves.

If there were no uniform chart radius, take examples with unit ball errors
$<j^{-3}$ and no chart on $B_{1/j}(p_j)$. Rescale distances by $j$.
Bishop--Gromov volume comparison gives noncollapse at unit scale, the Ricci lower bound
becomes $-j^{-2}$, and the rescaled balls converge on fixed radii to
a product cone after passing to a subsequence of the angles. A zero
limiting angle would give $\R^{2n-2}\times[0,\infty)$. A fixed unit ball
there is covered by $O(h^{-(2n-1)})$ balls of radius $h$. Transferring
this cover at fixed $h$ and using volume comparison gives a rescaled
unit volume at most $Ch$ for large $j$, contradicting noncollapse.
The first assertion gives a chart on the rescaled unit ball, a
contradiction.
\end{proof}

\medskip
\noindent
The conclusion concerns holomorphic coordinates. It gives no uniform
lower bound for the differential in the conical metric. For $\beta<1$ the
normal coordinate has degree greater than one.

\subsection{Convergent charts at a point with one product tangent cone}
The fixed-radius conclusion on the smooth members and the analytic
structure of the limit give a stronger form of approximation at these
particular points.

\begin{corollary}\label{cor:retainchart}
In \eqref{eq:hyp}, let $x_i\to x$ and assume that one tangent cone at
$x$ is $\C^{n-1}\times C_\beta$ as a metric cone. Then $x\in Z_{\sm}$.
There are $r>0$, a subsequence, holomorphic charts $P_i$ on
$B_{2r}(x_i)$ and a holomorphic chart $P$ on $B_{2r}(x)$ such that
$P_i\to P$ locally uniformly. For this subsequence, every holomorphic
germ at $x$ is a locally uniform limit of holomorphic functions on
$B_s(x_i)$ for some fixed $s>0$ depending on the germ.
\end{corollary}

\begin{proof}
Fix scales $r_j\downarrow0$ giving the stated cone, retaining the charts
as in Appendix~\ref{app:pass}. Choose $f=(z',w)$ in these complex
coordinates. Choose a Euclidean ball $D$ centered at zero containing
$f(\overline B_2(o))$ in its interior and a fixed $A>6$ so large that
$f^{-1}(\overline D)\subset B_{A/3}(o)$. The latter inclusion holds
since $f$ is a homeomorphism onto $\C^n$.

Start with the subsequence defining the atlas of Theorem~\ref{thm:main}.
For each fixed $j$, as in Appendix~\ref{app:pass}, first choose an
infinite set of indices $I_j$ along which the first $N(j)$ smooth
charts converge at scale $r_j$, where $N(j)\to\infty$. Next pass
to a subsequence in $j$ along which the limiting charts and their
inverses converge to the cone charts used to choose $f$.
In units of $r_j$, extend $f$ componentwise on a larger bounded
ball in a common metric realization, first to the rescaled limit
space and then to the smooth approximants. Denote the resulting
tuple by $f_{j,i}$.
Uniform Lipschitz bounds on the enlarged balls ensure compatibility
of these transfers on diagonals. Define
\[
 e_j=\limsup_{\substack{i\to\infty\\i\in I_j}}
          \inf_{P}\sup_{B_{A r_j}(x_i)} |P-f_{j,i}|,
\]
where $P$ ranges over holomorphic charts on the indicated ball
and the infimum is infinite if there are none. We claim $e_j\to0$.
Otherwise $e_j>2\varepsilon$ along a subsequence for some
$\varepsilon>0$. For each such $j$ there are arbitrarily large
$i\in I_j$ for which the infimum above exceeds $\varepsilon$.
Choose one such $i(j)$ so that the metric errors on increasing balls
and the errors of the retained charts on compact subcharts tend to
zero. Applying Proposition~\ref{prop:smoothlift} and
Theorem~\ref{charts} to this diagonal on balls of radius larger
than $A$ contradicts the lower bound. Thus for each sufficiently
large $j$ and all sufficiently large $i\in I_j$ there are charts
$P_{j,i}$ with error at most $e_j+2/j$.

Now hold $j$ fixed and pass to a subsequence in $I_j$. Interior harmonic
estimates give $P_{j,i}\to P_j$ locally uniformly on $B_{A r_j}(x)$.
By the fixed atlas and \eqref{eq:sheaf}, $P_j$ is holomorphic. In
units of $r_j$, the $P_j$ converge to $f$ on strict subballs as
$j\to\infty$. For large $j$, restrict $P_j$ over $D$ inside
$B_{2A r_j/3}(x)$. This is proper by the separation from the outer
annulus. By Theorem~\ref{thm:main} this whole ball lies in a local
analytic embedding for large $j$. Each compact fiber is therefore
finite, since a compact analytic subset in a domain of $\C^N$ has
dimension zero. At one target point away from the axis all preimages
lie in a single regular subchart. The Cauchy estimates give convergence
of the derivatives, so the inverse function theorem gives just one
simple preimage, as in the proof of
Theorem~\ref{charts}. The finite map is onto by dimension and properness,
and has degree one. Normality of $D$ makes it an isomorphism. Its
domain contains $B_{2r_j}(x)$ by the choice of $D$.

Fix one such $j$ and take $r=r_j$, $P=P_j$ and $P_i=P_{j,i}$ on the
chosen subsequence of $I_j$, restricting to the stated balls. For a germ
$h$ choose $s<r$ with $\overline B_s(x)$ in its domain and with
$P(\overline B_s(x))$ compactly contained in the coordinate domain of
$h\circ P^{-1}$. The compositions $(h\circ P^{-1})\circ P_i$ are then
defined on $B_s(x_i)$ for all large $i$ and converge to $h$ there.
\end{proof}

\section{The metric singular set}\label{sec:singular}

Return to the general setting of \eqref{eq:hyp}. By
Theorem~\ref{thm:main}\textup{(i)} the analytic smooth locus $Z_{\sm}$ and
its complement $Z_{\sing}$ are defined. Put
\[
 D(x)=\lim_{r\downarrow0}\frac{\mu(B_r(x))}{\nu_m r^m},
 \qquad \Reg=\{x\in Z:D(x)=1\}.
\]
By volume rigidity this is the set of points with Euclidean tangent
cones. In particular $\Reg\subset R\subset Z_{\sm}$, where $R$ is
the open set in \eqref{eq:R}.

\begin{theorem}\label{sing}
There is a positive closed $(1,1)$-current $\Theta$ on $Z_{\sm}$ such that,
for $c>0$, the sets
\[
 A_c=Z_{\sing}\cup\{x\in Z_{\sm}:\nu(\Theta,x)\geq c\}
\]
are closed analytic subsets of $Z$, and
\[
 Z\setminus\Reg=\bigcup_{j\geq1}A_{1/j}.
\]
For each $\epsilon>0$ there is $c=c(n,\epsilon)>0$ such that
$\{D\leq1-\epsilon\}\subset A_c$.
\end{theorem}

We adapt \cite[\S~4]{LS1}. Two points require attention in this setting.
We need potentials at analytic smooth points outside $R$, and we need a
volume test for metric regularity without polarized coordinates.

\subsection{Positive closed currents on the smooth locus}\label{ss:smoothcurrent}
In a relatively compact smooth coordinate neighborhood write $z(x)=0$,
$d\mu=W\,d\lambda$ with $d\lambda$ coordinate Lebesgue measure. Indeed the
coordinates are locally Lipschitz in $d$ by Lemma~\ref{lem:thin}. The
complement of $R$ is null for both measures by \eqref{eq:tube}. Transport
$\omega$ from $R$ and take its zero extension $T$ in this chart. This is
positive and closed by the Stokes argument following Lemma~\ref{lem:cln}.
Local trace mass is finite by the coordinate gradient estimate. Let
$T=\ddc u$ with $u$ plurisubharmonic, using $\ddc=i\partial\bar\partial$.
On $R$ the function
\[
                    \psi=-\log W+\Lambda u
\]
has a plurisubharmonic representative by Proposition~\ref{prop:metric}, and
$W^{-1}$ is locally bounded above there by the same gradient estimate.
The omitted set has locally finite $\mathcal H^{m-2}$ in coordinates.
Truncate $\psi$ below at $-L$ and restrict to almost every complex line
parallel to a fixed direction. On compact subcharts each such line meets
only finitely many omitted points. Bounded subharmonic extension, Fubini's theorem
in each fixed direction and then $L\to\infty$ give the desired representative
on the whole chart, as in Lemma~\ref{lem:psi}. On overlaps the changes are
pluriharmonic, including the logarithm of the squared coordinate Jacobian.
Thus $\Theta=\ddc\psi$ is well defined.

In fact $u(x)>-\infty$. To see this put $R_s=\max_{|z|\leq s}d(x,z)$.
Use Corollary~\ref{cor:sep} at radius $3R_s/2$. The separating tuple on
the coordinate $s$-ball vanishes at the center. By the Schwarz lemma on radial
lines, for some fixed small $\theta>0$ we have $R_{\theta s}\leq R_s/2$.
Hence $\{|z|<t\}\subset B_{Ct^\alpha}(x)$ for some $\alpha>0$. On this
last ball and its double $v=\log(1+|z|^2/t^2)$ is bounded by
$C(1+|\log t|)$, and $\ddc v\geq c t^{-2}\beta$ on $|z|<t$, where
$\beta=\ddc |z|^2$. By Lemma~\ref{lem:cln},
\[
 t^{2-m}\int_{|z|<t} T\wedge\beta^{n-1}
 \leq C t^{2\alpha}(1+|\log t|)^{n-1}.
\]
For $n=1$ use volume comparison directly. Integration against $dt/t$ and
Jensen's formula give the assertion. In particular $\nu(T,x)=0$.

\subsection{A determinant estimate}
Set $Q(r)=\mu(B_r)^{-1}\int_{B_r}zz^*\,d\mu$, where $B_r=B_r(x)$.
This Hermitian matrix is positive definite.
\begin{lemma}\label{loss}
If $x\in Z_{\sm}$ and $D(x)\leq1-\epsilon$, then for some $a=a(n,\epsilon)>0$
and all sufficiently small $r$ depending on $x,z$,
\[
             \det Q(r)\leq 2^{-m}(1-a)\det Q(2r).
\]
\end{lemma}
\begin{proof}
On a tangent cone with vertex $o$ consider a holomorphic tuple $h$ on $B_2(o)$
vanishing at $o$ with mean Gram matrix at most $I$ on $B_2$. It suffices
that each $h_j$ and every $h_jh_k$, including the squares $h_j^2$,
be harmonic. The mean square
of a scalar harmonic function vanishing at $o$ on balls of radius $s$ is
a sum $\sum_b c_b s^{2b}$, with $c_b\geq0$, $b\geq1$. Indeed projection
onto a link eigenfunction of eigenvalue $\lambda$ gives the radial equation
\[
 f''+(m-1)s^{-1}f'-\lambda s^{-2}f=0.
\]
Boundedness removes singular solutions, the vertex value removes the
constant and the link spectral gap gives $b\geq1$. The link is
$\mathrm{RCD}^*(m-2,m-1)$ of diameter at most $\pi$ by \cite[Theorem~1.2(1), p.~2]{K1}.
Consequently the mean Gram matrix at radius one is at most $I/4$.

We claim its determinant stays uniformly below $4^{-n}$ on cones of density
at most $1-\epsilon$. Otherwise take a sequence tending to equality, so the
inner and outer matrices tend to $I/4$ and $I$. The average of $h_i h_j$
on every centered ball vanishes, by harmonicity and the constant link mode.
Thus the real Gram matrix of the $m$ real and imaginary parts tends to
$I_m/8$ at radius one. The sum of their losses, defined as the mean square
at radius two minus four times that at radius one, tends to zero. The
loss form is positive semidefinite, so this holds for every unit real
combination, uniformly.

The $m$-th nonconstant link eigenvalue must tend to $m-1$. Otherwise
at most $m-1$ real modes have degree below $1+\delta$ for some fixed
$\delta>0$. Choose a unit combination orthogonal to those modes. Its
loss is at least $2^{2+2\delta}-4$ times its inner mean square, a
contradiction. Normalize the link measures to probability. For $m>2$
the diameter bound and Bishop--Gromov comparison give a measured GH
convergent subsequence with an $\mathrm{RCD}^*(m-2,m-1)$ limit.
Compact spectral convergence \cite[Theorem~7.8, pp.~58--59]{GMS} and rigidity
\cite[Theorem~1.4, p.~2]{K2} identify the limit as the unit sphere.
For $m=2$ the links of these surface tangent cones are circles
of length $2\pi\beta$ by \cite[Theorem~1.15, p.~415]{CJN}, since an
$\HH^0$-null exceptional set is empty. The first two nonconstant
eigenvalues are both $\beta^{-2}$, so $\beta\to1$.
Thus the cones converge to Euclidean space. Volume convergence at
this limit contradicts
the density bound. Indeed for the $j$-th cone first choose a smooth
approximant with Ricci curvature bounded below by $-1/j$ and both
unit ball volume and metric errors below $1/j$. Apply Colding volume
convergence to the resulting diagonal. This also treats sequences for
which no uniform lower density was assumed in the cone argument.

At fixed $x$, normalize $z$ by $Q(2r)^{-1/2}$ and pass along shrinking
radii to a tangent cone. Interior harmonic estimates and volume convergence
give convergence on strict subballs. Both the components and the products
are harmonic by Lemma~\ref{lem:thin} and harmonic stability. The outer Gram
bound passes by exhaustion, the inner Gram matrix by ordinary convergence.
The uniform cone gap, reduced by a factor of two, proves the lemma.
\end{proof}

\subsection{Characterization of the metric singular set}
Dyadic iteration and comparison on comparable radii give
$\det Q(r)\leq C_x r^{m+\gamma}$ with $\gamma=-\log_2(1-a)>0$.
The mean value estimate for the normalized coordinates shows that
$z(B_r)$ lies in $Q(2r)^{1/2}$ applied to a fixed Euclidean ball. Thus
\begin{equation}\label{eq:detloss}
\lambda(z(B_r))\leq C_x r^{m+\gamma}.
\end{equation}
For $p>(m+\gamma)/\gamma$, local $L^p$ integrability of $W$ would imply
\[
 c_x r^m\leq\mu(B_r)\leq C\lambda(z(B_r))^{1-1/p}=o(r^m).
\]
Since $W=e^{\Lambda u-\psi}$ and $u$ is locally bounded above, Skoda's
integrability theorem implies $\nu(\psi,x)\geq 1/p$, with the normalization $\nu(\log|z|^2,0)=1$.
Choose one such $p$ depending only on $n,\epsilon$.

Conversely suppose $x\in\Reg$. Then $x\in R$ and we may take $u$ continuous
and bounded. For $0<\eta<1/8$ and every sufficiently small $r$ there are
centered holomorphic charts $\xi_r$ with
\[
 B^{\rm eucl}_{s-\eta}\subset \xi_r(B_{sr})\subset B^{\rm eucl}_{s+\eta},
 \qquad s=1/2,1 .
\]
Apply \cite[Theorem~1.4 and Proposition~2.4]{LS1} to the smooth
approximants on slightly larger balls at each fixed scale. The inner
inclusion follows from openness and the
boundary estimate. Holomorphic transition limits give compatibility with
the fixed atlas. Write $J(r)=|\det d(z\circ\xi_r^{-1})(0)|^2$.
The Schwarz lemma applied to $\xi_{r/2}\circ\xi_r^{-1}$ gives
\[
 J(r/2)\geq\left(\frac{1/2-\eta}{1+\eta}\right)^m J(r).
\]
The submean inequality for the holomorphic Jacobian gives on a dyadic sequence
$\lambda(z(B_r))\geq cJ(r)\geq c_\eta r^{m+\delta(\eta)}$, with
$\delta(\eta)\to0$. If $\nu(\psi,x)>0$, the radial maximum characterization
gives $\psi\leq b\log|z|+C$ for some $b>0$. Boundedness of $u$ gives
$W^{-1}\leq C|z|^b$. Hence by Lipschitz continuity of $z$,
$\lambda(z(B_r))=\int_{B_r}W^{-1}d\mu\leq Cr^{m+b}$, a contradiction.

Finally push $\Theta$ forward in each local embedding away from $Z_{\sing}$.
The current has bidimension $(n-1,n-1)$, and normality gives
$\dim_{\C}Z_{\sing}\leq n-2$. The positive closed extension theorem across a
set of zero $\mathcal H^{2n-3}$ measure and Siu analyticity apply as in
\cite[\S~4]{LS1}. Adjoin the whole singular set. The result agrees on overlaps
since the smooth point Lelong numbers are intrinsic. In dimension one
normality already gives smoothness. This proves Theorem~\ref{sing}.

\begin{corollary}\label{smooth}
If $|\Ric(g_i)|\leq\Lambda$, then $\Reg=Z_{\sm}$ and
$\mathcal O_Z=j_*\mathcal O_{\Reg}$, where $j:\Reg\hookrightarrow Z$.
\end{corollary}
\begin{proof}
The two smooth inequalities pass to $0\leq\Theta\leq2\Lambda T$ on $R$
by the chart convergence of potentials and log determinants in
Proposition~\ref{prop:metric}. In real dimension two the two-sided
bound controls Gaussian curvature and local noncollapse gives a
positive lower injectivity radius on bounded regions. In particular
every point is regular. For $m\ge4$ the remaining set has real
codimension at least four \cite[Theorem~1.16, p.~415]{CJN}, hence is
$\mathcal H^{m-2}$-null in the Lipschitz coordinates.
Positive closed $(1,1)$-currents have zero trace mass on such a set by
the local $O(t^{m-2})$ mass bound. Thus the inequality holds on $Z_{\sm}$.
Use $\nu(T)=0$, Theorem~\ref{sing} and Hartogs extension on normal spaces.
\end{proof}

\addtocontents{toc}{\protect\vspace{2pt}}
\section{Uniqueness of the local tangent cone}\label{sec:unique}

We now impose an upper Ricci bound as well. It gives the regular
locus identification in Corollary~\ref{smooth} and the common
holomorphic spectrum used in the growth argument below.

\begin{theorem}\label{uniq}
Assume $|\Ric(g_i)|\leq\Lambda$. At every $x\in Z$ the metric tangent cone
is unique up to pointed isometry. Fix the limit atlas of
Theorem~\ref{thm:main}. When both cone complex structures are
induced by rescalings of this fixed atlas, the cones admit a graded
biholomorphic isometry.
\end{theorem}

We follow Donaldson and Sun \cite[\S~3]{DS2}. Homogeneous lifts
from Appendix~\ref{sec:appendix} and compactness on finite-dimensional
spaces of germs give the graded multiplicities. We then compare the
multiplication maps in bounded degree using a transverse slice to
the orbit of the change of basis group.

\subsection{The cone and its canonical bundle}\label{ss:canonical}
Fix $x$. By \cite[Theorem~1, Corollary~2 and \S~4]{LS2}, the cones $C$ at
$x$ are normal affine cones with a common discrete set of holomorphic
degrees $\Sigma=\{0=d_0<d_1<\cdots\}$. A constant rescaling first reduces the
Ricci bound to the normalization of that result. Write $R_d(C)$ for the
degree $d$ space. Its multiplicity is not assumed constant. The graded
sum is the coordinate ring. Indeed, in a positive homogeneous affine
embedding, the weight $d$ part of a germ at the vertex is a polynomial
by its convergent ambient power series. Use dilations to extend the
identity. On an invariant ball the compact torus Fourier decomposition
gives the orthogonal expansion in homogeneous functions. Each mode has
the stated radial degree by the holomorphic cone equation for the Reeb
field, first on the smooth locus and then by continuity.

The cone is itself a noncollapsed two-sided limit by diagonal approximation.
Its smooth locus equals its metric regular locus by Corollary~\ref{smooth}.
The affine model in \cite[Theorem~1]{LS2} agrees with this analytic structure, since its
coordinates are holomorphic on the good charts and the resulting bijective
map to the normal model is a homeomorphism and locally finite. On compact
regular subcharts the convergence may be taken in $C^{1,\alpha}$ by the
two-sided Ricci harmonic radius theorem, volume convergence and smooth
diagonal approximation. The parallel complex structures converge there.
The rescaled Ricci bound tends to zero, so the limiting harmonic coordinate
equation and elliptic regularity give a smooth Ricci-flat K\"ahler metric
on the regular locus.

We verify the input in \cite[Lemma~4.3 and Remark~4.4]{DS2} without an
ambient polarization. On $C_{\rm reg}$ the canonical connection is flat.
By \cite[Theorem~1.1, p.~1]{SWZ}, the image of
\[
 H_1(B_t(o)\cap C_{\rm reg},\mathbb Z)
 \longrightarrow H_1(B_1(o)\cap C_{\rm reg},\mathbb Z)
\]
has bounded exponent for some $t>0$. The hypotheses follow by comparison
and noncollapse on the unit ball. For a singular vertex $o$, both inclusions
into $C_{\rm reg}$ are homotopy equivalences by dilation. Since the
holonomy character of the flat canonical bundle factors through
$H_1(C_{\rm reg},\mathbb Z)$, its $\ell$-th power is trivial for
some positive integer $\ell$.
At a regular vertex the cone is Euclidean. A parallel section $\sigma$
of $K^\ell$ can now be normalized to satisfy
$(\sigma\otimes\bar\sigma)^{1/\ell}=\omega_C^n$ in the usual volume
convention. It and its inverse trivialize the reflexive power by normality.
Its radial weight is $n\ell$ since $\nabla(r\partial_r)=\id$. The
trivialization is algebraic as well. Pair the section with homogeneous
generators of the dual reflexive module. Each pairing extends as a
holomorphic homogeneous function, hence is polynomial. By reflexivity
this gives an algebraic section, and similarly for its inverse.
Local finiteness of the displayed volume gives discrepancies greater than
$-1$ on a resolution by monomial integrability. The cone is therefore
$\mathbb Q$-Gorenstein and klt. The continuous cone potential, a multiple
of $r^2$, is plurisubharmonic by normal extension. Its Monge--Amp\`ere
measure gives no mass to the singular set, so the weak cone equation holds.
These are the polarized affine cones of \cite[\S~4]{DS2}, with
polarization given by the Reeb grading. In particular we can use the
uniqueness and reductivity statements of \cite[Propositions~4.8--4.9]{DS2}.

We use two facts on rescalings of the fixed $Z$ converging to $C$.
\begin{enumerate}
\item Holomorphic functions bounded in normalized $L^2$ on a ball
subconverge locally uniformly on strict subballs to holomorphic functions,
with derivatives on compact holomorphic subcharts. Use Lemma~\ref{lem:thin},
harmonic estimates, convergence of charts and normal extension. Norms on
interior balls converge.
\item Any finite list of homogeneous functions on $C$ lifts along a
subsequence to holomorphic functions on the rescalings converging on
fixed balls. Keep the prescribed cone charts throughout
Appendix~\ref{app:pass}. The argument there works for that fixed embedding,
since it uses harmonicity, homogeneity, separation of the vertex and
holomorphicity in the retained full measure collection of charts.
Evaluate weighted polynomials in the approximating tuple to lift the list.
\end{enumerate}

\subsection{Germs and graded multiplicities}\label{ss:germs}
For $B_r=B_r(x)$ write
\[
 N_r(f)^2=r^{-m}\int_{B_r}|f|^2\,d\mu,\qquad
 R_r(f)=N_{r/2}(f)/N_r(f).
\]
For every $t\in\R\setminus \Sigma$, uniformly over holomorphic functions with finite
nonzero norm on $B_r$, for all sufficiently small $r$ one has
\begin{equation}\label{eq:tinyratio}
R_r(f)\geq 2^{-t}\quad\Longrightarrow\quad R_{r/2}(f)>2^{-t}.
\end{equation}
Otherwise normalize $N_{r/2}=1$ and pass to a cone. There $N_1\leq2^t$
by exhaustion, $N_{1/2}=1$ and $N_{1/4}\leq2^{-t}$. Log convexity from
$N_s^2=\sum_{d\in \Sigma}c_d s^{2d}$ forces equality and a nonzero homogeneous
function of degree $t$, which is impossible.

For a fixed nonzero germ, \eqref{eq:tinyratio} gives a limit of the dyadic ratios since
they eventually stay on one side of each threshold in a dense subset
of $(0,\infty)$. This uses the negative values of $t$ as well.
The norms at consecutive radii bound the ratios by $2^{m/2}$, and a
limit greater than one is excluded by local boundedness of the function.
Every positive limit is $2^{-d}$ for $d\in \Sigma$ by the same three-ball
equality argument. Logarithmic averaging and comparison at adjacent
radii give $d(f)=\lim_{r\to0}\log N_r(f)/\log r$, allowing infinity.
A nonzero germ actually has finite order. Restrict it to an analytic arc
not contained in its zero set. By \eqref{eq:center} the distance along the
arc is $O(|s|^\alpha)$ for some $\alpha>0$. Its finite Taylor order and
the interior mean estimate give a polynomial lower bound for $N_r$.
Put $d(0)=\infty$. The triangle inequality and
$\sup_{B_{r/2}}|f|\leq C N_r(f)$ give the order filtration by ideals
$I_{\geq d},I_{>d}$ and $d(fg)\geq d(f)+d(g)$. Write
$A=\bigoplus_{d\in \Sigma}A_d$ with $A_d=I_{\geq d}/I_{>d}$.

\begin{lemma}\label{frame}
If all nonzero elements of a finite-dimensional space $J$ of germs have
order $d$, then on every sequence of scales tending to zero, $N_r$-orthonormal
bases of $J$ subconverge on fixed balls to an orthonormal family in $R_d(C)$.
Moreover $\dim A_d=\dim R_d(C)$ for every tangent cone $C$.
\end{lemma}
\begin{proof}
Take a common domain for a basis of $J$. For $t>d$ outside $\Sigma$ the closed sets
\[
 \{[f]\in\mathbb P(J):R_{2^{-k}}(f)\leq 2^{-t}\}
\]
are decreasing for large $k$ by \eqref{eq:tinyratio}. Their intersection is empty by the
individual orders. Compactness gives eventual emptiness. For $0<t<d$
outside $\Sigma$ even a single late ratio at least $2^{-t}$ would propagate
forever and contradict its order. This proves uniform convergence of the
dyadic ratios to $2^{-d}$ for $d>0$. For $d=0$ evaluation at the center is
injective on $J$, since a vanishing germ is Lipschitz and has order at
least one. The assertion then follows directly.

For dyadic scales the adjacent bounds give uniform norms on each fixed
larger ball, and equality in the cone three-ball inequality gives
homogeneity. For arbitrary scales compare with the next larger dyadic
ones. The norms are uniformly comparable, and passing to a limit of the
ratio of radii in $[1/2,1]$ only dilates the homogeneous limit. This proves
the first assertion. Taking lifts of finite independent sets of classes
gives $\dim A_d\leq\dim R_d(C)$.

Conversely lift a basis of $\bigoplus_{e\leq d}R_e(C)$ on balls of radius
two. Choose $t$ strictly between $d$ and the next degree. On the coefficient
unit sphere all limiting ratios at radius one are at least $2^{-d}>2^{-t}$.
This holds with strict lower bound $2^{-t}$ for the entire lifted family
at a single sufficiently late scale, by compactness. By \eqref{eq:tinyratio} every nonzero
combination has order at most $t$, hence at most $d$. Thus
\[
 \sum_{e\leq d}\dim R_e(C)\leq \dim\mathcal O_{Z,x}/I_{>d}
 =\sum_{e\leq d}\dim A_e.
\]
Together with the upper bounds this proves each equality.
\end{proof}

\subsection{Multiplication in the associated graded ring}\label{ss:mult}
For $d,e>0$ multiplication of germs induces the linear map
\[
 m_{d,e}\colon A_d\otimes A_e\longrightarrow A_{d+e},
 \qquad [u]\otimes[v]\longmapsto[uv].
\]
Choose a subspace $J_d\subset I_{\geq d}$ mapping isomorphically
onto $A_d$, taking $J_0$ to be the constants. For $d>0$ put
$n_d=\dim A_d$. In a fixed basis of $J_d$ take the inverse square
root of the Gram matrix for $N_r$ to obtain an orthonormal basis
$(F_{d,r}^a)_{a=1}^{n_d}$. It varies continuously with $r$ since
metric spheres have measure zero by volume comparison. Write
$F_{d,r}\colon\C^{n_d}\to A_d$ for the map sending the standard basis
to the classes of these germs. Keep the unit in degree zero fixed.

For a cutoff $L$, the structure constants in these bases are given by
\[
 M_L(r)=\bigl(F_{d+e,r}^{-1}\circ m_{d,e}\circ
                  (F_{d,r}\otimes F_{e,r})\bigr)_
                 {d,e>0,\ d+e\le L}.
\]
They lie in a single orbit $O$ of
$G=\prod_{0<d\leq L}\mathrm{GL}(n_d,\C)$ in the direct sum of
the corresponding tensor spaces.

Given $r_i\downarrow0$, pass to a tangent cone $C$ and limiting
bases by Lemma~\ref{frame}. We claim that $M_L(r_i)$ converges to
the structure constants of $R(C)$ in these bases. For $b=d+e$ write
\begin{equation}\label{eq:productlimit}
F_{d,r_i}^a F_{e,r_i}^c
       =\sum_j v_{i,j}F_{b,r_i}^j+h_i,\qquad h_i\in I_{>b}.
\end{equation}
The difference defines $h_i$ on the common domain. A varying sequence
in $I_{>b}$ cannot converge at scales $r_i$ to a nonzero homogeneous
function of degree $b$, even after multiplying by individual scalars.
Indeed choose $b<t<\min(\Sigma\cap(b,\infty))$. Such convergence
would give $R_{r_i}(h_i)\to 2^{-b}>2^{-t}$. The threshold radius in
\eqref{eq:tinyratio} is independent of the germ. Propagation inwards
from $r_i$ gives $d(h_i)\le t$, hence $d(h_i)\le b$ by the spectral
gap, for each sufficiently late nonzero member. If $|v_i|$ is unbounded divide
\eqref{eq:productlimit} by $|v_i|$ on a subsequence
and pass to a unit vector limit to contradict this observation. For bounded
coefficients the limit remainder is homogeneous of degree $b$, so vanishes
by the same observation.

The preceding argument gives boundedness of $M_L(r)$ near zero.
By continuity the set
\[
 \mathcal K_L=\bigcap_{0<\delta<\delta_0}
            \overline{\{M_L(r):0<r<\delta\}}
\]
is an intersection of nested compact connected sets for $\delta_0$
small. Thus $\mathcal K_L$ is compact and connected. Each element
gives the structure constants of a tangent cone in orthonormal
bases through degree $L$, and every tangent cone occurs. In particular
$\mathcal K_L\subset\overline O$.

\subsection{A uniform rank bound}\label{ss:rank}
For some $L_*$ the functions of degree at most $L_*$ have generic
differential rank $n$ on every cone. For fixed $L$ concatenate the
positive-degree frames through $L$ as $F$. In the rescaled metric put
\[
 E_L(r)=\int_{B_1\cap\Reg}\sum_{a_1<\cdots<a_n}
 |dF^{a_1}\wedge\cdots\wedge dF^{a_n}|^2\,d\mu_r,\qquad \mu_r=r^{-m}\mu.
\]
For fixed $L$ the gradients are uniformly bounded by the norm bounds on
$B_2$ and the interior estimates. These integrals converge along a
subsequence realizing a cone to the corresponding cone integrals. Exhaust
the regular part of the open unit ball by compact regular subcharts,
and use convergence of holomorphic derivatives there. Indeed the squared
norm of a top holomorphic form times volume equals a fixed multiple of
its product with its conjugate, independently of the metric. Volume
convergence and the gradient bound control the omitted region. The integrals are invariant
under unitary frame changes and increasing in $L$.

If the assertion failed, choose $L_j\to\infty$ and cones $C_j$ of deficient
rank through $L_j$. Along scales giving $C_j$ the limiting integral for
$L_j$ is zero. Choose one such scale $r_j<1/j$ with $E_{L_j}(r_j)<1/j$.
Pass to a cone and diagonal limits for each fixed $L$. Monotonicity gives
zero for every $L$ there, contrary to a finite homogeneous embedding.

\subsection{Recovering the cone from a truncation}\label{ss:trunc}
Choose $C_0$ minimizing $h=\dim\Aut_{\rm gr}(C_0)$ among all cones at $x$.
Fix homogeneous generators of its coordinate ring and homogeneous generators
of their relation ideal. Take $L$ at least $L_*$ and at least all generator
and relation weights. Choose $q\in\mathcal K_L$ giving the structure
constants of $R(C_0)$ in orthonormal bases and put
$K=\prod_{0<d\leq L}U(\dim A_d)$.
\begin{enumerate}
\item $H=\Stab_G(q)$ is precisely $\Aut_{\rm gr}(C_0)$. Indeed, each
element of $H$ preserves multiplication through degree $L$. It sends
the generators to elements satisfying the relations, since all
intermediate weights are at most the final weights. It therefore
extends to an algebra map. Applying the same argument to its inverse
in $H$ gives the inverse algebra map.
All pieces through $L$ are spanned by the relevant monomials. This
identification is algebraic by evaluation of polynomials. Graded
automorphisms coincide with the centralizer of the Reeb torus since
homogeneous holomorphic functions are polynomial. Hence $H$ is reductive
by \cite[Proposition~4.9]{DS2}.
\item If $y\in\mathcal K_L$ comes from $C'$, then $\dim\Stab_G(y)\geq h$.
The kernel of the action of $\Aut_{\rm gr}(C')$ on the truncation has zero
Lie algebra. A vector field in the kernel annihilates the functions through
$L$ and thus vanishes on an open set by the rank bound. Generation in these
degrees on $C'$ is not required.
\item If $y\in Gq$, the truncated isomorphism defines a map
$R(C_0)\to R(C')$ by the relations as in the first step. Its image contains
every piece through $L$ on $C'$, so has transcendence degree at least $n$
by the rank bound. Its prime kernel has height zero in a domain and is zero.
Equality of all graded dimensions gives surjectivity. This isomorphism
preserves the Reeb field. Pull back the second metric and use
\cite[Proposition~4.8]{DS2} to obtain a graded holomorphic isometry on the
smooth loci. It extends to the pointed metric completions. Indeed the
intrinsic distances on the regular loci agree with the ambient ones.
In real dimension two the singular set is empty. For $m\ge4$
the segment inequality and \cite[Theorem~1.16, p.~415]{CJN} bound the average
length in a $2\delta$-tube of the singular set by $O(\delta^4)$ on
bounded balls. Entering the $\delta$-tube costs at least $\delta$ for endpoints outside
the larger tube. Approximating regular endpoints by pairs joined by regular
minimizers and using short paths in regular charts gives the assertion.
A graded isometry preserves the unit ball inner products, so $y\in Kq$.
\end{enumerate}

\subsection{The action of the stabilizer on a transverse slice}\label{ss:slice}
For clarity we give the finite-dimensional orbit argument of \cite[\S~3]{DS2}
in this setting. Take an $H$-invariant linear complement $N$ to $T_q(Gq)$
in the tensor space. Put $P=q+N$ and let $V$ be a vector space complement
to $\mathrm{Lie}(H)$ in $\mathrm{Lie}(G)$. The map
$(a,s)\mapsto\exp(a)s$ on $V\times P$ is a local biholomorphism at $(0,q)$.
Near $q$, $P$ is transverse to the $G$ action. Therefore $P\cap O$ is
smooth there of dimension $h-k$, with $k$ the stabilizer dimension on $O$.
For $s\in P\cap O$ near $q$ the stabilizer in $H$ has dimension at most
$k$. Thus $Hs\subset P\cap O$ has dimension at least $h-k$, hence equality.

Only finitely many such orbits meet a small neighborhood. Indeed $P\cap O$
is locally closed algebraic, and each connected $H^0$-orbit under
consideration is dense open in an irreducible component by the dimension
equality at its smooth point. Shrink so that only orbits whose closures
contain $q$ remain. By the local product chart every nearby point of
$P\cap\overline O$ is in the union of these finitely many closures, by
approximating with points of $O$ and moving them back into $P$. Ordinary
and Zariski closures agree for the constructible orbits.

Translate $P$ to $N$ so that $q$ is the origin. Every invariant polynomial
equals its value at the origin on the indicated closures. Separation of
disjoint closed orbits for a reductive group implies
$q\in\overline{Hs}$ for each such $s$. Hence for $y\in\mathcal K_L$
sufficiently close to $q$ we have $q\in\overline{Gy}$. Different orbits
would give $h>\dim\Stab_G(y)$ by strict dimension drop on the boundary,
contrary to the second step above. The third step gives $y\in Kq$.
Translating the neighborhood by $K$ gives the same assertion around
every point of $Kq\cap\mathcal K_L$, using invariance of $\overline O$
and of the stabilizer bound. Thus $Kq\cap\mathcal K_L$ is open and closed
in the connected set $\mathcal K_L$ and is nonempty. Hence
$\mathcal K_L\subset Kq$. The third assertion above proves
Theorem~\ref{uniq}.\qed

\section{Global holomorphic functions and asymptotic cones}\label{sec:infty}
In Section~\ref{ss:germs} the three-ball comparison controlled the
order of a fixed germ as the radius decreased. At infinity there are
two normalizations. On a fixed ball we retain the dimension of the
space of lifts. On expanding balls we recover a prescribed function
on the chosen asymptotic cone. Proposition~\ref{prop:smoothlift}
provides the local lifts.
The approximation in Theorem~\ref{global} is independent of the
normality argument of Theorem~\ref{thm:main} and of uniqueness
of the local tangent cone.

Let $(X^n,g,J,p)$ be a complete noncompact K\"ahler manifold
with $\Ric=0$ and Euclidean volume growth. Write $m=2n$, $B_R=B_g(p,R)$ and
\[
  N_R(u)^2=R^{-m}\int_{B_R}|u|^2\,dV_g,\qquad
  \mathcal O_t(X)=\{u\in\mathcal O(X): |u|\le C_u(1+d_g(p,\cdot))^t\}.
\]
The holomorphic spectrum $\Sigma$ of the asymptotic cones is common and
discrete by \cite[Theorem~1 and Corollary~2]{LS2}, including the remark
there on cones at infinity. The cones here and below carry the induced
complex structures. No uniqueness of asymptotic cone is used.
Denote the degree $d$ space of a cone $C$ by $R_d(C)$.

\begin{theorem}\label{global}
For $t>0$, $t\notin \Sigma$, and every asymptotic cone $C$,
\begin{equation}\label{eq:dimatinf}
\dim\mathcal O_t(X)=\sum_{d<t}\dim R_d(C).
\end{equation}
Fix a blow-down $R_i\to\infty$ converging to $C$. Take identifications
realizing this convergence for which on compact regular subsets the
rescaled metrics and complex structures converge smoothly to those
of $C$. Then every $F\in\bigoplus_{d<t} R_d(C)$ is the locally
uniform limit along this blow-down of functions $f_i\in\mathcal O_t(X)$.
Convergence is smooth on compact regular subsets.
\end{theorem}

\noindent
In particular, if $F$ is homogeneous of degree $\lambda$, choose
$\lambda<t<\lambda+\epsilon$ off the spectrum. This gives precisely the
global lifts of \cite[Theorem~2.8, p.~10]{SZ}.

\subsection{A three-ball comparison at infinity}
For all $R\ge R_0(t)$ and all nonzero holomorphic $u$ on $B_R$ with
finite norm,
\begin{equation}\label{eq:infimp}
N_R(u)\le 2^t N_{R/2}(u)
 \quad\Longrightarrow\quad
 N_{R/2}(u)<2^t N_{R/4}(u).
\end{equation}
Otherwise normalize $N_{R/2}=1$ on a countersequence $R\to\infty$.
Harmonic mean value and gradient bounds, volume convergence, and
smooth convergence on regular compact sets give a locally uniform
holomorphic limit $v$ on the open cone ball $B_1$. Use normality
to extend across the singular set. One has
$N_1(v)\le2^t$ by exhaustion, $N_{1/2}(v)=1$, and $N_{1/4}(v)\le2^{-t}$.
In the cone expansion $N_s(v)^2=\sum_{d\in \Sigma}a_ds^{2d}$, $a_d\ge0$.
Indeed the torus generated by the Reeb field acts unitarily, and its
holomorphic weight components are homogeneous by the cone equation.
A homogeneous function on a vertex ball extends by dilation.
Cauchy--Schwarz gives
$1=N_{1/2}^2\le N_1 N_{1/4}\le1$. Equality forces just one degree,
which would have to be $t$.

\subsection{From expanding balls to a fixed ball}
Let $k=\sum_{d<t}\dim R_d(C)$ and take a homogeneous basis.
Adjoin homogeneous embedding coordinates so that the positive-degree
tuple has common zero set $\{o\}$. The components are holomorphic
in the limiting charts on the regular locus. The cutoff argument
of Lemma~\ref{lem:thin} shows that they are weakly harmonic and
locally Lipschitz on $C$. Ricci flatness and Euclidean volume growth
give \eqref{eq:cone} for $(X,R_i^{-2}g,p)$. By
Proposition~\ref{prop:smoothlift}, after passing to a subsequence
we obtain holomorphic lifts on $B_{\delta R_i}$ for a fixed
$\delta>0$. We lift the constant separately. Only the original $k$
functions are retained. On the cone the doubling ratio of every nonzero
combination is at most $2^{d_*}<2^t$, where $d_*=\max(\Sigma\cap[0,t))$.
Convergence of the two Gram matrices, the inner one positive definite,
makes the same strict bound $<2^t$ valid for every combination of the
lifts at $s_i=\delta R_i/2$. In particular their span $V_i$ has dimension $k$.

Apply \eqref{eq:infimp} inwards from $s_i$ until the radius lies in $[R_0,2R_0)$,
enlarging $R_0$ to be at least one. Use $L=2R_0$ and choose an
$N_L$-orthonormal basis of $V_i$. For any member $u$ of this span,
\begin{equation}\label{eq:intgrowth}
N_r(u)\le C(m,t)(r/L)^tN_L(u),\qquad L\le r\le s_i.
\end{equation}
Indeed the last dyadic radius is comparable to $L$ and no larger
than $L$. Interpolate between consecutive radii by monotonicity of
the unnormalized integrals. Harmonic estimates and a diagonal limit
give $k$ entire functions still orthonormal on $B_L$. By \eqref{eq:intgrowth} and the
mean value estimate on $B_{2r}$ they lie in $\mathcal O_t(X)$.
This proves the lower bound in \eqref{eq:dimatinf}.

\subsection{Recovering the prescribed function at infinity}
Choose $t'>t$ with $[t,t']\cap \Sigma=\varnothing$. Uniformly for
$u\in\mathcal O_t(X)$ and $R\ge R_0(t')$,
\begin{equation}\label{eq:uppergrowth}
N_R(u)\le 2^{t'}N_{R/2}(u).
\end{equation}
A failure propagates to $2R,4R,\ldots$ by the contrapositive of
\eqref{eq:infimp} with $t'$, contradicting $N_s(u)=O_u(s^t)$. The threshold $t'$
supplies the strict gap.

For any finite-dimensional subspace of $\mathcal O_t(X)$ take
$N_{R_i}$-orthonormal bases. By \eqref{eq:uppergrowth} the rescaled functions have
uniform bounds on all fixed balls. Subsequential limits are orthonormal
on $B_1(o)$ and have $N_s\le C s^{t'}$ for $s\ge1$. Thus the cone
expansion places them in $\bigoplus_{d<t} R_d(C)$, proving
the upper bound in \eqref{eq:dimatinf}. Use the full space now. Every subsequence of
frames has a further limit which is a basis of the desired cone
space. In that basis take the coefficients of $F$ and use them on the
corresponding frames. This gives approximation along the further
subsequence on every fixed ball. Failure of approximation to a fixed
accuracy on any fixed ball along a subsequence would contradict this.
A slow diagonal choice gives approximation along the prescribed sequence.
Smooth convergence on regular compact sets follows by the interior
harmonic estimates in smoothly converging Einstein charts.
\qed

\subsection{Uniqueness of the asymptotic cone}
As in \cite[Proposition~2.10, pp.~11--12]{SZ}, we use the growth filtration
of polynomial growth functions. We compare its multiplication
maps exactly as in Section~\ref{sec:unique}, with the order of
the filtration reversed. In particular we now project away the terms of
\emph{lower} degree in a product.

\begin{theorem}[Sun and Zhang {\cite[Theorem~1.1, p.~2]{SZ}}]\label{inf:unique}
Any two asymptotic cones of $X$ are related by a graded
biholomorphic isometry.
\end{theorem}

\begin{proof}
For $d\in\Sigma$ set
\[
 P_d=\bigcap_{\substack{t>d\\t\notin\Sigma}}\mathcal O_t(X),\qquad
 P_{<d}=\bigcup_{\substack{0<t<d\\t\notin\Sigma}}\mathcal O_t(X),\qquad
 A_d^\infty=P_d/P_{<d},
\]
with $P_{<0}=0$. By \eqref{eq:dimatinf} and nesting, $\mathcal O_t(X)$
is constant on each gap of the spectrum. In particular $P_0$ consists
of the constants and $\dim A_d^\infty=\dim R_d(C)$ for every $C$.
The growth inequalities give $P_dP_e\subset P_{d+e}$ and
$P_{<d}P_e\subset P_{<d+e}$ by taking the excess in the exponent
of the second factor sufficiently small. Thus multiplication on the
graded pieces is fixed independently of the radius.

For the inner product defining $N_R$, take orthonormal frames
$F_{d,R}^a$ of $P_d\ominus P_{<d}$. Projection of fixed representatives
of a basis of the quotient, followed by the inverse square root of
the Gram matrix, makes these frames continuous in $R$. Along a
blow-down to $C$, the frames through degree $d$ converge after
extraction to an orthonormal basis of $\bigoplus_{e\le d}R_e(C)$.
Indeed this is the upper bound argument in Theorem~\ref{global}
with $t$ in the gap immediately above $d$. Applying it also to the
preceding gap shows by orthogonality that the degree $d$ frame
limits to a basis of $R_d(C)$.

For $d,e>0$ and $d+e\le L$, the structure constants of multiplication
in these quotient bases, with the inner product linear in the
first entry, are exactly
\[
   \big\langle F_{d,R}^a F_{e,R}^b,F_{d+e,R}^j\big\rangle_R .
\]
They converge to the cone structure constants by locally uniform
convergence and volume convergence. As in Section~\ref{ss:mult},
these tensors belong to one orbit under the product of the general
linear groups of the graded pieces. Their cluster set at infinity
is compact and connected, being the intersection of the closures of
the continuous images of $[R_0,\infty)$ as $R_0$ increases. Every
cone occurs in this set.

The rank bound of Section~\ref{ss:rank} applies with $R\to\infty$.
Indeed \eqref{eq:uppergrowth} bounds the frames on rescaled balls
of radius two, and smooth convergence on the regular locus and
the gradient bound give convergence of the same integrals $E_L(R)$.
If no uniform degree sufficed, we could take $L_j\to\infty$ and
$R_j>j$ with $E_{L_j}(R_j)<1/j$. The limiting cone would have
deficient rank in every degree. The cone properties verified in
Section~\ref{ss:canonical} apply since every blow-down is itself
a noncollapsed limit of Ricci-flat K\"ahler manifolds. We can now
choose a cone of least graded automorphism group dimension and a
cutoff containing its generators and relations, as in
Section~\ref{ss:trunc}. The stabilizer and transverse slice argument
of Sections~\ref{ss:trunc}--\ref{ss:slice} puts the entire cluster
set in one unitary orbit and gives the asserted isometry.
\end{proof}

\subsection{An alternative proof of quasiprojectivity}
We start with the local lifts used in Theorem~\ref{global}.
For properness and the identification of the coordinate ring we
follow \cite[Theorem~2.9, p.~11]{SZ} and \cite[\S~3]{LiuComp}. The lifts
of one cone embedding also give a direct proof that the map has
generic degree one. Neither uniqueness of the asymptotic cone
nor the weighted estimate for general forms in
\cite[Theorem~2.4, p.~8]{SZ} is needed here.

\begin{theorem}[Sun and Zhang {\cite[Theorem~1.1, p.~2]{SZ}}]\label{inf:qp}
A complete noncompact K\"ahler manifold with $\Ric=0$ and
Euclidean volume growth is biholomorphic to a quasiprojective variety.
\end{theorem}

\begin{proof}
There are $D,c>0$ such that for every $y$ with $s=d_g(p,y)$ sufficiently
large we can find a function $u\in\mathcal O_D(X)$ satisfying
\begin{equation}\label{inf:sep}
 u(p)=0,\qquad \sup_{B_{2s}}|u|\le1,\qquad |u(y)|\ge c .
\end{equation}
Otherwise choose counterexamples with $D=j$, $c=1/j$ and $s_j\ge j$.
Blow down by $s_j$ and pass to a limit of the marked points on the
unit sphere. A positive-degree homogeneous embedding coordinate is
nonzero at the limit point. Use Theorem~\ref{global} with a fixed
exponent above its degree, subtract the value at $p$, and divide by
a fixed constant bounding the lifts on the rescaled ball of radius
two. This contradicts the choice of the sequence.

Fix one blow-down $R_i\to\infty$ and a homogeneous embedding of its
cone. Enlarge $D$ off the spectrum so that all coordinates of this
embedding admit lifts in $\mathcal O_D(X)$. Let $F$ be a basis,
viewed as a map to $\C^N$, of the subspace of $\mathcal O_D(X)$
vanishing at $p$. It is finite dimensional by \eqref{eq:dimatinf}.
For $u$ in \eqref{inf:sep} the gradient bound gives
$|u(z)|\le C d_g(p,z)/s$ on $B_s$. The supremum norm on $B_1$ controls
the coefficient norm in the basis $F$, so $|F(y)|\ge c' s$.
Thus $F$ is proper.

Take a regular cone point $q$ of radius less than one and points
$q_i$ converging to $q$ at scale $R_i$. Every sequence with
$F(y_i)=F(q_i)$ has $s_i=d_g(p,y_i)=O(R_i)$. Indeed if $s_i>2R_i$,
apply \eqref{inf:sep} at $y_i$ and use
$c\le |u(q_i)|\le CR_i/s_i$. Each lifted embedding coordinate,
after subtraction of its value at $p$, is a linear combination of
the entries of $F$. Consequently every rescaled limit of the $y_i$
equals $q$. In smoothly converging charts near $q$, a projection
to $n$ of the coordinates has invertible limiting differential.
By $C^1$ convergence this projection of the lifted tuple is
injective and of full rank on a fixed smaller chart. Hence for all
large $i$ the fiber at $F(q_i)$ consists of $q_i$ alone and the
rank there is $n$. Properness now gives a single sheet over a
neighborhood of this image point. By the proper mapping theorem
$F$ is bimeromorphic onto an irreducible closed analytic image of
dimension $n$.

This image is algebraic. On the fixed cone the homogeneous generators
have a positive minimum weight. Functions of weight at most $t$
are therefore represented by polynomials of ordinary degree at most
$C t$ in these generators. The Hilbert polynomial of the projective
closure of the cone embedding and \eqref{eq:dimatinf}, applied at a
point off the spectrum in $(t,t+1)$, give
$\dim\mathcal O_t(X)\le C'(1+t)^n$. Thus no $n+1$ polynomial growth
functions are algebraically independent, by counting their monomials.
The Zariski closure of $F(X)$ thus has dimension at most $n$,
and the rank bound gives equality. Since this closure is
irreducible, the closed analytic image of the same dimension
is the whole closure. Lifting to its normalization
gives a proper bimeromorphic map $f:X\to Y$ onto a normal affine
variety.

In fact the polynomial growth ring is $\C[Y]$. Regular functions
on $Y$ pull back to polynomial growth functions by their monic
equations over $\C[F]$. Conversely a polynomial growth function
descends holomorphically by $f_*\OO_X=\OO_Y$. Its graph in
$Y\times\C$ is algebraic by the same dimension argument applied
to the augmented tuple in affine coordinates on $Y$. The projection
of this graph to $Y$ is bijective, hence birational in characteristic
zero, and is an isomorphism by Zariski's main theorem and normality.

Finally, nonnegative Ricci curvature and Euclidean volume growth
give finite fundamental group. Indeed any finite number of translates
of a Dirichlet domain, truncated at radius $R$ about their respective
centers, fit in a ball of radius $R+O(1)$ on the universal cover.
Volume comparison bounds their number by the reciprocal asymptotic
volume ratio. A positive tensor power of the flat canonical bundle
is therefore trivial. The K\"ahler class is positive on every
compact irreducible curve, so \cite[Theorem~2.13, p.~13]{SZ} makes $X$
projective over $Y$. This proves quasiprojectivity.
\end{proof}

\section{Varying the K\"ahler class on a compact Calabi--Yau manifold}\label{sec:cy}

Fix a compact K\"ahler manifold $X$ with $c_1(X)=0$ in real
cohomology. For a K\"ahler class $a$ write $\omega_a$ for its Ricci-flat
representative, and $d_a$ for the associated distance. Use any fixed
norm on $H^{1,1}(X,\R)$. We distinguish uniqueness of the global limit,
uniqueness of its local tangent cones, and a quantitative comparison
between two classes.

\begin{corollary}\label{cy}
Let $a_i$ be arbitrary K\"ahler classes tending to a nef and big class
$a$. The completion $Z_a$ of
$(X\setminus\operatorname{Null}(a),\omega_a)$ has a normal analytic
structure compatible with the smooth convergence on that open set.
Its analytic and metric singular sets agree and have real Hausdorff
codimension at least four. At every point of $Z_a$ the metric tangent
cone is unique.
\end{corollary}
\begin{proof}
Here $\omega_a$ denotes the limiting Ricci-flat metric off the null locus.
For $a$ in the K\"ahler cone, smooth convergence follows from the
implicit function theorem for the normalized complex Monge--Amp\`ere
equation. For $a$ on the boundary, global GH convergence to this
completion and smooth convergence on compact subsets of the indicated
open set follow from
\cite[Theorem~1.6, pp.~4--5]{CT}, including the observation there
about sequences. For crepant resolutions in the projective case see
\cite[Theorem~1.2, pp.~4--5]{RZ}. The diameters are uniformly bounded
\cite[Theorem~4.1, p.~19]{T2}. Since $\int_X a_i^n\to\int_X a^n>0$,
Bishop--Gromov volume comparison gives uniform noncollapse at every center.

To fix the identification, take a GH limit $Z'$ and extract a
subsequence along which the labels in a countable dense subset of
$X\setminus\operatorname{Null}(a)$ converge. Smooth convergence
along compact paths gives a $1$-Lipschitz map $Z_a\to Z'$ by
completion. It is onto. Indeed, compact subsets of the smooth open
set exhaust the limiting volume since the normalized Ricci-flat
volume forms on $X$ are independent of the class and the null
locus has measure zero. On each such compact set the labels converge
uniformly to the map by local smooth convergence. If a point of $Z'$ were outside the compact image of
$Z_a$, a ball of fixed radius around it would miss the images of
all these compact sets, contradicting uniform noncollapse. As $Z'$ is abstractly isometric to $Z_a$, this map is
an isometry. To see this, identify the two spaces and write $F$ for
the resulting surjection. By Arzel\`a--Ascoli, for each $\epsilon>0$
there are $j>k$ such that $F^j$ and $F^k$ differ uniformly by less
than $\epsilon$. Surjectivity makes $F^{j-k}$ uniformly
$\epsilon$-close to the identity, so $F$ preserves distances.
Apply Theorem~\ref{thm:main}, Corollary~\ref{smooth},
\cite[Theorem~1.16, p.~415]{CJN} and Theorem~\ref{uniq}. On the smoothly
converging region the original holomorphic atlas is compatible
with the limiting charts.
\end{proof}

The last assertion answers the question following
\cite[Conjecture~3.8, p.~10]{T1}. For a polarized Calabi--Yau variety with
crepant singularities see \cite[Theorem~1.1, p.~2]{Fu}. To obtain the
identification in Theorem~\ref{intro:cy}, we will use the contraction
of $a$ in Proposition~\ref{marked}. The following distance estimate
uses neither a contraction nor the complex structure theorem on
the limit.

\Needspace{6\baselineskip}
\subsection{A quantitative distance estimate}

\begin{theorem}\label{rate}
Let $B\subset H^{1,1}(X,\R)$ be compact and $v>0$. For any two nef and
big classes $a,b\in B$ with $\int_X a^n,\int_X b^n\geq v$ one has
\begin{equation}\label{eq:cyrate}
d_{\rm GH}(Z_a,Z_b)
                 \leq C(X,B,v)\,\|a-b\|^{2/(2n+1)}.
\end{equation}
For an interior class use the original smooth metric space.
\end{theorem}

\begin{proof}
It suffices to prove the estimate for interior classes in a slightly
larger compact set, with the volume bound halved, and use \cite[Theorem~1.6, pp.~4--5]{CT}.
Normalize $\int_X a^n=\int_X b^n=1$ by rescaling each class. This
changes the classes by a Lipschitz normalization on the given range.
The length scaling factors are uniformly bounded and Lipschitz there,
and the diameters are bounded, so undoing this costs at most an additional
$C\|a-b\|$ for nearby classes. Write $g,h$ for the normalized metrics and
$\delta=\|a-b\|$ in this normalization. The common probability measure
$\mu=\omega_a^n=\omega_b^n$ follows from Ricci flatness since the log of
the density ratio is pluriharmonic. For $0<r\leq1$ both sets of $r$-balls
have mass at least $c r^m$ by comparison and the diameter bound.

Let $\lambda_j$ denote the complex eigenvalues of $h$ relative to $g$.
The largest absolute length error on $g$-unit vectors is
$e_{gh}=\max_j|\sqrt{\lambda_j}-1|$. The product of the eigenvalues is one.
Hence
\begin{equation}\label{eq:normlength}
\int_X e_{gh}^2\,d\mu
 \leq\int_X\sum_j(\sqrt{\lambda_j}-1)^2\,d\mu
 \leq n\int_X a^{n-1}(b-a)\leq C\delta^2.
\end{equation}
The middle step uses $\sum\sqrt{\lambda_j}\geq n$. The last step follows
by expanding $\int_X(b^n-a^n)=0$. The same bound holds with $g,h$
interchanged.

We record the precise segment estimate. Suppose $U,V$ have $g$-diameter
at most $Ar$ and masses at least $\kappa r^m$. Set
$L=\sup_{U\times V}d_g$. For almost every pair take its unit-speed
minimizer $\gamma_{xy}$ of length $\ell$. Then
\begin{equation}\label{eq:avseg}
\frac{1}{\mu(U)\mu(V)}\int_{U\times V}\int_0^\ell
 e_{gh}(\gamma_{xy}(s))\,ds\,d\mu(x)d\mu(y)
 \leq C(A,\kappa,m)\sqrt{L}\,r^{(1-m)/2}\|e_{gh}\|_{L^2(\mu)}.
\end{equation}
Apply Cauchy--Schwarz to the average, gaining $\sqrt L$. For $e_{gh}^2$
on the second half, use $g$-polar coordinates $y=(t,\theta)$ at $x$ up
to the cut time. For $t/2\leq s\leq t$, Bishop's comparison gives
$J_x(t,\theta)\leq 2^{m-1}J_x(s,\theta)$. Since $t=d_g(x,y)$ ranges over
an interval of length at most $Ar$ for $y\in V$, Fubini's theorem bounds
this half of the average by $2^{m-1}Ar\,\|e_{gh}\|_{L^2(\mu)}^2/\mu(V)$.
Reversing the endpoints on the first half gives \eqref{eq:avseg}.
The left-hand side dominates the average of $(d_h-d_g)_+$.
By \eqref{eq:normlength}, $\|e_{gh}\|_{L^2(\mu)}\leq C(X,B,v)\delta$
for the fixed cohomology norm, and likewise for $e_{hg}$.

Take $r=\delta^{2/(m+1)}$ for $0<\delta\leq1$. For $U=V=B^g_r(x)$,
\eqref{eq:avseg} gives an average $h$-distance at most $2r+C\delta r^{1-m/2}\leq C'r$.
Consequently for each $x$ there is $y$ such that
$\mu(B^g_r(x)\cap B^h_{Ar}(y))\geq c r^m/2$ with a fixed $A\geq1$,
by averaging and Markov's inequality. The reverse holds starting with
any $h$-ball. Thus
\[
 \mathcal P=\{(x,y):\mu(B^g_{Ar}(x)\cap B^h_{Ar}(y))\geq c r^m/2\}
\]
projects onto both copies of $X$. For two pairs of $\mathcal P$ use
their intersections as $U,V$ in \eqref{eq:avseg} in both directions. Their diameters
in both metrics are at most $2Ar$. The mean of $|d_g-d_h|$ on
$U\times V$ is bounded by $C\delta r^{(1-m)/2}=Cr$.
The triangle inequality therefore bounds the distortion of $\mathcal P$
by $(4A+C)r$. The correspondence characterization gives \eqref{eq:cyrate}.
Larger separations are covered by the diameter bound.
\end{proof}

The estimate controls GH distance. The correspondence used
in the proof need not be the graph of the identity on $X$. For $n=3$ the exponent is $2/7$.
No optimality is claimed.

\subsection{The contraction and uniform convergence of distances}

Here we explicitly invoke the cone and transcendental base-point-free
theorems in \cite[Theorems~1.3 and~1.4]{HX}. This additional input is
unnecessary for Theorem~\ref{rate}. Compare \cite[Corollary~1.2, p.~5]{GSS}
for the completion of an already given K\"ahler--Einstein current.

\begin{proposition}\label{marked}
Let $\pi:X\to Y$ be the contraction of $a$ from \cite[Theorem~1.4]{HX}, so that
$a=\pi^*[\eta]$ for a K\"ahler form on a normal compact K\"ahler space.
Then the identification of the regular open set induces a biholomorphism
$Z_a\simeq Y$. Write $d_Y$ for the completion distance under this
identification. For every sequence as in Corollary~\ref{cy},
\[
 \sup_{p,q\in X}|d_{a_i}(p,q)-d_Y(\pi p,\pi q)|\longrightarrow0,
 \qquad
 \pi^{-1}(Y_{\sing})=\operatorname{Null}(a).
\]
\end{proposition}

\begin{proof}
We give the details of the uniform choice of forms, since an arbitrary
approach to the boundary need not be a ray. Let $\chi$ be a fixed K\"ahler
form on $X$. For small $\epsilon>0$, $a-\epsilon[\chi]$ is big. Resolve
an analytic-singularity K\"ahler current in this class to write it as
$[D]+\beta_X$, where $D$ is effective and $\beta$ descends on a modification
as a smooth semipositive class. Indeed on the modification the pullback
splits into its divisorial part and a smooth form bounded below by a
positive multiple of the pullback of $\chi$. Push forward and use this
modification as the nef data. For small $s>0$ the generalized pair
$(X,sD+s\beta)$ is gklt. On a fixed log resolution at $s=0$ the discrepancies
are those of the smooth $X$ and the finitely many boundary coefficients
vary linearly. Here $K_X$ is zero in real Bott--Chern cohomology.

By \cite[Theorem~1.3]{HX}, the cone of positive curve currents
$\overline{\mathrm{NA}}(X)$ is the sum of the part nonnegative on
$a-\epsilon[\chi]$ and finitely many curve rays. Every class close to $a$
is positive on the nonzero elements of the former part, since the
$[\chi]$-unit slice is compact. The duality discussed after
\cite[Definition~2.12]{HX} shows that nefness near $a$ is cut out by finitely
many linear inequalities. Intersect a sufficiently small closed polytope
about $a$ with those half-spaces. Its vertices $b_j$ are big and nef.
Each such class, including $a$ itself, has a smooth semipositive representative
by \cite[Theorem~1.4]{HX} applied with zero boundary and the nef data
on $X$ equal to that class. Their class identity is in Bott--Chern
cohomology \cite[\S~2]{HX}.

Since $2a_i-a\to a$ and the finitely many inequalities active at $a$
are positive on $2a_i-a$, this class lies in the polytope for large $i$.
Use convex combinations of fixed representatives of $b_j$ to obtain
uniformly smoothly bounded representatives $\theta_i$ of $a_i$ satisfying
$\theta_i\geq\pi^*\eta/2$. The map $\pi$ is bimeromorphic by bigness
and connected fibers. Its exceptional set is $\operatorname{Null}(a)$
by the projection formula applied to subvarieties, since every contracted
positive-dimensional fiber is covered by its positive-dimensional
components. A nowhere vanishing pluricanonical form on $X$ exists by the
torsion of $K_X$ (Beauville--Bogomolov decomposition). The exceptional
image has codimension at least two since the target is normal. The form
descends on its complement and trivializes the corresponding reflexive
power on $Y$ by normality. Thus $\pi$ is crepant. Over a
smooth target chart its Jacobian has no zeros by this identity, so the
exceptional image is exactly $Y_{\sing}$.

Write $\omega_i=\theta_i+\ddc\varphi_i$ with $\sup_X\varphi_i=0$.
The potentials have uniform oscillation. Indeed $\ddc\varphi_i\geq-C\chi$
gives a uniform $L^1$ bound relative to a fixed smooth volume form.
The normalized Ricci-flat volumes coincide. Now
$\Delta_{\omega_i}(-\varphi_i)\geq-n$ in complex trace convention.
The mean value inequality on a fixed ball larger than the uniform diameter
gives the required supremum bound for $-\varphi_i$.
For $u_i=\operatorname{tr}_{\omega_i}\pi^*\eta$, Chern--Lu gives
$\Delta_{\omega_i}\log u_i\geq-Cu_i$ where $u_i>0$. Use finitely many
ambient smooth K\"ahler extensions of $\eta$ in local embeddings.
At the maximum of $\log u_i-A\varphi_i$ we get
\[
            0\geq (A/2-C)u_i-An .
\]
Choosing $A>2C$ and using the oscillation bound makes $\pi$ uniformly
Lipschitz into the background distance of $\eta$.

Let $Z'$ denote an arbitrary subsequential GH limit, with no
identification of points with those of $Z_a$ fixed in advance.
After further extraction the maps $\pi$ converge to a surjection
$P:Z'\to Y$. It is holomorphic by convergence in regular charts,
the local embeddings of $Y$ and \eqref{eq:sheaf}. Over $Y_{\sm}$ it
is a biholomorphism. Indeed, any labels whose images approach a
smooth point converge in $X$ to its unique inverse image. On
nested coordinate balls there, smooth convergence gives uniform
metric bounds on the larger ball. Paths from the smaller ball to
the boundary of the larger one have length bounded away from zero.
Thus on a sufficiently small ball the limiting distances are those
of the smooth limit metric. The labels give a local isometry
preserving the limiting complex structure, and the preceding
uniqueness excludes any further points of the fiber.

We check injectivity on the remaining fibers. A subsequential weak limit
of $\omega_i$ on $X$ has bounded local potentials, by the bounds on
$\varphi_i$ and smooth precompactness of $\theta_i$. Its class is $a$.
By the $\partial\bar\partial$-lemma it is $\pi^*\eta+\ddc v$ with $v$
bounded, since the smooth limiting reference form differs from $\pi^*\eta$
by a smooth $\ddc$ term. Choose a local potential $\psi$ for $\eta$.
The bounded plurisubharmonic function
$w=(\psi\circ\pi+v)\circ\pi^{-1}$ on the smooth part of this
neighborhood extends across $Y_{\sing}$ by normality. Locally on
$(Z')_{\sm}$ we have
\[
                        \ddc(w\circ P)=\omega_{Z'} .
\]
Indeed equality holds over $Y_{\sm}$. On a smooth coordinate ball
the trace of the left side against a smooth K\"ahler form to the
power $n-1$ gives no mass to the analytic complement, by the
Bedford--Taylor theorem for locally bounded potentials. Positivity
gives the same conclusion for all its coefficients. The right side
is smooth since the limit is Ricci flat on its regular locus.

In a small local embedding $z$ of $Z'$ we have
$\ddc|z|^2\leq C\omega_{Z'}$ on the smooth part by the harmonic gradient
estimate. Thus $w\circ P-c|z|^2$ is plurisubharmonic there for small $c>0$,
and across the singular set by normality. The extension takes the indicated
values, since the bounded plurisubharmonic function $w\circ P$ is determined
by its restriction off a proper analytic subset. A nonconstant holomorphic
disc in a fiber would make this restriction a constant minus $c|z|^2$,
which is impossible. The proper bimeromorphic map $P$ is finite, hence an
isomorphism by normality.

Since $P$ is an isomorphism, $P^{-1}(Y_{\sm})$ is the smooth
locus of $Z'$. Removing the singular set leaves intrinsic distances
unchanged by the segment argument in Section~\ref{sec:unique}.
Completing the local isometry on the smooth part, with the intrinsic
length metrics on both sides, now identifies $Z'$ with $Z_a$ by an
isometry fixed on the labeled dense open set.
If marked uniform convergence failed, take pairs $p_i,q_i$ with
a fixed positive distance error and, by compactness in the original
topology, suppose $p_i\to p$ and $q_i\to q$. On a further GH subsequence
the maps converge to $P$ and the two labels converge in the realization
to $z,w$. Continuity of $\pi$ gives $P(z)=\pi p$ and $P(w)=\pi q$.
The isometry with the completion, fixed on the dense smooth part,
therefore gives
$d_{a_i}(p_i,q_i)\to d_Y(\pi p,\pi q)$.
Continuity of the completion distance in the topology of $Y$
gives the same limit for $d_Y(\pi p_i,\pi q_i)$, a contradiction.
\end{proof}

\subsection{Vanishing periods and a one-sided scale estimate}
For a smooth Ricci-flat metric $g$ let $\rho_g(p)$ be the supremum of
$r\in(0,1]$ such that $B_r(p)$ has volume ratio greater than
$1-\epsilon_m$, with a fixed sufficiently small dimensional threshold.
\begin{proposition}\label{period}
For a compact irreducible analytic subvariety $V$ of dimension $k>0$
through $p$,
\[
 \rho_g(p)\leq C_n\left(\int_V[\omega_g]^k\right)^{1/(2k)}.
\]
In particular $\rho_{\omega_{a_i}}\to0$ uniformly on $\operatorname{Null}(a)$,
and is bounded below on compact subsets of its complement.
\end{proposition}
\begin{proof}
At any admissible radius the almost Euclidean holomorphic chart theorem
\cite[Theorem~1.4]{LS1} on a fixed smaller ball gives centered coordinates
in units of $r$ whose image contains a fixed Euclidean ball, with
$|dz|_g\leq C/r$ over that ball by the harmonic gradient estimate.
First fix the chart theorem's required accuracy. Then choose
$\epsilon_m$ by volume almost rigidity at a smaller fixed scale.
The analytic image of $V$ in
that ball has Euclidean $2k$-volume bounded below by the multiplicity
estimate at the origin. Pulling back gives the bound. The null locus is
the union of finitely many irreducible components with zero top
intersection by \cite[Theorem~1.1, p.~2]{CT}, or by the contraction and projection formula
above. On the complement use smooth convergence.
\end{proof}

A lower bound of the same order using just one chosen curve fails even for
a fixed K\"ahler manifold of complex dimension three. Take the minimal resolution $S$ of
$(E\times E)/\langle(\zeta,\zeta^{-1})\rangle$, where $E$ is an elliptic
curve with an order-three multiplication $\zeta$. The nine fixed points
give $A_2$ singularities and the invariant volume form extends without
zeros. Fix two intersecting exceptional curves $C_1,C_2$ over one point,
with $C_j^2=-2$ and $C_1 C_2=1$. Write $a_0$ for the pullback of an ample
class and $H$ for an ample class on $S$. Then
\[
 B=H+\tfrac12(H C_2)[C_2],\qquad a_t=a_0+tB+t^2H .
\]
The class $B$ is nef, since it pairs to zero with $C_2$ and positively
with all other curves. Hence $a_t$ is K\"ahler. The two areas have orders
$t$ and $t^2$. At the intersection Proposition~\ref{period} gives
$\rho=O(t)$, whereas $\sqrt{a_t C_1}$ has order $\sqrt t$.
Take the product with a fixed flat elliptic curve and the sum of the
classes to obtain the stated noncollapsed example. Here
Calabi--Yau means $c_1=0$ in real cohomology.

\section{The canonical class and klt singularities}\label{sec:klt}
Here klt means that the pair $(Z,0)$ is Kawamata log terminal, so it
includes the local $\mathbb Q$-Cartier condition on $K_Z$. Allowing an
extra effective boundary gives a different question.

\begin{theorem}\label{thm:klt}
Under \eqref{eq:hyp} the germ at $x$ for any fixed limit atlas is
klt if $K_Z$ is $\mathbb Q$-Cartier near $x$. This additional hypothesis
can fail even for limits of compact K\"ahler manifolds of complex
dimension three with $\Ric\ge0$.
\end{theorem}
\begin{proof}[Proof of the first assertion of Theorem~\ref{thm:klt}]
By normality the curve case is immediate. Use the local model
$Y$ of Theorem~\ref{thm:main} and $l:Y\to D\subset\C^n$ as in
Section~\ref{sec:distance}, with $l^{-1}(0)=\{x\}$.
For $T_Y$ of \eqref{eq:TY}, write $l_*T_Y=\ddc w$ on a smaller ball
with $w$ psh. We claim $w(0)>-\infty$. The full inverse image of a
small ball centered at zero is connected: every component maps onto
the ball by properness and finiteness in pure dimension $n$, and must
meet the singleton fiber. Hence \eqref{eq:holder} puts
$\{|l|<s\}$ inside $B_{Cs^\alpha}(x)$. Use
$v_s=\log(1+|l|^2/s^2)$ on twice this last ball. It is bounded by
$C(1+|\log s|)$, and its Levi form dominates $c s^{-2}l^*\beta$
on $\{|l|<s\}$, where $\beta=\ddc|z|^2$. Lemma~\ref{lem:cln} gives
\begin{equation}\label{eq:trace-decay}
 s^{2-2n}\int_{|z|<s}\ddc w\wedge\beta^{n-1}
       \le C s^{2\alpha}(1+|\log s|)^{n-1}.
\end{equation}
Jensen's formula proves the claim. Neither \eqref{eq:trace-decay} nor
the finiteness of $w(0)$ uses a Cartier assumption. On $Y_{\sm}$ one has
$\ddc(w\circ l)\ge T_Y$. This holds on unramified sheets by the
trace definition and then everywhere because $T_Y$ has absolutely
continuous coefficients and the left hand side is positive.

Let $\sigma$ generate $\OO_Y(\ell K_Y)$ locally and denote its
adapted measure by $dV_\sigma$, given by $|h|^{2/\ell}d\lambda$
where $\sigma=h(dz_1\wedge\cdots\wedge dz_n)^\ell$.
Section~\ref{sec:singular} and the preceding domination show that
\[
       \Phi=\log(dV_\sigma/d\mu)+\Lambda w\circ l
\]
has a psh representative on $Y_{\sm}$. Indeed the coordinate term
$\log|h|^{2/\ell}$ is pluriharmonic there. It is important to
bound $\Phi$ above near the singular locus. Off the discriminant
take the maximum over the finitely many sheets. This psh function
extends over the branch locus outside $l(Y_{\sing})$ by local upper
bounds and properness. The remaining analytic set has complex
codimension at least two by finiteness. For the needed upper bound
one can take a small polydisc centered at zero with a vertical disc
whose boundary misses this analytic set. A small family of parallel
boundary circles still misses it. Almost every such parallel disc
misses the set entirely by the dimension bound. The maximum principle
bounds the function on these discs, hence almost everywhere on the
polydisc. This suffices on the smooth sheets.

On the resolution $\pi:X\to Y$ used in Proposition~\ref{prop:volume},
the resulting inequality of densities off the exceptional set is
\[
             |\pi^*\sigma|^{2/\ell}\le C W e^{-\Lambda w\circ l\circ\pi}.
\]
The right side is locally integrable near the whole fiber: use
$W\in L^{1+\delta}$ and Skoda's integrability theorem for the pulled-back psh
potential, finite at every point over $x$. In local normal crossings
coordinates the left density has powers $|t_j|^{2a_j}$ for the
discrepancies $a_j$ of $K_X-\pi^*K_Y$. Integrability forces
$a_j>-1$ for every divisor, proving the assertion.
\end{proof}

\subsection{A compact example with no rational Cartier index}
Let $B=\PP^1\times\PP^1$, $L=\OO(1,2)$ and
$\omega_B=\omega_1+2\omega_2$, with $\Ric(\omega_i)=2\omega_i$.
On the bundle of lines $X=\PP_B(\OO\oplus L^{-1})$, write
$\rho=\log|\xi|^2_{L^{-1}}$ off the two sections, using a metric
with $\ddc\rho=\omega_B$. Set
\[
 p=\frac{e^\rho}{1+e^\rho},\quad
 a_t=(t^3+(1-t^3)p)^{1/3},\qquad
 \omega_t=a_t\omega_B+a_t'\mathrm i\partial\rho\wedge\bar\partial\rho ,
                  \qquad 0<t\le1/2 .
\]
This is locally $\ddc$ of a primitive of $a_t$ in $\rho$. At the
zero section $E$, $a_t=t+c_t e^\rho+O_t(e^{2\rho})$, $c_t>0$,
and at infinity $a_t=1-c_t'e^{-\rho}+O(e^{-2\rho})$, $c_t'>0$.
These expansions in smooth fiber norms give smooth positive metrics.
In a local fiber coordinate $\xi$ the determinant is proportional to
$a_t^2 a_t'\det g_B/|\xi|^2$. Since
$a_t^2a_t'=(1-t^3)p'/3$, we have everywhere by smooth extension
\[
       \Ric(\omega_t)=2\omega_1+2\omega_2-\omega_B+
                2\ddc\log(1+e^\rho)\ge0 .
\]
The last form is semipositive off the sections and extends smoothly.

Fiber integration gives volume a fixed positive multiple of $1-t^3$.
Since $a_t'\le C p^{1/3}$ near zero, the radial distance down to $E$
from $\rho\le -A$ is $O(e^{-A/6})$. The diameter of $E$ is
$O(\sqrt t)$. Away from the tube there is smooth convergence to
$\omega_0$, including at infinity. At $t=0$ the level sets near
the removed section have diameter $O(e^{-A/6})$ by the horizontal
and circle coefficients on a fixed compact circle bundle. Consequently
the diameters are uniformly bounded and the GH limit is the completion
of $(X\setminus E,\omega_0)$ adding one point. Indeed replace the
part of any path between its first entrance and last exit from the
tube at a cost bounded by the tube diameter, compare outside it at
fixed $A$, then let $A$ increase. Bishop--Gromov volume comparison gives unit noncollapse.

The sections of $\OO_X(1)$, from $1$ and $H^0(B,L)$, contract $E$
to the vertex of the projective cone $Y$ and give an isomorphism
elsewhere. The cone is normal: its affine vertex ring is generated
by all bidegree $(1,2)$ monomials since every bidegree $(k,2k)$
monomial factors into $k$ of them. The semigroup consists of all
nonnegative integral exponent vectors whose second pair sums to
twice the sum of the first pair, hence is saturated.
The diameter estimate identifies the completion with $Y$ topologically.
Its sheaf is the indicated analytic sheaf, since the structures agree
by smooth convergence off the vertex and holomorphic functions extend
over the isolated point by normality on both spaces.

If $K_Y$ were $\mathbb Q$-Cartier at the vertex, then
$K_X=\pi^*K_Y+aE$ there for a rational $a$. On $E$ the pullback
restricts rationally trivially, but adjunction gives
\[
        K_X|_E=K_B\otimes L=\OO(-1,0),\qquad
        \OO_E(E)=\OO(-1,-2).
\]
These are not rationally proportional. This proves the second assertion
of Theorem~\ref{thm:klt}. The example uses varying classes and does
not address a fixed polarization.

\subsection{A local boundary on the limit}\label{ss:localboundary}
The example above shows why it is necessary to allow a boundary.
A normal complex space is \emph{of klt type} if near each point it admits an
effective $\Q$-divisor $\Delta$ such that $K+\Delta$ is $\Q$-Cartier and the
pair is Kawamata log terminal.

\begin{proposition}\label{fin:prop:klt}
Under \eqref{eq:hyp}, the limit $Z$ with any fixed limit atlas is of klt type.
In particular, it has rational singularities, and the direct image of its
structure sheaf under a local finite projection to a smooth $n$-fold is locally free.
\end{proposition}

\begin{proof}
For $n=1$ the normal curve is smooth and we can take $\Delta=0$.
Suppose $n\ge2$. Fix $x\in Z$ and write $p:U\to B\subset\C^n$ for the
finite projection denoted by $l$ in the proof of Theorem~\ref{thm:klt},
with $p^{-1}(0)=\{x\}$. We shrink the ball and its full inverse image
as necessary. Let $T$ be the current on $U_{\sm}$ of
Section~\ref{ss:smoothcurrent}. In smooth coordinates $\zeta$ write
$d\mu=W\,d\lambda_\zeta$ and $\ddc u=T$ locally. Then
$-\log W+\Lambda u$ has a plurisubharmonic representative.
For a holomorphic top form we normalize its squared density to be
Lebesgue measure for the standard coordinate form.

 Let $A$ be a hypersurface containing the branch values and the image of the singular locus. On $U^\circ=p^{-1}(B\setminus A)$ set
\[
 \eta=p^*(dz_1\wedge\cdots\wedge dz_n),\qquad
               |\eta|^2=J\,d\mu,\qquad J=J_p .
\]
The density $J$ is locally bounded above, uniformly also near the omitted set
on smaller inverse images. This follows from Lemma~\ref{lem:thin} and
Proposition~\ref{prop:metric}.
By Lemma~\ref{lem:intrinsic} and the conclusion $\mathcal B=\varnothing$
in the proof of Proposition~\ref{prop:volume}, \eqref{eq:good} gives,
after shrinking,
\begin{equation}\label{fin:eq:negative}
                         \int_U J^{-\delta}\,d\mu<\infty
                   \qquad\text{for some }\delta>0 .
\end{equation}
 The part of $Z_{\sm}$ outside $R$ has Lebesgue measure zero in every smooth chart. Indeed, the chart map is locally Lipschitz and $\mu$ is the normalized Hausdorff measure. On $R$ we use the change of variables formula for the measurable Hermitian metric. In particular $W\ge c>0$ almost everywhere on relatively compact smooth charts, by applying the differential estimate to the coordinates.

As in the proof of Theorem~\ref{thm:klt}, write $\ddc w=p_*T_Y$
on a smaller ball, computing the trace on $U\cap R$, where $T_Y$ agrees
with $T$. We denote this trace by $p_*T$. By \eqref{eq:trace-decay} and
Jensen's formula, $w(0)>-\infty$. On each unramified sheet $dd^c(w\circ p)\ge
T$, since the trace is the sum from all sheets. It follows that
\begin{equation}\label{fin:eq:psi}
                        \psi=\log J+\Lambda w\circ p
\end{equation}
has a plurisubharmonic representative on $U^\circ$, bounded above over a
smaller ball. Indeed in smooth coordinates the extra term in $\log J$ besides
$-\log W$ is the logarithm of the squared modulus of a nonvanishing Jacobian.

Choose an integer $M$ so large that $L=M-1\ge2$ and $b=M/L<1+\delta$, with
$\delta$ from \eqref{fin:eq:negative}. We claim that
\begin{equation}\label{fin:eq:psi-integrable}
                     \int_{U^\circ} e^{-b\psi}|\eta|^2<\infty .
\end{equation}
If $p$ has degree $d$, the density of $p_*\mu$ is $P(z)=\sum_{p(y)=z}J(y)^{-1}$
almost everywhere. Thus $\int P^{1+\delta}d\lambda\le d^\delta\int
J^{-\delta}d\mu$. The integrand in \eqref{fin:eq:psi-integrable} is
$J^{1-b}e^{-b\Lambda w\circ p}d\mu$. Choose $r>1$ with $r(b-1)<\delta$. The
first factor belongs to $L^r(d\mu)$. For the second, push the integral with the
conjugate exponent to the base and apply H\"older's inequality with $P\in
L^{1+\delta}$. The remaining integral is finite after shrinking by Skoda's
integrability theorem \cite{Skoda}, since $w$ has zero Lelong number at the origin.

Consider the Hilbert space and its evaluation kernel
\[
 \HH=\left\{u\in\OO(U^\circ):
    \int_{U^\circ}|u|^2e^{-M\psi}|\eta|^2<\infty\right\},
 \qquad \cK(y)=\sup_{\|u\|_{\HH}\le1}|u(y)|^2 .
\]
For $\psi(y)>-\infty$ we have
\begin{equation}\label{fin:eq:otkernel}
                           \cK(y)\ge c_0 e^{M\psi(y)} .
\end{equation}
Indeed $U^\circ$ is Stein, being finite over $B\setminus A$. Apply the
Ohsawa--Takegoshi extension theorem in the form of \cite[Theorem~4.1]{OT}, with
the trivial rank $n$ bundle and $s=c(p-p(y))$, where $c>0$ is fixed so that
$|s|\le e^{-2}$. Prescribe $\eta(y)$ at $y$ and zero at all other points of the
fiber. The factor $\wedge^n ds=c^n\eta$ in the estimate cancels the norm of the
prescribed form. The denominator $|s|^{2n}(-\log|s|)^2$ is bounded above.
Writing the extension as $u\eta$ gives \eqref{fin:eq:otkernel}. For the
singular weight, exhaust the base complement by relatively compact Stein
domains containing $p(y)$ and take their full inverse images. The chosen bound
on $s$ and the extension constant are unchanged along the exhaustion. On each
such set regularize $\psi$ by radial averages in the coordinates $p$ with a
common sufficiently small radius. These regularizations agree on overlaps since
the coordinates are the same. One can add $\epsilon|p|^2$ and let $\epsilon$
and the radii tend to zero. Local normal convergence along a subsequence and
Fatou's lemma give the stated estimate.

In a smooth chart write $\eta=q\,d\zeta_1\wedge\cdots\wedge d\zeta_n$. Then
\begin{equation}\label{fin:eq:divisibility}
 |u|^2e^{-M\psi}|\eta|^2
       =|u/q^L|^2 W^M e^{-M\Lambda w\circ p}\,d\lambda_\zeta .
\end{equation}
Since $W$ is locally bounded below, $u/q^L$ extends holomorphically across the
deleted hypersurface in the smooth locus by $L^2$ removability. Normality
extends $u$ to $U$. On a smaller inverse image the unit ball of $\HH$ is
uniformly bounded. In fact the function $\sum_{p(y)=z}|u(y)|^2$ is \psh{} off
$A$, extends across $A$ by local boundedness for each $u$, and has integral
bounded by $e^{M\sup\psi}\|u\|_{\HH}^2$. Apply the mean value inequality on the base.

Let $(u_j)$ be an orthonormal basis of $\HH$ and let $(\xi_j)$ be independent
standard complex Gaussian variables. On a smaller inverse image the partial
sums of $G=\sum_j\xi_j u_j$ are Cauchy in the $L^2$ space of the product of
probability measure and $|\eta|^2$, since $\sum_j|u_j|^2=\cK$ is bounded there.
A subsequence converges in the spatial $L^2$ norm for almost every sample.
Applying the same sheetwise mean value estimate to differences gives locally
uniform convergence on a still smaller inverse image. The limit
is holomorphic on the smooth part and hence on the normal space.
At a general smooth point of each component of the divisor of $q$,
Cauchy's formula preserves the vanishing of the requisite normal
derivatives. Thus $q^L$ divides $G$ on each smooth chart.

For each fixed $y$ in the smaller domain in $U^\circ$, the full sequence of
partial sums at $y$ converges in probability by square summability
of the coefficients. Its limit is a centered complex Gaussian of
variance $\sum_j |u_j(y)|^2=\cK(y)$, and agrees almost surely with
$G(y)$ by the subsequence convergence. Consequently, almost everywhere,
\[
 \mathbb E|G|^{-2/L}
    =\Gamma(1-1/L)\cK^{-1/L}\le C e^{-b\psi}.
\]
By \eqref{fin:eq:psi-integrable} and Tonelli's theorem we can fix a sample
satisfying $\int |G|^{-2/L}|\eta|^2<\infty$. On this neighborhood take
$K_U=\Div\eta$ and set
\begin{equation}\label{fin:eq:Delta}
       \Delta=L^{-1}\Div G-K_U\ge0,\qquad
                    K_U+\Delta=L^{-1}\Div G .
\end{equation}
Effectivity follows from \eqref{fin:eq:divisibility}. On a log resolution, if
the orders of the pulled-back top form and function along a prime divisor are
$k$ and $m$, then the transverse density has exponent $2(k-m/L)$. Integrability
implies $k-m/L>-1$. These are exactly the discrepancy inequalities for
\eqref{fin:eq:Delta}.

The analytic rational singularities theorem \cite[Theorem~3.12, p.~31]{FujMMP}
applies to this pair. Thus $Z$ has rational singularities and is
Cohen--Macaulay. At a point of the base of a finite projection, the
stalk of the direct image is the direct sum of the local rings at the
points of the fiber. A regular system of parameters on the base gives
a system of parameters in each summand by finiteness and purity of
dimension. It is a regular sequence since each summand is
Cohen--Macaulay. The stalk thus has full depth over the regular local
ring of the base and is free by the Auslander--Buchsbaum formula.
\end{proof}

\begin{corollary}\label{cor:twosidedklt}
Under \eqref{eq:hyp}, suppose in addition that $|\Ric(g_i)|_{g_i}\leq
\Lambda$. For any fixed limit atlas, $K_Z$ is locally $\Q$-Cartier
and $(Z,0)$ is klt.
\end{corollary}

\begin{proof}
It suffices to work near a singular point $x$. Take a small normal
Stein representative $Y$ and a projective log resolution
$\pi:X\to Y$ as in Proposition~\ref{prop:current}, isomorphic over
$U=Y_{\sm}$, with $F=\pi^{-1}(x)_{\rm red}$ a simple normal crossings
divisor. In the local model of Theorem~\ref{thm:main}, the current
$T_Y$ of \eqref{eq:TY} restricts on $U$ to $T$ by its defining
integral on $R$. On $U$ the proof of Corollary~\ref{smooth} gives
\[
              0\leq\Theta\leq 2\Lambda T,\qquad
              \Theta-\Lambda T=-\ddc\log W .
\]
Here $W$ is the density in Section~\ref{ss:smoothcurrent}. It transforms
as the squared norm of the coordinate frame of $-K_U$, and $\log W$
is locally integrable. Comparing this metric with a smooth one shows
that $(\Theta-\Lambda T)/(2\pi)$ represents $c_1(-K_U)$.

On $\pi^{-1}(U)$ transport $\Theta$ and $2\Lambda T-\Theta$ to $X$.
Their trivial extensions $P$ and $Q$ have locally finite mass by
domination by $2\Lambda T_X$, where $T_X$ is the extension in
Proposition~\ref{prop:current}. They are closed by the Skoda--El Mir
extension theorem and $P+Q=2\Lambda T_X$. If $v,w,u$ are local
plurisubharmonic potentials for $P,Q,T_X$, respectively, then
$v+w=2\Lambda u+h$ for a pluriharmonic function $h$. The equality
holds pointwise by uniqueness of plurisubharmonic representatives.
By \eqref{eq:finite} the sum is finite along $F$ and pluriharmonic
on each component. Both summands are therefore finite there, and
their restrictions to each component are pluriharmonic, since their
positive Levi currents sum to zero. The construction of
\eqref{eq:primitive} now applies to $v$ as well as to $u$. After
shrinking $Y$ we have $[P]=[T_X]=0$ in $H^2(X,\R)$. Restriction
gives $c_1(K_U)=0$ in $H^2(U,\R)$.

Write $E_j$ for the exceptional prime divisors. By the cohomology
sequence with supports, $c_1(K_X)$ is a real linear combination of
the classes $c_1(\OO_X(E_j))$. Indeed, removing the singular strata
and pairwise intersections of the exceptional divisor does not
change degree-two cohomology with supports, by real codimension at
least four, and the Thom isomorphism gives the assertion on the
remaining smooth divisors. Restrict to $F$. Since $F$ admits a finite
triangulation, the resulting linear system in $H^2(F,\Z)$ modulo
torsion has integer coefficients. It therefore has a rational
solution. Clearing denominators and killing the remaining torsion
gives an integer $m>0$ and an integral exceptional divisor $D$ with
\[
     c_1(L)|_F=0\quad\text{in } H^2(F,\Z),\qquad
     L=K_X^{\otimes m}\otimes\OO_X(-D).
\]
By proper base change $H^2(F,\Z)$ is the direct limit of
$H^2(\pi^{-1}(V),\Z)$ over neighborhoods $V$ of $x$. Thus $c_1(L)=0$
after a further Stein shrinking. Proposition~\ref{fin:prop:klt}
gives rational singularities independently of the Cartier index.
Consequently $H^1(X,\OO_X)=0$ by Leray and Cartan's theorem B.
The exponential sequence gives $L\simeq\OO_X$. Restricting to
$\pi^{-1}(U)$ and extending reflexively yields
$\OO_Y(mK_Y)\simeq\OO_Y$. Theorem~\ref{thm:klt} now applies.
\end{proof}

\addtocontents{toc}{\protect\vspace{2pt}}
\section{Weak convergence of scalar curvature and local integral bounds}\label{sec:realcontrast}
Return to \eqref{eq:hyp} and the normalization of volume in
Section~\ref{sec:intro}. We use real scalar curvature $S_g=\mathrm{tr}_{g}\Ric_g$.
Take $\Delta=\mathrm{div}\nabla$. Our sign and factor are fixed by
$S_g=2K_g$ on a surface. On a holomorphic coordinate domain $x$ put
$D_x=dV_g/dx$ for real coordinate Lebesgue measure. The identities
\begin{equation}\label{sc:basic}
 S_g=-\Delta_g\log D_x,\qquad
 S_g\,dV_g=\frac{2}{(n-1)!}\Ric(\omega)\wedge\omega^{n-1},
 \qquad \Ric(\omega)=-\ddc\log D_x
\end{equation}
use $\ddc=\mathrm i\partial\bar\partial$.

\begin{theorem}\label{sc:main}
Under \eqref{eq:hyp} there is a signed Radon measure $\mathsf S_Z$,
canonical for the metric space $(Z,d)$, such that in the given pointed
Gromov--Hausdorff identifications
\[
                  S_{g_i}\,dV_{g_i}\ \rightharpoonup\ \mathsf S_Z
\]
locally weakly along the entire sequence. Explicitly, for every
$\varphi\in C_c(Z)$ and $\varphi_i\in C_c(M_i)$ supported in balls
of a common fixed radius about the basepoints and converging uniformly
on compact sets under the GH identifications,
\begin{equation}\label{sc:weak}
       \lim_i\int_{M_i}\varphi_i S_{g_i}\,dV_{g_i}
                   =\int_Z\varphi\,d\mathsf S_Z .
\end{equation}
Any other such sequence giving the same metric limit gives the same
measure. With $D$ and $\Reg$ as in Section~\ref{sec:singular}, let
$\mathcal A$ be the nonregular points admitting a tangent cone
$\R^{m-2}\times C_\beta$ of angle $2\pi\beta$. Then
\begin{equation}\label{sc:sing}
 \mathsf S_Z\big|_{Z\setminus\Reg}
 =4\pi(1-D)\,\HH^{m-2}\big|_{\mathcal A}.
\end{equation}
On a converging almost Euclidean holomorphic chart with limit $x$,
the formula on the entire chart is
\begin{equation}\label{sc:chart}
  \int \varphi\,d\mathsf S_Z
     =-\int \log D_x\,\Delta_Z\varphi\,d\mu,\qquad
                       D_x=\frac{d(x_*\mu)}{dx}\circ x .
\end{equation}
Here $\varphi$ is a smooth compactly supported function of the real
chart coordinates. The Laplacian in this identity is the metric measure
Laplacian. For $n=1$ use counting measure in \eqref{sc:sing}.
\end{theorem}

The convergence in \eqref{sc:weak} allows functions transported by
a common ambient realization, or any continuous functions with
$\varphi_i(z_i)\to\varphi(z)$ whenever $z_i\to z$ on bounded sets.
The tests need no derivative bounds. The restriction to $\Reg$
can itself be singular to volume, as in Section~\ref{sc:cantor}.

Hu, Huang and Liu \cite[Theorems~D and~E(i), p.~5]{HHL} give, in the
Riemannian case, the sharp interval of densities at angle $2\pi a$.
In their three-dimensional example fix $0<a<1$. The same completed
metric
\[
 dr^2+a^{-2}\cos^2(ar)\,d\phi^2+\sin^2(ar)\,d\theta^2,
 \qquad 0<r<\pi/(2a),
\]
on the complement of the two end circles occurs as a limit of smooth
metrics on $S^3$ with $\Ric\ge a^2g$ and a common lower volume bound.
The singular circle $\Gamma$ at $r=0$ can carry any measurable
density between $4\pi(1-a)$ and $2\pi(a^{-1}-a)$. The regular
term is always $6a^2\HH^3$. Fix a nonnegative continuous cutoff
$\varphi$ supported in a small ball and positive at a point of
$\Gamma$. Use the same cutoff in the common polar identification.
Since the distances converge uniformly, these cutoffs converge
in the GH sense. Alternating sequences realizing the two constant
endpoint densities leaves the GH limit unchanged, while the two
limits of the integrals against $\varphi$ differ by
\[
            2\pi(1-a)^2a^{-1}\int_\Gamma\varphi\,d\HH^1>0 .
\]

Taking a product with a fixed flat torus gives this discrepancy also in
every even real dimension at least four. For K\"ahler sequences only the
lower endpoint survives. The work in \eqref{sc:chart} is also essential because
the cone calculation alone cannot determine the measure on $\Reg$.

\subsection{K\"ahler and Riemannian approximations of the same cone}
Take $m=2n\ge4$, $0<\beta<1$, and set
$A=\R^{m-2}\times\{o\}\subset\R^{m-2}\times C_\beta$.
Each constant $c$ in
$[4\pi(1-\beta),2\pi(\beta^{-1}-\beta)]$ can be realized as
the coefficient of $\HH^{m-2}|_A$ on this very cone by a
Riemannian sequence with $\Ric\ge0$. Indeed take the
three-dimensional example above with $a=\beta$ and constant density
$c$. At a point of $\Gamma$ rescale distances by $r^{-1}$. The
scalar measure in dimension three scales by $r^{-1}$, so the
volume part on a bounded rescaled ball has mass $O(r^2)$ and
the circle term tends to $c$ times length on the axis of
$\R\times C_\beta$, by the displayed metric. For $r_j\downarrow0$
first fix $r_j$ and choose the smooth member sufficiently late to
preserve both convergences on increasing rescaled balls. Require in
addition that the rescaled unit volume be at least half the limit
density times the Euclidean unit volume for large $j$.
Taking the product with $\R^{m-3}$ gives the assertion.

The K\"ahler endpoint occurs on $\C^{n-1}$ times a surface with
metric $ds^2+h_j(s)^2d\theta^2$, $h_j(0)=0$, where $h_j'$ decreases
smoothly from $1$ to $\beta$ between $1/j$ and $2/j$ and is constant
elsewhere. The surface scalar measure $-2h_j''\,ds\,d\theta$
has mass $4\pi(1-\beta)$ and converges to that mass at the vertex.
Proposition~\ref{sc:cone} shows that every K\"ahler approximation
under its hypotheses gives the same answer for all cutoffs.

\subsection{An independent proof of the local curvature integral estimate}
In real dimension $m\ge3$, the scalar curvature estimate of Xu
\cite[Theorem~1.1, p.~1]{Xu} takes the following form after rescaling.
On a complete Riemannian manifold, if $\Ric\ge0$ on $B_{2r}(p)$
and $\Vol B_r(p)\ge v r^m$, then
\[
          \int_{B_r(p)} S_g\,dV_g\le C(m,v)\,r^{m-2}.
\]
For fixed $0<\alpha<1$, Xu \cite[Theorem~1.2, p.~2]{Xu} also bounds the
integral on $B_{\alpha r}(p)$ by $C(m,v,\alpha)\,r^{m-2}$ times
the volume deficit $1-\Vol B_r(p)/(\nu_m r^m)$.

For K\"ahler manifolds with a general lower Ricci bound,
Jiang and Liu \cite[Theorem~1.1, p.~2]{JL} proved a local $L^1$ bound
for Ricci curvature by combining a neck decomposition with an
entropy estimate. Here we give a proof using the holomorphic charts
of Theorem~\ref{charts}. We first bound the scalar curvature integral
along sequences converging to a product cone. Two rescalings then
reduce the general estimate to this case. We compute the exact mass
on the axis in Section~\ref{sec:axis}.

\begin{lemma}\label{sc:productmass}
Let $(M_i,g_i,p_i)$ be complete K\"ahler manifolds of complex dimension $n$ with
$\Ric_i\ge-\epsilon_i g_i$, $\epsilon_i\ge0$, $\epsilon_i\to0$ and
$\inf_i\Vol B_1(p_i)>0$. Suppose they converge on every fixed ball
to $\R^{m-2}\times C_\beta$ based at the origin, $0<\beta\le1$.
For every $R<\infty$,
\[
                  \sup_i\int_{B_R(p_i)} |S_i|\,dV_i<\infty .
\]
\end{lemma}
\begin{proof}
Fix $R$ and start from any subsequence. By
Proposition~\ref{prop:smoothlift} and Theorem~\ref{charts}, on a
further subsequence there are charts $x_i\to f=(z',w)$,
$w=s^{1/\beta}e^{\mathrm i\theta}$, with a compatible flat frame.
Take the source ball large enough that the images contain a common
neighborhood of $f(\overline B_R(o))$ with room to shrink.
Properness and injectivity of $f$ give convergence of the inverse
charts on compact subsets. In real coordinate measure the volume density
of the limit is $W_C=\beta^2|w|^{-2(1-\beta)}$. On smaller domains
\[
 W_i\ge c,\quad W_i\,dx\rightharpoonup W_C\,dx,\quad
 \psi_i=-\log W_i+\epsilon_i u_i\longrightarrow\psi
 \quad\text{a.e. and in } L^1,\qquad e^{-\psi}\le W_C.
\]
Here $W_i=dV_i/dx$ in the $x_i$ coordinates. As in the proof of
Theorem~\ref{charts}, the local psh potentials $u_i$ on the target
have bounded $L^1$ norms and uniform upper bounds on compact subsets.
We take $\epsilon_i u_i\to0$ a.e. after extraction. The inequality
for $e^{-\psi}$ follows from Fatou's lemma.

Choose $p>1$ with $p(1-\beta)<1$. Then
$e^{-p\psi}\le W_C^p\in L^1_{\loc}$. Semicontinuity of complex singularity
exponents \cite[Theorem~0.2(2)]{DK} with $2c=q$, $1<q<p$, gives
on each compact subdomain $K$ of a potential chart
\[
         \sup_i\int_K W_i^q\,dx
             \le C_K\sup_i\int_K e^{-q\psi_i}\,dx<\infty .
\]
Here the first inequality uses the upper bound on $u_i$.
A finite cover therefore bounds $\int_K W_i|\log W_i|\,dx$
on any compact subset of the common target domain. The exponent
$q$ may depend on $\beta$.

Take a smooth cutoff $0\le\chi\le1$ compactly supported in that
domain and equal to one near $f(\overline B_R(o))$. Its pullback
$\chi_i=\chi(x_i)$ extends by zero and equals one on $B_R(p_i)$
for large $i$. The coordinate functions are harmonic with bounded
gradients on the support, so $\|\Delta_i\chi_i\|_\infty\le C_\chi$.
Putting $K=\supp\chi$ and using \eqref{sc:basic}, we get
\[
 \left|\int\chi_i S_i\,dV_i\right|
 =\left|\int (\log W_i)(x_i)\,\Delta_i\chi_i\,dV_i\right|
 \le C_\chi\int_K W_i|\log W_i|\,dx .
\]
Since $|S_i|\le S_i+2m\epsilon_i$ and the supports have bounded
volume, every subsequence has a further one on which the asserted
integrals are bounded. This suffices.
\end{proof}

\begin{proposition}\label{sc:massbound}
Let $(M,g)$ be a complete K\"ahler manifold of real dimension $m=2n$,
with $\Ric_g\ge-\Lambda g$, $\Lambda\ge0$. If $r>0$,
$\Lambda r^2\le A$ and $\Vol B_r(p)\ge v r^m$ for $v>0$, then
\[
          \int_{B_r(p)} (|S_g|+|\Ric_g|_g)\,dV_g
                      \le C(n,A,v)\,r^{m-2}.
\]
\end{proposition}
\begin{proof}
Scaling the metric by $r^{-2}$ reduces the claim to $r=1$ with a
fixed lower bound $-\Lambda g$, where we may take $\Lambda=A$.
The Hilbert--Schmidt norm of the positive semidefinite tensor
$\Ric_g+\Lambda g$ is at most its trace. Hence
\[
 |\Ric_g|_g\le S_g+(m+\sqrt m)\Lambda,\qquad
 |S_g|\le S_g+2m\Lambda .
\]
By volume comparison it suffices to bound the integral of
$S_g+m\Lambda$ on the unit ball.

Suppose first that $m\ge4$ and that this bound fails. Take a sequence
for which the positive measures
$\xi_i=\mathbf 1_{B_1(p_i)}(S_i+m\Lambda)dV_i$ have masses tending
to infinity. Put $k=m-2$ and let
\[
 L_i=\sup_{q,\ 0<s\le1}s^{-k}\xi_i(B_s(q)).
\]
For fixed $i$ the density is bounded on the compact closed unit ball,
and volume comparison bounds the volume of every $s$-ball by $Cs^m$
for $s\le1$. Thus $L_i<\infty$. Taking $q=p_i$ and $s=1$ gives
$L_i\to\infty$. Choose $q_i,s_i$ for which the quotient is at
least $L_i/2$. Then $d(q_i,p_i)<2$. Rescale the metric by setting
$g_i'=s_i^{-2}g_i$. The measures $\eta_i=L_i^{-1}s_i^{-k}\xi_i$
satisfy
\[
 \eta_i(B_t^{g_i'}(q))\le t^k\quad(0<t\le1),\qquad
                  \eta_i(B_1^{g_i'}(q_i))\ge1/2 .
\]
Bishop--Gromov volume comparison gives noncollapse at $q_i$ in $g_i'$.
After passing to a pointed limit, local covering bounds give a
weakly convergent subsequence of the $\eta_i$. A continuous cutoff equal to one out to radius one
and vanishing past radius two shows that the limit $\eta$ is nonzero.
The upper bound passes to open balls of radius less than one by
slightly enlarging their approximations. Covering by such balls gives
$\eta\ll\HH^k$.

We now rescale about a point $z\in\supp\eta$ with tangent cone
$\R^k\times C_\beta$, allowing $\beta=1$. Such a point exists by
$\eta\ll\HH^k$ and \cite[Theorem~1.15, p.~415]{CJN}, after a fixed change
of scale if necessary. Let $z_i\to z$ and choose $r_j\downarrow0$
realizing this tangent cone. For each fixed $j$ put
$c_j=\eta(B_{r_j/2}(z))/2>0$. Choose $i=i(j)$ late enough for metric
approximation on expanding rescaled balls and for
\[
          \eta_i(B_{r_j}^{g_i'}(z_i))\ge c_j,\qquad
                        L_i r_j^{-k}c_j\ge j .
\]
The first inequality follows from the lower limit on open balls,
and the second only requires divergence of $L_i$ at fixed $j$.
This order of choices allows $r_j^{-k}c_j$ to tend to zero.
For $\widehat g_j=r_j^{-2}g_i'$ the Ricci lower bound is
$-\Lambda s_i^2r_j^2$ in units of the new metric. The scalar
measure scales by $(s_i r_j)^{-k}$. Removing the original restriction
to $B_1(p_i)$ can only increase the shifted mass, so
\[
 \int_{B_1^{\widehat g_j}(z_i)}
 (S_{\widehat g_j}+m\Lambda s_i^2r_j^2)\,dV_{\widehat g_j}
                     \ge L_i r_j^{-k}c_j\ge j .
\]
The new pointed sequence is noncollapsed by volume comparison,
since $z_i$ are at bounded distance from $q_i$ in $g_i'$. Its
limit is the chosen product cone. Lemma~\ref{sc:productmass} bounds
the integral of $|S_{\widehat g_j}|$ on the unit ball, while the
integral of the shift is $O(s_i^2r_j^2)$. This is a contradiction.

For $m=2$ apply the four-dimensional result to $M\times\C$ with
the flat metric on the second factor. Its ball of radius two contains
$B_1(p)\times B_1(0)$ and hence has volume at least $\pi v$.
Use the result with $A$ replaced by $4A$ and the lower volume
ratio $\pi v/16$. Both curvature norms pull back from $M$, so
division by the area of the unit disc gives the required bound.
\end{proof}

\section{Scalar curvature along the axis of a product cone}\label{sec:axis}
\begin{proposition}\label{sc:cone}
Under the hypotheses and in the identifications of
Lemma~\ref{sc:productmass},
\begin{equation}\label{sc:axis}
 S_{g_i}\,dV_{g_i}\rightharpoonup
   4\pi(1-\beta)\HH^{m-2}\big|_{\R^{m-2}\times\{o\}} .
\end{equation}
In particular no excess measure on the axis is possible.
\end{proposition}

\begin{proof}
Start with any subsequence. On a further subsequence use the
coordinates $x_i$ and the local estimates from the proof of
Lemma~\ref{sc:productmass}. In each potential chart,
$\psi_i\to\psi$ and $\epsilon_i u_i\to0$ a.e. Thus
$W_i\to e^{-\psi}$ a.e. The uniform $L^q$ bound for some $q>1$
gives local $L^1$ convergence, and the weak volume limit identifies
$e^{-\psi}=W_C=\beta^2|w|^{-2(1-\beta)}$ a.e. In particular,
$W_i\log W_i\to W_C\log W_C$ in local $L^1$.

The gradient pairings
$H_i^{ab}=\langle\nabla x_i^a,\nabla x_i^b\rangle$ are bounded on
compact subcharts by the harmonic gradient estimate. Testing
$2H_i^{ab}=\Delta(x_i^ax_i^b)$ gives
$H_i^{ab}dV_i\rightharpoonup H_C^{ab}d\mu$
by \cite[Theorem~4.4 and Corollary~4.5]{AH}. Equivalently, use
Proposition~\ref{prop:metric} and the Cauchy estimates for the
coordinate functions in flat charts
off the axis, omitting a tube of arbitrarily small limiting volume.
Thus for any smooth compactly supported coordinate test
$\chi$, by \eqref{sc:basic},
\[
 \int \chi S_i\,dV_i
 =-\int (\log W_i)\sum_{a,b}\chi_{ab}H_i^{ab}W_i\,dx
 \ \longrightarrow\ -\int (\log W_C)\Delta_C\chi\,d\mu .
\]
Indeed $W_i\ge c$ and the $L^q$ bound give uniform integrability of
every finite power of $|\log W_i|$, so $\log W_i\to\log W_C$ in
$L^{q/(q-1)}_{\loc}(dx)$. Approximate $\log W_C$ in that norm by
continuous functions and apply H\"older's inequality to the error.

Write $dA$ for flat two-dimensional area. The tangential term integrates
to zero, since $W_C$ depends only on $w$. In the normal term the
factor $W_C$ cancels the inverse conformal factor. Hence the answer is
\[
 -\int\log W_C\,\Delta_{\R^2,w}\chi\,dA\,dz'
 =4\pi(1-\beta)\int\chi(z',0)\,dz',
\]
using $\Delta_{\R^2}\log |w|^2=4\pi\delta_0$. The right side is
unchanged by the frame and orientation choices.
Lemma~\ref{sc:productmass} gives a uniform total variation bound on
each fixed ball. Uniform approximation in the limiting coordinates,
with a common compact margin, now gives the assertion for continuous
GH tests. Every subsequence has the indicated further limit.
\end{proof}

\section{Comparison of two limit complex structures}\label{sec:twoframes}

Identify isometric open parts of two limits as in \eqref{eq:hyp}.
Volume convergence gives the same $\mu$ on both.
By Proposition~\ref{sc:massbound} and local volume comparison, the
scalar measures have locally bounded total variation. Let $\sigma_x$
and $\sigma_y$ be any two subsequential limits. We prove equality on
an open neighborhood of each $p\in\Reg$, including mass on sets of
zero volume. The set $\Reg$ itself need not be open.

The common Laplacian determines the gradient pairings of harmonic
coordinates. Their gradients are divergence free, which will let us
recover the connection by testing these pairings against functions
of the coordinates.

\subsection{Local integrability of the volume densities}

\begin{lemma}\label{sc:high}
For every fixed $1<P<\infty$ there are, after further extraction on
each sequence, converging almost Euclidean holomorphic charts $x_i\to x$
and $y_i\to y$ about $p$ as in Section~\ref{sec:charts}. On smaller
fixed coordinate domains the smooth volume densities with respect
to coordinate Lebesgue measure are uniformly bounded in $L^P$ and
the coordinate gradients are uniformly bounded. The charts share a neighborhood
of $p$ which may depend on $P$.
\end{lemma}

\begin{proof}
Work on one sequence. Take radii $r_j\downarrow0$ so that the
$r_j^{-1}$-rescalings around $p$ are successively closer to Euclidean
space on balls of radii tending to infinity. At each fixed $j$,
apply \cite[Theorem~1.4 and Proposition~2.4]{LS1} in units of $r_j$
on slightly larger balls for all $i\ge i_0(j)$. Choose the centered
charts so that their distance errors tend to zero as $j\to\infty$,
uniformly in $i\ge i_0(j)$.
There are uniformly bounded normalized potentials $u_{j,i}$. A fixed
Euclidean ball about zero is inside the images, with a margin, by
openness and the distance estimate on a larger sphere. The gradient
estimate gives a uniform positive lower bound for the rescaled
coordinate densities $D_{j,i}$ on this ball.

Fix a smaller closed coordinate ball $B$. We claim that for all
sufficiently large $j$,
\[
           \limsup_{i\to\infty}\|D_{j,i}\|_{L^P(B)}<\infty .
\]
Otherwise, along a subsequence in $j$, choose $i(j)\ge i_0(j)$
arbitrarily large with $\|D_{j,i(j)}\|_{L^P(B)}>j$. We can require
that the rescaled spaces converge to Euclidean space and the charts
to an isometry. Volume convergence on this diagonal gives
$D_{j,i(j)}\,dx\rightharpoonup dx$ in real Euclidean coordinates.
The functions
\[
 v_j=-\log D_{j,i(j)}+\Lambda r_j^2 u_{j,i(j)}
\]
are psh, uniformly bounded above, and uniformly bounded in local
$L^1$ by the lower density bound and $\log^+D\le D$. A subsequence
converges in local $L^1$ and a.e. to $v$. Fatou's lemma applied to nonnegative
tests gives $e^{-v}\le 1$ almost everywhere. Thus the complex
singularity exponent is infinite on compact subballs.
Apply \cite[Theorem~0.2(2)]{DK} with $2c=P$. This bounds
$\int e^{-Pv_j}$ on the prescribed inner ball and contradicts the
choice of $i(j)$. Fix one such $j$ with finite limsup and pass to
a subsequence in $i$ on which the charts converge. Restoring the
original scale only changes the constants. Apply this argument
separately to the two sequences.
Further extractions preserve the already selected scalar measures.
\end{proof}

From now on take $P=16$. Work on a common neighborhood with compact
closure in both chart domains, shrinking further at any step. Write
$F=y\circ x^{-1}$ in real coordinates. Denote the limit real metric
matrices by $G_x,G_y$, their inverses by $H_x,H_y$, and write
\[
 D_x=\sqrt{\det_{\R}G_x},\qquad D_y=\sqrt{\det_{\R}G_y},\qquad
 F_*(D_x\,dx)=D_y\,dy .
\]
All pushforwards are restricted to corresponding open subsets.
These statements follow from Proposition~\ref{prop:metric}, with the
conversion to real volume. In particular $D_x,D_y\ge c>0$, so null
sets correspond in both directions. This uses only the common volume,
before any differentiability of $F$ is known. We distinguish the
constant coordinate complex structures $I$ in the $x$ chart and
$K$ in the $y$ chart. Both matrices are skew-symmetric for the
corresponding coordinate Euclidean inner product.

\subsection{Weak derivatives of the transition map}

\begin{lemma}\label{sc:weakchange}
Put $B(h,k)=\frac12\Delta_Z(hk)$ for real harmonic coordinate
functions from either chart, and $C=(B(x^a,y^b))_{ab}$ expressed
in $x$. Then $C\in W^{1,2}_{\loc}\cap L^\infty_{\loc}$ and
\begin{equation}\label{sc:frames}
 DF=C^tG_x,\qquad H_y\circ F=C^tG_x C,\qquad
                  G_x=(DF)^t(G_y\circ F)DF
\end{equation}
almost everywhere. Both transitions belong locally to
$W^{1,32}\cap W^{2,8/5}$. In their own coordinates the metrics
belong locally to $W^{1,8/5}\cap L^{16}$ and their inverses to
$W^{1,2}\cap L^\infty$. The columns $Y_b$ of $C$ are the gradients of $F^b$
for $G_x$ and satisfy
\begin{equation}\label{sc:div}
              \mathrm{div}_{\R^m}(D_xY_b)=0
              \quad\text{in distributions}.
\end{equation}
\end{lemma}

\begin{proof}
Take a metric ball with a slightly larger ball in the common domain.
The limits of the coordinate functions in their respective sequences
are harmonic by \cite[Corollary~4.5]{AH}. On the first sequence
use the actual coordinates $x_i$ and approximate $y$ by real
harmonic functions on strict subballs \cite[Corollary~4.12]{AH}.
Local strong $L^2$ convergence, the mean value inequality and
interior harmonic estimates give uniform convergence in the GH
realizations and uniformly bounded gradients further inside.
For the resulting finite list the gradient pairings satisfy
\begin{equation}\label{sc:gram}
 B_i(h,k)dV_i=\langle dh_i,dk_i\rangle_{g_i}dV_i
         \rightharpoonup B(h,k)d\mu .
\end{equation}
Indeed $2B_i(h,k)=\Delta_i(h_ik_i)$, and the products satisfy the
local norm and Laplacian bounds of \cite[Theorem~4.4]{AH}.
This identifies the same $B$ whichever sequence we use. All these
arguments on metric balls take place inside the original complete
spaces. Local isometries preserve the weak Laplacian with volume
measure.

Work now in a fixed, smaller Euclidean $x$ domain. Its inverse images
lie in the preceding interior balls by convergence of inverse charts.
Put $G_i=g_i$ in these real coordinates, $H_i=G_i^{-1}$, and
$D_i=\sqrt{\det_{\R}G_i}$. Then
\[
  G_i\ge c\,\mathrm{Id},\quad \|G_i\|\le C_0D_i,\quad
  \int |\partial b|^2\,dx\le C_0\int |\nabla b|_{g_i}^2\,dV_i .
\]
The middle inequality holds because eigenvalues occur in equal
pairs. Here $\partial$ denotes the full Euclidean derivative.
Bochner's formula with a squared cutoff bounds
$\int |\nabla^2 h_i|^2\,dV_i$ locally by integrating the Laplacian of
$|\nabla h_i|^2$ once and absorbing the cross term by Young's inequality.
Hence every $B_i(h,k)$ is bounded in Euclidean $W^{1,2}\cap L^\infty$.
The Rellich--Kondrachov theorem gives a.e. convergence after extraction, in particular
$H_i\to H$. Fatou's lemma applied to $(\det H_i)^{-8}=D_i^{16}$ gives
invertibility of $H$ a.e. Consequently $G_i\to H^{-1}$ and
$D_i\to(\det H)^{-1/2}$ a.e. and locally in $L^s$ for every
$1\le s<16$, by the uniform $L^{16}$ bounds. These limits are
$G_x,D_x$ by Proposition~\ref{prop:metric}. This also passes
closedness of the K\"ahler forms to the limit in distributions.
Testing \eqref{sc:gram} in $x_i$ coordinates now identifies the
limits of the pairings with $B$ in $x$. In particular $B(x,x)=H_x$,
and likewise $B(y,y)=H_y$ in the other chart.

Let $F_i$ denote the harmonic lifts of $y$ expressed in $x_i$ and
$C_i=B_i(x,y)$. On the smooth domains
\[
 DF_i=C_i^tG_i,\qquad B_i(y,y)=C_i^tG_i C_i,\qquad
 |DF_i|\le C_0D_i^{1/2}.
\]
The uniform
$L^{32}$ bound and a.e. convergence of $DF_i$ identify the weak
derivative of the uniform limit $F$. Passing to the limit in the
second identity gives $H_y\circ F=C^tG_x C$, which is invertible
a.e. This proves \eqref{sc:frames}. Moreover
\[
 |\partial G_i|\le C_0 D_i^2 |\partial H_i|,\qquad
 |\partial DF_i|\le C_0 (D_i|\partial C_i|+D_i^2|\partial H_i|).
\]
H\"older's inequality gives $L^{8/5}$ bounds since $2/16+1/2=5/8$. Weak compactness
gives the asserted Sobolev regularity, including the distributional
second derivatives. Harmonicity of $F_i^b$ tested in the $x_i$ chart
passes to \eqref{sc:div} by convergence of $D_i C_i$ in $L^1$.
The reversed argument gives all statements for the other chart.
In particular the reversed derivative at $F(x)$ equals $C(G_y\circ F)$,
which is $(DF)^{-1}$ by \eqref{sc:frames}. No general chain rule
for inverses of Sobolev homeomorphisms is needed.
\end{proof}

\subsection{Parallelism of the two complex structures}

\begin{lemma}\label{sc:parallel}
In the $x$ chart put $J=(DF)^{-1}K\,DF$ a.e. Then $J$ belongs to
$W^{1,3/2}_{\loc}$ and the two orthogonal complex structures $I,J$
are parallel a.e. for the same connection.
\end{lemma}

\noindent
For both proofs, the Christoffel formula in $x$ gives a torsion-free
metric connection a.e. with symbols in $L^{8/5}_{\loc}$ by
Lemma~\ref{sc:weakchange}. The limiting K\"ahler form is closed
in distributions.
As the coefficients are Sobolev, the usual identities
$\partial_a g_{b\bar c}=\partial_b g_{a\bar c}$ and their conjugates
hold a.e. The mixed Christoffel symbols vanish and $\nabla I=0$.
The corresponding assertions hold in $y$ for its own connection and
$K$. By \eqref{sc:frames}, $J$ is orthogonal for $G_x$ a.e.
It remains to establish its weak regularity and parallelism.

\begin{proof}[First proof of Lemma~\ref{sc:parallel} via harmonic gradients]
Set $Q=C^tG_x C=H_y\circ F$. This is a bounded $W^{1,2}$ matrix
in the $x$ chart by the pairing argument for $B(y,y)$.
Since $DF\,C=Q$ commutes with $K$,
\begin{equation}\label{sc:Jframe}
           J=CKC^{-1},\qquad JY_b=\sum_d K^d{}_bY_d .
\end{equation}
For any compact subdomain $U$,
\[
 \int_U (D_y\circ F)^{15}\,dx
       \le c^{-1}\int_{F(U)}D_y^{16}\,dy .
\]
Since $|v|^2/\|G_y\circ F\|\le v^tQv\le\|G_x\||Cv|^2$,
we have $\|C^{-1}\|^2\le C_0 D_x(D_y\circ F)$, hence
$C^{-1}\in L^{15}_{\loc}$. For $T_\delta=(C^tC+\delta\,\mathrm{Id})^{-1}C^t$,
\[
 \|T_\delta\|\le\|C^{-1}\|,\qquad
 |\partial T_\delta|\le 2\|C^{-1}\|^2|\partial C| .
\]
Indeed its differential in direction $E$ is
$(C^tC+\delta\,\mathrm{Id})^{-1}E^t(\mathrm{Id}-CT_\delta)
-T_\delta E T_\delta$ and $\|\mathrm{Id}-CT_\delta\|\le1$.
Since $1/2+2/15<2/3$, passage to the limit proves the weak inverse
rule in $W^{1,3/2}$. Thus $J\in W^{1,3/2}\cap L^{15}$ locally.
In particular this derivative includes any distributional contribution
from degeneration of the frame.

To compare the connections, define the following coefficients in the $x$ chart
\[
                 T_{abc}=G_x(\nabla_{Y_a}Y_b,Y_c).
\]
These coefficients are locally integrable for $\mu$ since the $Y$ fields are
bounded and $W^{1,2}$, the Christoffel symbols are in $L^{3/2}$,
and both $G_x$ and the density are in $L^{16}$.
The symmetry $T_{abc}=T_{cba}$ follows from $G_xY_b=dF^b$ in
column notation and the symmetry of weak second derivatives of $F^b$.
In differentiating $G_xY_b$ and $G_x(Y_b,Y_c)$ the terms contain
either $\partial G_x$ times bounded fields or $G_x$ times one $L^2$
derivative and bounded factors. The Sobolev product rule therefore
applies, with both types of terms locally integrable against $\mu$.
Metric compatibility now gives
\[
              2T_{abc}=Y_a Q_{bc}+Y_c Q_{ba}-Y_b Q_{ac}
                        \quad\text{a.e.}
\]
For $\chi\in C_c^\infty$ of the $y$ variables supported in the common
domain, \eqref{sc:div} gives
\begin{equation}\label{sc:connection}
\begin{aligned}
 2\int\chi(y)T_{abc}\,d\mu
 =-\sum_d\int (\partial_d\chi)(y)
       \big(Q_{bc} Q_{ad}+Q_{ba} Q_{cd}-Q_{ac} Q_{bd}\big)\,d\mu .
\end{aligned}
\end{equation}
Indeed $\chi(F)Q_{bc}$ is a compactly supported $W^{1,2}$ test
in $x$ and $D_x Y_a\in L^2$, so smooth approximation is valid.
The ordinary chain rule here concerns only the smooth function
$\chi$, and $Y_a F^d=Q_{ad}$.

In the $y$ chart repeat the same computation for the gradients of
its own coordinates, the columns of $H_y$. The right side of
\eqref{sc:connection} is identical, since $Q=H_y\circ F$ and the
volume is common. Consequently the two arrays $T_{abc}$ agree
$\mu$-a.e. as functions on the common domain. In the $y$ chart $K$
is parallel and acts on that gradient frame by the same constant
matrix $K$, since $H_y$ commutes with $K$. Thus
\[
       \sum_d\big(K^d{}_b T_{adc}+K^d{}_c T_{abd}\big)=0.
\]
In the $x$ chart the left side is exactly
$G_x((\nabla_{Y_a}J)Y_b,Y_c)$ by \eqref{sc:Jframe} and skew-adjointness.
The $Y_a$ span a.e. and $J$ already has weak first derivatives.
This proves $\nabla J=0$ on the chart.
\end{proof}

\begin{proof}[Second proof of Lemma~\ref{sc:parallel} by pulling back the metric and the K\"ahler form]
Put $L=DF$, $V=G_y\circ F$ and work on compactly contained subcharts.
Lemma~\ref{sc:weakchange} gives
\[
 G_x,G_y\in W^{1,8/5}\cap L^{16},\qquad
 L\in W^{1,8/5}\cap L^{32},\qquad H_x,H_y\in W^{1,2}\cap L^\infty .
\]
The common volume and $D_x\ge c$ give
\[
 \int |b\circ F|^s\,dx\le c^{-1}\int |b|^sD_y\,dy
                  \le C\|b\|_{L^{16s/15}(dy)}^s,\qquad s\ge1 .
\]
Apply this with $s=15$ to $G_y$, and with $s=3/2$ to its derivatives.
Smooth approximation in $L^{16}\cap W^{1,8/5}$ and the chain rule
for smooth outer functions give $V\in L^{15}$ and
$\partial_a V=\sum_b ((\partial_bG_y)\circ F)L^b{}_a$ weakly.
Write $P(u,v)=G_x(u,Jv)$ for the pullback of the K\"ahler form
up to sign. The two matrix identities are
\[
            G_x=L^t V L,\qquad P=L^t V K L=G_xJ .
\]
Both products belong to $W^{1,5/4}\cap L^7$. Indeed, the reciprocal exponents for
the undifferentiated products and the two kinds of derivative terms are
\[
 \frac{2}{32}+\frac1{15}<\frac17,\qquad
 \frac23+\frac3{32}<\frac45,\qquad
 \frac58+\frac1{15}+\frac1{32}<\frac45 .
\]
Thus local mollification justifies both product rules on the full domain.
Likewise $J=H_xP$ has a weak derivative in $L^{5/4}$ since
$1/2+1/7<4/5$, using bounded mollifications of $H_x$.

At a point where these weak identities hold and $L$ is invertible, put
\[
 U_a=\sum_b L^b{}_a(\Gamma_b^y\circ F),\qquad
 A_a=L^{-1}(\partial_a L+U_aL).
\]
Metric compatibility in the $y$ chart gives
$\partial_a V=U_a^t V+V U_a$. Differentiating $L^t V L$ gives
$\partial_aG_x=A_a^tG_x+G_xA_a$. Symmetry of the weak Hessian of $F$
and zero torsion in $y$ give $A_a e_c=A_c e_a$ for the coordinate
vectors. The pointwise Christoffel formula therefore gives $A_a=\Gamma_a^x$.
As $K$ commutes with $U_a$,
$\partial_a(VK)=U_a^t VK+VK U_a$. The same computation now gives
$\partial_a P=(\Gamma_a^x)^tP+P\Gamma_a^x$.
Differentiating $H_xG_x=\mathrm{Id}$
and $J=H_xP$ yields
\[
                      \partial_a J=J\Gamma_a^x-\Gamma_a^x J .
\]
Orthogonality and $c\,\mathrm{Id}\le G_x\le C D_x\,\mathrm{Id}$
give $|J|^2\le C' D_x$, so $J\in L^{32}$.
Since $\Gamma_a^x\in L^{8/5}$ and $5/8+1/32<2/3$, this identifies
the full weak derivative in $L^{3/2}$ and proves parallelism.
The inverse of $L$ enters only in the pointwise algebra.
\end{proof}

\subsection{The logarithmic volume ratio}

\begin{proposition}\label{sc:pluri}
On a neighborhood of $p$, the difference $\log D_x-\log D_y$,
regarded as an a.e. defined function on $Z$, has a representative
harmonic for the metric measure Laplacian of $Z$.
\end{proposition}

\begin{proof}
On a connected $x$ chart let
\[
             A=-\tfrac12(IJ+JI),\qquad B=IJ-JI .
\]
The operator $A$ is self-adjoint for $G_x$, commutes with $I,J$
and has spectrum in $[-1,1]$. It is weakly parallel by
Lemma~\ref{sc:parallel}. In the holomorphic tangent frame of $x$
its complex matrix is holomorphic because the $(0,1)$ part of the connection
is the ordinary $\bar\partial$ on these coefficients. Thus
$\bar\partial A=0$ in distributions, and the Weyl lemma applies.
The coefficients of its complex characteristic polynomial are
holomorphic and real a.e., so they are constant. In particular
no Sobolev differentiation of large matrix powers is needed.
The projections to the distinct eigenvalues are holomorphic polynomials
in $A$ with constant coefficients. The projection identities, initially
a.e., hold everywhere. The ranks are constant, and the projections
are parallel a.e.

Write $E_+,E_-,E_0$ for the sums corresponding to eigenvalues $1$,
$-1$ and $(-1,1)$, respectively. On $E_\pm$ we have $J=\pm I$
a.e., as follows by computing $|(J\mp I)v|_{G_x}^2$. On $E_0$ the
skew-adjoint $B$ is invertible since $B^2=-4(\mathrm{Id}-A^2)$.
The same argument in $y$ gives the corresponding splitting.
Indeed, writing $L=DF$, the reversed derivative is $L^{-1}$ by Lemma~\ref{sc:weakchange},
so the anticommutators are conjugate by $L$ and $L$ preserves the
three summands a.e.

Every sum of these holomorphic subbundles is involutive. For two
local holomorphic sections of the sum, the complementary projection
of their bracket is zero a.e. by parallelism and zero torsion.
As a holomorphic section it is therefore zero everywhere. Apply
holomorphic Frobenius to the complement of each summand. Combining
its independent first integrals for the three complements gives
holomorphic product coordinates $(x_+,x_-,x_0)$, since the three
sets of differentials together form a coframe. Likewise obtain
$(y_+,y_-,y_0)$. Empty blocks are omitted. In these coordinates the
metrics are block diagonal a.e. by orthogonality. We only require
this pointwise block decomposition.

To compute the volume density on $E_0$, put
$\Omega=(G_x(B\,\cdot,\cdot))^{2,0}$ in the $x$ chart.
The underlying real form is of type $(2,0)+(0,2)$ since $BI=-IB$.
It has weak first derivatives since both product terms are locally
integrable by $G_x\in W^{1,3/2}\cap L^{16}$ and
$B\in W^{1,3/2}\cap L^{15}$. Smooth approximation justifies the
Leibniz rule. The form is parallel a.e., so its $(2,0)$ coefficients
are distributionally holomorphic, hence holomorphic on the entire
chart. Its kernel contains $E_+\oplus E_-$ and its restriction to
$E_0$ is nondegenerate a.e. by invertibility of $B$ there.
Thus $\dim_\C E_0=2k$ if this block occurs, and locally
\[
 \Omega^k=h\,dx_0^1\wedge\cdots\wedge dx_0^{2k}
\]
with $h$ holomorphic. The squared norm of $\Omega^k$ has weak
derivative zero by metric compatibility and parallelism. To see that
this calculation is distributional, $\Omega^k$ is now smooth, and
the entries of the inverse metric are bounded $W^{1,2}$ functions
by the Gram matrix estimate. Their finite products obey the weak
product rule, also after the smooth adapted coordinate change.
The norm is therefore a strictly positive constant a.e. on a
connected subchart. The real volume density of the $0$ block is
\[
                         D_{x,0}=c_x |h|^2 \quad\text{a.e.}
\]
Indeed the squared dual norm of a complex top coordinate form is
a fixed constant times the reciprocal of the real volume density.
The positive lower metric bound on smaller domains forces $|h|$
to be bounded below a.e., hence everywhere by continuity.
Consequently $\log D_{x,0}$ has a pluriharmonic representative in
$x$. The same holds for $\log D_{y,0}$ in $y$.

For $E_+$ and $E_-$ we use the transition map directly. In the
adapted coordinates the weak derivative of $F$ is block diagonal.
On a smaller product polydisc, slicing and continuity
give $F=(F_+(x_+),F_-(x_-),F_0(x_0))$. The first factor is holomorphic
and the second antiholomorphic by the distributional Cauchy--Riemann
equations, since $LJ=KL$. Both are injective, by fixing the other
coordinates in the injective map $F$. The absolute real Jacobians
$j_+,j_-$ are therefore squared moduli of nowhere zero holomorphic
functions in $x$, using the conjugate map for the minus sign.
Taking determinants of the metric identity on $E_+$ and $E_-$
gives, in the adapted charts,
\begin{equation}\label{sc:blocklog}
 \log D_x-\log D_y\circ F
   =\log j_+ +\log j_- +\log D_{x,0}-\log D_{y,0}\circ F .
\end{equation}
Changing back to the initial charts adds pluriharmonic terms in
the respective variables. In particular the transition on the $0$
block need not be holomorphic.

Any pluriharmonic term in either chart is harmonic for the common
metric Laplacian. Lift its smooth coordinate expression to smaller
charts of its own approximating sequence. The lifts are harmonic
and converge locally uniformly, so \cite[Corollary~4.5]{AH} applies.
Their sums are therefore harmonic on the whole neighborhood.
This proves the claim, with no singular set removed in deriving
the representative.
\end{proof}

\subsection{Comparison of the scalar curvature measures}

\begin{proposition}\label{sc:cutoffcompare}
For each $p\in\Reg$ there is an open neighborhood $U$ of $p$ in the
common domain on which $\sigma_x=\sigma_y$ as Radon measures.
In particular their integrals agree for every $\varphi\in C_c(U)$.
\end{proposition}

\begin{proof}
Choose nested metric balls about $p$ well inside the domain of
Proposition~\ref{sc:pluri}. First take $\varphi=\chi(y)$ with $\chi$
smooth and supported in the coordinate image of the innermost ball.
Use the actual $y_i$ on the second sequence. On the first sequence
use the harmonic approximations to $y$ in Lemma~\ref{sc:weakchange}.
Denote either tuple by $u_i$ and let $\varphi_i=\chi(u_i)$.
The image under $y$ of a closed outer annulus is compact and disjoint
from $\supp\chi$. Thus on both sequences $\varphi_i$ vanishes on
the corresponding annulus for large $i$ and extends smoothly by zero.
The two families converge to the same $\varphi$ in the given GH
identifications. On both sequences
\[
 \Delta_i\varphi_i=\sum_{a,b}\chi_{ab}(u_i) B_i(u^a,u^b),
 \qquad \sup_i\|\Delta_i\varphi_i\|_\infty<\infty,\qquad
 (\Delta_i\varphi_i)dV_i\rightharpoonup(\Delta_Z\varphi)d\mu .
\]
Use \eqref{sc:gram} and the chain rule, or directly
\cite[Theorem~4.4]{AH}. The tuple used for the cutoff on the first
sequence only needs to be harmonic. The volume density on that
sequence is still taken in its own holomorphic chart $x_i$.

Here is the weighted limit in detail. Write $z_i$ for the actual
holomorphic chart on the sequence under consideration, $z$ for its
limit, $D_i$ for its real coordinate density and $D$ for the limit
density. On a compact subchart $K$ containing the supports we have
$D_i\to D$ a.e. after extraction, $D_i\ge c$ and
$\sup_i\|D_i\|_{L^q(K)}<\infty$ for some $q>1$. Hence
$\log D_i\to\log D$ in $L^{q'}(K,dz)$, $q'=q/(q-1)$, by uniform
integrability of every fixed finite logarithmic power. For any
continuous $\ell$ on $K$,
\[
 \left|\int(\log D_i-\ell)(z_i)\,\Delta_i\varphi_i\,dV_i\right|
 \le C\|D_i\|_{L^q(K)}\|\log D_i-\ell\|_{L^{q'}(K)} .
\]
Pass first to the limit with $\ell$ fixed in the continuous test,
then approximate $\log D$ in $L^{q'}$. Applying \eqref{sc:basic}
on the two sequences and subtracting now gives
\begin{equation}\label{sc:diffmeasure}
 \int\varphi\,d(\sigma_x-\sigma_y)
    =-\int(\log D_x-\log D_y)\Delta_Z\varphi\,d\mu=0 .
\end{equation}
In the last equality we used the harmonic representative $h$ in
Proposition~\ref{sc:pluri}. Indeed $\Delta_Z\varphi$ is a bounded
function supported in the inner domain, so changing a density on a
$\mu$-null set has no effect. Test the Laplacian identity with
$\eta h$ for a compactly supported Lipschitz $\eta=1$ on a neighborhood
of $\supp\varphi$. Locality and weak harmonicity give
$\int h\Delta_Z\varphi\,d\mu=-\int\langle dh,d\varphi\rangle\,d\mu=0$.

The left side of \eqref{sc:diffmeasure} is a pairing of Radon
measures. Smooth compactly supported functions of $y$ are uniformly
dense among continuous tests with compact support in the inner
domain, with a common compact margin. Thus the equality includes
mass singular to $\mu$. This last step would fail if one compared
only the absolutely continuous densities of $\sigma_x$ and $\sigma_y$.
The same weighted limit in one chart proves \eqref{sc:chart} in
every converging almost Euclidean chart, using just the local
$L^{1+\delta}$ bound in the proof of Proposition~\ref{prop:metric}.
\end{proof}

\subsection{A regular limit with singular scalar measure}\label{sc:cantor}

The three blocks of \eqref{sc:blocklog} can occur together even
when all the scalar mass is singular to volume. Let $\nu$ be a
non-atomic singular probability measure inside $(1,3)$ invariant under
$t\mapsto4-t$, for instance a rescaled Cantor probability measure.
Approximate it weakly by symmetric smooth probability densities
$\rho_i$ supported in $(1,3)$. On the sphere obtained by closing the
two ends of $(0,4)\times S^1$, set
\[
 a_i(t)=t-2\int_0^t(t-s)\rho_i(s)\,ds,\qquad
 g_i^\Sigma=dt^2+a_i(t)^2d\theta^2 .
\]
Symmetry gives $a_i=t$ near zero and $a_i=4-t$ near the other pole.
Concavity gives positivity inside and nonnegative Gauss curvature.
Since the limit distribution function is continuous, $a_i$ converge
in $C^1$ to the profile defined using $\nu$. The distance functions
converge uniformly, with Euclidean tangents everywhere. Yet
\[
            S_{g_i^\Sigma}\,dV_{g_i^\Sigma}
                      =4\rho_i(t)\,dt\,d\theta
                 \rightharpoonup 4\,d\nu(t)\,d\theta .
\]
The regular set is the entire sphere and the limit measure is singular
to area. For comparison, \cite[Theorem~E(ii), p.~5]{HHL} also gives examples
of singular measures on regular Riemannian limits.

Take the product of two such spheres and a flat four-torus. On the
two spheres keep the first orientation and reverse the second in the
second sequence. On the flat factor use constant orthogonal complex
structures $I_0,J_0$ with $I_0J_0=-J_0I_0$, given by left quaternionic
multiplication. Constant tensors descend under translations. These
are two marked K\"ahler sequences, and the smoothings of $\nu$ may be
chosen independently. Their common limit has the plus, minus and
noncommuting blocks respectively. Product scalar curvature gives
the sum of the two displayed singular measures, each multiplied by
volume on the other factors. The measures agree for all continuous
cutoffs although the marked complex structures differ.

\section{Uniqueness and comparison with matched cutoffs}\label{sec:sccompact}

\begin{proof}[Proof of Theorem~\ref{sc:main}]
On each bounded region Proposition~\ref{sc:massbound} gives
\begin{equation}\label{sc:growth}
          \int_{B_r(q_i)}|S_i|\,dV_i\le C_L r^{m-2},
 \qquad d(p_i,q_i)\le L,\quad 0<r\le r_0 .
\end{equation}
Indeed Bishop--Gromov volume comparison gives a uniform lower volume ratio there and
$r_0$ can be chosen so $\Lambda r_0^2\le m-1$. Consequently there
are local weak subsequential limits $\sigma$. Each
$\sigma+m\Lambda\mu$ is positive, and $|\sigma|$ satisfies the same
growth bound. Proposition~\ref{sc:cutoffcompare} identifies the
measure on an open neighborhood of every metric regular point.
Second countability gives a countable subcover of $\Reg$ by such
neighborhoods, so the restrictions to $\Reg$ agree.

Put $k=m-2$. Away from a set of zero $\HH^k$ measure each singular
point has a unique tangent $\R^k\times C_\beta$, $\beta=D(x)<1$,
by \cite[Theorems~1.12 and~1.15, pp.~414--415]{CJN}. The top stratum is countably
$k$-rectifiable and $\sigma$-finite for $\HH^k$. The exceptional set
has zero $|\sigma|$ measure by \eqref{sc:growth}. For $m=2$ one
may also use the surface description. Noncollapsed lower Gauss
curvature limits have circle links at interior points and angle
defects occur at most countably often. Equivalently apply the above
stratification after a product with a fixed flat two-plane, and slice
the exceptional set. The rescaled scalar measures on the product
are just products with area.

At a point with this unique tangent let $r_j\downarrow0$ be arbitrary.
Choose a diagonal from the sequence defining $\sigma$, late enough
at each fixed $j$ to realize both the metric convergence on the
$r_j$ scale and the weak convergence of the rescaled measures. More
explicitly use finite nets of bounded Lipschitz tests on successive
compact balls in common realizations, with the required accuracy
chosen after the factor $r_j^{-k}$ is fixed. Bound \eqref{sc:growth}
controls total variations on each rescaled compact ball. The lower
Ricci bounds are now $-\Lambda r_j^2$. Proposition~\ref{sc:cone}
identifies the limit at this scale. The limiting axis measure gives
zero mass to the unit sphere. Apply the argument to the positive
shifted measures, whose shift tends to zero after rescaling. It follows
for every such $x$ that
\[
             \lim_{r\downarrow0}\frac{\sigma(B_r(x))}{\nu_k r^k}
                 =4\pi(1-D(x)),\qquad \nu_0=1 .
\]

To pass from this density to the restriction, decompose the top stratum
up to a null set into disjoint measurable rectifiable pieces of finite
$\HH^k$ measure. On each piece $\sigma$ is absolutely continuous for
this measure by \eqref{sc:growth}. For $k>0$ let $E$ be one such
piece and put $\mu_E=\HH^k|_E$. By Kirchheim's density theorem
\cite[Theorem~9]{Kirchheim}, $\mu_E(B_r(x))/(\nu_k r^k)\to1$ at
$\mu_E$-almost every $x$. In particular $\mu_E$ is asymptotically
doubling there, so the differentiation theorem applied to
$d(\sigma|_E)/d\mu_E$ gives the density of the restriction.
The complement contributes zero at almost every such point.
Indeed, for a compact subset $K$ of a piece,
cover points of $K$ with positive upper $k$-density of
$|\sigma|\big|_{Z\setminus K}$ by arbitrarily small balls witnessing
a fixed positive threshold. A disjoint subfamily with fivefold
dilates covering these points bounds their $\HH^k$ measure by a
constant times the mass of shrinking punctured neighborhoods of $K$,
which tends to zero. Exhaust by compact sets up to a null set.
For $k=0$ the argument is just evaluation of atoms. This proves
\eqref{sc:sing}. No assertion that the singular term accounts for
all mass singular to $\mu$ is needed.

Thus any two limits agree, even if their approximating complex
structures differ. Relative compactness gives local weak convergence
of the whole sequence. To verify \eqref{sc:weak}, place a slightly
larger closed ball and the corresponding approximating balls in a
common compact metric realization. Extend the continuous limit test
to this space and multiply by a continuous cutoff with an outer
margin. The difference from the given tests tends uniformly to zero
on their common bounded region by compactness. Its contribution tends
to zero by \eqref{sc:growth} and a finite covering. Every argument
identifying the measure works inside isometric open limit neighborhoods.
The volume is intrinsic there, harmonicity and the Laplacian are
local, and tangent cones only use the germ. Thus an isometry of
open limit neighborhoods also preserves the restricted measures.
\end{proof}

\subsection{Stability under Gromov--Hausdorff approximation}

\begin{theorem}\label{sc:localuniform}
Fix $n,\Lambda,v,R,L$ and $\varepsilon>0$. There exists $\delta>0$
with the following property. Let $(M,p),(N,q)$ be pointed complete
K\"ahler manifolds of complex dimension $n$ with $\Ric\ge-\Lambda g$ and unit ball volumes at
the basepoints at least $v$. Let $\mathcal C$ be a correspondence of
their closed $(R+1)$-balls, containing $(p,q)$ and with distortion
at most $\delta$. Take $L$-Lipschitz cutoffs $\phi,\psi$ with values
in $[-1,1]$ supported in the respective closed $R$-balls. Then
\[
 \sup_{(z,w)\in\mathcal C}|\phi(z)-\psi(w)|\le\delta
 \quad\Longrightarrow\quad
 \left|\int_M\phi S_M\,dV_M-\int_N\psi S_N\,dV_N\right|<\varepsilon .
\]
In particular the same fixed Lipschitz function of distance to the
respective basepoint can be used on both spaces, with the tolerance
for the distortion divided by $\max(1,L)$.
\end{theorem}

\begin{proof}
Take contrary pairs with errors tending to zero. Pass to pointed
limits on both sides. On the compact balls the limiting relation is
an isometry. Indeed, take a Hausdorff limit of the graphs of the
closures of the correspondences in common compact realizations of the two
convergences. Both projections are onto and the limiting distortion
is zero. Restrict this isometry to the open $(R+1)$-balls. By
Arzel\`a--Ascoli on the converging balls the two cutoffs have locally
uniform subsequential limits, identical under this isometry by the
matching hypothesis. Their supports have a common interior margin.
Theorem~\ref{sc:main} and its local invariance give equal limiting
integrals, contradicting the choice of the pairs.
\end{proof}

\begin{corollary}\label{sc:uniform}
On the compact class with the same bounds and $\diam\le D$, total
real scalar curvature is uniformly continuous in GH distance.
Indeed apply Theorem~\ref{sc:localuniform} with $R>D$ and both
cutoffs equal to one. A lower volume bound at a different center
can be transferred by Bishop--Gromov volume comparison, as in \eqref{eq:pointedbg}.
\end{corollary}
This compactness argument gives a modulus without an explicit rate.

\subsection{Local convergence near a product cone}
\begin{proposition}\label{sc:buffer}
Let $R_0>0$ be fixed. Suppose $B_{R_0}(p_i)$ is relatively compact
in a K\"ahler manifold with $\Ric_i\ge-\Lambda g_i$ there
and a uniform positive lower volume ratio at the center at that
scale. Assume the pointed balls converge to the corresponding
vertex ball of $\R^{m-2}\times C_\beta$. Then \eqref{sc:axis} holds
against continuous tests $\varphi_i\to\varphi$ locally uniformly
under the given GH identifications, subject to the following common
support condition. There exists $R<R_0$, independent of $i$, with
\[
  \supp\varphi\subset\overline B_R(o),\qquad
  \supp\varphi_i\subset\overline B_R(p_i)\quad\text{for all large }i .
\]
The given Ricci lower bound need not tend to zero.
\end{proposition}
\begin{proof}
We give the localization details. First work on relatively compact
balls of radii $T_i\to\infty$ converging to the product on compact
sets, with Ricci errors $\epsilon_i\to0$. We prove the conclusion of
Proposition~\ref{sc:cone} in this setting. Local volume convergence,
the almost Euclidean chart theorem and the annular estimates for
$r^2/2$ use only fixed interior balls with larger margins
\cite{CCwarp,CC,LS1}. We explain how to obtain the harmonic
approximations and the weighted estimates on these interior balls.

Every locally uniform limit of uniformly bounded harmonic functions
is harmonic on the flat complement of the axis. In fact on a small
flat subball centered at $q$ let $t_i=d(q_i,\cdot)^2/2$ for $q_i\to q$.
Laplacian comparison gives a nonnegative measure
$(m+o(1))dV_i-\Delta t_i$ there, with the error chosen constant
on the subball. Its mass tends to zero on strict subballs by testing
with a nonnegative radial cutoff equal to one there. Indeed
$\int\zeta(t_i)\Delta t_i=-\int 2t_i\zeta'(t_i)dV_i$ and volume
converges to Euclidean volume. Thus in $\Delta\zeta(t_i)$ the only
error from the Euclidean formula tends to zero in total variation.
Integration by parts gives the limit harmonic equation against
every such radial test about every interior center. Euclidean
mollification gives the equation for arbitrary tests. The same
calculation with products of harmonic functions gives weak convergence
of their gradient pairings against volume, first on radial tests,
then on all tests by convolution and the gradient bounds.

For a Lipschitz harmonic function $f$ on a cone ball of radius $b$
with a margin, extend its values by a Lipschitz extension in common
metric realizations and call the restrictions $f_i^0$. Take the
harmonic energy minimizers $u_i$ with $u_i-f_i^0\in W^{1,2}_0(B_b)$.
They are bounded by the maximum principle and have bounded energy.
The local gradient estimate gives a locally Lipschitz subsequential
limit $u$, harmonic off the axis and across it by logarithmic
cutoffs of vanishing Dirichlet energy. To identify the boundary data,
extend $v_i=u_i-f_i^0$ by zero. For $0<h<b/20$,
\[
       \int_{B_b\setminus B_{b-h}} |v_i|^2 dV_i\le C_b h^2 .
\]
Indeed cover the layer by a bounded-overlap net of balls of radius
$3h$ with centers in the layer. For fixed $h$ and large $i$ each
ball contains an exterior ball of radius $h/4$, by continuing the
corresponding cone ray beyond radius $b$. Local volume comparison
and Poincar\'e with this zero set give the bound by $C_b h^2$
times the total energy, using bounded overlap also after dilation.
The same proof works on a ball in a flat patch. In the limit
$u-f$ has finite energy (exhaust the flat complement using the
pairing convergence) and satisfies the layer estimate. Multiplication
by cutoffs vanishing on the outer $h$-layer with slope $O(1/h)$
gives a bounded $W^{1,2}_0$ sequence converging to $u-f$ in $L^2$.
Weak closedness and harmonicity imply $u=f$.

Use this first for Euclidean coordinates on flat patches. For each
such harmonic lift the squared gradient converges weakly to one.
Testing the Bochner formula with the radial cutoffs shows that the
Hessian tends to zero in interior $L^2$. Indeed, the limiting radial
Laplacian integrates to zero against the constant one and its measure
error pairs with a bounded squared gradient. The Poincar\'e inequality
shows that the ordinary and $J_i$-rotated gradient pairings are
constant in the limit. This gives the parallel complex structure
in the proof of Theorem~\ref{charts}. Next apply harmonic replacement
to the corresponding tuple on cone balls with radii tending sufficiently
slowly to infinity. On compact flat subballs the limiting holomorphic charts
are compatible by the gradient pairings just proved, since the real
gradients of the Euclidean lifts are asymptotically orthonormal.
Thus \eqref{eq:harmonic} follows by transport in those charts and
the small volume of a tube about the axis.

For the weighted estimate take the maximal distributional
operator $D$ on $B_{T_i/2}$ and its Hilbert adjoint $D_{\phi_i}^*$.
The maximal operators form a closed complex. Given
$v\in\operatorname{Dom}D\cap\operatorname{Dom}D_{\phi_i}^*$, fix
$R$ and put $V=\zeta_Rv$. For large $i$ this form has compact support
in $B_{T_i/2}$ and both distributional derivatives are in the
corresponding $L^2$ spaces. Local graph
approximation by Friedrichs mollifiers applies to $V$. In the proof
of \eqref{eq:coercive} use \eqref{eq:grad} and the curvature identity
only on $V$, using
\[
 E_i(V)\le 2E_i(v)+C R^{-2}\|v\|_{\phi_i}^2,\qquad
 \int_{r_i>R}w_i|v|^2e^{-\phi_i}dV_i
          \le (1+R^2)^{-2}\|v\|_{\phi_i}^2.
\]
First fix $R$, then let $R\to\infty$ to obtain \eqref{eq:coercive}
on the joint domain. The same cutoff gives the derivative estimate
of Lemma~\ref{lem:solve}. Minimization and the adjoint identities
use only the Hilbert complex, and all regularity is interior.
In Appendix~\ref{app:large} choose $L_i\to\infty$ so slowly that
$8L_i(L_i+3)<T_i$. In the new units the available radius
$T_i/L_i$ exceeds $8(L_i+3)$, leaving room for every ball of radius
at most $L_i+2$. Choose the support radii for the extended tuple
and weights to grow sufficiently slowly in these units.
Proposition~\ref{prop:linear} and Lemma~\ref{cp:fixedlift} now
give holomorphic approximations on the interior balls as their
radii tend to infinity. The proof of Theorem~\ref{charts} and the
tests in Lemma~\ref{sc:productmass} and Proposition~\ref{sc:cone}
therefore apply without the general integral bound.

Return to $B_{R_0}(p_i)$. We record the volume bound for moving
centers. Fix $R'<R_0$ and $0<h<(R_0-R')/10$. For $q\in B_{R'}(p_i)$,
subdivide a minimizing segment from $p_i$ to $q$ into at most
$1+R'/h$ steps of length at most $h$. Relative volume comparison
first bounds $\Vol B_h(p_i)$ below. For consecutive points $z,z'$
the inclusion $B_h(z)\subset B_{2h}(z')$ and relative volume
comparison transfer this bound to $B_h(z')$ up to a fixed factor.
All the doubled balls stay in $B_{R_0}(p_i)$. Comparing down from
$h$ gives $\Vol B_s(q)\ge c s^m$ for $s\le h$ uniformly in $i,q$.
Thus all the interior rescalings below are noncollapsed.

Every interior point of the limit has
a Euclidean or product tangent. On some fixed ball about each such
point the scalar measures have uniformly bounded total variation
for all large $i$. Otherwise take shrinking radii and arbitrarily late members
with normalized masses exceeding the limiting unit ball mass in
\eqref{sc:axis} by at least one. Take the members late enough for
convergence on expanding rescaled balls. This contradicts the preceding
calculation, since the negative part vanishes in the limit and the
limiting unit sphere is uncharged. A finite cover gives local weak
compactness.

To identify the limit off the axis with a fixed Ricci lower bound
we use a second small radius. On a flat subball take any almost Euclidean chart
function $u_i$ and a center $q_i\to q$ in that ball. For radial
$\zeta(t_i)$ supported at radius $b$ with derivatives bounded by
$C b^{-2},C b^{-4}$, take $b$ small enough that the doubled ball
in the limit stays in the flat patch. Laplacian comparison gives
$M_i=(m+C\Lambda b^2)dV_i-\Delta t_i\ge0$ on the doubled ball.
Test against a nonnegative radial cutoff equal to one on $B_b(q_i)$
and supported in $B_{2b}(q_i)$. The radial integration formula above
and Euclidean volume convergence at fixed $b$ give
$M_i(B_b(q_i))\le C\Lambda b^{m+2}+o_i(1)$. Since
$|\nabla t_i|^2=2t_i$ almost everywhere, the measure error in
$\Delta\zeta(t_i)$ is $\zeta'(t_i)(\Delta t_i-m\,dV_i)$, of total
variation at most $C\Lambda b^m+o_i(1)$. Subtract $u_i(q_i)$ before
pairing. The error is then
$O(\Lambda b^{m+1})+o_i(1)$. With a radial mollifier of integral one
this says $|\Delta(u*\zeta_b)|\le C\Lambda b$ on smaller domains,
so the limit $u$ is harmonic. For two real components $u_i,v_i$,
let $\gamma$ be a local weak limit of the measures
$\langle\nabla u_i,\nabla v_i\rangle\,dV_i$. Apply the radial test
to $u_iv_i-u_i(q_i)v_i(q_i)$, whose oscillation on the test ball
is $O(b)$ by the interior gradient bounds. Since the Laplacian of
the product is twice the gradient pairing, this gives
\[
 \left|2(\gamma*\zeta_b)(q)-\Delta((uv)*\zeta_b)(q)\right|
                    \le C\Lambda b .
\]
Here convolution is in the flat limit coordinates and $\zeta_b$
is the normalized radial mollifier. Letting $b\downarrow0$ in
distributions identifies $\gamma$ with
$\langle\nabla u,\nabla v\rangle\,dx$ in those coordinates.
In particular for the limit chart $x$ these pairings agree a.e.
with $G_x^{-1}$ by Proposition~\ref{prop:metric}.
The smooth Euclidean harmonic map $x$ is a local diffeomorphism
on the open set where its Jacobian is nonzero, a set of full measure
by the pairing identity and equivalence of the chart and volume
measures. On this open set the pulled-back Euclidean metric is
K\"ahler by the distributional closedness in Proposition~\ref{prop:metric}.
The associated complex structure in flat coordinates is constant on
each connected component. Fix it on one component. The resulting
constant Cauchy--Riemann equations for $x$ extend to the whole flat
ball by real analyticity. Thus the injective $x$ is biholomorphic
there. Its Euclidean volume density has pluriharmonic
logarithm. Hence \eqref{sc:basic} and the convergence against the
bounded coordinate Gram matrices from Proposition~\ref{prop:metric}
give zero limiting scalar measure there.

Finally, at each axis point rescale a given weak limit along any
sequence of shrinking radii by an arbitrarily late diagonal as above.
Applying \eqref{sc:axis} on the rescaled balls gives density
$4\pi(1-\beta)$ there.
The limit is supported on the flat axis and is positive there.
Finite upper density at every axis point gives absolute continuity
by ball covering, and Euclidean differentiation on the axis gives
\eqref{sc:axis}. In the original metric all balls used in the
rescalings lie inside $B_{R_0}(p_i)$.
\end{proof}

\addtocontents{toc}{\protect\vspace{2pt}}
\section{Holomorphic separation and growth estimates for sections}\label{cp:growth}

We turn to Theorem~\ref{cp:positive}. In complex dimension one,
the Cheeger--Gromoll soul theorem and orientability leave the plane
and the cylinder as topological possibilities. A cylinder has two
ends, so the Cheeger--Gromoll splitting theorem would contradict
positive curvature. Uniformization and the Liouville
theorem for positive harmonic functions exclude the disc. Thus the
surface is $\C$. We henceforth assume
\begin{equation}\label{cp:assume}
 n\ge2,\quad m=2n,\quad \rho=\Ric(\omega)\ge0,\qquad
 \theta=\lim_{R\to\infty}\frac{\Vol B_R(o)}{\nu_m R^m}\ge\nu>0 .
\end{equation}
Throughout Sections~\ref{cp:growth}--\ref{cp:cones}, $X$ is a complete
noncompact K\"ahler manifold. We write $r=d(o,\cdot)$ and $B_R=B_R(o)$.
Constants $C$ in uniform estimates depend only on $n,\nu$.
We use $S=2\Lambda_\omega\rho$ and $\Delta=2\Lambda_\omega\ddc$.

\subsection{Domains with plurisubharmonic exhaustions}

\begin{proposition}\label{cp:domain}
Fix $R,v>0$ and $\Lambda\ge0$.
On a complete K\"ahler manifold of complex dimension $n$, suppose
$\Ric\ge-\Lambda R^{-2}g$ and $\Vol B_R(x)\ge v R^m$.
Given $0<\eta<1/2$, there are $a_0,c>0$ and $N$, depending only
on $n,\Lambda,v,\eta$, and a radius $a_0 R\le t<R/4$ at which a
holomorphic tuple $H:B_{2t}(x)\to\C^N$ has generic rank $n$,
$H(x)=0$, $|H|\le1$ and
\[
 |H(z)-H(w)|\ge c\quad
 (z,w\in\overline B_t(x),\ d(z,w)\ge\eta t).
\]
Moreover, for some $\tau=\tau(n,\Lambda,v)>0$ there is a connected
domain $\Omega$ which satisfies
\[
 B_{\tau R}(x)\subset\Omega\Subset B_R(x)
\]
and has a smooth nonnegative plurisubharmonic exhaustion.
\end{proposition}
\begin{proof}
By relative volume comparison every ball centered at $x$ of radius
$s\le R$ has volume at least $v' s^m$ for $v'=v'(n,\Lambda,v)>0$.
Use Theorem~\ref{thm:onecone} with $v',\eta$, and denote its constants
by $b,\delta,c,N$. Put $\kappa=(1+\Lambda)^{-1/2}$. There is a uniform
$\lambda>0$ such that some scale $s\in[\lambda R,\kappa R]$ at $x$ has
rescaled closed unit ball $\delta$-close to a cone ball. Indeed,
if this failed, rescale counterexamples to $R=1$ with no such
scale in $[1/j,\kappa]$. Pass to a noncollapsed pointed limit. At its
center choose a fixed scale in $(0,\kappa)$ at which the error is less
than $\delta/2$, by existence of a tangent cone. Convergence at that
fixed scale gives a contradiction. The Ricci bound in units of
$s$ is at least $-1$. Taking $t=bs$, $a_0=b\lambda$ proves the
separation assertion.

Use this argument with $\eta=1/4$ for the second assertion.
In units of $s$, the tuple $H$ of Theorem~\ref{thm:onecone} satisfies
$H(x)=0$ and $|H|\ge c$ on the sphere of radius $b$. On $B_b(x)$
its gradient is bounded in terms of $n,\Lambda,v$ by the harmonic gradient
estimate. Choose $0<a<b$ uniformly so that $|H|<c/4$ on $B_a(x)$.
The component through $x$ of $\{|H|<c/2\}$ in $B_b(x)$ is relatively
compact there. It has the exhaustion $-\log(1-4|H|^2/c^2)$.
Restoring scale gives $\tau=a\lambda$.
\end{proof}

Under \eqref{cp:assume} the volume ratio at infinity is independent
of the center. Bishop--Gromov volume comparison gives the hypotheses at every center
and scale with $\Lambda=0$, $v=\nu\nu_m$. Hence $\tau=\tau(n,\nu)$.
These domains can be chosen to exhaust $X$ by taking successive
radii with $\tau R_{j+1}>2R_j$. They can contain compact analytic
sets. Their role is to permit complete auxiliary K\"ahler metrics
for a scalar $\dbar$ problem. No compatibility of the tuples $H$
between consecutive radii is required.

\subsection{A potential for the trace of the Ricci form}
Bishop--Gromov volume comparison and Proposition~\ref{sc:massbound} with
$\Lambda=0$ give, with $C=C(n,\nu)$,
\begin{equation}\label{cp:mass}
 \nu\nu_m t^m\le\Vol B_t(x)\le\nu_m t^m,\qquad
 \int_{B_t(x)}S\,dV\le Ct^{m-2}\qquad(x\in X,\ t>0).
\end{equation}
The scalar bound in \eqref{cp:mass} also follows independently
of Appendix~\ref{sec:appendix} from \cite[Theorem~1.1, p.~1]{Xu}. Apply
that theorem to $t^{-2}g$ at $x$. The real dimension is $m=2n\ge4$,
the unit ball has volume at least $\nu\nu_m$ and the double ball
has nonnegative Ricci curvature. Rescaling the scalar curvature
integral back to $g$ supplies the factor $t^{m-2}$.
Let $G$ be the minimal positive Green function for $-\Delta$ normalized
to have unit pole mass. The Li--Yau heat kernel bound
\cite[Theorem~3.1(i), pp.~174--175]{LY} integrated in time and the
Cheng--Yau gradient estimate \cite{CY} give
$G(x,y)\le C d(x,y)^{2-m}$ and
$|d_xG(x,y)|\le C d(x,y)^{1-m}$. Define
\begin{equation}\label{cp:potential}
 u(x)=\int_X \big(G(o,y)-G(x,y)\big)S(y)\,dV_y,\qquad
 I(R)=\int_{B_R}G(o,y) S(y)\,dV_y .
\end{equation}
The constant part of the potential will also relate the scalar
measure of an asymptotic cone to $\int_X\rho^n$ in
Section~\ref{cp:cones}.

\begin{lemma}\label{cp:bmo}
The function $u$ is smooth, $\Delta u=S$, and
\[
 u(x)\le I(2+2r(x))+C\le C_X+C\log(2+r(x)),\qquad
 \av_B \exp(\epsilon|u-u_B|)\le C
\]
for all balls $B$, where $u_B$ is the average and
$\epsilon=\epsilon(n,\nu)>0$.
\end{lemma}
\begin{proof}
On a dyadic annulus of inner radius $t>2r(x)$ the contribution of
the difference is bounded by $Cr(x)/t$ by \eqref{cp:mass}. Tails
therefore converge locally uniformly and are harmonic away from
their sources. Local integrability at either pole and the Green
equation give the equation for $u$ and elliptic regularity gives
smoothness. Dropping the negative term on $B_{2+2r(x)}$ gives the
first bound. Each annulus outside $B_1$ contributes at most $C$
to $I$.

On $B=B_t(z)$, the average size of the nonconstant term from $2B$
is at most $Ct^{2-m}\int_{2B}S\,dV$, since
$\int_B G(x,y)\,dV_x\le Ct^2$ for $y\in 2B$. The oscillation due
to the exterior is bounded by $C\sum_{j\ge1}2^{-j}$ by comparing
points of $B$ to $z$ along radial segments. Apply the John--Nirenberg
inequality on doubling spaces \cite[Theorem~5.2, p.~14]{JN}.
\end{proof}

\subsection{Holomorphic sections of polynomial growth}
Let $L=K_X^{-1}$ with its natural metric $h$, so $\ii\Theta(h)=\rho$.
Put $h_0=h e^u$ and, for nonnegative integers $a,b$, set
\[
 E_{a,b}=K_X^a\otimes L^b,\qquad
 H_{a,b}=h^{-a}\otimes h_0^b,\qquad
 V_{a,b}(d)=\{s\in H^0(X,E_{a,b}): |s|_{H_{a,b}}\le C_s(2+r)^d\}.
\]
Here $d\ge0$. Although $E_{a,b}=L^{b-a}$, its metric
$H_{a,b}=h^{b-a}e^{bu}$ also depends on $b$.
The curvature of $h_0$ has zero trace, and the trace for $H_{a,b}$
is $-a\Lambda_\omega\rho\le0$. It follows that $\log|s|^2$ for
$s\ne0$ and $|s|^\alpha$ for every $\alpha>0$ are subharmonic,
with these metrics. This follows distributionally across the zeros
by the divisor formula and convex approximation. No potential for
the full Ricci form has been asserted.

\begin{proposition}\label{cp:dim}
For every $a,b,d$ as above,
\begin{equation}\label{cp:dimest}
                    \dim V_{a,b}(d)\le C(1+d)^n .
\end{equation}
For a tuple $s=(s_0,\ldots,s_n)$ in this space,
\begin{equation}\label{cp:jac}
 J(s)=s_0^{n+1}d(s_1/s_0)\wedge\cdots\wedge d(s_n/s_0)
 \in V_{1+(n+1)a,(n+1)b}((n+1)d).
\end{equation}
The alternating formula defines $J$ even when $s_0$ vanishes.
\end{proposition}
\begin{proof}
On a $k$-dimensional subspace take the Gram form
$Q_\sigma(s)=\int_X e^{-z}|s|^2\,dV$, $z=r^2/(4\sigma)$.
In a fixed basis, the volume upper bound and polynomial growth give
$\log\det Q_\sigma\le k(d+n)\log\sigma+O(1)$ for $\sigma\ge1$.
At some $\sigma$ the derivative in $\log\sigma$ is at most
$k(d+n+1)$. Differentiating under the integral and taking a
$Q_\sigma$-orthonormal basis $s_j$ there gives
\[
               \int_X z e^{-z}\sum_j |s_j|^2\,dV\le k(d+n+1).
\]
For each unit vector $s$, $P=\sigma^n e^{-z}|s|^2$ has integral
one in the metric $\sigma^{-1}g$, retaining the bundle metric.
The inequality $\Delta_{\sigma^{-1}g}P\ge-nP$ follows from
$\Delta_{\sigma^{-1}g} z\le n$ and logarithmic subharmonicity.
For the distributional calculation one may use
$\log(|s|^2+\delta)$ and the weak chain rule, then let
$\delta\downarrow0$. The mean value inequality gives $P\le C$.
Point evaluation has rank at most one, so the same bound applies
to $\sigma^n e^{-z}\sum |s_j|^2$. At least half the total mass is
in $z\le2(d+n+1)$, whose rescaled volume is at most $C(1+d)^n$.
This proves \eqref{cp:dimest}.

To see the extension in \eqref{cp:jac}, write $s_j=f_j e$ in a
local holomorphic frame $e$ of $E_{a,b}$. Then
\[
 J(s)=\left(\sum_{j=0}^n(-1)^j f_j\,df_0\wedge\cdots\wedge
          \widehat{df_j}\wedge\cdots\wedge df_n\right)
          \otimes e^{\otimes(n+1)} .
\]
This expression is holomorphic across $f_0=0$. Replacing the
differentials by the Chern covariant derivatives leaves the determinant
unchanged, since the added terms are multiples of its row of values.
The Bochner identity with nonpositive curvature trace and a cutoff in
$B_{2R}$ gives $\int_{B_R}|\nabla' s_j|^2\,dV\le C_s R^{m+2d-2}$
for $R\ge1$. H\"older's inequality on the $n$ derivative factors gives
\[
       \int_{B_R}|J|^{2/n}\,dV\le C_s R^{m-2+2d+2d/n}.
\]
Apply the mean value inequality to this subharmonic power using
the metric in \eqref{cp:jac}. The resulting exponent $(n+1)d-n$
at large radius suffices.
\end{proof}

\section{A uniform bound on vanishing orders}\label{cp:order}

\begin{theorem}\label{cp:mult}
Under \eqref{cp:assume}, for all $a,b,d$ and $0\ne s\in V_{a,b}(d)$,
\begin{equation}\label{cp:multest}
                  \sup_{x\in X}\ord_x s\le C(n,\nu)(1+b+d).
\end{equation}
In particular the bound for a holomorphic function of polynomial
growth of order $d$ is $C(n,\nu)(1+d)$.
\end{theorem}

\begin{proof}
Write $q=b-a$, $\ell=\log|s|_{h^q}^2$, $v_s=\ell+bu$ and
$M(t)=\sup_{B_t}v_s$. Since $M(t)\le 2d\log(2+t)+C_s$, there are
arbitrarily large powers $R$ of four for which
\[
                       M(4R)-M(R)\le 2d\log4+1 .
\]
Indeed the reverse strict inequality at all late powers contradicts
the upper bound upon summing. We will use only these radii.

For $\delta>0$ apply the weak Harnack inequality \cite{SC} on
$B_{4R}$ to the smooth nonnegative superharmonic function
\[
 w_\delta=\log\frac{\exp M(4R)+\delta}{e^{v_s}+\delta}.
\]
Indeed $e^{v_s}$ is smooth, and $t\mapsto\log(e^t+\delta)$ is
increasing and convex. We have
$\av_{B_R}w_\delta\le C\inf_{B_R}w_\delta
 \le C(M(4R)-M(R))$.
As $\delta\downarrow0$ the functions increase to $M(4R)-v_s$.
By monotone convergence, for
$\ell_R=\ell-M(4R)+b u_{B_R}$, Lemma~\ref{cp:bmo} gives
\begin{equation}\label{cp:ell}
 \av_{B_R}|\ell_R|\le C(1+d+b),\qquad
 \av_{B_R}\exp\big(\epsilon\ell_R/(1+b)\big)\le C .
\end{equation}
The second inequality uses $\ell_R\le b(u_{B_R}-u)$.
Here and below averages use Riemannian volume.

Take the domain of Proposition~\ref{cp:domain} for $B_R$ and put
\[
 T=A(1+b+d),\qquad y_\delta=T^{-1}\log(e^{\ell_R}+\delta),
 \quad 0<\delta\le1 .
\]
Choose smooth convex $\gamma$ with $1\le\gamma'\le3$, linear at
either end with left slope one, and $\gamma''\ge c_0>0$ on
$[-2,-1]$. Let $\chi$ increase smoothly from zero to one across
this interval, constant on either side. Set $\Gamma_\delta=\gamma(y_\delta)$.
Use the canonical identification of scalar functions with $L$-valued
$(n,0)$-forms. Give $L$ the metric $h e^{-\Gamma_\delta}$.
Its curvature satisfies
\[
 P_\delta=\rho+\ddc\Gamma_\delta
 \ge(1-3q_+/T)\rho+
      \gamma''(y_\delta)\ii\partial y_\delta\wedge\dbar y_\delta ,
 \qquad q_+=\max(q,0).
\]
Indeed away from zeros $\ddc\ell_R=-q\rho$, and the regularization
is a convex function of $\ell_R$ with derivative between zero and
one before division by $T$. The inequality extends by smoothness.
Choose $A\ge6$. For every $(1,0)$ vector $\xi$ the datum obeys
\[
 |\dbar\chi(y_\delta)(\bar\xi)|^2
 \le C\,\mathbf 1_{\{-2\le y_\delta\le-1\}}P_\delta[\xi,\bar\xi],
\]
where brackets denote the associated Hermitian form. This gives the
dual curvature bound even in null directions.

The smooth nonnegative plurisubharmonic exhaustion $\psi$ makes
$\omega+\ddc\psi^2$ complete on $\Omega$, since it controls the
length of $d\psi$. For fixed $R$ and $\delta>0$ the datum and weight
are smooth on a neighborhood of $\overline\Omega$. In the top form
identification the density of the top degree factor is unchanged,
and the auxiliary metric dominates $\omega$ on tangent vectors.
Thus the datum is also square integrable for this metric.
The semipositive $L^2$ theorem for top forms
\cite[Chapter~VIII, Theorem~6.1]{Dem} gives
\begin{equation}\label{cp:l2}
 \dbar H_\delta=\dbar\chi(y_\delta),\qquad
 \int_\Omega |H_\delta|^2 e^{-\Gamma_\delta}\,dV
 \le C\Vol(B_R)\frac{1+b+d}{T}.
\end{equation}
For clarity, in degree one this estimate also follows directly from
the Bochner--Kodaira inequality on the auxiliary complete metric.
The squared pairing of the closed datum with a compactly supported
test form is bounded by its integrated dual curvature norm times the
curvature integral of the test form. The latter is bounded by the
sum of the two Dolbeault graph energies. On the complete metric,
density of compactly supported smooth forms in the graph norm
extends the estimate to the common domain. Projecting a test form
onto $\ker\dbar$ preserves the pairing and its $\dbar^*$, since the
orthogonal complement lies in $\ker\dbar^*$. Riesz representation
on the closure of the adjoint range gives the solution.
Here the top-form density is independent of the auxiliary base
metric. For degree $(n,1)$ the inverse curvature expression is the
dual form on the datum above, as is seen by diagonalizing relative
to that metric. The weight is bounded on the transition, which
lies in $\{\ell_R\le-T\}$. Its volume is bounded by
\eqref{cp:ell}. These facts give \eqref{cp:l2}.

Fix $R,T$ and let $\delta\downarrow0$. For fixed $T$, $e^{-\Gamma_{\delta'}}\le e^{-\Gamma_\delta}$
for $\delta'\ge\delta$. Weak compactness for each earlier weight,
a diagonal extraction and monotone convergence give the same bound
for a solution $H$ at $y=\ell_R/T$. The cutoffs converge in
distributions, with value zero near the zero set. The function
$F=\chi(y)-H$ is holomorphic. Taking $3/T\le\epsilon/(1+b)$ gives
$\int_\Omega e^{\gamma(y)}\,dV\le C\Vol(B_R)$ by \eqref{cp:ell}.
Thus Cauchy--Schwarz and \eqref{cp:l2} yield
\[
 \int_\Omega |1-F|\,dV\le C(A^{-1}+A^{-1/2})\Vol(B_R).
\]
The mean value inequality on balls of radius $\tau R/4$ centered
in $B_{\tau R/2}$ gives $|F|\ge1/2$ there after a uniform choice
of $A$. Near a zero in this inner ball $H=-F$. The left slope
of $\gamma$ now gives local integrability of $|s|_{h^q}^{-2/T}$.
At a zero of order $k$ the norm is at most $C_x|z|^k$ in centered
coordinates, so $k<nT$. The selected inner balls exhaust $X$.
\end{proof}

\subsection{Interpolation of first jets}
From here through the end of Section~\ref{cp:finite} we assume
$\rho>0$ as in Theorem~\ref{cp:positive}.

\begin{proposition}\label{cp:interp}
Let $F\subset X$ be a finite set. For every sufficiently large
integer $p$ there is a $d\ge0$ such that sections in $V_{0,p}(d)$
realize arbitrary first jets of $L^p$ at the points of $F$.
In particular, at each $x\in X$ there is a tuple
$s_0,\ldots,s_n\in V_{0,p}(d)$ with $J(s_0,\ldots,s_n)(x)\ne0$,
and quotients of sections of the same power separate any two points.
\end{proposition}
\begin{proof}
Choose disjoint relatively compact coordinate balls centered at the
points of $F$, with coordinates $z_j$ vanishing at their centers.
On each ball choose a cutoff $0\le\chi_j\le1$ equal to one near the
center. Multiply local holomorphic sections with the prescribed
jets by these cutoffs and denote the resulting sum by $\sigma$.

Identify $L^p$ with $K_X\otimes L^{p+1}$. To solve
$\dbar H_\delta=\dbar\sigma$ on the complete manifold $X$, give
$L^{p+1}$ the metric $h^{p+1}e^{-\varphi_\delta}$, where
\[
 \varphi_\delta=(n+1)\sum_j\chi_j\log(|z_j|^2+\delta),
 \qquad 0<\delta\le1 .
\]
The negative part of $\ddc\varphi_\delta$ is supported on fixed
compact annuli and bounded there independently of $\delta$. Since
$\rho$ is positive definite, for all sufficiently large $p$ the
curvature $(p+1)\rho+\ddc\varphi_\delta$ is positive on $X$ and
dominates $\omega$ on the annuli supporting $\dbar\sigma$.
The top form estimate used in \eqref{cp:l2} gives
\[
   \int_X |H_\delta|_{h^p}^2 e^{-\varphi_\delta}\,dV
       \le C_{\sigma,p}
\]
uniformly in $\delta$. Weak compactness for each fixed earlier
weight and monotone convergence give a solution $H$ with the same
bound for the limiting weight. It is holomorphic near each center.
Square integrability against $|z_j|^{-2(n+1)}$ forces its constant
and linear terms to vanish. Thus $s=\sigma-H$ has the prescribed
jets and is square integrable with respect to $h^p$.

By Lemma~\ref{cp:bmo}, $e^{pu}\le C_{X,p}(2+r)^{Cp}$.
The mean value inequality for the subharmonic function
$|s|_{h_0^p}^2=e^{pu}|s|_{h^p}^2$ on unit balls and
\eqref{cp:mass} give $|s|_{h_0^p}^2\le C_{s,p}(2+r)^{Cp}$.
Hence $d=Cp/2$ works independently of the prescribed jets.
In a local frame, prescribing the jets of $1,z_1,\ldots,z_n$ at
one point gives the Jacobian assertion by \eqref{cp:jac}.
At two points prescribe a denominator nonzero at both and a
numerator vanishing at just one of them.
\end{proof}

\section{A projective model and its boundary}\label{cp:boundary}
We first embed a dense open subset of $X$ into a smooth projective
variety $Y$. By studying integrable twisted bicanonical sections
we show that the complement of its image is a finite union of
prime divisors. These divisors will be used in Section~\ref{cp:finite}.

\subsection{The field of quotients}
Let $\mathcal K$ consist of quotients of polynomial growth sections
of the same bidegree, with nonzero denominator. Products of sections
add the two indices and the growth exponents. Clearing denominators
shows that $\mathcal K$ is a field. By Proposition~\ref{cp:interp}
it contains $n$ functions $f_1,\ldots,f_n$ with independent
differentials at one point. They are algebraically independent.
If $u_1,\ldots,u_l\in\mathcal K$ are linearly independent over
$\C(f_1,\ldots,f_n)$, multiply them by the monomials of degree at
most $k$ in the $f_j$. Use one common denominator for the $u_i$
and the $k$th power of a common denominator for the $f_j$.
Proposition~\ref{cp:dim} gives
\[
 l\binom{k+n}{n}\le C(1+k d_0+d_l)^n .
\]
Here $d_0$ depends only on the fixed representations of the $f_j$,
and $d_l$ is independent of $k$. Letting $k\to\infty$ bounds $l$
independently of the chosen independent set. Thus $\mathcal K$ is a
finite extension of $\C(f_1,\ldots,f_n)$. The argument works for
any such tuple of coordinates. Normalize $\PP^n$ in $\mathcal K$
and resolve to obtain a smooth projective model $Y$.

Fix a very ample line bundle $A$ on $Y$ with embedding coordinates
$Z_0,\ldots,Z_N$. Represent all $Z_j/Z_0$ as $s_j/s_0$ with the same
bidegree $(a,b)$ and a common growth exponent. Multiply all $s_j$
by a sufficiently high power of a nonzero section given by interpolation if necessary so that
$b-a\ge1$. Each $f_j$ is a rational expression in the ratios
$s_k/s_0$, which generate $\mathcal K$. Away from the denominators
the chain rule and $df_1\wedge\cdots\wedge df_n\not\equiv0$ show
that some $n$ of these ratios have generically independent
differentials. Reorder them so that \eqref{cp:jac} gives
$J=J(s_0,\ldots,s_n)\not\equiv0$. Put
\[
                  T=s_0 J,\qquad V=X\setminus Z(T).
\]
By \eqref{cp:jac}, $T$ is a nonzero section of $L^{(n+2)(b-a)-1}$,
a positive power of $L$.
The ratios define a local biholomorphism $\Phi:V\to Y$ because
the defining relations of $Y$ hold and the differential has full
rank. Two distinct points with the same image could be separated
by a quotient regular at both points, by Proposition~\ref{cp:interp}.
In the two local inverse branches it gives the same rational germ
on $Y$, a contradiction. Hence $\Phi$ identifies $V$ with an open
set $U\subset Y$ in the ordinary topology.

There is an increasing exhaustion of $V$ by relatively compact
Stein open sets. Indeed on the intersection with a domain from
Proposition~\ref{cp:domain} add
\begin{equation}\label{cp:exh}
             -\log |T|^2+\log\Big(1+\sum_{j>0}|s_j/s_0|^2\Big)
\end{equation}
to its exhaustion, using the original power of $h$ in the first
term. That term is plurisubharmonic on $V$, is bounded below on
the intersection and diverges at the removed divisor. The second
term is nonnegative and strictly plurisubharmonic by full rank.
Use the Levi problem for strictly plurisubharmonic exhaustions and
take relatively compact Stein sublevels containing successive compact
sets and the previous closure. The same reasoning applies after
multiplying $T$ by any additional nonzero section of a nonnegative
power of $L$ of polynomial growth in its recorded bidegree.
Completeness is needed on $X$ for interpolation, never on $V$.

\subsection{Integrable twisted bicanonical sections}
For $d\ge n+1$ integral put $B_d=2K_Y+2dA$, using additive notation.
Give $A$ the metric induced by the chosen embedding. On any open
set we use the norm $\int|F|\,dV$ for sections of $B_d$. The
bicanonical factor makes this density independent of the choice
of base metric. Write $H^0_{(1)}$ for this space of integrable
holomorphic sections.

\begin{lemma}\label{cp:bican}
The space $H^0_{(1)}(U,B_d)$ is finite dimensional, and each of its
members is the restriction of a rational section on $Y$. The same
holds on every connected open set in $Y$ containing $U$.
\end{lemma}
\begin{proof}
Pull $F$ back by $\Phi$ and use $Z_j\mapsto s_j$ on $V$ to get
a section $F'$ of $2K_X+2d E_{a,b}$. On $V$ the ratio of squared
metrics on the hyperplane bundle is $\sum_j|s_j|^2_{H_{a,b}}$.
Consequently
\[
 \int_{V\cap B_R}|F'|\,dV
 \le \sup_{V\cap B_R}\Big(\sum_j |s_j|_{H_{a,b}}^2\Big)^d
                         \int_U |F|\,dV_Y .
\]
Near a smooth point of the reduced divisor $Z(T)$ local integrability
permits at most a simple pole. Indeed the absolute circle mean in
a transverse coordinate is at least the absolute value of any
Laurent coefficient times the corresponding power of the radius.
Fubini's theorem eliminates all powers at most $-2$ on almost all slices,
and holomorphic dependence eliminates them on every slice.
Thus $G_F=TF'$ extends across this locus, and then across its
codimension at least two complement by the Hartogs extension theorem. The displayed
integral and the polynomial growth of $T$ give a polynomial integral
bound with exponent independent of $F$. The mean value inequality
for $|G_F|$ and \eqref{cp:dimest} give finite dimensionality.

For $\zeta=\bigwedge_{j=1}^n d(Z_j/Z_0)$, pullback gives
\begin{equation}\label{cp:rat}
 \Phi^*\left(\frac{F}{\zeta^2 Z_0^{2d}}\right)
             =\frac{G_F}{T J^2 s_0^{2d-2(n+1)}} .
\end{equation}
The bidegrees on the right agree by \eqref{cp:jac}, including the
two canonical factors. This quotient belongs to $\mathcal K=\C(Y)$.
The assertions on a larger open set follow by restriction and the
identity theorem.
\end{proof}

\subsection{The complement as a union of prime divisors}
\begin{lemma}\label{cp:poles}
Let $U$ be a nonempty connected open subset of a smooth projective
variety $Y$ of dimension $n\ge2$. Suppose $U$ is exhausted by relatively compact Stein
open sets and the two conclusions of Lemma~\ref{cp:bican} on $U$
hold for every sufficiently large $d$. Then $Y\setminus U$ is the
union of finitely many prime divisors, possibly empty.
\end{lemma}
\begin{proof}
Put $r_0=n-1$, $k=3$. Fix one $d\ge k(r_0+1)$ so large that $B_d$
is globally generated, $K_Y+(2d-kr_0)A$ is ample and the assumed
conclusions hold. Consider a smooth connected complete intersection
curve $C$ cut out transversely by $r_0$ sections of $kA$. Denote the
tuple by $\sigma$ and scale it to have $|\sigma|\le e^{-2}$.
We claim that every $f\in H^0_{(1)}(C\cap U,B_d|_C)$ extends to a
member of $H^0_{(1)}(U,B_d)$. All norms on the curve in this argument
use fixed smooth ambient bundle metrics and the induced volume.
We restrict the ambient bundle to $C$.

Let $N_f$ be the curve norm. For successive Stein open sets
$W\Subset W'\Subset U$, Cartan's theorem B on $W'$ gives a
holomorphic extension on $W'$ and hence an integrable extension on
$W$. Denote the infimum of extension norms on $W$ by $m_W$.
Given any such extension $F$ on $W$, fix generating global sections
$b_\mu$ of $B_d$ and set
\[
        D_\delta=\Big(|F|^2+\delta\sum_\mu|b_\mu|^2\Big)^{1/2},
        \qquad \delta>0 .
\]
Use compatible metrics on $K_Y,A$ and their tensor products. Divide
the metric on $M=K_Y+2dA$ by $D_\delta$. Its local weight is
\[
 \tfrac12\log\Big(|F_{\loc}|^2+\delta\sum_\mu |b_{\mu,\loc}|^2\Big)
                      +d\phi_A ,
\]
where $e^{-\phi_A}$ is the metric on $A$. Writing $\alpha=\ii\Theta(A)$,
the curvature is at least $d\alpha$. Adding
$r_0\ddc\log|\sigma|^2$ leaves a lower bound
$(d-kr_0)\alpha\ge k\alpha$.

Apply \cite[Theorem~4.1]{OT} on $W$ with coefficient line $M$,
defining bundle $(kA)^{\oplus r_0}$ and auxiliary function equal
to two. The curvature and size conditions have just been checked.
Here $K_Y+M=B_d$. The norm of $\Lambda^{r_0}d\sigma$ has a positive
lower bound along the compact curve and $D_\delta\ge|f|$ on $C\cap W$.
The factor $|\sigma|^{2r_0}(-\log|\sigma|)^2$ is bounded above.
The extension theorem thus gives an extension $G_\delta$ with
\[
 \int_W |G_\delta|^2/D_\delta\,dV_Y\le C_C N_f,\qquad
 m_W^2\le \|G_\delta\|_1^2
 \le C_C N_f\big(\|F\|_1+C'\sqrt\delta\big).
\]
The last inequality is Cauchy--Schwarz. The constants are independent
of $W,F,\delta$. Let $\delta\downarrow0$ and take the infimum over
$F$. Thus $m_W\le C_C N_f$ also when $m_W=0$. Locally uniform
subsequential convergence of nearly minimizing extensions on the
exhaustion follows from local holomorphic estimates. Fatou's lemma proves
the claim on $U$.

Let $P$ be the union of the polar divisors of the rational extensions
of a basis of $H^0_{(1)}(U,B_d)$. Then $P\subset Y\setminus U$.
Suppose $y\in Y\setminus(U\cup P)$ and choose $x\in U$. We can take a
curve as above through both $x$ and $y$. In the very ample embedding
cubics vanishing at both points have no other base points, and give
independent differentials there by multiplying a linear form vanishing
at one point by the square of a form vanishing at the other. Apply
Bertini successively and connectedness of ample sections.

By adjunction $B_d|_C-K_C$ has positive degree, hence
$H^1(C,B_d|_C)=0$. The exact sequence for adding the point $y$ gives
a meromorphic section of $B_d|_C$ with a genuine simple pole at $y$
and no other poles. It is integrable on $C\cap U$, since a simple
pole on a smooth curve is locally $L^1$. Its extension gives a
rational section on $Y$ regular at $y$. As $x\in C\cap U$, the
curve is contained in no polar divisor of the extension. The
restriction therefore makes sense meromorphically on $C$ and agrees
with the prescribed section near $x$, hence on the whole curve.
This contradicts the pole at $y$. The argument does
not require $y$ to be in the closure of $C\cap U$.
\end{proof}

Applying the lemma to $\Phi(V)$ gives the fixed list
$D_1,\ldots,D_h$ of boundary divisors on $Y$. It remains to construct
a projective model containing all of $X$.

\section{Finitely many sections and projective compactification}\label{cp:finite}

\subsection{Log discrepancies of divisorial valuations}
For $x\in X$ let $v_x$ be the order at $x$ restricted to
$\mathcal K^*$, with the order of a quotient given by subtraction.
This is a valuation because the associated graded ring of the local
ring of the smooth manifold at $x$ is a polynomial ring.

\begin{lemma}\label{cp:discrep}
Each $v_x$ is a primitive divisorial valuation. Writing $A_x$ for
its log discrepancy over the fixed smooth $Y$, the vectors
\[
                    (A_x,v_x(D_1),\ldots,v_x(D_h))
\]
take only finitely many values on $X$.
\end{lemma}
\begin{proof}
Take polynomial growth sections of one $L^p$ giving local coordinates
by ratios at $x$. Normalize $\PP^n$ in the finite extension
$\mathcal K$ of the field of these coordinates. The coordinate map
lifts locally to the normalization. Indeed a finite set of integral
generators on an affine chart defines meromorphic germs at $x$
satisfying monic equations with holomorphic coefficients. They are
holomorphic by normality and obey all the relations. Composing with
the coordinate inverse gives a holomorphic section of the finite
projection locally over the base. Its graph is a closed analytic
subset of dimension $n$ in the preimage. The normal germ there is
irreducible of the same dimension and therefore equals the graph.
The point upstairs is smooth, with the given identification of all
field germs. Blowing up that point realizes $v_x$ with multiplicity
one.

If $\zeta$ is a rational volume form regular and nonvanishing near
the generic point of the center on $Y$, denote by $\zeta_X$ its
expression in the field coordinates on $X$. On a common resolution
the order of the pulled back form along this valuation equals
$A_x-1$ from $Y$ and $\ord_x\zeta_X+n-1$ from the local blowup. Thus
\begin{equation}\label{cp:disc}
                         A_x=n+\ord_x\zeta_X .
\end{equation}
Cover $Y$ by finitely many algebraic charts on which wedges of
differentials of rational coordinates give such frames and the
$D_\lambda$ are principal. These charts can be taken from affine
projections nonsingular on the indicated open sets. Express the
coordinates as $b_j/b_0$ using a common bidegree. Then
$\zeta_X=J(b)/b_0^{n+1}$. Theorem~\ref{cp:mult} and
Proposition~\ref{cp:dim} bound the numerator order uniformly.
The order of the denominator is nonnegative. Similarly use the
numerators of the finitely many local defining functions for the
$D_\lambda$ to bound $v_x(D_\lambda)$. These integers are nonnegative
and $1\le A_x\le A_*$ for some finite $A_*$.
\end{proof}

\subsection{Vanishing orders on jet schemes}
Take any $t\in V_{0,p}(d)$. With the notation just used,
\[
              t\zeta_X^p=\frac{tJ(b)^p}{b_0^{(n+1)p}}\in\mathcal K .
\]
The numerator has the bidegree of the denominator plus $(p,p)$.
Tensor the denominator with the identity in $K_X^p\otimes L^p$.
Its squared norm $e^{pu}$ has polynomial growth by Lemma~\ref{cp:bmo}.
This also proves the same assertion for a section of bidegree
$(a,b)$ with $q=b-a\ge0$ multiplied by $\zeta_X^q$, using the
identity in bidegree $(b,b)$. In particular, for
$t_0,\ldots,t_n\in V_{0,p}(d)$ with $p\ge1$, a nonzero Jacobian
$J=J(t_0,\ldots,t_n)$ defines a rational section $J_Y$ of $-qK_Y$
with $q=(n+1)p-1$.
It is regular on $U$ since there the field identification is a
biholomorphism. Choose a divisor $P_J=\sum m_{J\lambda}D_\lambda$
clearing its poles, so $\widehat J=J_Y\sigma_{P_J}$ is regular.
In a frame with $J_Y=f\zeta^{-q}$, the coefficient corresponds to
$J\zeta_X^q$. Thus
\begin{equation}\label{cp:jetorder}
 v_x(\widehat J)=\ord_x J + q(A_x-n)+
                          \sum_\lambda m_{J\lambda}v_x(D_\lambda).
\end{equation}
Here the value of a regular section uses a frame nonvanishing at
the generic point of the center. Fix one of the vectors
$(a,\delta_1,\ldots,\delta_h)$ in Lemma~\ref{cp:discrep}. For each
tuple with $J\not\equiv0$ put
\[
 k_J=1+q(a-n)+\sum_{\lambda=1}^h m_{J\lambda}\delta_\lambda,
 \qquad \ell_J=\max\{0,k_J-1\}.
\]
At points $x$ with this vector, \eqref{cp:jetorder} gives
$J(x)=0$ if and only if $v_x(\widehat J)\ge k_J$.

Let $Y_\ell$ be the scheme of $\ell$-jets of arcs in $Y$ and
$\pi_{\ell,s}\colon Y_\ell\to Y_s$ the truncation for $s\le\ell$.
Since $Y$ is smooth, $\dim Y_\ell=n(\ell+1)$ and the successive
truncations are affine space bundles. For $k_J>0$ and $\ell\ge k_J-1$
define
\[
 C_{J,\ell}=\{\gamma\in Y_\ell:
                       \gamma^*\widehat J\equiv0\pmod{t^{k_J}}\}.
\]
In a local frame the first $k_J$ coefficients must vanish. These
equations define a closed subset independent of the frame. For
$k_J\le0$ set $C_{J,\ell}=Y_\ell$. In both cases
$C_{J,\ell}=\pi_{\ell,\ell_J}^{-1}(C_{J,\ell_J})$ for
$\ell\ge\ell_J$. We need no uniform bound on $\ell_J$.

\begin{lemma}\label{cp:jet}
Each $v_x$ determines irreducible closed subsets $Z_\ell(v_x)\subset
Y_\ell$ of codimension at most $A_x$, with
$\pi_{\ell,s}\colon Z_\ell(v_x)\to Z_s(v_x)$ dominant for $s\le\ell$.
For $x$ with the fixed vector and $\ell\ge\ell_J$,
\[
             v_x(\widehat J)\ge k_J
             \quad\Longleftrightarrow\quad
             Z_\ell(v_x)\subset C_{J,\ell}.
\]
\end{lemma}
\begin{proof}
Realize $v_x=\ord_F$ on a smooth birational model $\pi:W\to Y$.
Define $Z_\ell(v_x)$ as the closure in $Y_\ell$ of the images
of the $\ell$-jets of arcs on $W$ transverse to $F$ at points
of a fixed dense Zariski open subset of $F_{\sm}$. Shrinking this
open subset does not change the closures at any level. Nor do they
depend on the choice of model. Indeed two smooth models realizing
the same valuation are isomorphic over $Y$ near the generic points
of the corresponding divisors, as their local rings there are the
same valuation ring. Transverse arcs over this common open set
therefore give the same images. For $\ell\ge1$ the source jets form
an open subset of an irreducible subvariety of codimension one. They lift
to all higher orders, which gives dominance under truncation.
For each fixed $\widehat J$, a general transverse arc computes
$v_x(\widehat J)$. The vanishing of the first $k_J$ coefficients,
when $k_J>0$, is a closed condition, so it holds on $Z_\ell(v_x)$
exactly when it holds for a general such arc.

Along a general transverse arc $\gamma$ the Jacobian of $\pi$ has
order $A_x-1$. A tangent vector to the space of $\ell$-jets is
represented in local coordinates by a vector over
$\C[t]/(t^{\ell+1})$. The differential of the induced map on jets
acts by $d\pi(\gamma(t))$ modulo $t^{\ell+1}$. If its elementary
divisors over $\C[[t]]$ have orders $\alpha_j$, the kernel has
dimension $\sum_j\min(\alpha_j,\ell+1)\le\sum_j\alpha_j=A_x-1$.
Restricting to transverse jets loses at most one further dimension
in rank.
The claimed bound follows and also holds in degree zero by truncation.
\end{proof}

\begin{proposition}\label{cp:select}
There are finitely many tuples $t^\alpha=(t^\alpha_0,\ldots,t^\alpha_n)$
with $t^\alpha_j\in V_{0,p_\alpha}(d_\alpha)$, $p_\alpha\ge1$, such that
\[
                      X=\bigcup_\alpha\{J(t^\alpha)\ne0\}.
\]
\end{proposition}
\begin{proof}
Fix a vector as above. For an irreducible closed subset
$T\subset Y_\ell$, consider the set
\[
 X(T)=\{x\in X:(A_x,v_x(D_1),\ldots,v_x(D_h))
       =(a,\delta_1,\ldots,\delta_h),\ Z_\ell(v_x)\subset T\}.
\]
We prove that finitely many sets $\{J\ne0\}$ cover $X(T)$ by
descending induction on $c=\operatorname{codim}_{Y_\ell}T$, allowing
$\ell$ to vary. For $c>A_*$ the set $X(T)$ is empty by
Lemma~\ref{cp:jet}.

Suppose $X(T)\ne\varnothing$. Choose $x_0\in X(T)$ and, by
Proposition~\ref{cp:interp}, a tuple with $J(x_0)\ne0$. In this case
\eqref{cp:jetorder} gives $k_J=1+v_{x_0}(\widehat J)\ge1$,
since $\widehat J$ is regular. Put $s=\max\{\ell,\ell_J\}$ and
$T'=\pi_{s,\ell}^{-1}(T)$.
Then $T'$ is irreducible of codimension $c$ in $Y_s$. By
Lemma~\ref{cp:jet}, $Z_s(v_{x_0})$ is contained in $T'$ and
is not contained in $C_{J,s}$. Hence every irreducible component
$T_\alpha$ of $T'\cap C_{J,s}$ has codimension greater than $c$.
For $x\in X(T)$ with $J(x)=0$, the irreducible set $Z_s(v_x)$
lies in one of these components. Thus
\[
 X(T)\subset \{J\ne0\}\cup\bigcup_\alpha X(T_\alpha).
\]
There are only finitely many components, so the induction hypothesis
proves the assertion. Take $T=Y_0$ and then the union over the
finitely many vectors of Lemma~\ref{cp:discrep}.
\end{proof}

\subsection{A finite family of algebraic charts}

\begin{proof}[Proof of Theorem~\ref{cp:positive}]
Take the tuples $t^\alpha$ of Proposition~\ref{cp:select} and put
$J_\alpha=J(t^\alpha)$. Choose a common multiple $p$ of the $p_\alpha$.
For each $\alpha$ take all monomials of degree $p/p_\alpha$ in
the entries of $t^\alpha$. Together these sections of $L^p$ define
a projective map on $X$ without base points. At every point
one tuple has nonzero Jacobian. Dividing by a pure power of a
nonvanishing coordinate of that tuple recovers all its coordinate
ratios, so the map has full rank everywhere.

Since $X$ is connected, the Zariski closure of the image is
irreducible. Its dimension is at most $n$ since its coordinate
ratios belong to $\mathcal K$, and at least $n$ by the rank
of the map. Normalize in $\mathcal K$, a finite extension of its function
field. As in Lemma~\ref{cp:discrep}, the integral generators
are meromorphic functions satisfying monic equations with holomorphic
coefficients. Normality makes them holomorphic, giving a lift to the
normalization. Locally choose $n$ independent ratios.
Composing with their inverse exhibits the lifted image as a section
of the corresponding local projection. The section is a closed
analytic graph over a small coordinate domain in the preimage, of the
full dimension of the normal target. Local irreducibility therefore
makes the lift an open immersion locally, with smooth image.
All rational functions agree with the designated field germs by the
construction of the lift. Separation by quotients as in
Section~\ref{cp:boundary} gives injectivity. Resolving the target
away from its smooth locus gives an open embedding
$\Psi:X\to Y'$ into a smooth projective model of $\mathcal K$.

For the Zariski assertion use the finite cover by nonempty sets
\[
                 V_{\alpha j}=\{t^\alpha_j J_\alpha\ne0\}.
\]
Each is the complement in $X$ of a proper analytic subset and is
connected. Formula \eqref{cp:exh} with $T=t_j^\alpha J_\alpha$
and ratios $t_i^\alpha/t_j^\alpha$ gives a Stein exhaustion
on that set using the domains of Proposition~\ref{cp:domain}.
Choose very ample coordinates on $Y'$ and express their ratios by
common denominators as before. On the smaller open set obtained by
also removing the zeros of the first coordinate section and the
corresponding nonzero Jacobian, the coordinate map agrees with
$\Psi$ by the field identification. Apply Lemma~\ref{cp:bican}
with $T$ the product of all the removed factors, including
$t_j^\alpha J_\alpha$. The conclusions extend by restriction
and the identity theorem to $\Psi(V_{\alpha j})$. By
Lemma~\ref{cp:poles} each of these images is Zariski open and so
is their union $\Psi(X)$.
\end{proof}

\section{Scalar curvature at infinity and the top power of the Ricci form}\label{cp:cones}

We return to the assumptions of \eqref{cp:assume}, allowing $\rho\ge0$.
The intrinsic measure of Section~\ref{sec:realcontrast} enters a
quantitative version of the bound for $\int_X\rho^n$. We use the same
scalar potential that controlled vanishing orders. If one uses
\cite[Theorem~1.1, p.~1]{Xu} for \eqref{cp:mass}, the estimates
$\int_X\rho^n\le C(n,\nu)\lambda_X^n$ and $\lambda_X\le C(n,\nu)$
require neither holomorphic approximation on cones nor a projective
compactification. The comparison with the cone masses uses the
convergence of the scalar measures.

\begin{theorem}\label{cp:top}
Assume \eqref{cp:assume}. Put
\[
 \lambda_X=\limsup_{R\to\infty}\frac{I(R)}{\log R},\qquad
 M(C)=\mathsf S_C(B_1(o_C)),
\]
where $I$ is as in \eqref{cp:potential} and $C$ ranges over the
metric tangent cones at infinity of $X$. Then
\begin{equation}\label{cp:topbound}
 \int_X \rho^n\ \le\ C(n,\nu)\lambda_X^n,\qquad
 0\le\lambda_X\le
             \sup_C \frac{M(C)}{m\nu_m\theta}\le C(n,\nu).
\end{equation}
In particular, if $\rho$ is positive definite at one point, at least
one tangent cone at infinity has nonzero scalar measure.
\end{theorem}

\begin{proof}
By \eqref{cp:mass} and the upper bound for the Green function, $\lambda_X\le C(n,\nu)$.
For each $\epsilon>0$ Lemma~\ref{cp:bmo} gives
$u\le C_{X,\epsilon}+(\lambda_X+\epsilon)\log(2+r)$.
For the original metric $h^p$ on $L^p$, let $B_p$ denote the
Bergman function of the square integrable holomorphic sections.
Their $h_0^p$ norms have growth exponent $p(\lambda_X+\epsilon)/2$
by the mean value inequality on unit balls. Thus
\[
 \int_X B_p\,dV=\dim H^0_{(2)}(X,L^p,h^p)
            \le C(n,\nu)\big(1+p(\lambda_X+\epsilon)\big)^n
\]
by \eqref{cp:dimest}.

At a point $x$ with $\rho(x)>0$, choose coordinates unitary at $x$
and a frame $e$ of $L$ such that
$-\log|e|_h^2=\sum \lambda_j |z_j|^2+O_x(|z|^3)$, $\lambda_j>0$.
Shrink inside the positive locus so the weight dominates half its
quadratic part and the volume density is bounded by a dimensional
constant. Cut off $e^p$ there. Using $L^p=K_X\otimes L^{p+1}$,
correct the $\dbar$ error on the complete manifold $X$ by the
semipositive $L^2$ estimate for top forms
\cite[Chapter~VIII, Theorem~6.1]{Dem} with coefficient metric $h^{p+1}$
and a regularized cutoff pole $n\chi\log(|z|^2+\delta)$. Here $\chi$
is one near $x$ and supported in the coordinate ball. On a fixed
annulus containing the cutoff derivatives the weight of $e$ has a
positive minimum and the curvature dominates $c_xp\,\omega$ for
large $p$, uniformly in $0<\delta\le1$. Elsewhere the curvature
is semipositive and the datum vanishes. Passing to the limit as
$\delta\downarrow0$ gives a correction vanishing at $x$ with
squared norm $O_x(e^{-c'_xp})$ in $h^p$. The cut-off section
has squared norm at most $C_n p^{-n}/\prod_j\lambda_j$ by Gaussian
integration. The extremal characterization of $B_p$ yields
\[
             \liminf_{p\to\infty}p^{-n}B_p(x)
                      \ge c_n\frac{\rho^n}{dV}(x).
\]
At a degenerate point the right side is zero. Fatou's lemma and then
$\epsilon\downarrow0$ give the first inequality of \eqref{cp:topbound}.
In particular $\int_X\rho^n<\infty$ follows already at this stage.

To estimate $\lambda_X$ in terms of the asymptotic cones, let
$R_i\to\infty$ with $(X,R_i^{-2}g,o)\to (C,o_C)$.
By Theorem~\ref{sc:main} the scalar measures in this convergence
are $R_i^{2-m}S\,dV$ and converge to $\mathsf S_C\ge0$.
For each $s>0$ the rescalings by $s/R_i$ in distance have limit
$(C,s\,d_C)$, isometric to $C$ via the cone dilation $\delta_s$.
Uniqueness in Theorem~\ref{sc:main} gives
\[
           \mathsf S_C(\delta_s A)=s^{m-2}\mathsf S_C(A).
\]
Since $m>2$ the vertex has zero mass. The radial pushforward is
$(m-2)M(C)t^{m-3}\,dt$, in particular it has no atoms. The number
$M(C)$ may equivalently be recovered from any fixed nonnegative
nonzero continuous radial cutoff supported away from zero by dividing
its integral by the corresponding radial factor.

The Green function normalized to equal $r^{2-m}$ in Euclidean
space is $(m-2)m\nu_m$ times our unit pole Green function.
With $\lim_{R\to\infty}R^{-m}\Vol B_R=\nu_m\theta$,
\cite[Proposition~2.21]{CM} therefore gives
\[
          G(o,y)r(y)^{m-2}\longrightarrow
                 \frac{1}{(m-2)m\nu_m\theta}.
\]
This convergence is uniform on fixed rescaled compact annuli.
Consequently, for $\xi\in C_c((0,\infty))$, weak convergence gives
\begin{equation}\label{cp:shell}
 \lim_i\int_X \xi(r/R_i)G(o,y)S(y)\,dV_y
           =\frac{M(C)}{m\nu_m\theta}
                           \int_0^\infty\xi(t)\frac{dt}{t}.
\end{equation}
Here $r=r(y)$. In particular, approximation at the two radii using
the atomless radial measure gives
\[
       I(2R_i)-I(R_i)\longrightarrow
                 \frac{M(C)\log 2}{m\nu_m\theta}.
\]
Every diverging sequence of radii has a subsequence with a cone
limit. Bound \eqref{cp:mass} bounds $M(C)$ uniformly. Taking the
upper limit of these dyadic increments and summing from a fixed
radius proves the remaining assertions by monotonicity of $I$.
No uniqueness of the cone at infinity is needed.
\end{proof}

\subsection{Sharpness of the exponent}
On the plane in polar coordinates let
\[
 g_\beta=ds^2+h_\beta(s)^2d\vartheta^2,\qquad
 h_\beta(s)=\beta s+(1-\beta)\tanh s,\qquad 0<\beta<1 .
\]
The profile is odd with derivative one at zero. The metric is smooth
and complete, with strictly positive curvature $-h_\beta''/h_\beta$
whose value at zero is $2(1-\beta)$. Its total Gauss curvature is
$2\pi(1-\beta)$. The product of $n$ such surfaces has
$\theta=\beta^n$ and unique asymptotic cone $C=C_\beta^n$.
Indeed $h_\beta(Rs)/R\to\beta s$ uniformly, with smooth convergence
away from zero and arbitrarily small diameter on a small central disc
in the rescaled metric. Products preserve this convergence, and the
volume ratio follows by integration in the $n$ radial variables.

On each factor the scalar measure $-2h_\beta''\,ds\,d\vartheta$
concentrates at the vertex under blow-down with total mass
$4\pi(1-\beta)$. The product formula multiplies each such measure by
volume on the remaining factors. Hence
\[
 M(C)=4\pi n(1-\beta)\nu_{2n-2}\beta^{n-1},
 \qquad \lambda_X=\frac{M(C)}{2n\nu_{2n}\beta^n}
                   =\frac{2n(1-\beta)}{\beta}.
\]
Here every dyadic increment has the same limit in \eqref{cp:shell},
so the upper bound for $\lambda_X$ is attained. Finally
\[
             \int_X\rho^n=n!\,[2\pi(1-\beta)]^n
                         =n!\Big(\frac{\pi\beta}{n}\Big)^n\lambda_X^n .
\]
As $\beta\uparrow1$ the volume ratios stay uniformly positive.
Thus the exponent $n$ in the first inequality of \eqref{cp:topbound}
cannot be increased uniformly near $\lambda_X=0$.

\setlist[enumerate]{label=\textup{(\roman*)},leftmargin=2.2em,itemsep=2pt,topsep=4pt}

\addtocontents{toc}{\protect\vspace{2pt}}
\section{Lifting holomorphic germs}\label{fin:sec:lift}

We now prove Theorem~\ref{fin:thm:main}. In dimension one
Gauss--Bonnet and volume comparison bound the genus, and the moduli
space of curves of each genus is connected. Assume $n\ge2$. Given a
sequence $(X_i,\omega_i)$ satisfying \eqref{fin:eq:metric}, we will
find an infinite subsequence in one deformation class.

Bishop--Gromov comparison gives a uniform upper volume bound and
$\Vol B_r(x_i)\ge c(n,D,v)r^{2n}$ for all $x_i\in X_i$ and $0<r\le D$.
Apply Gromov compactness and volume convergence \cite[Theorem~5.9, p.~434]{CC}. After
passing to a subsequence we have measured Gromov--Hausdorff convergence
\[
             (X_i,d_i,\omega_i^n/n!)\longrightarrow (Z,d,\mu).
\]
Fix a compact metric realization of the convergence and write $x_i\to x$
in this realization. We use the atlas of \eqref{eq:R} and the normal
complex structure of Theorem~\ref{thm:main} for this subsequence.
We denote the current of Section~\ref{ss:smoothcurrent} by $T$.
Our curvature convention is $c_1(L,h)=\Theta_h/(2\pi)$, where
$\Theta_h=\ii\Theta(h)=-\ddc\log|e|_h^2$ in a holomorphic frame.

Proposition~\ref{prop:smoothlift} lifts prescribed homogeneous
functions from a tangent cone. To deform the finite projections of
Proposition~\ref{fin:prop:klt}, we must lift arbitrary holomorphic
germs from $Z$ itself. Lemma~\ref{lem:solve} supplies approximate
solutions on complete rescaled manifolds. We first obtain exact
solutions on a smaller ball, with a uniform estimate in the original
metric.

\begin{proposition}\label{fin:prop:local}
Let $x_i\to x$ and let $r_0>0$. There exist $0<r'<r<r_0$ and $C<\infty$ such
that for all large $i$ and $1\le q\le n$, every distributionally closed $a\in
L^2_{0,q}(B_r(x_i))$ admits a solution
\begin{equation}\label{fin:eq:localsolve}
 \dbar u=a\quad\text{on }B_{r'}(x_i),\qquad
              \|u\|_{L^2(B_{r'}(x_i))}\le C\|a\|_{L^2(B_r(x_i))}.
\end{equation}
Given finitely many holomorphic germs at $x$, there is a number $\rho>0$ such
that they are represented on $B_\rho(x)$ and are locally uniform limits of
holomorphic functions on $B_\rho(x_i)$.
\end{proposition}

Fix $x_i\to x$. Choose scales $\lambda_j\downarrow0$ at $x$
giving a tangent cone, and take $i_j$ sufficiently large that
$(X_{i_j},\lambda_j^{-2}\omega_{i_j},x_{i_j})$ converges to this
cone on expanding balls. Write $r_j$ for distance to the rescaled
center. Retain the limiting charts as in Section~\ref{app:pass}.
Lift a homogeneous embedding of the cone \cite[Theorem~1]{LS2} by
Proposition~\ref{prop:smoothlift} and the dilation argument of
Section~\ref{app:large}. After extracting a subsequence and
subtracting the values at the centers, we obtain holomorphic tuples
$H_j$ on expanding balls with $H_j(x_{i_j})=0$ and constants $c,C,d>0$
such that
\begin{equation}\label{fin:eq:tuple}
 |H_j|\ge c\ \text{on }\{1/2\le r_j\le 2\},\qquad
 |H_j|\le C(1+r_j)^d,\qquad \sup_{B_2}|dH_j|\le C .
\end{equation}
One may slow the expansion of the balls. Indeed, the homogeneous tuple has no
common zero off the vertex and the lifts converge uniformly on compact sets.
The derivative estimate follows from the interior gradient estimate \cite{CY}.

Use the functions $\rho_j$, weights $w_j$ and $\varphi_{j,a}=\phi_{a,j}$
of \eqref{eq:weights}. Write $\|\cdot\|_{j,a}$ for the norm of
$L^2(e^{-\varphi_{j,a}})$ on the complete rescaled manifold. By
slowing the expansion once more we can assume
$1+2\rho_j\asymp1+r_j^2$ throughout these balls.

On $(0,l)$-forms with coefficients in $\bigwedge^p\C^N$ use total degree $l-p$.
Let $\iota_H$ denote contraction by the tuple $H$, with the sign $(-1)^l$ on
such forms. With $D_0=\dbar$, set $\DD=D_0+\iota_{H_j}$. On $B_2$ we have
$\DD^2=0$. The product of a form of exterior degree $p$ in $\bigwedge\C^N$ with
one of antiholomorphic degree $l'$ includes the sign $(-1)^{pl'}$. With this
convention $\DD$ is a graded derivation wherever the product rule applies. We
suppress $j$ when the domain is clear.

\begin{lemma}\label{fin:lem:approx}
For each $\theta>0$ there is $C_\theta$ such that, for large $j$, every $R$ of
total degree $q\ge1$ in the maximal domain on $B_2$ admits a $U$ of total
degree $q-1$ on the same ball with
\begin{equation}\label{fin:eq:kapprox}
 \|U\|_2\le C_\theta\|R\|_2,\qquad
 \|R-\DD U\|_2\le\theta\|R\|_2+C_\theta\|\DD R\|_2 .
\end{equation}
\end{lemma}

\begin{proof}
If the assertion fails, let the proposed constants and the indices tend to
infinity. By normalization and the competitor $U=0$ we get a sequence with
$\|R\|_2=1$ and $\|\DD R\|_2=o(1)$. On $1/2\le r_j\le2$ define
\[
 h=\sum_{\nu=1}^N\frac{\overline{H_{j,\nu}}}{|H_j|^2}e_\nu,
 \qquad b=h(1+D_0h)^{-1}.
\]
The inverse is a finite series in the graded algebra. In fact $\DD h=1+D_0h$
and $\DD(1+D_0h)=0$. By \eqref{fin:eq:tuple}, multiplication by $b$ is
uniformly bounded and $\DD b=1$. Choose a cutoff $\zeta$ equal to one on
$B_{1.7}$ and supported in $B_{1.8}$. Then
\[
              A=(\zeta-bD_0\zeta)R,\qquad
              \DD A=(\zeta-bD_0\zeta)\DD R .
\]
Extend $A$ by zero. We may take the fixed cutoffs here smooth
with uniformly bounded first derivatives. Smooth the Lipschitz
distance cutoffs inside slightly wider transition annuli, leaving
a positive margin on both sides, and compose with a smooth
truncation to retain the exact constant values. No bound on their
second derivatives is required.

For the argument on the complete manifolds, cut off $H_j$ between radii $s_j$
and $2s_j$ with $s_j\to\infty$ sufficiently slowly, and denote the result by
$\widehat H$. On the support of this tuple we require the comparison for
$\rho_j$ just established. We have $|D_0\widehat H|\le C s_j^{d-1}$ on the
cutoff annulus and $D_0\widehat H=0$ elsewhere. Put
$\widehat{\DD}=D_0+\iota_{\widehat H}$.

We descend from $l=n$ to $l=q$. At a given step $A$ has no components of
antiholomorphic degree greater than $l$, and for some fixed $a>0$,
\[
 \|w_j^{-1/2}A\|_{j,a}=O(1),\qquad
                   \|\widehat{\DD} A\|_{j,a}=o(1).
\]
These bounds hold initially by compact support in $B_2$. Since
$D_0A_l=(\widehat{\DD} A)_{l+1}$, apply Lemma~\ref{lem:solve} coefficientwise
in degree $l$ and write
\[
 \|u_l\|_{j,a}=O(1),\qquad e_l=A_l-D_0u_l,\qquad \|e_l\|_{j,a}=o(1).
\]
Here $u_l$ has bidegree $(0,l-1)$ and exterior degree $l-q$. Set
$A'=A-\widehat{\DD}u_l-e_l$. Its highest component has disappeared, and
\begin{equation}\label{fin:eq:cutoff}
 \widehat{\DD} A'=\widehat{\DD}A-D_0 A_l
      -[D_0,\iota_{\widehat H}]_{\mathrm{gr}}u_l-\iota_{\widehat H}e_l .
\end{equation}
The derivative of $e_l$ is precisely $D_0A_l$. The graded commutator in
\eqref{fin:eq:cutoff} is the square of the cutoff differential. For $a'=a+d+2$
and $\delta\varphi=\varphi_{j,a'}-\varphi_{j,a}$ we have
\[
 w_j^{-1/2}|\widehat H|e^{-\delta\varphi/2}\le C,\qquad
             |D_0\widehat H|e^{-\delta\varphi/2}\le C s_j^{-3}.
\]
In estimating $A'$ it is important that $u_l$ itself need not have compact support. We have
\[
                 A'=\sum_{r<l} A_r-\iota_{\widehat H}u_l ,
\]
so its new term is supported in $B_{2s_j}$. Outside this ball the comparison
for $\rho_j$ is unnecessary. The original lower components satisfy the stronger
weighted bound there because $\varphi_{j,a'}\ge\varphi_{j,a}$. In
\eqref{fin:eq:cutoff} the commutator is supported on the cutoff annulus. Its
norm is $O(s_j^{-3})\|u_l\|_{j,a}$, and the last term is bounded by
$C\|e_l\|_{j,a}$. This gives both induction bounds for $A'$ with weight $a'$.
At $l=q$ the exterior degree of $u_l$ is zero, so $A'=0$. Restricting the sum
$U^0$ of the primitives to $B_{1.7}$ gives $\|U^0\|_2=O(1)$ and $\|R-\DD
U^0\|_2=o(1)$ there.

Choose $\eta=1$ on $B_1$ supported in $B_{1.4}$, and choose $\xi$ zero on
$B_{0.6}$ and one outside $B_{0.9}$. Put $E=R-\DD(\eta U^0)$ and $U=\eta
U^0+\xi bE$. On the original ball,
\[
 R-\DD U=(1-\xi)E-(D_0\xi)bE+\xi b\DD R .
\]
The first two terms only use $E$ on $B_1$. Thus $\|U\|_2=O(1)$ and the error
tends to zero on $B_2$, a contradiction.
\end{proof}

\begin{proof}[Proof of Proposition~\ref{fin:prop:local}]
On $B_2$ introduce $z\in\C^N$ and set $\DD_z=\DD-\iota_z$. For a power series
$A=\sum_\nu A_\nu z^\nu$ use $\|A\|_\tau=\sum_\nu\tau^{|\nu|}\|A_\nu\|_2$. If
$\DD_z A=0$ then $\|\DD A\|_\tau\le N\tau\|A\|_\tau$. Applying
Lemma~\ref{fin:lem:approx} to each coefficient gives
\[
 \|U\|_\tau\le C_\theta\|A\|_\tau,\qquad
 \|A-\DD_z U\|_\tau\le(\theta+2C_\theta N\tau)\|A\|_\tau .
\]
Take $\theta=1/4$ and then $\tau$ so that the factor is less than $1/2$. The
residual is again closed since $\DD_z^2=0$. Iteration converges in the graph
norm, because at each stage
$\|\DD U\|_\tau\le (1+\theta+C_\theta N\tau)\|A\|_\tau$.
An ordinary closed $(0,q)$-form, viewed as a constant series of exterior degree
zero, is $\DD_z$-closed. On a fixed smaller ball $\max_\nu |H_{j,\nu}|<\tau/2$
by \eqref{fin:eq:tuple}. Substituting $z=H_j$ in the exterior degree zero
equation cancels the contraction terms. For the summed primitive $U$, the inequality
$\|D_0 U\|_\tau\le\|\DD U\|_\tau+\|H_j\|_\infty\|U\|_\tau$
holds on $B_2$. Hence the series and its $D_0$ derivative converge absolutely
in $L^2$ after substitution. Since $D_0H_j=0$, passage to the limit in the
finite sums is valid distributionally.

To obtain fixed radii in the original metrics, take scales
$\lambda_j\downarrow0$ at $x$ giving a tangent cone. If the assertion failed,
then for each $j$ there would be arbitrarily large $i$ for which
\eqref{fin:eq:localsolve} fails with radii $2\lambda_j,\lambda_j/j$ and
constant $j\lambda_j$. Choose the indices so that the rescaled sequence
converges to the cone on expanding balls. In the metric
$\lambda_j^{-2}\omega_i$ the proposed constant is $j$. The preceding estimate
on a fixed inner ball contradicts this failure.

Finally, choose representatives of the given germs on a common ball
about $x$. Their real and imaginary parts are weakly harmonic by
Lemma~\ref{lem:thin}. Take $r_0$ strictly inside this ball and use
\cite[Corollary~4.12]{AH} and the interior estimates to approximate
these parts by harmonic functions on the approximating balls, with
locally uniform convergence. On each
converging chart subtract the holomorphic expression for the limit in the chart
coordinates. The difference is harmonic and tends to zero locally uniformly.
The Cheng--Yau estimate makes its gradient tend to zero on smaller charts. A
finite number of such charts cover all but arbitrarily small volume in an
interior ball. Uniform interior gradient bounds on the remaining part show that
the $\dbar$ errors tend to zero in $L^2$. Correct them by
\eqref{fin:eq:localsolve}. The corrections are harmonic, since they are
differences between harmonic functions and holomorphic functions. The mean
value inequality makes them uniformly small on an interior ball. The same radii
work for a fixed finite collection.
\end{proof}

\section{Contractions and finite projections}\label{fin:sec:contract}

\begin{proposition}\label{fin:prop:contractions}
After passage to a subsequence there are proper bimeromorphic maps
$f_i:X_i\to Y_i$ to normal compact complex spaces with
\begin{equation}\label{fin:eq:small}
        (f_i)_*\OO_{X_i}=\OO_{Y_i},\qquad
        \sup_{y\in Y_i}\diam_{d_i} f_i^{-1}(y)\longrightarrow0 .
\end{equation}
Near every point of $Z$ the spaces $Y_i$ admit finite projections of fixed
degree to a common polydisc. On smaller polydiscs the finite algebras have
bases containing the unit in which the multiplication tables converge to those for $Z$.
\end{proposition}

\subsection{The local quotients}
Take a finite projection $p:U\to B$ as in the proof of
Proposition~\ref{fin:prop:klt}, restricting the target to a polydisc about $0$.
Choose a basis $1=u_1,u_2,\ldots,u_d$ for $p_*\OO_U$. This is possible by
Proposition~\ref{fin:prop:klt}, since the unit is nonzero in the fiber algebra.
Lift the coordinates of $p$ and the $u_a$ simultaneously by
Proposition~\ref{fin:prop:local}. Write $P_i,u_{a,i}$ for the lifts, with
$u_{1,i}=1$. We take the lifts on a connected ball. Choose $0<r_1<r_2$ so that
$|p|$ is bounded below by a positive constant on the closed annulus $r_1\le
d(x,\cdot)\le r_2$ in the ball. By properness and $p^{-1}(0)=\{x\}$, we may
shrink $B$ so that
$p^{-1}(\overline B)\Subset B_{r_1}(x)$ in the original projection
domain. We also require $\overline B$ to miss the images of the
corresponding annuli under $P_i$ for all large $i$. The map
\[
                     P_i:B_{r_2}(x_i)\cap P_i^{-1}(B)
                         \longrightarrow B
\]
is proper, since the source lies in $B_{r_1}(x_i)$ and inverse images of compact subsets are closed there.

The map has generic rank $n$ on each component. Indeed it has full rank
somewhere in a converging chart, and the minors cannot all vanish on any open
subset of the connected ball. Each component therefore maps onto $B$. To
calculate the degree, choose a regular value of $p$ all of whose preimages
belong to $R$. Such values have full measure by the Lipschitz property of $p$.
Convergence in disjoint coordinate charts and compactness away from the
preimages give exactly $d$ preimages for $P_i$, counted with multiplicity, for
all large $i$.

Apply Stein factorization to $P_i$. The first map contracts the compact
connected components of its fibers and the second map is finite of degree $d$.
The intermediate space is normal and the first map is bimeromorphic. On every
smaller polydisc the ambient diameters of the contracted sets tend uniformly to
zero. Otherwise a Hausdorff limit of such sets would be a connected subset of
positive diameter in a finite fiber of $p$.

Use finitely many charts and in each take the inverse images of three
nested polydiscs $B^-\Subset B^0\Subset B^+\Subset B$. Choose them so
that the innermost sets cover $Z$. The corresponding inner sets cover
$X_i$ for large $i$. Moreover the distance from each inner set to the
complement of the middle set has a uniform positive lower bound, and
likewise for the middle and outer sets. Otherwise two sequences at
distance tending to zero would have the same limit but incompatible
projection values. The annulus condition above excludes escape through
the boundary of the original ball.

Suppose a point belongs to the middle sets of two charts. Both of its
fiber components lie in the intersection of the outer sets, by the
diameter estimate and the uniform margins. The second projection is
constant on the first component since it is holomorphic on a compact
connected reduced complex space. This gives inclusion in the second
component, and interchanging the charts proves equality. Thus the
component assigned to a point in any inner chart is independent of
the choice. Every point of that component lies in the middle set
of the same chart, so it is assigned the same component. This defines
an equivalence relation.

For fixed large $i$, let equivalent pairs converge to $(z,w)$. Choose
an inner chart at $z$. Eventually the first points lie there and the
second points lie in its middle set. In the outer chart their images
under the local Stein factorization agree, so the images of $z,w$
agree as well. The relation is closed and the quotient is compact
Hausdorff. The middle sets are saturated, since they are inverse
images of polydiscs and the local and global classes agree there.
On each such set the quotient topology agrees with that of the
Stein factor, by properness of the local quotient.

The local structure sheaves agree by the direct image description in Stein
factorization. This defines $Y_i$ and $f_i$ satisfying \eqref{fin:eq:small}.
Write $P_i=p_i f_i$ on a finite chart, and use the same symbols for the
descents of $u_{a,i}$. We say that points of $Y_i$ converge to $y\in Z$ if
their lifts to $X_i$ converge to $y$. By \eqref{fin:eq:small} this is
independent of the lifts. The same compatibility argument applies to any
additional fixed finite list of charts. In particular one may use degree one
projections at points of $Z_{\sm}$. A finite degree one map onto a normal
polydisc is an isomorphism. This gives converging smooth charts of $Y_i$ there,
even at points outside $R$. In these charts locally uniform convergence of
holomorphic functions gives convergence of all derivatives on smaller sets.

\subsection{The finite algebras}
We prove a slightly more precise assertion. Whenever $v_i$ are holomorphic on
the finite charts and converge on compact subsets to $v$ in the sense just
defined, their coefficients in the bases $u_{a,i}$ converge on compact subsets
of a smaller base to the coefficients of $v$.

For a finite map $g:W\to B$ the stalk $(g_*\OO_W)_y$ is the direct
sum of $\OO_{W,w}$ over $w\in g^{-1}(y)$. Reduction modulo
$\mathfrak m_y$ thus gives $H^0(W_y,\OO_{W_y})$, with the full
analytic structure on the fiber. This description requires no
flatness assumption on $g$.

Let $S=p(U_{\sing})$. Suppose first that $y\notin S$. Use disjoint converging
smooth charts about the points of $p^{-1}(y)$. For any sequence $y_i\to y$ all
nearby preimages lie in these charts. In a chart centered at a point of local
degree $d_0$, the total length of the zero scheme $F_i$ of $p_i-y_i$ is $d_0$.
This follows from invariance of the local mapping degree and the equality of
the degree with the length of a zero-dimensional complete intersection. In
particular the argument includes ramified fibers.

For each coordinate $z_k$ put
\[
 Q_{k,i}(s)=\prod_{a\in|F_i|}(s-z_k(a))^{\operatorname{length}_a F_i}.
\]
In a local Artin algebra of length $e$ the $e$th power of the
maximal ideal is zero. Thus $Q_{k,i}(z_k)=0$ in the fiber algebra,
and $Q_{k,i}(s)$ converges to $s^{d_0}$. The algebras
\[
   A_i=\C[z_1,\ldots,z_n]/(Q_{1,i}(z_1),\ldots,Q_{n,i}(z_n))
\]
are identified as vector spaces by the monomials of degree less than $d_0$ in
each variable. Their multiplications converge. Each maps onto
$H^0(F_i,\OO_{F_i})$ by polynomial interpolation of finite jets. Any
Grassmannian limit of the kernels is an ideal of codimension $d_0$ in the
limiting algebra. For a monic polynomial $Q$ with all roots inside
$|\xi|=r$, the remainder of a holomorphic function $h$ on a
neighborhood of the closed disc is
\[
  \frac{1}{2\pi\ii}\int_{|\xi|=r} h(\xi)
           \frac{Q(\xi)-Q(z)}{(\xi-z)Q(\xi)}\,d\xi .
\]
Indeed this is a polynomial of degree less than $\deg Q$ and its
difference from $h$ is divisible by $Q$, by Cauchy's formula.
For $Q_{k,i}$ we may fix the circles with denominators uniformly
bounded away from zero on smaller discs. Successive division in the
coordinates therefore preserves convergence. Applying it to
$p_i-y_i$ shows that every limiting ideal contains the remainders
of $p-y$. To see why this determines the limit, let $I_\infty$ be
a limit of the kernels in
$A_\infty=\C[z]/(z_1^{d_0},\ldots,z_n^{d_0})$. The inclusion of the remainders
gives a surjection
\[
                 \OO_{\C^n,0}/(p-y) \longrightarrow A_\infty/I_\infty .
\]
The source has length $d_0$ by the local degree formula and the target has
dimension $d_0$ by construction. This is an isomorphism. Thus every
subsequential kernel limit is the same, including at a nonreduced fiber.

In the fixed monomial spaces take complements to the limiting kernels.
These remain complements for large $i$. Projection onto them and
direct sum over the charts identify the fiber algebras as vector
spaces, with convergence of the representatives of $u_{a,i}$ and
$v_i$. The limiting basis matrix is invertible, so the $u_{a,i}$
give a basis at $y_i$ and the coefficients converge by matrix
inversion. By properness the full inverse image of a neighborhood of
$y_i$ is in the smooth charts. The depth argument at the end of
Proposition~\ref{fin:prop:klt} gives local freeness there. Nakayama's
lemma now lifts the fiber basis to a local frame. Both the frame
assertion and coefficient convergence hold uniformly on compact
subsets of $B\setminus S$, since a failure would give a sequence
$y_i\to y$ as above after passage to a subsequence.

Normality and finiteness give $\codim_B S\ge2$. Near any point of $S$ choose a
two-dimensional linear slice with isolated intersection there. In product
coordinates take a small horizontal polydisc and a vertical two-dimensional
shell whose closure misses $S$. On the shell the assertion just proved holds. A
section on the product of the horizontal disc and the full vertical polydisc
has an expansion on the shell. Extend the coefficients by Hartogs' theorem with
parameters. The expansion agrees with the section everywhere since every
component dominates the base. Cartan's theorem A on the product
polydisc now gives surjectivity of the map from the free module
with these generators to the direct image. Its kernel is a
subsheaf of a free module and vanishes on the shell, so it vanishes
on the product by the identity theorem. Convergence of the extended
coefficients follows from the maximum principle in the vertical
variables. Finitely many such products and compact sets off $S$
suffice on any smaller closed polydisc. Taking $v_i=u_{a,i}u_{b,i}$ proves
Proposition~\ref{fin:prop:contractions}. The argument also applies to a
separated group of sheets on an overlap, by extending a section by zero on the
other groups.

\section{A finite-dimensional deformation of the limit}\label{fin:sec:family}

\begin{proposition}\label{fin:prop:family}
There is a proper flat analytic family $\pi:\cY\to T$ over a finite-dimensional
pointed complex space $(T,0)$ and a sequence $t_i\to0$ such that
\[
                  \cY_0\simeq Z,\qquad \cY_{t_i}\simeq Y_i .
\]
For a fixed smooth Hermitian form $\eta_Y$ on $\cY$ near the central fiber, with these identifications,
\begin{equation}\label{fin:eq:hermitian}
                           f_i^*\eta_Y\le C\omega_i .
\end{equation}
\end{proposition}

We first construct a proper anaplat family over a Banach analytic
space whose points form a convergent sequence together with its
limit. We interpolate the multiplication tables and changes of
charts simultaneously. Douady's theorem
\cite[pp.~578 and~598]{Douady} then gives the required
finite-dimensional family.

\subsection{The parameter space}
Let $E=\ell^1(\mathbb N,\C)$, with unit vectors $e_j$. Use the completed
projective tensor product, so $E^{\widehat\otimes k}=\ell^1(\mathbb N^k)$. For
positive numbers $\epsilon_j\to0$ define
\begin{equation}\label{fin:eq:banach}
 D_k e_j=\epsilon_j^{k-1}e_j^{\otimes k},\qquad
 Q(x)=x\otimes x-D_2x,\qquad S=Q^{-1}(0)
\end{equation}
with the analytic zero space structure. Write $\xi_j(x)$ for the $j$th
coordinate of $x\in E$. The points of $S$ are $0$ and $x_j=\epsilon_j e_j$.
Each $x_j$ is reduced and isolated. Indeed, near $x_j$ the $j$th coordinate is
invertible, and division of the $j$th row of $Q$ by that coordinate recovers $x-x_j$.

By the definition of the analytic zero space \cite[p.~571]{Douady},
an ambient analytic germ $F$ with values in a Banach space $B$
induces zero on $S$ precisely when $F(x)=C(x)Q(x)$, where $C$ is
holomorphic with values in the bounded linear maps from
$E^{\widehat\otimes 2}$ to $B$. For this particular $S$ it suffices
to test vanishing on points.

\begin{lemma}\label{fin:lem:banach}
Let $B$ be a complex Banach space. If an analytic map $F:E\to B$ near zero
vanishes at zero and at $x_j$ for all sufficiently large $j$, then as a germ
$F(x)=C(x)Q(x)$ for an analytic operator-valued map $C$. This also holds with
additional finite-dimensional variables in a common open polydisc, after shrinking.
\end{lemma}
\begin{proof}
Any fixed finite set of initial coordinates may first be set to zero. Indeed,
$\xi_j(x)=Q_{jj}(x)/(\xi_j(x)-\epsilon_j)$ near zero for these coordinates, and
the difference of the two values of $F$ is given by integrating its derivative
on the segment. On the tail write $F(x)=\sum_{k\ge1} A_k x^{\otimes k}$, where
polarization gives $\|A_k\|\le C_0 R^{-k}$ for some $R>0$. Choose the tail so
that $\sup\epsilon_j<R/2$ there. The operator series
$\sum_{k\ge1} A_kD_k$ converges in norm. On each tail basis vector
its value is $F(x_j)/\epsilon_j=0$, so it vanishes by density of
the finite sequences. With $P_k=x^{\otimes k}-D_kx$ we have $P_1=0$ and
\[
 P_k=Q(x)\otimes x^{\otimes(k-2)}
           +(D_2\otimes I^{\otimes(k-2)})P_{k-1}.
\]
Writing $P_k=B_k(x)Q(x)$ gives $\|B_k(x)\|\le(k-1)(R/2)^{k-2}$ for $\|x\|<R/2$.
Thus $\sum_{k\ge2}A_kB_k$ converges normally. For additional variables use the
Banach space of $B$-valued continuous functions on a smaller closed polydisc
holomorphic in its interior. Cauchy's formula gives analyticity in this Banach norm.
\end{proof}

For countably many convergent sequences $v_j^{(\alpha)}\to v_0^{(\alpha)}$ in
Banach spaces we may choose the same $\epsilon_j$ so that each sequence of
quotients $(v_j^{(\alpha)}-v_0^{(\alpha)})/\epsilon_j$ is bounded. For example,
take successive tails on which the first $k$ errors are at most $2^{-k}$ and
use $2^{-k}$ between successive starting indices. For each such sequence use
the affine map
\begin{equation}\label{fin:eq:interpolation}
                v(x)=v_0+\sum_{j\ge1}\xi_j(x)
                                  (v_j-v_0)/\epsilon_j .
\end{equation}
Here we use the sup norms on smaller closed polydiscs for the
multiplication tables and for the coefficients of changes of charts.
The choice of subcharts below uses only convergence along the
sequence and separation of finitely many sheets. It can therefore
be made before fixing the $\epsilon_j$, using the parameter set
$\{0\}\cup\{1/j:j\ge1\}$ with its usual topology. Take a countable
collection of these restrictions and choose one sequence
$\epsilon_j$ for all of them. Data defined only on a tail may be
assigned arbitrary initial values. Each germ identity uses only
finitely many restrictions, hence holds on a common tail once it
has been checked on the given charts.

\subsection{Resolutions of the local algebras}
On $S\times B$ the interpolated multiplication table defines a
commutative associative algebra $\mathcal{A}$ with free basis
$b_1=1,b_2,\ldots,b_d$. Indeed the unit, symmetry and associativity
identities hold on points and hence by Lemma~\ref{fin:lem:banach}
as analytic identities. Let $M_a$ be multiplication by $b_a$.
Introduce variables $u_2,\ldots,u_d$ and set $u_1=1$. In the
structure sheaf $\cB$ of $S\times B\times\C^{d-1}$ let $W$ be
defined by the relations $u_a u_b=\sum_c(M_a)_{cb}u_c$.
The quotient by these relations is isomorphic as a module to
\begin{equation}\label{fin:eq:quot}
                 \cB^d\Big/\sum_{a=2}^d(u_a I-M_a)\cB^d .
\end{equation}
Indeed $b_c\mapsto u_c$ kills the matrix relations, and in the
displayed module $u_ab_1=b_a$ and $u_ab_c=M_ab_c$. Thus the
defining equations of $W$ annihilate $b_1$, and $1\mapsto b_1$
induces the inverse map. For $d=1$ this gives $W=S\times B$
with the trivial resolution.

We claim that the Koszul complex of the commuting endomorphisms in
\eqref{fin:eq:quot} resolves this quotient and remains exact in positive
degrees on fixing a point of $S$. At a point of the joint spectrum choose a
linear combination of the $M_a$ separating the finitely many distinct spectral
points. A contour integral of the resolvent gives an analytic idempotent on a
neighborhood, commuting with all $M_a$. Its image and kernel have local frames
obtained from independent columns. On the complementary block a linear
combination of $u_a I-M_a$ is invertible, so the complex is contractible.

On the retained block translate the chosen point to the origin. At the center
each matrix has only zero as eigenvalue. For a germ $v$ and one variable $u$,
choose a small circle $|\xi|=r$ in the domain of the germ. After shrinking the
base, the spectrum of $M$ stays strictly inside it. We have
\begin{align*}
 v(u)&=v_0+(uI-M)g(u),\\
 v_0&=\frac{1}{2\pi\ii}\int_{|\xi|=r}(\xi I-M)^{-1}v(\xi)\,d\xi,\\
 g(u)&=\frac{1}{2\pi\ii}\int_{|\xi|=r}
               (\xi I-M)^{-1}\frac{v(\xi)}{\xi-u}\,d\xi .
\end{align*}
Multiplying out and applying Cauchy's formula gives the identity.
The remainder fixes constants and vanishes on the image of $uI-M$.
The operator $uI-M$ is injective by inversion off the spectrum for
each fixed parameter, holomorphicity in $u$ and
Lemma~\ref{fin:lem:banach}. The integrals may be taken on ambient
representatives after shrinking. Their restrictions are independent
of the representatives by the same lemma. On $S$ the resolvent
commutes with the other matrices. Division thus identifies the
successive quotients with free modules in the remaining variables,
with the remaining operators acting by the same matrices. At each
step the next operator is injective on the preceding quotient.
Induction by the mapping cone description of the Koszul complex
proves exactness in positive degrees. The identical calculation
works after fixing the parameter in $S$. This gives the local free
resolutions required by condition (A1) on open charts in
\cite[p.~578]{Douady}.

We spell out how the calculation recovers the finite charts.
The points of $W$ over a base point are the characters of its
finite algebra. Each $u_a$ is an eigenvalue of $M_a$, so the
coordinates over a compact set are bounded. Hence
$p_W:W\to S\times B$ is proper with finite fibers. Near a fixed
base point, separate the characters by disjoint contours for a
single linear combination of the matrices. The corresponding
idempotents are orthogonal and sum to the identity. On each block
the successive remainders just computed identify the module of
germs at the spectral point with the image of its idempotent over
the base. Taking the direct sum over the fiber proves that
\[
           \mathcal{A}\longrightarrow (p_W)_*\OO_W,\qquad b_a\longmapsto u_a,
\]
is an isomorphism of algebras. The same computation after fixing
$s\in S$ identifies $W_s$ with the original finite chart, since a
finite complex space over $B$ is determined by its direct image
algebra. This includes the analytic structure at branch points.

\subsection{Gluing and properness}
The preceding calculation also proves the following fact. An analytic function
on one of the finite charts which vanishes at all its points is zero as a germ.
Indeed, separate the spectral block of the point and shrink the
base so that the full block lies in the domain of the germ. Reduce
the function to its coefficient vector by division. For each fixed
parameter the chart over the horizontal polydisc is reduced, since
it is a chart of the corresponding normal space. Thus on a common
smaller polydisc the vector vanishes at the central parameter and
at all sufficiently late $x_j$. Apply Lemma~\ref{fin:lem:banach}. This argument uses
reducedness of the chart over the polydisc. An individual Artin fiber over a
branch value can have nilpotents.

Let $K$ be the compact metric space realizing the Hausdorff convergence $X_i\to
Z$. Using the points $x_i=\epsilon_i e_i$ of \eqref{fin:eq:banach}, form
\begin{equation}\label{fin:eq:layers}
   L=(Z\times\{0\})\ \cup\
       \bigcup_{i\ge1}(X_i\times\{x_i\})\ \subset\ K\times S
\end{equation}
with its subspace topology. This set is closed. Indeed, if $i_j\to\infty$ and
$z_j\in X_{i_j}$ converge in $K$, the limit belongs to $Z$. Thus $L$ is
compact. Identify points in the same noncentral layer precisely when they have
the same $f_i$-image, and leave the central layer unchanged. Over each isolated
parameter the relation is closed. For pairs in layers tending to zero,
\eqref{fin:eq:small} forces the two limits to coincide. The relation is
therefore closed in $L\times L$, and the quotient is compact Hausdorff. Its map
to $S$ is proper. Over a closed inner polydisc the full inverse
images in the chosen charts give a closed saturated subset of $L$,
by the annulus condition and convergence of the lifted projections.
The functions $P_i,u_{a,i}$ and their central limits descend to
continuous coordinates on its quotient. They give a bijection onto
the corresponding closed restriction of $W$ by the identification
on each fiber over $S$. It is a homeomorphism by compactness.
Over the open inner polydisc the inverse images are open in $L$
by the uniform margins in Section~\ref{fin:sec:contract}, so these
are open charts of the quotient. A finite collection covers it
after discarding finitely many initial parameters.

On the overlaps choose a countable collection of relatively compact subcharts
on which the relevant spectral blocks are separated and their images lie inside
the target charts. By compactness these inclusions persist for all large
indices on each fixed subchart. On a smaller polydisc a spectral block is open
and closed in the full inverse image, both at the center and for all
sufficiently large indices. Indeed, use a contour separating the corresponding
values of one linear combination of the generators, with a positive distance to
the spectrum on a closed subpolydisc. Convergence of the multiplication
matrices preserves this separation. Extend the target coordinates on this block
by zero on the other blocks. The coefficient convergence of
Section~\ref{fin:sec:contract} now applies to sections of the full finite
chart. Interpolate these coefficients by \eqref{fin:eq:interpolation}
and multiply by the source generators to obtain the target
coordinates. The maps preserve the parameter in $S$. The target
equations hold pointwise, hence as germs by the vanishing criterion
above. The inverse and cocycle identities follow by applying the
criterion to the differences of the finitely many target
coordinates. At isolated parameters one uses the given charts
directly. We obtain a proper analytic family $\cW\to S$ satisfying
Douady's anaplat condition.

\begin{proof}[Proof of Proposition~\ref{fin:prop:family}]
By Douady's theorem \cite[p.~598]{Douady} there are a
finite-dimensional proper flat deformation $\cY\to(T,0)$ of $Z$,
a morphism of germs $h:(S,0)\to(T,0)$ and an isomorphism
$\cW\simeq S\times_T\cY$ over a neighborhood of zero. Thus
$t_i=h(x_i)\to0$ and $\cY_{t_i}\simeq Y_i$.

Cover the central fiber by finitely many relatively compact open
sets $V'\Subset V$ in local embeddings of $\cY$, with the embedding
coordinates bounded on $V$. Properness gives the same cover by the
$V'$ on nearby fibers. There is a uniform $r>0$ such that if
$f_i(a)\in V'$ then $f_i(B_r(a))\subset V$ for all large $i$.
Otherwise, for a fixed pair $V',V$ there would be $a_i,b_i$ with
$d(a_i,b_i)\to0$, $f_i(a_i)\in V'$ and $f_i(b_i)\notin V$.
After passage to a subsequence both lifts converge in $K$ to the
same point of $Z$. By the quotient topology of \eqref{fin:eq:layers}
and the pullback isomorphism, their images in $\cY$ then converge
to the same point of $\overline{V'}\subset V$, a contradiction.
The embedding coordinates composed with $f_i$ are bounded
holomorphic functions on these balls. The Cheng--Yau estimate
bounds their gradients at the centers uniformly. Since $\eta_Y$
is locally the restriction of a smooth ambient Hermitian form,
the finite cover gives \eqref{fin:eq:hermitian}.
\end{proof}

\section{The relative anticanonical model}\label{fin:sec:anti}

In this section and the rest of the finiteness proof, $m$ denotes a
tensor exponent. We write the real dimension as $2n$.

\begin{proposition}\label{fin:prop:anti}
For all large $i$, the map $f_i$ is locally projective over $Y_i$ and
$-K_{X_i}$ is $f_i$-nef. There is a positive integer $m=m(n)$ such that the
factorization \eqref{fin:eq:factor} has the following properties.
\begin{enumerate}
\item $V_i$ is normal with Gorenstein canonical singularities and $K_{X_i}=g_i^*K_{V_i}$.
\item The line bundle $L_i=\OO_{V_i}(-mK_{V_i})$ is $h_i$-ample and $g_i^*L_i=\OO_{X_i}(-mK_{X_i})$.
\item $V_i$ is the normalization of the component dominating $Y_i$ in
$\PP_{Y_i}((f_i)_*\OO_{X_i}(-mK_{X_i}))$, with the convention of one-dimensional quotients.
\end{enumerate}
\end{proposition}

\Needspace{9\baselineskip}
\subsection{Potentials near the fibers}
\begin{lemma}\label{fin:lem:trace}
Fix $A\ge2$. For all sufficiently large $i$, every fiber of $f_i$ has a
neighborhood on which there is a \psh{} function $\phi$ with
\begin{equation}\label{fin:eq:potential}
                   dd^c\phi\ge\omega_i,\qquad \JJ(A\phi)=\OO .
\end{equation}
The function is smooth off the zero set of a nonzero holomorphic function on the neighborhood.
\end{lemma}

\begin{proof}
It suffices to prove the assertion on a fixed smaller ball after taking a
subsequence about any $x_i\to x$. Indeed, given a sequence of bad fibers,
choose a point on each, take a convergent subsequence and use \eqref{fin:eq:small}.

Take the proper maps $P_i$ of Section~\ref{fin:sec:contract} associated to the
projection $p$ at $x$. On a smaller fixed target ball take
\[
                   dd^cw_i=(P_i)_*\omega_i .
\]
After normalization and extraction $w_i$ converge in $L^1_{\loc}$ to a
potential $w$ of $p_*T$. We give the details of the compactness used here. The
trace masses are bounded by the uniform gradient bound for $P_i$ and the volume
bound on $X_i$. One may solve the scalar trace equation by the Newton potential
of the trace measure cut off in a larger ball. The remaining closed current has
zero trace on an inner ball, so its coefficients are harmonic there. They are
bounded with all derivatives on smaller balls by the distribution bounds.
Adding smooth local potentials for the remaining currents gives a family of
\psh{} potentials with bounded local $L^1$ norms. These are precompact in
$L^1_{\loc}$. To identify the limit of the currents, test on compactly
supported smooth forms of bidegree $(n-1,n-1)$. On the converging charts the
integrals converge by the coefficient convergence and the Cauchy estimates. The
contribution outside a finite union of such charts is bounded by a constant
times the omitted volume, which can be made arbitrarily small.

By \eqref{eq:trace-decay}, $w(0)>-\infty$. Put $\phi_i=w_i\circ P_i$. The trace
includes the given sheet away from the critical values, so
$dd^c\phi_i\ge\omega_i$ there. By Remmert's proper mapping theorem
the critical values form a proper analytic subset of the fixed
target ball. By Cartan's theorem~A there is a holomorphic function
on this ball, not identically zero, vanishing on that subset.
Let $H_i$ be the zero set of its pullback. Across $H_i$ the same
inequality follows by subtracting a smooth local potential for
$\omega_i$ and applying \psh{} removability. The trace is smooth
away from the critical values.

Subtract $\sup_{B_{4R}(x_i)}\phi_i$ from $\phi_i$. For every $\delta>0$ one can
first fix $R>0$ sufficiently small and then take $i$ sufficiently large so that
\begin{equation}\label{fin:eq:smallmean}
       \frac{1}{\Vol B_R(x_i)}\int_{B_R(x_i)}|\phi_i|\,dV_i\le\delta .
\end{equation}
Indeed, before subtraction, the upper limit of the outer suprema is at most
$w(0)+o_R(1)$ by the Hartogs lemma for \psh{} functions. The images of
$B_{R/2}(x_i)$ contain a fixed neighborhood of zero depending on $R$. To see
this, repeat the annulus argument for properness inside $B_{R/2}(x_i)$ and use
surjectivity. The submean inequality for $w$ and $L^1$ convergence then give a
lower limit of at least $w(0)$ for the inner suprema. Apply the weak Harnack
inequality to the nonnegative superharmonic functions $-\phi_i$ on the outer
ball, first truncating from above. Its constants are uniform by the Ricci and
volume bounds.

Taking $R\le\min(1,D)$ sufficiently small, apply
Proposition~\ref{cp:domain} with lower bound $-R^{-2}g_i$ and the
uniform volume ratio from Section~\ref{fin:sec:lift}. This gives a
connected domain $B_{\tau R}(x_i)\subset\Omega_i\Subset B_R(x_i)$
with a smooth nonnegative plurisubharmonic exhaustion and $\tau>0$
independent of $i$. On $\Omega_i\setminus H_i$ a smooth \psh{} exhaustion is
obtained by adding the inverse squared modulus of a defining function to an
exhaustion of $\Omega_i$. Write $y=A\phi_i\le0$ and take a smooth convex
increasing function $\gamma$ with $1\le\gamma'\le3$, slope one sufficiently far
to the left and $\gamma''\ge c>0$ on $[-2,-1]$. Choose a smooth function $\chi$
equal to zero on $(-\infty,-2]$ and one on $[-1,\infty)$. Then
\[
 \Ric(\omega_i)+dd^c\gamma(y)
         \ge (A-1)\omega_i+\gamma''(y)\ii\partial y\wedge\dbar y .
\]
Regard scalar functions as $-K_{X_i}$-valued top forms with the induced bundle
metric. The inverse curvature norm of $\dbar\chi(y)$ is bounded on its support.
That support has volume at most $A\delta\Vol B_R$ by \eqref{fin:eq:smallmean}.
Let $\Psi$ be the positive smooth plurisubharmonic exhaustion just
constructed, adding a constant if necessary. Use the auxiliary metric
\[
             \widehat\omega_i=\omega_i+dd^c(\Psi^2)+dd^c\gamma(y).
\]
It is complete since it controls $d\Psi$ and $\Psi$ is proper.
On the transition region $dd^c\gamma(y)\ge
c\,\ii\partial y\wedge\dbar y$. Thus
$|\dbar\chi(y)|_{\widehat\omega_i}$ is bounded there. In the
top form identification the density of the other factors is
$e^{-\gamma(y)}dV_i$, so the datum also belongs to the ordinary
weighted $L^2$ space of the auxiliary metric. The $L^2$ estimate for
top forms \cite[Chapter~VIII, Theorem~6.1]{Dem} now gives
\[
 \dbar u=\dbar\chi(y),\qquad
     \int_{\Omega_i\setminus H_i}|u|^2 e^{-\gamma(y)}\,dV_i
                        \le CA\delta\Vol B_R .
\]
In a unitary
frame diagonalizing the bundle curvature, the norm in the right hand integral
for a top form with one antiholomorphic index is the inverse curvature norm of
that index times the top form density. Both are independent of the auxiliary
metric. The holomorphic function $F=\chi(y)-u$ extends across $H_i$ by local
$L^2$ integrability. Its difference from one has squared integral at most
$CA\delta\Vol B_R$. For fixed $A$, the mean value inequality and a sufficiently
small $\delta$ give $|F|\ge1/2$ on $B_{\tau R/2}(x_i)$. Where $y<-2$ one has
$u=-F$ and $\gamma(y)-y$ is bounded. Hence $e^{-A\phi_i}$ is integrable on this
inner ball, as required.
\end{proof}

\subsection{Projectivity and a boundary on the source}
Fix $b=2n+2$ and $A>2b+2$. Fix $i$ sufficiently large, suppress the index, and
restrict $f:X\to Y$ to the inverse image of a small Stein neighborhood of a
point $y_0$. By properness we may assume \eqref{fin:eq:potential} on this
inverse image. We keep the notation $X,Y$ for the restrictions. The source is
weakly pseudoconvex, as is seen by pulling back a smooth \psh{} exhaustion. The
metric on $-K_X$ with additional weight $2\phi$ has curvature at least $\omega$
and trivial multiplier ideal. Nadel vanishing \cite[Theorem~4.8, p.~24]{DemN} yields
\begin{equation}\label{fin:eq:Nadel}
                     H^q(X,\OO_X)=0\qquad(q>0)
\end{equation}
and the same holds over smaller Stein open sets.

Let $F=f^{-1}(y_0)$. By the exponential sequence, proper base change and \eqref{fin:eq:Nadel},
\[
             \varinjlim_{U\ni y_0}\Pic(f^{-1}U)\simeq H^2(F,\Z).
\]
Choose line bundles representing a basis after tensoring with $\R$, and give
them smooth metrics. A real combination of their curvature forms represents the
class of $3\omega/2$ on a smaller neighborhood. The difference is $dd^c$-exact
there. Indeed, take a real primitive and solve for its $\dbar$-closed $(0,1)$
part using \eqref{fin:eq:Nadel}. Keeping the resulting potential and
approximating the coefficients by rational numbers gives a rational line bundle
$P$ with a smooth metric satisfying
\begin{equation}\label{fin:eq:curvP}
                     1.4\,\omega<\Theta_P<1.6\,\omega
\end{equation}
near the compact fiber. The relative Kodaira embedding theorem gives local projectivity of $f$.

\begin{lemma}\label{fin:lem:boundary}
After shrinking $Y$ there is an effective rational divisor $\Delta_X\sim_\Q-P$
for which $(X,b\Delta_X)$ is klt and $-(K_X+\Delta_X)$ is relatively ample.
\end{lemma}
\begin{proof}
Give $-P$ the additional weight $2\phi$. The resulting local weights $\psi$
have curvature at least $0.4\,\omega$. For a sufficiently large divisible
integer $\ell>b$ there are finitely many sections $s_j$ of $-\ell P$ on a
neighborhood of $F$ whose local coefficients satisfy
\begin{equation}\label{fin:eq:baselower}
                    \sum_j|s_j|^2\ge c_\ell e^{\ell\psi}
\end{equation}
off the hypersurface in Lemma~\ref{fin:lem:trace}. We justify the uniformity in
the point, allowing the constants to depend on the chosen neighborhood and $\ell$.

Cover $F$ by finitely many nested coordinate balls with room for cutoffs. At a
point $z$ of an inner ball off the hypersurface, point extension on the larger
ball gives a holomorphic coefficient of squared value $e^{\ell\psi(z)}$ and
bounded $L^2(e^{-\ell\psi})$ norm. Multiply it by a cutoff about $z$ of fixed
small radius. Solve away the error using $-\ell P-K_X$-valued top forms with
the extra weight $n\chi_z(x)\log|x-z|^2$, where $\chi_z$ is one near $z$ and
supported in the coordinate ball. The negative curvature of this extra term is
uniformly bounded on a fixed annulus. The initial curvature is at least
$(0.4\ell-1)\omega$, so for large $\ell$ the top form estimate gives a uniform
bound. Work off the hypersurface and the point $z$. Choose a smooth
nonnegative plurisubharmonic exhaustion $\Psi$ of the complement
of the hypersurface by adding the inverse squared modulus of its
defining function to the pullback of a smooth nonnegative
plurisubharmonic exhaustion of $Y$, as in Lemma~\ref{fin:lem:trace}. Let $\rho_z$
be a smooth cutoff supported in $|x-z|<r<1$, equal to one on
$|x-z|\le r/2$, with fixed $r$ and uniform derivative bounds.
Use the auxiliary metric
\[
 \widehat\omega_z=\omega+dd^c(\Psi^2)
       -\delta\,dd^c\big(\rho_z\log(-\log|x-z|^2)\big).
\]
The last term is bounded below by $-C\delta\omega$ on the cutoff
annulus. Near $z$ it dominates
$\delta\,\ii\partial v\wedge\dbar v$ for $v=\log(-\log|x-z|^2)$.
Thus for fixed small $\delta>0$ the metric dominates $\omega/2$
and is complete at both ends. On the support of the datum the
logarithmic weight is uniformly bounded. The point extension estimate
therefore bounds the ordinary weighted norm as well as the inverse
curvature integral, uniformly in $z$.
The correction extends across $z$ and vanishes there by the pole in the weight.
The corrected section extends across the hypersurface. The sections obtained
this way are locally uniformly bounded on a smaller neighborhood by the
unweighted mean value inequality in fixed coordinates.

For each point of $F$ select finitely many of these coefficients generating the
ideal of their germs. Principalize that finite ideal. On a coordinate box
centered over the point its generators have a common monomial factor and the
quotients have no common zero. Every other coefficient is divisible by that
monomial at the center. Vanishing of the transverse derivatives along the
coordinate hyperplanes extends the divisibility to the box. Cauchy estimates
give a uniform bound for the quotients on smaller boxes. A finite covering of
the compact inverse image of the point and then of $F$ gives \eqref{fin:eq:baselower}.

Since $\psi=2\phi+O(1)$ in the chosen frames, \eqref{fin:eq:potential} and
\eqref{fin:eq:baselower} imply local integrability of $(\sum
|s_j|^2)^{-b/\ell}$. On a log resolution of the base ideal this is exactly the
klt inequality for the fixed part with coefficient $b/\ell$. A general member
$D_\ell$ of the linear system has moving part transverse to every
stratum of the resolved divisor. Indeed the moving system is base
point free, so on each stratum the universal zero set is smooth.
Apply Sard's theorem to the projections of these zero sets to the
parameter space, including the open stratum. As $b/\ell<1$,
the choice $\Delta_X=D_\ell/\ell$
works. Finally $-K_X+P$ has a positive curvature representative by \eqref{fin:eq:curvP}.
\end{proof}

\begin{proof}[Proof of Proposition~\ref{fin:prop:anti}]
Locally over the target we can represent $K_X$ by a Cartier
divisor. Indeed, pull back the coordinate volume form of a local
finite projection of $Y$ to a ball. The composite has generic
rank $n$, so this top form is generically nonvanishing.
If a contracted curve has positive $K_X$-degree, there is such an extremal ray
over its image. Indeed the relative numerical space at a point is
finite-dimensional, since intersection numbers are detected on the compact
fiber. For a relatively ample class $H$ and any finite basis of divisor classes
$D_j$ near the fiber, $mH\pm D_j$ are ample there for $m$ sufficiently large.
Thus $|D_j\cdot z|\le m H\cdot z$ on the closed cone of curves. The slice
$H\cdot z=1$ is compact and the maximum of $K_X\cdot z$ is attained at an
extreme point. On a $K_X$-positive ray the divisor $K_X+b\Delta_X$ is negative
by Lemma~\ref{fin:lem:boundary}. Since the pair is klt, its non-lc
locus is empty, so the relative ampleness condition there is
automatic. The length theorem \cite[Theorem~13.2, p.~44]{FujCone},
applied over the singleton in the base, gives a rational curve $C$
spanning the ray, with
\[
  2n\ge -(K_X+b\Delta_X)\cdot C
       >(b-1)K_X\cdot C\ge 2n+1 .
\]
The last inequality uses integrality on the smooth source. Hence $-K_X$ is
relatively nef. Relative bigness is automatic here. Indeed,
on a Stein neighborhood in the base take a relatively very ample
divisor $H$. For any Cartier divisor $D$ on the inverse image,
$f_*\OO_X(D-H)$ has rank one by bimeromorphicity. Cartan's theorem~A
supplies a nonzero section, so $D\sim H+E$ with $E\ge0$.
Apply \cite[Theorem~6.4, p.~39]{FujMMP} with zero boundary and $D=-K_X$.
Here $D$ is Cartier and relatively nef, and $D-K_X=-2K_X$ is
relatively nef and big. We obtain relative generation of $-mK_X$
locally on the target, with the same $m=m(n)$ everywhere.

Return to the compact spaces. The evaluation quotient defines a map to the
projectivization in (iii), with image the component dominating $Y_i$. It
factors through its normalization $V_i$. The pullback of the tautological line
bundle to $V_i$ is $h_i$-ample and pulls back on $X_i$ to $-mK_{X_i}$. The map
$g_i$ is locally projective, by the graph embedding over local projective
charts of $f_i$. Since $g_i$ is proper and bimeromorphic with normal
target, $(g_i)_*\OO_{X_i}=\OO_{V_i}$ and its fibers are connected.
The pullback formula for $-mK_{X_i}$ gives numerical triviality of
$K_{X_i}$ on these fibers.

Apply \cite[Theorem~6.2 and Remark~6.3, p.~38]{FujMMP} over $V_i$ to $D=K_{X_i}$ with
$2D-K_{X_i}=K_{X_i}$ relatively nef and big. Near any given fiber, all
sufficiently high powers are generated. A generated numerically trivial line
bundle on a connected projective fiber defines a constant map on its reduction.
Consequently, for each of two consecutive high powers one can take a section
nonvanishing on the whole fiber. By properness, we may shrink downstairs so
that both sections are nowhere vanishing upstairs. Their quotient trivializes
$K_{X_i}$ over the inverse image of that neighborhood. On the open subset of
$V_i$ where $g_i$ is an isomorphism this trivialization identifies $\OO$ with
the canonical sheaf. The complement has codimension at least two by normality.
Taking reflexive extensions of the isomorphism and its inverse gives a
generator of the reflexive canonical sheaf downstairs. The natural meromorphic
comparison of its pullback with $K_{X_i}$ sends that generator to the chosen
nowhere vanishing form, since they agree on the dense isomorphism locus. This
also proves equality of canonical divisors for compatible choices. Hence
$K_{V_i}$ is Cartier and $K_{X_i}=g_i^*K_{V_i}$. The smooth crepant resolution
gives canonical singularities, which are rational and therefore
Cohen--Macaulay. The projection formula identifies the tautological bundle with
$\OO_{V_i}(-mK_{V_i})$.
\end{proof}

\section{Centers of exceptional divisors}\label{fin:sec:centers}

Our next objective is to put the maps $h_i:V_i\to Y_i$ in one proper analytic
family after extraction. We first give an estimate valid on any family of
modifications already constructed. We use additive notation for tensor products
of line bundles.

\subsection{Parameter spaces}
All families are restricted to a neighborhood of a compact central fiber. We
will repeatedly use the following elementary observations about parameters.

\begin{lemma}\label{fin:lem:parameters}
Suppose $t_i\to0$ in a finite-dimensional complex space.
\begin{enumerate}
\item After passage to a subsequence, restriction of the base and resolution,
we may work on a smooth irreducible base germ $(T,0)$ with $t_i\to0$ such that
each proper closed analytic subgerm contains at most finitely many $t_i$.
\item On a smooth irreducible base as in (i), let $r:\cX\to\cY$ be a proper
morphism of spaces proper over $T$, and let $\cF$ be coherent on $\cX$. Off a
proper closed analytic subset of the base, restriction to a fiber commutes with
$R^j r_*\cF$ for all $j$.
\end{enumerate}
\end{lemma}
\begin{proof}
Choose a reduced irreducible subgerm of smallest dimension containing
infinitely many terms. Any smaller proper analytic subset has finitely many
irreducible components as a germ, hence contains at most finitely many terms.
Lift the points to a resolution and extract a convergent subsequence by
properness. If the lifted parameters are contained infinitely often in a proper
analytic subgerm, repeat the minimum dimension choice there. Each repetition
strictly decreases dimension. On the final germ, avoiding a fixed finite
collection of proper analytic subsets costs only finitely many terms.

For (ii), Grauert's direct image theorem \cite[Hauptsatz~I, p.~59]{Grauert} gives coherence. By
Frisch's generic flatness theorem for complex spaces
\cite[Theorem~IV.9, p.~133, and Proposition~IV.14, p.~135]{Frisch}
and the proper mapping theorem,
we can arrange that $\cF$ and the finitely many possibly nonzero $R^j r_*\cF$
are flat over $T$ off a proper closed analytic subset. For one local parameter
$s$ vanishing at a good point, the exact sequence for multiplication by $s$ on
$\cF$ yields
\[
       (R^j r_*\cF)/s(R^j r_*\cF)
                        \simeq R^j r_{s*}(\cF/s\cF).
\]
Here $r_s$ is the map on the hypersurface $s=0$. The next direct image has no
$s$-torsion. The quotients are flat over that hypersurface. Repeating for a
regular system of parameters proves the assertion.
\end{proof}

After adjoining cycle parameters we make the choice in (i) again. If $T'\to T$
is the resulting morphism of pointed bases and a proper closed subgerm of $T$
has already been excluded, its inverse image is still proper in $T'$. Otherwise
all sufficiently late projected terms of the lifted sequence would lie in that
subgerm. For a proper modification or finite surjective change of base we lift
the sequence and take a limit first. We retain all previously imposed open
conditions on the selected fibers. For families of modifications we take the
component obtained by closing the isomorphism locus, followed by resolution
when needed. The original flat family $\cY$ is always pulled back as a flat
family, with central fiber $Z$. In what follows a general parameter means a
point outside a \emph{finite} union of proper closed analytic subsets in a
representative of the germ. The given sequence need not avoid a countable union
of such sets.

After each change to a smooth base germ, $\cY$ is normal near the
central fiber. Indeed, by flatness the parameters cut out $Z$ by
a regular sequence. Since $Z$ has rational singularities it is
Cohen--Macaulay, and so is the total space along $Z$. The family
is smooth at points of $Z_{\sm}$. Thus the singular locus of the
total space meets $Z$ in dimension at most $n-2$. Cutting by the
parameters lowers dimension by at most $\dim T$, so this locus
has codimension at least two near $Z$. Serre's criterion gives
normality. The components are consequently disjoint, and by
connectedness of $Z$ and properness only one remains after shrinking.

After shrinking, the fibers are also normal and irreducible.
Indeed the total space is Cohen--Macaulay near $Z$, hence over a
smaller base by properness. Flatness makes the parameters of the
smooth base a regular sequence at each point of each fiber. The
fibers are therefore Cohen--Macaulay of pure dimension $n$.
The relative nonsmooth locus meets each fiber in dimension at most
$n-2$ by properness and upper semicontinuity of fiber dimension.
Serre's criterion gives normality of the fibers. Upper semicontinuity
of $h^0(\OO)$ for the proper flat family and
$h^0(Z,\OO_Z)=1$ give $h^0(\cY_t,\OO_{\cY_t})=1$ for nearby $t$.
Thus these fibers are connected and hence irreducible.

\subsection{A positive current from the Jacobian ideal}
Omit $i$ and set
\[
             \alpha=\frac{\omega}{2\pi},\qquad
             \beta=\alpha+\frac{\Ric(\omega)}{2\pi}\ge0 .
\]
Both forms are closed. Since $B_{2D}(x_i)=X_i$, Proposition~\ref{sc:massbound}
with $r=2D$, $A=4D^2$ and volume ratio lower bound $v/(2D)^{2n}$ gives
\begin{equation}\label{fin:eq:lone}
              \int_{X_i}|\Ric(\omega_i)|_{\omega_i}\,\omega_i^n\le C(n,D,v).
\end{equation}
Together with volume comparison this bounds $\int_X\alpha^n$ above and below by
positive constants and bounds $\int_X\beta\alpha^{n-1}$ above. By the
Khovanskii--Teissier inequalities,
\begin{equation}\label{fin:eq:mixed}
                       \int_X\beta^j\alpha^{n-j}\le C
                           \qquad(0\le j\le n).
\end{equation}
Indeed, the mixed integrals for $\beta+\epsilon\alpha$ are log concave in $j$.
Their successive ratios are bounded by the first ratio, and we let $\epsilon$
decrease to zero.

Define the ideal $\ideal_f$ by
\[
       \im\big(f^*\textstyle\bigwedge^n\Omega_Y^1\to K_X\big)=
                    \ideal_f K_X .
\]
Denote its divisorial part by $D_f$. In a finite cover by local embeddings
$z_a$ of the total family $\cY$ choose smooth cutoffs $\chi_a\ge0$ subordinate
to the cover with $\sum_a\chi_a^2=1$. Let $J_{a,I}$ be the $n$-minors of
$d(z_a\circ f)$ regarded as local holomorphic sections of $K_X$. For a smooth
metric $h$ on $K_X$ put
\[
 T_f=c_1(K_X,h)+\frac{1}{2\pi}dd^c\log
               \sum_{a,I}(\chi_a\circ f)^2 |J_{a,I}|_h^2.
\]
For any smooth compact modification $a:R\to X$, the same formula using the
pulled-back sections of $a^*K_X$ defines a closed current $T_R$ with
\begin{equation}\label{fin:eq:jac}
       T_R\ge [a^*D_f]-C a^*\alpha,\qquad
                       \{T_R\}=a^*\{\alpha-\beta\}.
\end{equation}
Square brackets around a divisor denote its integration current, and braces denote cohomology classes.

To see the inequality, use a chart on which $\chi_b$ is bounded below. The
minors in any other chart in the sum are linear combinations of those in chart
$b$, with coefficient matrix the exterior power of the differential of a
transition map. On the supports, these maps have local holomorphic extensions
in fixed ambient spaces. After removal of the common factor the resulting
squared norm is $u^*G(f)u$ for a holomorphic vector $u$ and a smooth matrix
metric $G$ with a uniform positive lower bound. The curvature formula for the
logarithm of a squared norm bounds its complex Hessian below by $-C f^*\eta_Y$.
This extends across the common zeros by local \psh{} extension after adding a
smooth local dominating potential in ambient coordinates. The common factor
contributes $[D_f]$ by Poincar\'e--Lelong. Apply \eqref{fin:eq:hermitian}.
Composing these expressions with $a$ gives the same estimate, since the common
factor then contains $a^*D_f$. This proves \eqref{fin:eq:jac} with a constant
independent of $R$.

\subsection{The volume estimate}
Consider a proper family $\rho:\cW\to\cY$ of modifications with an effective
Cartier divisor $\mathcal H$ such that $-\mathcal H$ is relatively ample.
Include the identity with $\mathcal H=0$. The families used below are obtained
by blowing up coherent ideals, taking dominating components and resolving by
blowups. The tautological ideal on a blowup provides such a divisor. For a
composition, tensor the new relatively ample line bundle with the pullback of a
sufficiently high power of the previous one. This property persists under base
change to the dominating component as long as that component is not contained
in the divisor. We work over relatively compact representatives of the base throughout.

On a selected fiber $p:W\to Y$ take a common smooth resolution
\[
                 X\xleftarrow{a}R\xrightarrow{q}W,\qquad fa=pq .
\]
Write $H=\mathcal H|_W$ and assume $W$ is not contained in $\mathcal H$. Fix a
Hermitian form $\eta_W$ on the total space. There is a metric on $-\mathcal H$
with normalized curvature $\theta$ satisfying
\begin{equation}\label{fin:eq:FS}
                        \theta+C_1\rho^*\eta_Y\ge c_1\eta_W
\end{equation}
near the central fiber. Indeed, use relative projective embeddings on an open
cover of the target and combine the local logarithms of the metrics by a
partition of unity pulled back from the target. The curvature is positive on
vertical tangent vectors. Compactness gives \eqref{fin:eq:FS}, as a limiting
unit vector violating the inequality for increasing $C_1$ would be vertical. On
a changed base one adds a positive form in the new parameter directions to the
pullback of $\eta_Y$. This preserves \eqref{fin:eq:hermitian} on the fibers.

Set $A=a^*\alpha$, $B=a^*\beta$. By \eqref{fin:eq:hermitian} and
\eqref{fin:eq:FS} we can choose $C_2$ such that
\begin{equation}\label{fin:eq:Gamma}
 \Gamma=C_2 A+q^*\theta\ge c_1q^*\eta_W,\qquad
                   \{\Gamma\}=C_2\{A\}-\{[q^*H]\}.
\end{equation}
The forms $A,B,\Gamma$ are closed and semipositive. For $r+s+t=n$ we have
\begin{equation}\label{fin:eq:gammapowers}
             \int_R A^rB^s\Gamma^t
                     \le C_2^t\int_X\alpha^{r+t}\beta^s\le C_3 .
\end{equation}
At each step replace one factor $\Gamma$ in cohomology. The subtracted integral
over $q^*H$ is nonnegative. No power of the divisor is estimated separately.
Only the pointwise comparison in \eqref{fin:eq:Gamma} involves the possibly
nonclosed form $\eta_W$.

Let $\cE$ consist of the strict transforms on $X$ of the $h$-exceptional prime
divisors on $V$. If $E\in\cE$, let $E_R$ be its strict transform on $R$ and put
\[
          k_E=\ord_E\ideal_f,\qquad C_E=q(E_R),\qquad d_E=\dim C_E .
\]
At a general smooth point $x$ of $E$ we have
$\operatorname{rank}d(f|_E)_x\le n-2$ since $\dim f(E)\le n-2$.
Adding the normal direction gives $\operatorname{rank}df_x\le n-1$
in any local embedding of $Y$. Thus all the $n$-minors vanish on
$E$, so $k_E\ge1$.

\begin{proposition}\label{fin:prop:centers}
For each fixed family $\cW\to\cY$ as above, and $0\le d\le n-1$, the selected fibers satisfy
\begin{equation}\label{fin:eq:centerbound}
              \sum_{d_E=d} k_E\int_{C_E}\eta_W^d\le C(\cW,d,m).
\end{equation}
The centers are taken with their reduced structure.
\end{proposition}
\begin{proof}
Let $r=n-1-d$. Pair \eqref{fin:eq:jac} with $B^r\Gamma^d$. By \eqref{fin:eq:gammapowers},
\begin{align}
 \sum_{d_E=d}k_E\int_{E_R}B^r\Gamma^d
 &\le \int_R [a^*D_f]B^r\Gamma^d \notag\\
 &\le \int_R\big((C+1)A-B\big)B^r\Gamma^d\le C_4 .\label{fin:eq:upper}
\end{align}
Resolve $E_R$ for the following fiber integration. The map $ga$ on $E_R$ is
bimeromorphic onto a divisor of $V$. The complement of its open
isomorphism locus has dimension at most $n-2$. In a general fiber
over $C_E$ that complement has dimension at most $n-2-d=r-1$
or is empty. Thus an $r$-dimensional fiber component $F$ meets
the open isomorphism locus and has $r$-dimensional image under
$ga$. This image lies in a single fiber of $h$.

Take a positive representative $\lambda$ for $c_1(L)$ on this projective
$h$-fiber. By Proposition~\ref{fin:prop:anti}, on a resolution of $F$ we have
\[
                \{B\}|_F=\{A\}|_F+m^{-1}(ga)^*\{\lambda\}|_F .
\]
All terms in the expansion are nonnegative and the pure $\lambda$ term is at
least $m^{-r}$ by integrality of the degree of the image. For $r=0$ this just
counts points. The other fiber components have nonnegative integrals of $B^r$.
Applying \eqref{fin:eq:Gamma} and integrating over the smooth part of the center gives
\[
             \int_{E_R}B^r\Gamma^d
                \ge c_1^d m^{-r}\int_{C_E}\eta_W^d .
\]
The claimed bound follows from \eqref{fin:eq:upper}.
\end{proof}

The constant in \eqref{fin:eq:centerbound} is allowed to change when a new
family $\cW$ is introduced. For $W=Y$ each nonempty compact irreducible
$d$-dimensional analytic subset in the family has uniformly positive
$\eta_Y$-volume. This follows by taking a finite cover by inner ambient balls
and applying the Euclidean monotonicity formula at a point of the subset, with
radius bounded below in the corresponding larger ball. For $d=0$ the integral
is one. In particular there is $M_0$ independent of all subsequent
modifications such that
\begin{equation}\label{fin:eq:M0}
                      \#\cE_i\le M_0,\qquad 1\le k_E\le M_0 .
\end{equation}
The proof required that $E$ remain a divisor on $V$. We will treat the divisors
contracted by $g$ separately in Section~\ref{fin:sec:models}.

\section{Families of anticanonical models}\label{fin:sec:modelsfamily}

\begin{theorem}\label{fin:thm:Vfamily}
After extraction and changes of parameter as in Lemma~\ref{fin:lem:parameters},
there is a proper family $\cV\to\cY\to T$ inducing $h_i:V_i\to Y_i$ at the
selected parameters. We can take $\cV$ normal and the first morphism projective
locally over $\cY$. There is a projective resolution $\cP\to\cV$ inducing
resolutions of the selected fibers.
\end{theorem}

\subsection{Extracting the divisors}
After \eqref{fin:eq:M0} take a subsequence and number the finitely many
divisors under consideration. Begin with a projective resolution of the total
space of $\cY$ by blowups, using analytic resolution of singularities
\cite[Theorem~1.6, p.~215]{BM}. We use the following observation throughout. For a proper
bimeromorphic map of irreducible spaces proper over a smooth parameter base,
take a dense open set of isomorphism. The complement on either side is a proper
analytic subset. Its general fibers have smaller dimension than the
corresponding ambient fibers, by the fiber dimension theorem and properness.
The smooth source of a resolution is smooth over a general parameter, since the
critical set has proper analytic image of measure zero. Thus on the selected
general fibers the isomorphism locus is dense, and when one of the fibers is
irreducible and the other is smooth, the latter is irreducible as well. We
apply this after each necessary restriction of base, taking the dominating
component. In particular the initial model $p:W\to Y$ is smooth and
bimeromorphic on the selected fibers.

For a divisor $E$ as in Proposition~\ref{fin:prop:centers}, write $a(E,W)$ for
its discrepancy over the smooth $W$, with value zero for a divisor on $W$. At a
general point of $E_R$ the map $a:R\to X$ is an isomorphism. Factoring the
pullback of each ambient top differential of $Y$ through $W$ gives
\begin{equation}\label{fin:eq:orders}
                k_E=a(E,W)+\ord_E\ideal_p ,
 \qquad \ideal_p K_W=\im(p^*\textstyle\bigwedge^n\Omega^1_Y\to K_W).
\end{equation}
The order of the ideal is the minimum of the orders of local generators. Thus
$a(E,W)\le k_E$ without any pullback of $K_Y$. If $C_E$ has codimension $c\ge2$
in $W$, then $a(E,W)$ is a positive integer. Blowing up its reduced ideal and
taking a smooth model $W'$ dominating the blowup gives
\begin{equation}\label{fin:eq:drop}
         a(E,W')\le a(E,W)-(c-1)\ord_E\II_{C_E}\le a(E,W)-1 .
\end{equation}
Indeed one may work at a general smooth point of the center, where the blowup
is smooth and the usual formula for the relative canonical divisor applies.
Further smooth modifications have effective relative canonical divisor. A
center of codimension one realizes the valuation itself, since the local ring
there is a discrete valuation ring.

Here is how to perform each step in a family. Choose an index of a divisor
still to be extracted and pass to a subsequence on which its center has fixed
dimension $d$. At this stage $\cW$ is fixed, and all the centers
are contained in the inverse image of a compact parameter neighborhood.
By \eqref{fin:eq:centerbound} and Bishop compactness, the centers
$C_i$, taken with multiplicity one, have a convergent subsequence
in the space $\mathcal C_d(\cW)$ of compact cycles \cite[Theorem~1, p.~26]{Barlet}.
The limit may have multiplicities. Apply
Lemma~\ref{fin:lem:parameters}(i) to the points $(t_i,[C_i])$ in
$T\times\mathcal C_d(\cW)$ near their limit. Write $T'$ for the
resulting smooth base with maps $a:T'\to T$ and
$c:T'\to\mathcal C_d(\cW)$.

In $\cW\times_T T'$ take the reduced inverse image of the universal
incidence set under $(w,t')\mapsto(w,c(t'))$. Explicitly its support is
\[
 \cC=\{(w,t'):\ w\in\Supp c(t'),\quad s(w)=a(t')\},
 \qquad s:\cW\longrightarrow T .
\]
This is a closed analytic subset proper over $T'$. On each lifted
selected fiber its support is exactly $C_i$, since the cycle $c(t'_i)$
is supported in $\cW_{t_i}$. Restriction to the dominating component
of the pulled-back family preserves this assertion over the good
parameters, where the fibers are smooth and irreducible. Relabel the
base and family. Blow up the reduced ideal of $\cC$, take the dominating
component and resolve. We need no equality of the scheme-theoretic
fiber of $\cC$ with the reduced center at its singular points.

We verify that \eqref{fin:eq:drop} applies on the selected fibers. The family
before blowing up is smooth over the good parameter set. Exclude the
images of the vertical components of $\cC$. For each remaining
component $C_\alpha$ put $d_\alpha=\dim C_\alpha-\dim T$.
After finitely many analytic exclusions, its fibers have dimension
$d_\alpha$. Thus $\max_\alpha d_\alpha=d$, since the selected
fibers of $\cC$ have support $C_i$. For every component with
$d_\alpha=d$, its singular set, its intersections with the other
components and its relative critical locus on the smooth part
are contained in proper analytic subsets of $C_\alpha$.
For the critical locus one may use the rank minors in a local
embedding. Properness and the fiber dimension theorem bound the
dimensions of the corresponding general fibers by $d-1$, with the
empty set understood when $d=0$. The components of smaller relative
dimension obey the same bound. Thus a general point of the selected
irreducible $C_i$ lies on a unique component smooth over the base.
There the reduced ideal of $\cC$ is generated by $c=n-d$ relative
coordinates, so blowing up commutes with passage to the fiber.
The selected new fiber dominates this smooth blowup near the
general point of $C_i$. Its relative canonical divisor over the
blowup is effective, giving \eqref{fin:eq:drop}.
Further resolutions preserve all previously extracted divisors. The new family
has an effective divisor whose negative is relatively ample in the sense of
Section~\ref{fin:sec:centers}, so \eqref{fin:eq:centerbound} applies to it again.

To make the termination argument precise, set
\[
           s_i(W)=\sum_{E\in\cE_i} a(E,W_i).
\]
On the initial resolution, \eqref{fin:eq:orders} and \eqref{fin:eq:M0} give
$0\le s_i(W)\le M_0^2$. If all divisors are already present for infinitely many
parameters, keep those parameters and stop. Otherwise one of the finitely many
indices is missing for infinitely many parameters. Choose that index and keep
just this subsequence. The next resolution dominates the old one on the
retained fibers. Each discrepancy is nonincreasing, and \eqref{fin:eq:drop}
decreases the chosen one by at least one. Hence $s_i(W')\le s_i(W)-1$ on the
entire retained subsequence. This allows at most $M_0^2$ steps, regardless of
the new constants in \eqref{fin:eq:centerbound}. We have obtained
a proper family $\rho:\cW\to\cY$ with $W$ smooth for general
parameters. On each retained fiber every prime divisor of $V$
appears on $W$. Indeed, it either dominates a divisor of $Y$ or
is one of those just extracted.

\subsection{Separating the components}
Write $s:\cW\to T$ and take the total source and parameter base smooth. Wedge
with a local volume form on $T$ to define the map
\[
 \rho^*\textstyle\bigwedge^n\Omega^1_{\cY/T}
               \longrightarrow K_{\cW}\otimes s^*K_T^{-1}
               =\omega_{\cW/T}.
\]
Changing a lift of a relative differential adds only terms killed by the wedge.
On fibers where $s$ is a submersion the image ideal restricts to
$\ideal_p$. Write its full divisorial part as
$\sum e_j B_j+D_{\rm vert}$, where each $B_j$ dominates the base
and no component of $D_{\rm vert}$ does. Removing the full divisorial
part leaves a zero set of codimension at least two. Exclude the
proper analytic image of $D_{\rm vert}$ in the base. The same
codimension bound on the residual zero set holds on general
fibers, and the same dimension check applies to the singular loci and pairwise
intersections of the $B_j$. Each horizontal component is transverse to the
general fiber at its general points. Its multiplicity is consequently
unchanged. On a selected fiber a prime divisor occurs in the divisorial part
precisely when $p$ contracts it. One direction follows by the rank calculation
used for $D_f$ and the other by normality of the target in codimension one.

We must distinguish the irreducible components in a general fiber of a
horizontal divisor. Resolve each $B_j$ and take the Stein factorization of the
resulting proper map to $T$. On a dense analytic open set the finite map is
unramified and the first map is smooth with connected fibers. These fibers are
irreducible. The nonisomorphism locus of the resolution has smaller dimension
in general fibers. Thus the points of the finite factor index exactly the
irreducible components in a general fiber of $B_j$. To order these
points, take the corresponding fiber products of the finite spaces
over $T$. Choose a dominating component with distinct entries over
the unramified locus, then normalize and resolve it. Denote the
resulting base by $T'$. Lift the selected parameters to $T'$ and take
a convergent subsequence by properness. Apply
Lemma~\ref{fin:lem:parameters}(i) anew at its limit. Replace $T'$ by
the resulting smooth germ, composing the labeling maps with this
last change of base. Its general points still map into the previous
good open set since the selected parameters do. In the pullback of
$\cW$ take the component dominating this germ. Over that open set
the smooth irreducible fibers and their labels are unchanged.

Write $\widetilde B_j\to S_j\to T$ for the Stein factorization.
Each label gives a morphism $T'\to S_j$. In
$\widetilde B_j\times_{S_j}T'$ for this morphism take the unique
component dominating $T'$. Uniqueness follows from smoothness
and connectedness of the fibers over the good open set. Its image
in $\cW\times_T T'$ is closed analytic by properness. The strict
transform of this image in the final smooth total space is a
horizontal Cartier divisor. We resolve without changing the
smooth family over the good open set, where this divisor restricts
to the component with the chosen label. The multiplicities computed
above are therefore unchanged. After extraction we may fix the
subset of labels corresponding to divisors exceptional over $Y$
that appear on $V$. Call these components marked.

\begin{lemma}\label{fin:lem:direct}
On a selected fiber let $F'$ be the sum of the unmarked $p$-exceptional prime
divisors $Q$ with coefficients $e_Q=\ord_Q\ideal_p$. Then
\begin{equation}\label{fin:eq:direct}
 p_*\big(K_W^{-m}\otimes\OO_W(mF')\big)
       =h_*K_V^{-m}=f_*K_X^{-m}.
\end{equation}
The divisors $F'$ are restrictions of one Cartier divisor on the final smooth total space.
\end{lemma}
\begin{proof}
The last assertion follows by summing the unmarked horizontal components with
the multiplicities just computed. To compare the sheaves, let $Y^0\subset
Y_{\sm}$ be the common isomorphism locus of $p$ and $h$, with inclusion $j$.
Its complement has codimension at least two. Both sides embed into
$j_*K_{Y^0}^{-m}$ and can be compared on small open subsets of $Y$.

Take a common smooth resolution $W\xleftarrow{a}R\xrightarrow{b}V$. The
identifications by top differentials compare the line bundles as sheaves of
meromorphic forms locally. A section on the left of \eqref{fin:eq:direct} is
holomorphic along every prime divisor on $V$ because its corresponding divisor
on $W$ is absent from $F'$. Normality gives extension on $V$. Conversely, a
section of $K_V^{-m}$ has pole order at most $m\,a(Q,V)$ along $Q$ when viewed
as an anticanonical tensor on $W$, by the identity
\[
                     b^*K_V^{-m}=K_R^{-m}(mK_{R/V}).
\]
Every ambient top differential of $Y$ pulls back to a holomorphic section of
$K_V$ on $V_{\sm}$ and extends because $K_V$ is invertible and $V$ normal.
Taking orders on $R$ gives
\[
                         0\le a(Q,V)\le e_Q .
\]
For a divisor appearing on both $W$ and $V$ there is no pole. This proves the
other inclusion. The last equality follows from crepancy and the projection formula.
\end{proof}

\begin{proof}[Proof of Theorem~\ref{fin:thm:Vfamily}]
Let $\cF'$ be the total divisor in Lemma~\ref{fin:lem:direct}. Apply
Lemma~\ref{fin:lem:parameters}(ii) to the single sheaf
\[
             \II=\rho_*(\omega_{\cW/T}^{-m}\otimes\OO_{\cW}(m\cF')) ,
\]
that is, to the indicated direct image of the line bundle. Its restriction at
$t_i$ is the sheaf in \eqref{fin:eq:direct}. Projectivize $\II$ and let $G$ be
the reduced closure of the graph over the dense open set where $\II$ is
invertible. Resolve $r:\widehat G\to G$ and take its Stein factorization. This
gives the normalization $\cV$ of $G$.

For general parameters, $\widehat G_t$ is smooth and its isomorphism locus over
$\cY_t$ is dense by the dimension argument at the start of this section.
Projectivization commutes with restriction because symmetric powers commute
with base change. Work over the dense open subset of $\cY$ where $\II$ is a
line bundle and the graph resolution is an isomorphism. Its intersection with a
general fiber is dense on both sides. The proper image of $\widehat G_t$ is
therefore the closure of that section of $\PP_{\cY_t}(\II|_{\cY_t})$, with the
reduced structure. Write $\nu:\cV\to G$ for the finite map. Using base change
for a finite morphism and Lemma~\ref{fin:lem:parameters}(ii) for $r$ gives
\[
             (\nu_t)_*\OO_{\cV_t}
        =(\nu_*\OO_{\cV})|_{G_t}
        =(r_*\OO_{\widehat G})|_{G_t}
        \simeq r_{t*}\OO_{\widehat G_t}
\]
as algebras. The right side kills the nilradical of $G_t$ and is the
normalization algebra of its reduced support, because $r_t$ is proper and
bimeromorphic onto this support with smooth source. This proves the assertion
even if the scheme-theoretic fiber $G_t$ is nonreduced.
Proposition~\ref{fin:prop:anti} now identifies $\cV_{t_i}$ with $V_i$. A
resolution of the total space by blowups gives $\cP$ with the stated property,
again by generic smoothness and density of the isomorphism locus.
\end{proof}

\section{Local monodromy in degree two}\label{fin:sec:disk}

We now work with deformations of rational singularities. All cohomology in this
and the next two sections has rational coefficients unless otherwise indicated.
For a complex space $B$ let $B_{\sm}$ denote its analytic smooth locus.

\subsection{Rational singularities in families}
We recall the facts about rational singularities that we need. If a flat family
over a smooth germ has a central fiber with rational singularities, its total
space has rational singularities near that fiber. The same holds for the
inverse images of smooth coordinate subspaces through the origin and after any
change to a smooth base germ with the same central fiber. For the latter
assertion apply the former to the pulled-back flat family.

We give a Cartier divisor argument for the analytic analogue of
Elkik's deformation theorem \cite[Theorem~2, p.~145]{Elkik}. Let $S\subset B$ be a Cartier divisor with rational
singularities. Near $S$ the space $B$ is Cohen--Macaulay and smooth at smooth
points of $S$, hence normal after shrinking by Serre's criterion. Take an
embedded resolution $r:\widehat B\to B$ with smooth strict transform $\widehat
S$. By the residue sequence and Grauert--Riemenschneider vanishing the map
\[
            r_*\omega_{\widehat B}(\widehat S)\longrightarrow
                             \omega_S
\]
is onto. Here we used rationality of $S$. The source is a subsheaf of
$\omega_B(S)$, and the map agrees with residue on a dense smooth open set of
$S$, hence everywhere. Nakayama's lemma gives equality with $\omega_B(S)$.
Multiplication by a local defining equation of $S$ gives $r_*\omega_{\widehat
B}=\omega_B$, since its pullback vanishes along $\widehat S$. The canonical
sheaf criterion for rational singularities gives the assertion. Apply this
successively to parameter coordinates.

For a flat disc deformation $u:M\to\Delta$ we will also use rationality of the
nearby fibers. On a slightly larger representative take a resolution
$r:\widehat M\to M$ isomorphic over $M_{\sm}$. Over a compact
subrepresentative, after shrinking the disc, the nonzero levels of $u r$ are
smooth. Indeed the function is constant on each critical component and only
finitely many local components occur near the compact set. Similarly the
isomorphism locus is dense in the fibers on both sides, by excluding levels
containing a component of the exceptional locus or of its image of fiber
dimension. Apply $Rr_*$ to the exact sequence for multiplication by $u r-t$.
Rationality of $M$ gives $r_{t*}\OO_{\widehat M_t}=\OO_{M_t}$ and vanishing of
all higher direct images. This proves normality and rationality on these
representatives. A general affine hyperplane section of a space with rational
singularities again has rational singularities. We may take the section
transverse to the prescribed positive-dimensional strata. This follows by
taking a general smooth inverse image on a resolution, applying the restriction
sequence to the structure sheaf and using Bertini's theorem. In using this fact
we allow the point on the stratum to vary.

\begin{lemma}\label{fin:lem:h1}
If $(B,z)$ is a germ with rational singularities, then
\[
                     \varinjlim_{U\ni z} H^1(U_{\sm},\Q)=0 .
\]
\end{lemma}
\begin{proof}
Take a projective resolution $r:\widehat B\to B$, isomorphic on $B_{\sm}$, with
exceptional set a divisor with simple normal crossings. Over a small Stein
neighborhood $U$, $H^1(r^{-1}U,\OO)=0$. A holomorphic unit on the inverse image
descends to a unit on $U$ and has a logarithm after shrinking. The exponential
sequence therefore gives vanishing of the direct limit of $H^1(r^{-1}U,\Z)$. In
degree two, cohomology with support in the exceptional divisor is generated by
the fundamental classes of the exceptional prime divisors. This follows from
the Thom isomorphism after removing sets of complex codimension at least two in
the smooth source. The map to ordinary cohomology is injective as a germ. A
relation would give an exceptional divisor numerically trivial on all
contracted curves over a smaller neighborhood. The negativity lemma applied
with both signs gives zero for every coefficient. The support exact sequence
proves the claim. Small conical representatives, or proper base change on the
resolution, allow passage to rational coefficients.
\end{proof}

\subsection{Nearby fibers}
Let $u:(M,x)\to(\Delta,0)$ be a flat deformation whose central fiber has a
rational singularity of dimension $d\ge2$ at $x$. Choose an embedding in a ball
times the disc and a Whitney stratification adapted to the central fiber and
the relative smooth locus. We use the Thom $a_u$ condition for a holomorphic
function \cite[Theorem~4.2.1]{BMM}. For a small transverse closed ball put
\[
 U_t=M_t\cap\overline B_\epsilon,\quad
 S_t=(M_t)_{\sing}\cap\overline B_\epsilon,\quad
 U_t^*=U_t\setminus S_t,\quad
 L_t=M_t\cap\partial B_\epsilon,\quad L_t^*=L_t\setminus S_t .
\]
For small $t\ne0$ the stratified pair is locally trivial over the punctured
disc. The boundary has a stratified collar. The notation $L_0^*$ refers to the
part of the central link in the analytic smooth locus.

\begin{theorem}\label{fin:thm:monodromy}
For a sufficiently small representative as above, $H^0(U_t^*)=\Q$,
$H^1(U_t^*)=0$, and the monodromy on $H^2(U_t^*)$ has finite order.
\end{theorem}

\begin{proof}
For a smooth central germ the assertion is immediate. For general $d$,
Poincar\'e--Lefschetz duality on the open manifold with boundary and the
description of Borel--Moore homology using the compact pair give
\begin{equation}\label{fin:eq:PL}
           H^j(U_t^*,L_t^*)\simeq H_{2d-j}(U_t,S_t).
\end{equation}
The interior of $U_t$ is Stein and the collar makes its inclusion a homotopy
equivalence. The Andreotti--Frankel--Hamm theorem \cite{Hamm} gives homotopy
dimension at most $d$. Also $\dim_\R S_t\le2d-4$.

Suppose $d=2$. The central singularity is isolated, and the outer boundary is
smooth over the whole disc. Its link is a rational homology three-sphere and an
$L$-space in the sense of Heegaard Floer theory \cite[Theorem~1.3, p.~2]{Nem}. The
nearby fibers have at most finitely many singularities, all rational. By
\eqref{fin:eq:PL} restriction to the outer boundary is injective in degrees
zero and one, proving the first two assertions.

Resolve the singularities in the interior of one nearby fiber. The resulting
compact smooth surface $\widehat U_t$ with boundary is a strong symplectic
filling of $L_t$. Indeed a resolution by blowups admits a relatively ample line
bundle $\OO(-E)$ with $E$ effective and exceptional. Choose a metric positive
along the exceptional fibers and flat in the natural trivialization on an outer
collar. Interpolate the metrics away from the exceptional set. A small positive
multiple of its curvature added to the pullback of the ambient strictly \psh{}
Levi form is \kah{} and agrees with the ambient form near the strictly
pseudoconvex boundary. By \cite[Theorem~1.4]{OS} we have $b_2^+(\widehat
U_t)=0$. The boundary is a rational homology sphere, so the intersection
pairing is nondegenerate and negative definite.

Remove disjoint open conical neighborhoods of the interior singularities. The
remaining manifold is a deformation retract of $U_t^*$. Each new boundary
component is a rational homology sphere. Mayer--Vietoris for gluing back the
resolved neighborhoods gives an injection $H_2(U_t^*)\hookrightarrow
H_2(\widehat U_t)$ preserving intersection numbers. They can be computed on
compact cycles in the interior. The monodromy acts by orientation-preserving
homeomorphisms of the smooth parts and preserves the integral lattice modulo
torsion with this negative definite form. Its isometry group is finite. Duality
over $\Q$ gives the result for $H^2(U_t^*)$.

Assume $d\ge3$ and argue by induction. The right side of \eqref{fin:eq:PL}
vanishes for $j\le2$, since $2d-j>d$ and $2d-j-1>2d-4$. It suffices to prove
the assertions on $L_t^*$.

Put $M^\times=u^{-1}(\Delta^*)$ and let $j:M^{*,\times}\hookrightarrow
M^\times$ be the inclusion of the relative smooth locus there. We use unshifted
nearby cycles. Let $\widetilde j:M^{*,\times}\hookrightarrow M$
be the inclusion. Its complement is analytic, so
$R\widetilde j_*\Q$ is constructible by
\cite[Theorem~2.5(c), p.~7]{MS} applied to the constant sheaf on $M$.
Its restriction to $M^\times$ is $Rj_*\Q$. Thus the nearby cycles
are constructible by \cite[Corollary~4.12, p.~65]{MS}. Write
\[
       \Psi=\left.(\psi_u Rj_*\Q)\right|_{L_0},\qquad
                          \Psi^q=\HH^q(\Psi).
\]
Choose the Whitney stratification adapted also to the central nearby cycle
sheaves before fixing the link radius. We use constructibility and the covering
space definition of nearby cycles as in \cite[Definition~4.1, p.~61]{MS}. We claim there is
a monodromy-equivariant spectral sequence
\begin{equation}\label{fin:eq:nearby}
             H^p(L_0,\Psi^q)\ \Longrightarrow\ H^{p+q}(L_t^*).
\end{equation}

Here the smooth parts of the fibers need not be proper. To verify the target,
let $\widetilde{\Delta^*}\to\Delta^*$ be the universal cover and
\[
             h:M^{*,\times}\times_{\Delta^*}\widetilde{\Delta^*}
                     \longrightarrow M
\]
the natural map. Since a covering map is locally a homeomorphism, pullback by
this cover commutes with the derived direct image of $j$, as is seen on evenly
covered sets. The definition gives $\Psi=(Rh_*\Q)|_{L_0}$. Compactness of $L_0$ gives
\begin{equation}\label{fin:eq:linklimit}
      \mathbb H^k(L_0,\Psi)
            \simeq\varinjlim_{V\supset L_0} H^k(h^{-1}V,\Q).
\end{equation}
Indeed, sections on a compact subset of the ambient metric space are the direct
limit of sections on its open neighborhoods. The restriction of a flabby sheaf
to that compact subset is soft, since each closed subset of it is compact as
well. Apply this to a flabby resolution computing $Rh_*$ and use exactness of
filtered direct limits.

A cofinal system in \eqref{fin:eq:linklimit} consists of the sets
\[
         V_{\delta,\rho}=\{\,\big||z|-\epsilon\big|<\delta,\quad
                                         |u|<\rho\,\}\subset M
\]
in the chosen embedding. Take $\delta$ small and then $\rho$ small depending on
$\delta$. On the central strata in the closed annulus the radius is submersive.
By Thom's condition the radius and $u$ are jointly submersive on the nearby
strata over the punctured disc. The map of the full annular family to the
interval of radii times the punctured disc is proper over the open target. The
first isotopy lemma gives a bundle of stratified pairs, preserving the relative
smooth part. After passing to the universal cover the base is contractible, so
restriction to a lifted fiber of radius $\epsilon$ induces an isomorphism with
$H^k(L_t^*)$. For nested annuli and discs, use the same lifted parameter in the
smaller disc and compare the two restriction maps. This identifies the
transition maps by parallel transport and the deck action with monodromy, up to
the choice of generator. The hypercohomology spectral sequence now gives
\eqref{fin:eq:nearby}.

We describe their stalks along the central link. Each central stratum meeting
the link has positive complex dimension, since we made $x$ a stratum and chose
the ball to exclude other zero-dimensional strata. The nearby cycle sheaves
with their monodromy are locally constant along each such stratum
of the ambient central fiber before restriction to the link. On each
connected stratum choose a general point $y$ and a transverse affine hyperplane
$w=0$ through it, with $dw$ nonzero along the stratum. We may choose the point
and the hyperplane together so that the central slice has rational
singularities. Indeed the hyperplanes meeting a small open piece of the stratum
transversely contain an open set in the space of hyperplanes, to which the
general section assertion applies. The point need not lie on the sphere, since
stalks can be transported along the stratum.

In ambient coordinates $(z,w)$ about $y$, take boxes $|z|\le e$, $|w|\le a$.
Choose $e$ so small that every sphere $|z|=e'$ with $0<e'\le e$
is transverse to the strata of the central slice. Indeed a sequence
of stratified critical points of $|z|^2$ approaching the center
would, by real analytic curve selection, give an arc in a single
stratum on which the radius is both positive and constant, yet tends
to zero. Take $e$ also in this range for the stratification used
in the induction hypothesis on the slice. By
Whitney regularity $w$ is submersive on the nearby central strata. On the side
$|z|=e$ the same holds for small $a$ by transversality and compactness. Thom's
condition now gives submersivity of $(u,w)$ on all nearby strata and on that
side for sufficiently small $t\ne0$. The first isotopy lemma gives local
triviality over the $w$-disc at fixed $t$. Inclusion of $w=0$ induces a
cohomology isomorphism on the smooth parts, equivariant for monodromy since the
inclusion is over the punctured $t$-disc. Here a smaller open box gives the
same cohomology by the transverse collars. The slice is flat over the disc.
Indeed $u$ is a nonzerodivisor by flatness, and $w$ is a nonzerodivisor modulo
$u$ by the choice of slice. The regular sequence $u,w$ can be permuted in the
local ring, so $u$ remains a nonzerodivisor on the slice. Its smooth locus is
exactly the transverse intersection with the smooth locus of the fiber. At a
singular point cutting by one equation lowers the embedding dimension by at
most one. The boxes form a cofinal system. For two nested sufficiently small
boxes the restrictions commute with the slice inclusions, and on the slice the
restrictions are isomorphisms by transversality on the intervening annulus for
sufficiently small $t$. Thus the computation gives the nearby cycle stalk.

The induction hypothesis gives $\Psi^0=\Q$ by the natural map, $\Psi^1=0$, and
finite monodromy on the stalks of $\Psi^2$. The monodromy endomorphism of a
local system is determined at one point of each connected stratum. There are
only finitely many relevant connected strata near the compact link. Taking a
common multiple of the stalk orders gives a power acting trivially on $\Psi^2$
and therefore on $H^0(L_0,\Psi^2)$. To compute the low-degree terms on the
central link, write $j_0:L_0^*\hookrightarrow L_0$. The local stratified collar
of the sphere identifies smooth-locus germs on the link, up to a real interval,
with the corresponding germs in $M_0$. Normality and Lemma~\ref{fin:lem:h1}
give $(j_0)_*\Q=\Q$ and $R^1(j_0)_*\Q=0$. Thus Leray gives
\[
 H^1(L_0)\simeq H^1(L_0^*),\qquad H^2(L_0)\hookrightarrow H^2(L_0^*).
\]
The first group on the right vanishes by the same lemma at $x$, since the
punctured central germ is stratified conical and $x$ is singular. The link is
connected by normality. Thus \eqref{fin:eq:nearby} gives the assertions in
degrees zero and one and the exact sequence
\begin{equation}\label{fin:eq:edge}
 0\longrightarrow H^2(L_0)\xrightarrow{\iota} H^2(L_t^*)
                  \longrightarrow H^0(L_0,\Psi^2).
\end{equation}
In fact $E_2^{2,0}$ survives and $E_\infty^{0,2}$ is a subspace of $E_2^{0,2}$.

It remains to exclude a unipotent extension in \eqref{fin:eq:edge}. By the
injection just proved and the universal coefficient theorem we can choose
finitely many compact two-cycles in $L_0^*$ detecting $H^2(L_0)$. Near their
supports the boundary family is a smooth submersion over the whole disc.
Horizontal lifts with cutoffs transport the cycles along radial segments,
giving continuous families over the disc after shrinking. Let
$P:H^2(L_t^*)\to\Q^s$ be evaluation on these transported cycles. The
transported homology classes are single valued, since the transport is defined
over the full disc and varies continuously on the finite union of the cycle
supports. Thus for monodromy $T$ we have $PT=P$. The map $\iota$ is induced by
the unit $\Q_{L_0}\to\Psi$, which is the identity in degree zero under the
preceding identification. In \eqref{fin:eq:linklimit}, one represents a central
class by an extension to a sufficiently small annular neighborhood and pulls
the extension back to the cover. The extension exists by the same compactness
argument. A transported cycle and its central cycle are homologous in that
neighborhood by the radial transport. Therefore $P\iota$ is evaluation on the
original cycles and is injective. For a power killing the monodromy on the
right of \eqref{fin:eq:edge}, we obtain
\[
              (T^N-1)H^2(L_t^*)\subset\im\iota\cap\ker P=0 .
\]
Restriction from $U_t^*$ is injective by \eqref{fin:eq:PL}. This proves the theorem.
\end{proof}

\section{Local divisor classes in a flat family}\label{fin:sec:class}

\subsection{The analytic local class group}
We recall the rational coefficient form of Flenner's local class group formula
\cite[Satz~6.1]{Fle}. We give the argument for the analytic germs that occur
here. The local class group is the group of Weil divisor germs modulo principal
divisor germs.

\begin{proposition}\label{fin:prop:class}
For a rational singularity $(B,z)$ the first Chern class induces an isomorphism
\begin{equation}\label{fin:eq:class}
     \Cl(\OO_{B,z})\otimes_\Z\Q
         \ \simeq\ \varinjlim_{U\ni z} H^2(U_{\sm},\Q).
\end{equation}
\end{proposition}
\begin{proof}
Write $d=\dim B$ and $j:B_{\sm}\hookrightarrow B$. Choose a small Stein
representative and a projective resolution $r:\widehat B\to B$ which is an
isomorphism over $B_{\sm}$. Normalize the intersection complex by
$I=\IC_B[-d]$, so that $I$ restricts to $\Q$ in degree zero on $B_{\sm}$. The
natural morphism induces
\begin{equation}\label{fin:eq:IC}
                     \tau_{\le2}I\simeq\tau_{\le2}Rj_*\Q .
\end{equation}
Indeed, at a general point of each codimension two singular stratum a
transverse surface section has a rational singularity. The link of this surface
is a rational homology sphere. By the local stratified product structure the
stalk of $R^2j_*\Q$ is zero there. The remaining exceptional strata can be
taken to have codimension at least three, by constructibility and refinement.
In Deligne's construction across strata of complex codimension $c$, the middle
perversity truncation is $\tau_{\le c-1}$. At $c=2$ the discarded degree two
stalks are already zero. Subsequent truncations preserve all degrees through
two, and derived direct images of open immersions preserve cohomological lower
bounds. This gives \eqref{fin:eq:IC}.

Embed $B$ as a closed subspace of a smooth ball and compose $r$ with that
embedding. The composite is projective. By the decomposition theorem and strict
support decomposition for this morphism of complex manifolds
\cite[Theorem~1, p.~1]{Saito}, $I_\R$ is a direct summand of $Rr_*\R$, identifying
complexes with their closed direct images. The summand map can be normalized to
restrict to the identity over $B_{\sm}$. Its composition with the restriction
to $Rj_*\R$ is the natural map by adjunction. By \eqref{fin:eq:IC} the restriction
\[
                    (R^2r_*\Q)_z\longrightarrow(R^2j_*\Q)_z
\]
is surjective. Here surjectivity over $\R$ implies surjectivity over $\Q$,
since the restriction is rational and the stalks are finite-dimensional.

After shrinking and clearing denominators, a lifted class is the first Chern
class of a line bundle on $r^{-1}U$. This follows from $H^2(r^{-1}U,\OO)=0$, by
rationality and the Stein property of $U$, and the exponential sequence. We can
clear denominators on the resolution by proper base change and finite
triangulability of the compact exceptional fiber. The double dual of the direct
image of the line bundle is a rank one reflexive sheaf on $U$, giving the
desired Weil class.

For injectivity, pull a rank one reflexive sheaf back to the resolution and
take its double dual. If the Chern class on the smooth locus vanishes
rationally as a germ, the support sequence expresses this lifted Chern class as
a rational combination of exceptional divisor classes. After clearing
denominators and removing these divisors, a further positive power has integral
Chern class zero on a smaller neighborhood. By $H^1(r^{-1}U,\OO)=0$ it is
trivial there. Restricting to $U_{\sm}$ and extending reflexively proves that
the original class is torsion.
\end{proof}

\subsection{A common choice of neighborhoods}
We work with the proper flat family $\pi:\cY\to T$ of
Proposition~\ref{fin:prop:family}, after the parameter changes of
Theorem~\ref{fin:thm:Vfamily}. Its central fiber has rational singularities by
Proposition~\ref{fin:prop:klt}. Write $\cY^*$ for the locus where $\pi$ is
smooth. On each fiber this is its smooth locus by flatness. We always shrink
around the central fiber. The following assertion concerns only $\cY$, even
when the central fiber of $\cV$ is poorly behaved.

\begin{lemma}\label{fin:lem:balls}
After a proper modification of the parameter space, resolution, and the choices
of Lemma~\ref{fin:lem:parameters}, there is a polydisc about $0\in T$ with
\[
      T^\circ=(\Delta^*)^a\times\Delta^{b-a},\qquad b=\dim T,
\]
such that $t_i\in T^\circ$ for all sufficiently large $i$. At every point of
$\cY_0$ one can take arbitrarily small coordinate balls for which the following
assertions hold after shrinking the parameter polydisc.
\begin{enumerate}
\item The pair consisting of the fiber in the closed ball and its smooth part,
with the outer boundary included, is topologically locally trivial over $T^\circ$.
\item The smooth part of the fiber in the ball is connected, has vanishing
first cohomology and has finite monodromy in degree two.
\end{enumerate}
For any finite selection of such balls a single change of base by powers of the
first $a$ coordinates makes all the second cohomology systems constant.
\end{lemma}

\begin{proof}
Choose a complex analytic Whitney stratification adapted to $\cY^*$. We can
work with finitely many strata near the compact central fiber, with analytic
closures. Remove from the parameter base the images of vertical strata and the
critical values of the other strata. To obtain a proper closed analytic set
containing these bad values, resolve each stratum closure isomorphically over
the stratum. The critical set of its projection has proper image by proper
mapping and Sard's theorem. Over the remaining open set the strata are submersive.

For each such stratum $S$ consider in a relative embedding into $B^N\times T$ the graph closure
\begin{equation}\label{fin:eq:grass}
     G_S=\overline{\{(y,T_y S_{\pi(y)}):y\in S,\ \pi(y)
                                    \text{ a good parameter}\}} .
\end{equation}
Put $e=\dim S-b$. On the reduced closure $\overline S$ take the
relative Grassmann space of rank $e$ quotients of
$\Omega^1_{\overline S/T}$. It is a closed subspace of the corresponding
Grassmann space for $\Omega^1_{\cY/T}|_{\overline S}$ since the former
sheaf is a quotient of the latter. Over the submersive part of $S$
the former sheaf is locally free of rank $e$, so there is just one
such quotient up to isomorphism. Its dual is the fiber tangent plane
in \eqref{fin:eq:grass}. Taking the reduced closure of this section, or equivalently
the union with reduced structure of the components dominating the
respective irreducible components of $\overline S$, gives $G_S$. Thus the local closures are
analytic and fit together in a space proper over $\cY$.

For each horizontal $S$, the complement of the graph over $S$ in its closure,
over the current good set, is contained in the inverse image of $\overline
S\setminus S$. This is a proper analytic subset of $G_S$. If $e=\dim G_S-b$,
exclude the parameters for which its fiber has dimension at least $e$. By
properness and the fiber dimension theorem this is a proper analytic exclusion.
Each component of a nonempty graph fiber has dimension at least $e$, since $b$
equations cut out the fiber in the pure-dimensional graph closure. Thus the
actual graph is dense in every remaining fiber.

The disjoint union of the finitely many $G_S$ is proper over $T$. Apply
Hironaka's flattening theorem for proper analytic maps \cite{Hir} to its
structure sheaf. On the modified base take the strict transform, given by
quotienting out the torsion over the new base. Each graph is then flat over
that base. Include the exceptional values of the modification in the excluded
set, and resolve the base and the inverse image of the excluded set together.
Locally the complement of the remaining good set is a union of coordinate
hyperplanes. Pull back the already flat graphs to this resolution. They remain
flat, and retain their fibers over good parameters. In particular the same
construction works for all graph closures before any ball or disc is chosen.
Lift the sequence. If a smaller parameter germ is required, repeat the
construction there. Each such restart decreases the dimension. For a
zero-dimensional base, $T^\circ=T$ is a point and the assertions on cohomology
follow by applying Theorem~\ref{fin:thm:monodromy} to the constant disc family.
We henceforth take $b>0$.

Fix a disc through the new origin whose punctured part lies in $T^\circ$. We
claim that every point of every central graph fiber can be approached by actual
fiber tangent planes along this one disc. This statement concerns all the
limits of planes, including those over positive-dimensional subsets of the
central fiber. Indeed each neighborhood of the point has open image containing
zero by flatness. It therefore meets the graph fibers over all sufficiently
small nonzero points of the disc. Use density of the actual graph in these
fibers and then a decreasing sequence of neighborhoods. On the disc family take
a Whitney stratification refining the inverse images of the strata and
satisfying Thom's condition for the disc coordinate. Along the sequence just
constructed, pass to a fixed finer stratum and a limit of its fiber tangent
spaces. These spaces lie inside the original fiber tangent planes. Their limit
contains the tangent space of the central stratum at the point by Thom's
condition. Hence every possible limiting plane over that point, from any
sequence of good parameters, contains this central tangent space.
Indeed compactness of the Grassmann fibers supplies a convergent
subsequence. Its limit lies in the transformed graph because that
graph is closed in the pulled-back relative Grassmann space and
contains the graphs over every good parameter.

Choose a small sphere transverse to the resulting central strata. Failure of
transversality on nearby good fibers would give a limiting plane contained in
the tangent hyperplane of the sphere, contradicting the preceding inclusion.
Apply the first isotopy lemma on the closed balls with the boundary strata
included. This proves (i), and a collar gives the same cohomology for open balls.

For $a>0$ take the finitely many monomial discs whose first $a$ exponents are
$(1,\ldots,1)$ and $(1,\ldots,1)+e_j$ for $1\le j\le a$. The other coordinates
may be zero. Choose the radius in the common range of sufficiently
small radii for the finitely many disc families, transverse to all
the central stratifications used in the proof of
Theorem~\ref{fin:thm:monodromy}. Each pullback is flat with the same
central fiber. By Theorem~\ref{fin:thm:monodromy} the smooth part has the
asserted low cohomology and each of these loops acts with finite order on
$H^2$. Since $\pi_1(T^\circ)=\Z^a$, the differences of the indicated loops give
generators and the whole image is finite. For $a=0$ use an ordinary disc and
simple connectivity of the parameter polydisc. Finally take common multiples of
the orders for finitely many balls. The resulting power maps kill the monodromies.
\end{proof}

\subsection{Extension across the parameter divisors}

Fix a point $y\in Z$. In a ball as in Lemma~\ref{fin:lem:balls}, let $U$ be the
part of $\cY^*$ in the open ball, and put $U^\circ=U\cap\pi^{-1}(T^\circ)$. We
may choose a section $\sigma:T\to U$ through a smooth point of the central
fiber, by the holomorphic submersion theorem. We shall distinguish the ball on
which a fiber class is given from the smaller neighborhood on which it is
represented by a divisor.

\begin{lemma}\label{fin:lem:extend}
After trivializing the monodromy in degree two for the chosen ball,
each class in $H^2(U\cap\pi^{-1}(t),\Q)$, $t\in T^\circ$, is
represented on a smaller neighborhood of $y$ by the first Chern class
of a rational Weil divisor on the total space. Here the cohomology is
taken on the smooth part of the fiber in the open ball. The
representation holds on all the good fibers under parallel transport.

Conversely, suppose a Weil divisor on the ball has zero first Chern
class in $H^2(U\cap\pi^{-1}(t),\Q)$ for one $t\in T^\circ$.
It is $\Q$-Cartier near each point of the central fiber in the ball.
This assertion does not require trivial monodromy.
\end{lemma}

\begin{proof}
Write $\pi^\circ:U^\circ\to T^\circ$ for the restriction.
The stratified trivializations of the closed balls in
Lemma~\ref{fin:lem:balls} preserve both the outer boundary and the
relative smooth locus. Removing the boundary and the singular parts
therefore gives a locally trivial bundle. In particular the stalks
of $R^q\pi^\circ_*\Q$ are the ordinary cohomology groups of the
open smooth fiber parts. Connectedness, the vanishing of
$R^1\pi^\circ_*\Q$ and the section give an exact sequence
\begin{equation}\label{fin:eq:leray}
 0\longrightarrow H^2(T^\circ)\longrightarrow H^2(U^\circ)
 \longrightarrow H^0(T^\circ,R^2\pi^\circ_*\Q)\longrightarrow0 .
\end{equation}
In fact, in the Leray spectral sequence the only possible obstruction to
surjectivity is the differential $d_3^{0,2}$ into $H^3(T^\circ)$. Its image
vanishes because pullback from the base is injective by the section. When the
monodromy is trivial, any fiber class therefore has a lift $\xi\in
H^2(U^\circ)$. Subtracting the pullback of $\sigma^*\xi$, we arrange that
\begin{equation}\label{fin:eq:normalized}
                              \sigma^*\xi=0 .
\end{equation}

Let $D_j=U\cap\{t_j=0\}$ for $1\le j\le a$. These are smooth divisors with
simple normal crossings in $U$. Delete their pairwise intersections from $U$ to
obtain $U'$, and put $D_j^\circ=D_j\cap U'$. The Gysin sequence gives
\[
 H^2(U')\longrightarrow H^2(U^\circ)
             \xrightarrow{\partial}\bigoplus_j H^1(D_j^\circ).
\]
On $D_j$ with the triple intersections removed, apply the Gysin sequence once
more. The obstructions to extending $\partial_j\xi$ are locally constant
functions on the open double intersections. Up to signs their values are the
integrals of $\xi$ on small normal two-tori.

We compute these functions as germs at $y$. The full inverse image of each
coordinate intersection is a normal irreducible germ there by
Section~\ref{fin:sec:disk}. On a sufficiently small irreducible representative,
deleting the other coordinate divisors and the locus where $\pi$ is not smooth
leaves a connected open set. It suffices to evaluate the integral near a
section through a central smooth point close to $y$. This gives the same value
as at $\sigma$. Indeed, the two central smooth points can be joined by a
compact path in the smooth part of the central fiber in the original ball,
using local conical structure and normality. Lift radial segments
in the parameter polydisc from this compact path using a smooth
horizontal distribution, shrinking the polydisc once. We may take the
local sections at the endpoints to be smooth sections obtained by
these lifts, since any two local sections through the same point are
homotopic through sections in a submersion chart after shrinking.
The lifts of a small normal two-torus, with all remaining deleted
coordinates fixed and nonzero, give a homology between the two tori
in $U^\circ$. This comparison uses the original ball, where $\xi$
is defined. Equation~\eqref{fin:eq:normalized} gives zero.

It follows that $\partial_j\xi$ extends to $D_j$ near $y$, since the triple
intersections have complex codimension at least two in $D_j$. The full inverse
image of $\{t_j=0\}$ has rational singularities. In its smooth locus the
complement of $D_j$ has codimension at least two. Indeed, the nonsmooth locus
in the central fiber has this codimension, and the same dimension bound holds
on nearby fibers by properness and upper semicontinuity. The fiber dimension
theorem gives the bound on every coordinate intersection. Deleting an analytic
subset of codimension at least two from a complex manifold preserves cohomology
in degrees one and two, by the support sequence and stratification. Thus
Lemma~\ref{fin:lem:h1} kills the extended class after shrinking. More
precisely, take direct limits of the Gysin sequences over neighborhoods of $y$
in the full space. The residue germs vanish at this stage. Exactness gives a
class on $U'$ after a further shrinking, and we can restore the double
intersections in $U$. By the same codimension argument and
Proposition~\ref{fin:prop:class} on $\cY$, the resulting germ is represented by
a rational Weil divisor. All the restrictions asserted in the first part hold
on some smaller neighborhood.

For the converse the divisor class gives a section of $R^2\pi^\circ_*\Q$
vanishing at one point, hence everywhere. By \eqref{fin:eq:leray} its class
over $U^\circ$ comes from the base. Pulling back by $\sigma$ shows that this
base class extends over the polydisc, so it vanishes. The kernel upon
restriction from $U$ to $U^\circ$ is generated locally by the classes of the
components of the $D_j$. At each central point the full inverse images of the
coordinate hyperplanes are irreducible germs. Their relative smooth parts stay
connected after removing the other coordinate divisors. Thus locally the only
degree two support generators are the individual coordinate divisors, which are
principal with multiplicity one. Their classes vanish as germs. Injectivity in
\eqref{fin:eq:class} proves the converse.
\end{proof}

\subsection{Compatibility on overlaps}

\begin{proposition}\label{fin:prop:list}
After a finite change of parameter there are a finite open cover $U_\alpha$ of
a neighborhood of $Z$ in $\cY$ and Weil divisors $D_{\alpha,\nu}$, $1\le\nu\le
l$, on $U_\alpha$ with the following properties.
\begin{enumerate}
\item $D_{\alpha,\nu}-D_{\beta,\nu}$ is Cartier on each overlap.
\item For $t\in T^\circ$ and $\theta\in H^2((\cY_t)_{\sm},\R)$ there is a
single vector $r\in\R^l$ such that on $U_\alpha\cap(\cY_t)_{\sm}$ one has
\[
                     \theta=\sum_{\nu=1}^l r_\nu c_1(D_{\alpha,\nu})
                          \qquad\text{for every }\alpha .
\]
\end{enumerate}
\end{proposition}
\begin{proof}
At each central point choose a ball and apply Lemma~\ref{fin:lem:extend} to a
rational basis of the second cohomology of its smooth fiber part over a good
parameter. This group is finite-dimensional by triangulation. Allow a separate
power map for each ball. Take a finite cover by the resulting smaller
neighborhoods $W_\alpha$, and then take common multiples of the exponents of
the power maps. On this new base pull back the chosen divisorial sheaves and
take double duals. The resulting Weil divisors $B_{\alpha,k}$ have the desired
restrictions on the relative smooth locus. Clear denominators, rescaling basis
vectors if necessary.

Take $U_\alpha\Subset W_\alpha$ still covering $Z$. For each pair cover
$Z\cap\overline U_\alpha\cap\overline U_\beta$ by finitely many balls
$B_j\Subset W_\alpha\cap W_\beta$ as in Lemma~\ref{fin:lem:balls}. On the good
set the power map is locally an isomorphism, so the balls can be chosen using
the original transversality assertion. We need no further power maps. For one
common $t\in T^\circ$, write $B_{j,t}^*=B_j\cap(\cY_t)_{\sm}$ and define a
rational linear map by
\begin{equation}\label{fin:eq:kernel}
 A(r)_j=\left.
 \left(\sum_k r_{\alpha,k}c_1(B_{\alpha,k})-
       \sum_k r_{\beta,k}c_1(B_{\beta,k})\right)\right|_{B_{j,t}^*}
                         \in H^2(B_{j,t}^*).
\end{equation}
The map $A$ is the evaluation at $t$ of a morphism from a
constant rational local system to the direct sum of the cohomology
local systems of the comparison balls. Since $T^\circ$ is connected,
vanishing at one parameter is equivalent to vanishing at all parameters. This proves that
the kernel is independent of the chosen good parameter, even if these smaller
balls have nontrivial monodromy. Choose a rational basis
$w_1,\ldots,w_l$ of $\ker A$. On $W_\alpha$ form the rational
divisors $\sum_k(w_\nu)_{\alpha,k}B_{\alpha,k}$. By the converse
in Lemma~\ref{fin:lem:extend} their differences on overlaps are
$\Q$-Cartier near the centers of the comparison balls. Here one
may center a comparison at any point of the central overlap by
restricting the vanishing class on a covering ball to a smaller
ball about that point. By compactness and finiteness of the lists
one integer $N>0$ clears the coefficients and the local Cartier
indices after shrinking. Thus
\[
         D_{\alpha,\nu}
         =N\sum_k(w_\nu)_{\alpha,k}\,B_{\alpha,k}|_{U_\alpha}
\]
satisfy \textup{(i)}.

For \textup{(ii)}, expand $\theta$ on the original larger balls
in the chosen bases and let $c=(c_{\alpha,k})$ be the coefficient
vector. On each comparison ball the two expressions restrict to
the same class, namely the restriction of $\theta$. Thus
$c\in\ker(A\otimes_\Q\R)=(\ker A)\otimes_\Q\R$. Writing
$c=N\sum_\nu r_\nu w_\nu$ gives the required single vector $r$.
Only restriction of classes is used here. The restriction maps
need not be isomorphisms.
\end{proof}
\section{Relative ample models}\label{fin:sec:models}

We return to the maps $X_i\to V_i\to Y_i$. If the class of a line bundle on
$X_i$ is measured only on the common isomorphism locus, one loses the classes
of the exceptional divisors. Conversely, the exceptional divisors by themselves
do not determine a small resolution. For example, on $xy=zw$ the two Weil
divisors $(x,z)$ and $(x,w)$ add up to $\Div(x)$. Blowing up their ideals gives
the two small resolutions. They are distinguished over the node
by the limiting ratios $[x:z]$ and $[x:w]$, respectively. Indeed,
on the arcs $(x,y,z,w)=(s,a b s,a s,b s)$ the two limits are $[1:a]$
and $[1:b]$. Fixing $a$ and varying $b$ precludes an isomorphism
over the node. Every Cartier divisor pulled back from the node
has degree zero on the exceptional curves. We shall keep both
the local classes of Proposition~\ref{fin:prop:list} and the
exceptional divisor classes.

\subsection{Divisors on a resolution}

After the preceding changes of base pull back the family $\cV$ of
Theorem~\ref{fin:thm:Vfamily}, normalize the dominating component and take a
projective resolution
\[
                 p:\cP\longrightarrow\cV,\qquad
                 \lambda:\cP\longrightarrow\cV\longrightarrow\cY.
\]
Here is the verification on the selected fibers. At each change of base the
full pullback has the prescribed fibers at the lifted parameters. The common
isomorphism locus over the pulled-back $\cY$ is dense in each of these fibers,
because the exceptional dimension conditions on the old base have already been
excluded. Its closure is the dominating component, so the entire reduced
selected fiber lies in this component. Resolve that component and use the
argument with $r_*\OO_{\widehat G}$ at the end of
Section~\ref{fin:sec:modelsfamily}, now for this resolution. The isomorphism
loci are dense on general fibers by the same dimension argument. The
normalization therefore has the normalization of the reduced selected fiber as
its fiber for all sufficiently large selected indices. This is $V_i$, which is
already normal. The argument also applies if a further restriction of the
parameter germ was made. Separate the horizontal exceptional prime divisors of
$\lambda$ by the Stein factorizations of their resolutions as in that section.
In particular, after lifting the parameters to the resolved labeling
cover we again apply Lemma~\ref{fin:lem:parameters}(i) before making
any further analytic exclusions. The selected fibers remain over
the previous good set.
Resolve again, leaving the smooth family over the good set unchanged. The
dimension estimates there give a finite list $F_1,\ldots,F_s$ on $\cP$ whose
restrictions account for all the exceptional prime divisors of
$\lambda_i:P_i\to Y_i$. The classes of Proposition~\ref{fin:prop:list} retain
their properties under these operations. On the new flat family $\cY$ the
complement of the relative smooth locus has codimension at least two, and the
total space is normal near the center by Section~\ref{fin:sec:disk}. Pull back
the line bundles on the relative smooth locus. Their reflexive extensions are
the double duals of the pullbacks of the original divisorial sheaves. A Cartier
difference pulls back to the same difference because tensoring by an invertible
sheaf commutes with the double dual.

On each $\lambda^{-1}U_\alpha$ form the list of line bundles $M_{\alpha,j}$ given by
\begin{equation}\label{fin:eq:bundles}
 \begin{aligned}
 M_{\alpha,\nu}&=(\lambda^*\OO_{\cY}(D_{\alpha,\nu}))\dual
                                           &&(1\le\nu\le l),\\
 M_{\alpha,l+k}&=\OO_{\cP}(F_k)             &&(1\le k\le s).
 \end{aligned}
\end{equation}
The differences on overlaps are pullbacks of line bundles on $\cY$. The double
dual is taken for each individual sheaf before forming linear combinations.
Write $N=l+s$.

\begin{lemma}\label{fin:lem:positive}
On the selected fibers the bundles \eqref{fin:eq:bundles} determine line
bundles $M_{\alpha,j}^{X_i}$ on $f_i^{-1}(U_\alpha\cap Y_i)$, with the same
differences pulled back from the base. For each $i$ there is a vector
$b_i\in\Q^N$, independent of $\alpha$, for which
\begin{equation}\label{fin:eq:ampleX}
                      D_i^X=\sum_j b_{i,j}M_{\alpha,j}^{X_i}
\end{equation}
is relatively ample locally over $Y_i$, and hence also over $V_i$.
\end{lemma}

\begin{proof}
We first check that every prime divisor on $X_i$ appears on $P_i$. By Proposition~\ref{fin:prop:anti},
\begin{equation}\label{fin:eq:discrep}
               T_i=K_{P_i}-p_i^*K_{V_i}\ge0,\qquad
               K_{X_i}=g_i^*K_{V_i}.
\end{equation}
If a divisor on $X_i$ had center of codimension at least two on $P_i$, its
discrepancy over $P_i$ would be strictly positive. Adding its order on $T_i$
would give strictly positive discrepancy over $V_i$, contrary to crepancy. The
same argument over the smooth $X_i$ shows that a prime on $P_i$ has coefficient
zero in $T_i$ exactly when it appears on $X_i$.

On a common smooth resolution $P_i\xleftarrow{a}R\xrightarrow{w}X_i$ set
\[
             M_{\alpha,j}^{X_i}
               =\big(w_*a^*(M_{\alpha,j}|_{P_i})\big)\dual .
\]
In codimension one on $X_i$ this is the identification at the corresponding
prime of $P_i$. Hence it preserves tensor products and the pullbacks of the
differences on overlaps. The assertion follows on the entire smooth space by
reflexivity.

The class $[\omega_i/(2\pi)]$ on the isomorphism locus of $f_i$ determines a
class on $(Y_i)_{\sm}$, because the missing set there has complex codimension
at least two. Use Proposition~\ref{fin:prop:list} for that class. On the common
isomorphism locus the first $l$ bundles give its prescribed real expansion. We
can also use this expansion on the isomorphism locus of $f_i$ alone, by
restoring sets of codimension at least two there. On each inverse image of a
chart we obtain
\begin{equation}\label{fin:eq:support}
       [\omega_i/(2\pi)]-\sum_{\nu=1}^l r_{i,\nu}c_1(M_{\alpha,\nu}^{X_i})
                          =\sum_E a_{\alpha,E}[E] .
\end{equation}
Indeed, the left side comes from cohomology with support in the exceptional
locus. Remove the singular parts, intersections and components of codimension
at least two. The support group in degree two is unchanged, and the Thom
isomorphism for the remaining hypersurfaces gives the formula. Here $E$
initially runs over local branches.

On overlaps the left sides differ by a class pulled back from the base. The
difference of the exceptional combinations therefore has degree zero on every
compact contracted curve. Apply the negativity lemma to this difference and its
negative, locally over the base. All coefficients agree. Following the smooth
part of each irreducible divisor identifies the coefficients on its local
branches. Each such divisor occurs among the $F_k|_{P_i}$, so the last $s$
terms of \eqref{fin:eq:bundles} supply the missing coefficients. Use zero on
unused components.

Shrink to a finite relatively compact cover and choose smooth Hermitian metrics
on the line bundles on the larger charts. For fixed $i$ a sufficiently small
simultaneous rational perturbation of all the real coefficients preserves
positivity of $\omega_i/(2\pi)$ plus the corresponding change in the Chern
forms. By \eqref{fin:eq:support} this positive form represents the perturbed
class on each compact fiber. The fibers are projective by
Proposition~\ref{fin:prop:anti}. The Nakai--Moishezon criterion on their
reductions and the openness of relative ampleness give \eqref{fin:eq:ampleX}.
No common bound on the denominators is needed.
\end{proof}

\subsection{Finiteness over the total space}

For $b\in\Q^N$ consider the local rational line bundles
\begin{equation}\label{fin:eq:adj}
                  K_{\cP}+\sum_{j=1}^N b_j M_{\alpha,j}.
\end{equation}
An ample model over a given open set in $\cV$ will be taken with its
bimeromorphic map from $\cP$. We use the relative $\Proj$ of the section
algebra after clearing the denominators. Passing to a Veronese subalgebra or
twisting in degree one by a bundle from the base does not change this model.

\begin{proposition}\label{fin:prop:finite}
There is a number $\eta>0$ such that the relative ample models of
\eqref{fin:eq:adj} for rational $b$ with $|b_j|\le\eta$ exist and give only
finitely many bimeromorphic maps over $\cV$, after shrinking about the central
fiber. For $t$ outside a fixed proper closed analytic subset of $T$ the
restrictions of these models are the relative ample models over $\cV_t$ of
\[
                       K_{P_t}+\sum_j b_j M_{\alpha,j}|_{P_t}
\]
simultaneously for all these $b$.
\end{proposition}

\begin{proof}
Cover a neighborhood of the compact central fiber of $\cV$ by finitely many
Stein open sets subordinate to the inverse images of $U_\alpha$. Work on a
semianalytic Stein compact set $K$ inside such a chart, with room to enlarge
it. The interiors of the compact sets may be taken to cover the central fiber,
by using local embeddings and closed balls. The intersection of $K$ with any
closed analytic subset defined near $K$ has only finitely many connected
components by semianalytic triangulation. These are the compactness hypotheses
in the complex analytic minimal model program of Fujino \cite[conditions~(P1)--(P4), p.~3]{FujMMP}.

Suppress $\alpha$ and choose a relatively very ample line bundle $H$ with a
finite-dimensional generating system. There are effective divisors
\[
                     D_0\sim-H,\qquad D_j^\pm\sim\pm M_j .
\]
Indeed the direct image under $p$ of each of these line bundles has rank one
since $p$ is bimeromorphic. Cartan's theorem A gives a nonzero section over the
Stein chart. On a slightly larger neighborhood take a log resolution of all the
supports. Choose a general member $A$ of the system for $H$. For a sufficiently
large divisible integer $k$ put $\tau=1/k$, so that $\tau A$ is a general
relatively ample rational divisor in the sense of
\cite[Definition~2.51, p.~26]{FujMMP}. We work on a slightly smaller Stein
neighborhood of $K$ so that all supports under consideration have finitely many
irreducible components. For $b_j^\pm=\max\{\pm b_j,0\}$ put
\begin{equation}\label{fin:eq:poly}
       \Delta_b=\tau A+\tau D_0+
                  \sum_j(b_j^+D_j^++b_j^-D_j^-).
\end{equation}
Bertini's theorem on the resolution and the strict discrepancy inequalities
show that for $\tau$ sufficiently small and then $\eta$ sufficiently small all
these pairs are klt. They have the fixed relatively ample part $\tau A$. The
divisor $K_{\cP}+\Delta_b$ is rationally linearly equivalent to
\eqref{fin:eq:adj} and is big over $\cV$ since $p$ is bimeromorphic.

Let $V$ be the rationally defined real vector space spanned by all prime
components of $D_0$ and $D_j^\pm$ on this neighborhood. For every $b$ in the
box the divisor $\Delta_b-\tau A$ is effective and belongs to $V$. All the
boundaries therefore belong to the same space $\mathcal L_{\tau A}(V;p^{-1}K)$
of \cite[Definition~11.8, p.~51]{FujMMP}. By
\cite[Theorem~F(1), p.~7]{FujMMP}, a log terminal model exists near $K$. In particular it is a weak log canonical model.
Since $\Delta_b$ contains the relatively ample part $\tau A$, it
is big over the base. By \cite[Lemma~11.16(2)--(4), p.~53]{FujMMP},
the semiample contraction and the ample model exist after shrinking
around $K$. This ample model is bimeromorphic since the morphism
to the base is already an isomorphism on a dense open set. By
\cite[Lemma~11.3(3) and Definitions~11.1, 11.2 and~11.4, pp.~49--50]{FujMMP} the map to this
model is nonpositive for $K_{\cP}+\Delta_b$ and the pushforward is relatively
ample. In particular it is a weak log canonical model. By
\cite[Theorem~E, p.~7]{FujMMP}, only finitely many such maps occur
over the interior of $K$. The
outer neighborhood used for existence may depend on $b$. The interior of $K$ is
fixed. Take the minimum of the bounds $\eta$ for the finite cover.

To identify these ample models with the stated relative $\Proj$,
write $D=K_{\cP}+\Delta_b$ and take a resolution of the graph
$\cP\xleftarrow{u}Q\xrightarrow{q}\cM$ of a local model.
Nonpositivity gives $u^*D=q^*D_{\cM}+E$ with $D_{\cM}$ relatively
ample and $E$ effective and $q$-exceptional. For every sufficiently
divisible $k>0$, normality gives
$q_*\OO_Q(kE)=\OO_{\cM}$, since functions with poles confined to
$E$ extend on $\cM$ across its image of codimension at least two.
The projection formula and $u_*\OO_Q=\OO_{\cP}$ identify the
degree $k$ direct images of the two section algebras over the base,
compatibly with products. Their common Veronese algebra therefore
has relative $\Proj$ equal to $\cM$. Rational linear equivalence
gives the same conclusion for \eqref{fin:eq:adj}.

For the same $b$ the local section algebras on overlaps differ, after taking a
common multiple, by the graded twist from \eqref{fin:eq:bundles}. Their
relative $\Proj$ spaces are canonically identified. The identifications agree
on the dense isomorphism locus and are unique by separatedness. Thus each
combination of local maps that occurs determines one global model. We get a
finite collection of proper models $\cM\to\cV$ over a neighborhood of the
central fiber. Shrinking $T$ suffices by properness.

For each of these finitely many maps fix a resolution of its graph
\[
                    \cP\xleftarrow{u}Q\xrightarrow{q}\cM .
\]
For every $b$ giving this map the defining comparison of the ample model gives locally
\begin{equation}\label{fin:eq:graph}
 u^*\Big(K_{\cP}+\sum_j b_jM_{\alpha,j}\Big)
            \sim_{\Q,\cV}q^*H_b+G_b,\qquad
            G_b\ge0,\quad \codim_{\cM} q(\Supp G_b)\ge2 ,
\end{equation}
where $H_b$ is the relatively ample pushforward of $K_{\cP}+\Delta_b$ on this
chart. It has rational coefficients. An $\R$-Cartier divisor with rational
coefficients is locally $\Q$-Cartier, since expressing it as a linear
combination of a finite list of Cartier divisors amounts to a consistent system
of rational linear equations. Compactness over $K$ permits clearing the
denominators for each fixed $b$. Apply nonpositivity first to
$K_{\cP}+\Delta_b$, then use its rational linear equivalence to
\eqref{fin:eq:adj}. If the comparison is given on a higher resolution, pushing
down to $Q$ preserves effectivity and exceptionality. In particular all
possible supports of $G_b$ are contained in the exceptional divisors of the fixed $q$.

Apply Lemma~\ref{fin:lem:parameters}(ii) to $q_*\OO_Q=\OO_{\cM}$. Use the
dimension estimates of Section~\ref{fin:sec:modelsfamily} for the two
isomorphism loci, all exceptional components of $q$ and their images,
simultaneously for the finite collection of graphs. Over the resulting general
set $Q_t$ and $P_t$ are smooth, $u_t$ and $q_t$ are bimeromorphic and $\cM_t$
is normal. Indeed, $q_{t*}\OO_{Q_t}=\OO_{\cM_t}$ and $Q_t$ is normal, with
dense isomorphism locus on both sides. In more detail, let $E$ be a prime
exceptional divisor of a fixed $q$ and set $n=\dim P_t$. If $E$ is vertical,
omit its proper image in $T$. Otherwise, by properness and upper semicontinuity
we can arrange
\[
                    \dim E_t\le n-1,\qquad
                    \dim (q(E))_t\le n-2 .
\]
The same bounds hold for every local branch of $E$. Thus no $G_b$ contains a
component of $Q_t$ and every nonempty restriction is effective and
$q_t$-exceptional. Indeed, every local exceptional prime divisor
lies in the analytic nonisomorphism locus of $q$, hence in one of
its finitely many divisorial components near the compact central
fiber. The line bundle equivalences in \eqref{fin:eq:graph} can
now be restricted for any $b$. Here $H_{b,t}$ denotes the restriction
as a rational line bundle, formed by restricting a Cartier multiple.
No representative of $H_b$ has to meet every good fiber properly.
Only $G_b$ is restricted as an effective divisor, and its possible
supports have already been treated simultaneously. Adjunction
replaces $K_{\cP}$ by $K_{P_t}$ up to a trivial factor.

For each sufficiently divisible positive integer $m$, normality and the projection formula give
\[
 q_{t*}\OO_{Q_t}\big(mq_t^*H_{b,t}+mG_{b,t}\big)
                        =\OO_{\cM_t}(mH_{b,t}).
\]
A section allowing poles along $G_{b,t}$ is regular in codimension one
downstairs and hence extends. Pushing on to $\cV_t$ and using
$u_{t*}\OO_{Q_t}=\OO_{P_t}$ identifies the section algebras up to the base
twist. This proves the last assertion without any simultaneous base change for
infinitely many graded pieces.
\end{proof}
\section{Proof of the finiteness theorem}\label{fin:sec:proof}

We identify the selected smooth manifolds among the fibers of the finite
collection obtained in Proposition~\ref{fin:prop:finite}. One point in this
identification is that the divisor on $P_i$ in the direction $b_i$ need not be
the transform of the ample divisor on $X_i$. The discrepancy term in
\eqref{fin:eq:discrep} controls the difference.

\begin{proposition}\label{fin:prop:recover}
For all sufficiently large $i$ in the selected subsequence there is a rational
number $\eps_i>0$ with $|\eps_i b_{i,j}|\le\eta$ for all $j$ such that $X_i$ is
the relative ample model over $V_i$ of
\[
             K_{P_i}+\eps_i D_i^P,\qquad
             D_i^P=\sum_j b_{i,j} M_{\alpha,j}|_{P_i}.
\]
The identifications are compatible on overlaps.
\end{proposition}

\begin{proof}
Work over a relatively compact Stein chart of $V_i$ subordinate
to a chart of $Y_i$ in Lemma~\ref{fin:lem:positive}. Use a common
resolution
\[
                  P_i\xleftarrow{a}R\xrightarrow{w}X_i
\]
projective over $P_i$, obtained by resolving the graph. This is possible since
$g_i$ is locally projective. Choose a positive integer $k$ clearing
the denominators in both $D_i^P$ and $D_i^X$. By Cartan's theorem A
applied to the rank one direct image under $p_i$, choose a nonzero
section $s_P$ of $\OO_{P_i}(kD_i^P)$ over the inverse image of the
chart. The section $a^*s_P$ induces a section $s_X$ of
$\OO_{X_i}(kD_i^X)$ by direct image under $w$ and passage to the
double dual, using Lemma~\ref{fin:lem:positive}. Represent the two
divisors by $k^{-1}\Div s_P$ and $k^{-1}\Div s_X$. Their orders
agree at each prime on $X_i$ and its corresponding prime on $P_i$.
For $B_i=a_*w^*D_i^X$ the difference $D_i^P-B_i$ is therefore
supported on the components with strictly positive coefficients
in $T_i$. Moreover,
\begin{equation}\label{fin:eq:effective}
                      E_i=a^*B_i-w^*D_i^X\ge0 .
\end{equation}
Indeed $a_*E_i=0$ and $-E_i$ is $a$-nef because $D_i^X$ is $g_i$-ample. Apply
the negativity lemma over $P_i$. The divisor $E_i$ is also $w$-exceptional,
since every prime on $X_i$ appears on $P_i$. For the same reason $a^*T_i$ is
$w$-exceptional. No component over the support of $T_i$ can dominate a prime of $X_i$.

Take a sufficiently small positive rational $\eps_i$ so that
\[
                 T_i+\eps_i(D_i^P-B_i)\ge0
                        \quad\text{and}\quad
                 |\eps_i b_{i,j}|\le\eta\quad(1\le j\le N).
\]
Only finitely many supports on a finite relatively compact cover are involved
for fixed $i$. By \eqref{fin:eq:discrep} and \eqref{fin:eq:effective},
\begin{align*}
 &a^*(K_{P_i}+\eps_i D_i^P)-w^*(K_{X_i}+\eps_i D_i^X)\\
 &\hspace{32mm}=a^*\big(T_i+\eps_i(D_i^P-B_i)\big)+\eps_i E_i .
\end{align*}
The right hand side is effective and $w$-exceptional. By the same pushforward
argument as in Proposition~\ref{fin:prop:finite}, the two relative section
algebras agree after passing to a common multiple. The divisor $K_{X_i}+\eps_i
D_i^X$ is $g_i$-ample by crepancy and Lemma~\ref{fin:lem:positive}. Its
relative $\Proj$ is $X_i$. On overlaps the maps agree on the common isomorphism
locus, so these identifications glue uniquely.
\end{proof}

\begin{proof}[Proof of Theorem~\ref{fin:thm:main}]
Suppose there were a sequence of pairwise deformation inequivalent compact
\kah{} manifolds satisfying \eqref{fin:eq:metric}. Apply the preceding
constructions to a convergent subsequence. Propositions~\ref{fin:prop:finite}
and \ref{fin:prop:recover} give finitely many proper families over $T$ such
that, for all sufficiently large $i$ in the subsequence, $X_i$ is biholomorphic
to the fiber of one of them at $t_i$. The general set in
Proposition~\ref{fin:prop:finite} was fixed before the choice of $\eps_i b_i$
and contains $t_i$ for all sufficiently large $i$ by
Lemma~\ref{fin:lem:parameters}. Pass to an infinite subsequence in one family
$\cM\to T$.

Generic flatness and properness remove a proper closed analytic subset of $T$
outside of which the family is flat. At a selected parameter there, the fiber
is smooth and therefore the morphism is smooth along that fiber. The nonsmooth
locus of the morphism is closed analytic, and its proper image is consequently
a proper analytic subset. Equivalently, one may take the union of the nonflat
locus and the relative tangent dimension jump locus before projecting. After
shrinking to a smooth connected representative, the complementary dense
analytic open set is connected and contains all but finitely many of the
remaining $t_i$. The restriction of the family to it is a proper holomorphic
submersion. Its selected fibers are deformation equivalent, a contradiction.
\end{proof}

By Ehresmann's theorem the fibers of each such submersion are diffeomorphic,
with the complex orientation preserved along paths. This proves
Corollary~\ref{fin:cor:main}.

\appendix
\addtocontents{toc}{\protect\vspace{2pt}}
\section{Holomorphic approximation on rescaled balls}\label{sec:appendix}

We prove Proposition~\ref{prop:lift}. We first work on complete
K\"ahler manifolds $(M_i,g_i,p_i)$ such that
\begin{equation}\label{eq:cone}
 \Ric(g_i)\ge-\eps_i g_i,\quad 0\le\eps_i\to0,\quad
 \inf_i\Vol B_1(p_i)>0,\quad (M_i,d_i,p_i)\gh(C,d_C,o).
\end{equation}
Here $C$ is a metric cone. For Proposition~\ref{prop:lift}
it arises as a tangent cone in \eqref{eq:hyp}. For
Proposition~\ref{prop:smoothlift} we require only \eqref{eq:cone}
and the specified tuple on $C$.
The complex structure is induced by convergent holomorphic charts.
We write $r_i=d_i(p_i,\cdot)$, $B_R=B_R(p_i)$ when working on $M_i$,
and $D=\dbar$ on scalar forms. Adjoint operators are taken for the
indicated volume and weight. We introduce graded derivations in
\eqref{eq:koszul} and an auxiliary parameter in the proof of
Lemma~\ref{cp:fixedlift}. To obtain the
linear estimate we apply the Weitzenb\"ock formula to the minimizing
forms and their residuals. All differential equations here are solved on
the smooth manifolds $M_i$. For the interior argument in
Appendix~\ref{sec:interior}, graph approximation will be used only
after insertion of a compactly supported cutoff.

\subsection{Harmonic approximation}\label{app:start}

For the tangent cones in Proposition~\ref{prop:lift},
by \cite[Theorem~1, Proposition~10 and \S~4]{LS2} there is a
holomorphic embedding $f=(f_1,\ldots,f_N)$ of the cone such that for
the radial dilations $\sigma_L$,
\begin{equation}\label{eq:hom}
 f(o)=0,\qquad f_j(\sigma_L y)=L^{d_j}f_j(y),\qquad d_j>0.
\end{equation}
Its components are harmonic on the cone and locally Lipschitz. Put
$d=\max_j d_j$. We use that $f$ is
holomorphic on the limits of a family of converging charts covering
a full measure subset of the cone. For Proposition~\ref{prop:smoothlift}
we use the given tuple with these properties and \eqref{eq:hom}.
Its simultaneous zero set is $\{o\}$, the only separation property
used in the proof on the smooth manifolds.

Apply \cite[Corollary~4.12]{AH} on successively larger balls to the
real and imaginary parts of $f$. Strong local $L^2$ convergence, the
mean value inequality and the interior harmonic gradient estimate give
smooth harmonic tuples $f_i$ on expanding balls converging uniformly
on compact sets. On every fixed ball they satisfy
\begin{equation}\label{eq:harmonic}
 \sup_{B_R}|df_i|\le C_R,\qquad
 \norm{Df_i}_{L^P(B_R)}\longrightarrow0\quad(1\le P<\infty).
\end{equation}
For the second assertion transport the holomorphic coordinate expressions
of $f$ to the smooth charts. The differences from $f_i$ are harmonic
and uniformly small on compact subcharts. The interior gradient estimate
makes their gradients small on smaller subcharts. Cover all but an
arbitrarily small volume of a fixed ball by finitely many such subcharts,
using inner domains with null boundary. Volume convergence and the
first bound give \eqref{eq:harmonic}. By diagonal extraction we may
assume $|f_{ij}|\le C(1+r_i)^{d_j}$ on expanding balls, by requiring
uniform approximation with error at most one on each successive ball.
If a global tuple is needed, cut off farther out and extend by zero.
All expanding balls subsequently used may be chosen to grow more slowly.

\subsection{A weighted estimate for the Dolbeault operator}

We describe smooth nonnegative functions $\rho_i$ used to define the
weights. For every fixed compact annulus about $p_i$ they satisfy
\begin{equation}\label{eq:rho}
 \norm{\rho_i-r_i^2/2}_\infty+
 \norm{\nabla^2\rho_i-g_i}_2+
 \norm{d\rho_i-r_i\,dr_i}_2\longrightarrow0 .
\end{equation}
We require also $|\nabla\rho_i|\le Cr_i$ globally and
$1+2\rho_i\asymp1+r_i^2$ on $B_{R_i}$ for some $R_i\to\infty$.

For each fixed $s_k=2^k$, the Cheeger--Colding estimates
\cite{CCwarp}, in the form of \cite[equation~(4.1)]{LS2} applied after
division of distance by $s_k$, give smooth $\rho_{ik}$ on
$s_k/3<r_i<10s_k$ with the errors in \eqref{eq:rho} tending to zero
there and $|\nabla\rho_{ik}|\le Cs_k$. Take a nonnegative smooth $\chi$
supported in $(1/2,4)$ and equal to one on $[0.9,2.1]$. For $|k|\le J$
and $i$ large the functions
\[
 \chi_{ik}=\chi(\sqrt{2\rho_{ik}}/s_k)
\]
extend by zero. Their sum is at least one for
$2^{-J}\le r_i\le2^{J+1}$, with bounded overlap. Put
$\theta_{ik}=\chi_{ik}/\sum_l\chi_{il}$ and
$\rho_i^0=\sum_k\theta_{ik}\rho_{ik}$. Then
$\rho_i^0\asymp r_i^2$ and $|\nabla\rho_i^0|\le Cr_i$ uniformly in $J$.

On each fixed interior annulus the relevant $\nabla\theta_{ik}$ are
uniformly bounded and $\nabla^2\theta_{ik}$ are bounded in $L^2$. In
the Hessian of $\rho_i^0$, terms containing $d\theta_{ik}$ may be
computed with $d\rho_{ik}-r_i\,dr_i$ in place of $d\rho_{ik}$, and
terms containing $\nabla^2\theta_{ik}$ with $\rho_{ik}-r_i^2/2$ in
place of $\rho_{ik}$. This follows by differentiating
$\sum_k\theta_{ik}=1$. The first errors tend to zero in $L^2$ and
the second errors before multiplication tend to zero uniformly.
This proves \eqref{eq:rho} for the interpolated functions.

On $[2^{-J},2^{1-J}]$ and $[2^J,2^{J+1}]$ interpolate to the constants
$2^{-2J}/2$ and $2^{2J}/2$, respectively, keeping the functions constant
beyond these annuli. Smooth cutoffs with gradient $O(1/s_k)$ are obtained
from $\sqrt{2\rho_{ik}}/s_k$ with $k=-J,J$ by leaving a margin at the
endpoints. Taking $J=J_i$ tending to infinity sufficiently slowly gives
the stated functions with $R_i=2^{J_i}$.

For $a>0$ fixed set
\begin{equation}\label{eq:weights}
 \phi_i=\phi_{a,i}=a\log(1+2\rho_i),\qquad
 w_i=(1+r_i^2)^{-2},\qquad
 E_i(v)=\norm{Dv}_{\phi_i}^2+\norm{D_{\phi_i}^*v}_{\phi_i}^2 ,
\end{equation}
where $\norm{\cdot}_{\phi_i}$ is the $L^2$ norm with measure
$e^{-\phi_i}\dV_i$. In particular $\sup|\nabla\phi_i|\le C_a$.

For each $i$ the weight is constant outside a large ball, so the
weighted measure may have infinite mass. Use the maximal distributional
realization of $D=\dbar$ and its Hilbert space adjoint $D_{\phi_i}^*$.
We spell out the domain argument for completeness
\cite[Chapter~VIII, Theorem~3.2]{Dem}. Let $\delta_{\phi_i}$ be the
formal adjoint on its maximal distributional domain. Smoothing distance
cutoffs with room at both endpoints gives smooth $0\le\chi_T\le1$,
equal to one on $B_T$, supported in $B_{2T}$ and with $|d\chi_T|\le C/T$.
By completeness their supports are compact. The two commutators are
exterior multiplication by $\dbar\chi_T$ and its negative pointwise
adjoint. Thus
\[
 \norm{[D,\chi_T]v}_{\phi_i}+\norm{[\delta_{\phi_i},\chi_T]v}_{\phi_i}
 \le \frac C T\norm{\ind_{B_{2T}\setminus B_T}v}_{\phi_i}.
\]
On the corresponding domains $\chi_Tv\to v$ in either graph norm or in
the joint graph norm. On compact supports use a partition of unity and
Friedrichs' mollifier lemma in charts for the two first order operators.
This gives smooth compactly supported approximants in those norms.
Testing against compactly supported smooth forms and then using density
identifies $D_{\phi_i}^*=\delta_{\phi_i}$ on the stated domain.

\begin{lemma}\label{lem:weight}
For every $1\le q\le n$ there exist constants $c_a,C_a>0$ and numbers
$\eta_i\ge0$ tending to zero such that every scalar $(0,q)$-form
in the joint domain of $D,D_{\phi_i}^*$ satisfies
\begin{equation}\label{eq:coercive}
 c_a\norm{\sqrt{w_i}v}_{\phi_i}^2
    \le C_a E_i(v)+\eta_i\norm v_{\phi_i}^2 .
\end{equation}
\end{lemma}

\begin{proof}
First take $v$ smooth of compact support. For scalar $(0,q)$-forms
the Weitzenb\"ock formula reads
$2\Box_{\dbar}=\nabla^*\nabla+\Ric_i^{[q]}$, with the curvature
endomorphism given by the sum of the actions on the antiholomorphic
indices. Indeed $2\Box_{\dbar}=\Delta_d$ on a K\"ahler manifold.
In the Weitzenb\"ock formula for $\Delta_d$ the curvature term
involving two distinct slots vanishes on forms of pure type $(0,q)$
by the K\"ahler curvature symmetries and alternation of the two slots.
Applying the formula to $e^{-\phi_i/2}v$ and using the gradient bound
of the weight gives
\begin{equation}\label{eq:grad}
 \norm{\nabla v}_{\phi_i}^2
 \le C_a(E_i(v)+\norm v_{\phi_i}^2).
\end{equation}
Identifying scalar $(0,q)$-forms isometrically with
$K_{M_i}^{-1}$-valued $(n,q)$-forms, the Bochner--Kodaira--Nakano
inequality \cite[Chapter~VII]{Dem} gives
\begin{equation}\label{eq:bkn}
 E_i(v)\ge\int\left\langle
  (\Ric_i+\ddc\phi_i)^{[q]}v,v\right\rangle e^{-\phi_i}\dV_i .
\end{equation}

Normalize $E_i(v)+\norm v_{\phi_i}^2=1$. Apply \eqref{eq:bkn} to
$V=\zeta_R v$, where $\zeta_R=1$ on $B_R$, vanishes outside $B_{2R}$
and $|d\zeta_R|\le C/R$. Its left side is at most $2E_i(v)+C/R^2$.
For fixed $R$ the weighted and unweighted norms on $B_{2R}$ are
comparable for large $i$. By \eqref{eq:grad}, Kato's inequality and
the local scalar Sobolev inequality, $\norm V_{W^{1,2}}$ and
$\norm V_{2m/(m-2)}$ are bounded by $C_{a,R}$ when $m>2$. For $m=2$
we may use any fixed finite Sobolev exponent.

On a fixed annulus replace $\rho_i,d\rho_i,\nabla^2\rho_i$ in
\[
 \ddc\phi_i=\frac{2a}{1+2\rho_i}\ddc\rho_i
       -\frac{4a}{(1+2\rho_i)^2}\ii\,\partial\rho_i\wedge\dbar\rho_i
\]
by $r_i^2/2,r_i\,dr_i,g_i$, respectively. The resulting measurable
form $A_i$ is bounded and $A_i\ge c_aw_i\omega_i$. In fact, for the
convention $\omega_i=\ii g_{j\bar k}dz_j\wedge d\bar z_k$ and
$|\partial r_i|^2=1/2$ almost everywhere, the radial complex eigenvalue
is $2a/(1+r_i^2)^2$ and the other eigenvalues are $2a/(1+r_i^2)$.
By \eqref{eq:rho} the error is small in $L^2$ on that annulus.

We must estimate this error against $|V|^2$ uniformly in $v$.
Fix an annular cutoff $\xi$ and a smooth function $\chi_L(|V|)$ which
vanishes for $|V|\le L$, equals one for $|V|\ge2L$ and has derivative
bounded by $C/L$. For the factor $1-\chi_L$ the $L^2$ convergence
suffices with $L$ fixed. In the term with $\chi_L$ integrate the
entire complex Hessian of $\phi_i$ by parts once. The K\"ahler condition
$\nabla J_i=0$ and the bound on $|\nabla\phi_i|$ give the absolute bound
\[
 C_{a,R,\xi}\int_{\{|V|>L\}}
      \big(|V|\,|\nabla V|+|V|^2\big)\dV_i=o_L(1)
\]
uniformly in $i$. Indeed derivatives of $\chi_L$ occur only when
$|V|^2/L\le2|V|$, and the $L^2$ tails tend uniformly to zero by the
Sobolev bound. For example, if $p_*>2$ is the Sobolev exponent just used, then
\[
 \int_{\{|V|>L\}}|V|^2\dV_i\le L^{2-p_*}\norm{V}_{p_*}^{p_*},
 \qquad \int_{\{|V|>L\}} |V|\,|\nabla V|\dV_i
     \le C_{a,R} L^{1-p_*/2}.
\]
The $A_i$ term uses only the first bound.

For the part in $B_{2h}$ use a cutoff equal to one on $B_h$ with
gradient bounded by $C/h$. Integration by parts as above costs at most
\[
 C_{a,R}\left(\norm V_{L^2(B_{2h})}\norm{\nabla V}_2+
          (1+h^{-1})\norm V_{L^2(B_{2h})}^2\right).
\]
The square of the local $L^2$ norm is $O_R(h^2)$ for $m>2$, by the Sobolev inequality
and volume comparison. For $m=2$ the $L^6$ estimate gives $O_R(h^{4/3})$.
Both errors tend to zero. Use the complementary cutoff on the fixed
annulus, first taking $i\to\infty$ with $R,h,L$ fixed and then
$L\to\infty$ and $h\downarrow0$. The Ricci term costs at most $q\eps_i$.
The exterior contribution satisfies
\[
 \int_{M_i\setminus B_R}w_i |v|^2 e^{-\phi_i}\dV_i
       \le (1+R^2)^{-2}\norm v_{\phi_i}^2\le (1+R^2)^{-2}.
\]
Letting $R\to\infty$ proves that the positive part of
$c_a\norm{\sqrt{w_i}v}_{\phi_i}^2-2E_i(v)$ tends to zero uniformly
over the normalized forms. Undoing the normalization gives
\eqref{eq:coercive} after increasing $C_a$. The graph norm density above
extends \eqref{eq:coercive} to the joint domain. Applying
\eqref{eq:grad} to differences of approximants extends that estimate as well.
\end{proof}

\subsection{Approximate solutions of the Dolbeault equation}

\begin{lemma}\label{lem:solve}
Suppose that $\alpha_i$ are scalar $(0,q)$-forms, $q\ge1$, with
\[
 \norm{w_i^{-1/2}\alpha_i}_{\phi_i}\le A,\qquad
 \norm{D\alpha_i}_{\phi_i}\longrightarrow0 .
\]
There are $(0,q-1)$-forms $u_i$ such that
\begin{equation}\label{eq:solve}
 \norm{u_i}_{\phi_i}\le C,\qquad
 \norm{Du_i-\alpha_i}_{\phi_i}\longrightarrow0,\qquad
 \norm{u_i}_{W^{1,2}(B_R)}\le C_R
\end{equation}
for every fixed $R$ and all large $i$. Smooth data give smooth solutions.
\end{lemma}

\begin{proof}
For fixed $i$ and $\tau_i>0$ minimize $\norm{Du-\alpha_i}_{\phi_i}^2+
\tau_i\norm u_{\phi_i}^2$ on $\operatorname{Dom}D$ in degree $q-1$.
The norm $(\norm{Du}_{\phi_i}^2+\tau_i\norm u_{\phi_i}^2)^{1/2}$
is equivalent to the graph norm of the closed operator $D$.
Riesz representation gives a unique minimizer $u_i$.
For $v_i=\alpha_i-Du_i$, the variational equation is
\[
 \langle v_i,Dw\rangle_{\phi_i}=\tau_i\langle u_i,w\rangle_{\phi_i}
 \qquad(w\in\operatorname{Dom}D).
\]
Thus $v_i\in\operatorname{Dom}D_{\phi_i}^*$ and $u_i\perp\ker D$.
The range in each degree lies in the next kernel since $D^2=0$
distributionally. Consequently
\[
 D_{\phi_i}^*v_i=\tau_i u_i,\qquad Dv_i=D\alpha_i,\qquad
 D_{\phi_i}^*u_i=0 ,
\]
with the last condition vacuous in degree zero. By \eqref{eq:coercive},
\begin{align*}
 X_i&=\norm{v_i}_{\phi_i}^2+\tau_i\norm{u_i}_{\phi_i}^2
       =\operatorname{Re}\langle v_i,\alpha_i\rangle_{\phi_i}\\
 &\le CA\big(\tau_i\norm{u_i}_{\phi_i}+
    \norm{D\alpha_i}_{\phi_i}+\sqrt{\eta_i}\norm{v_i}_{\phi_i}\big).
\end{align*}
Choose $\tau_i\to0$ with
$\norm{D\alpha_i}_{\phi_i}+\sqrt{\eta_i}\le\tau_i$.
The zero competitor gives $\norm{v_i}_{\phi_i}\le A$.
Young's inequality now gives $X_i=O(\tau_i)$.
Apply \eqref{eq:grad} to $u_i$ for the local derivative bound, using
the scalar formula in degree zero. For fixed $i$, smoothness follows
from interior elliptic regularity for
$(\Box_{\phi_i}+\tau_i)u_i=D_{\phi_i}^*\alpha_i$, where
$\Box_{\phi_i}=DD_{\phi_i}^*+D_{\phi_i}^*D$.
\end{proof}

\subsection{A local estimate for the Dolbeault--Dirac operator}

Fix
\begin{equation}\label{eq:exponents}
 P=2n+2,\qquad p_0=\infty,\qquad p_j=P/j\quad(1\le j\le n+1).
\end{equation}
In particular $p_{n+1}=2$. Use the unweighted Dolbeault--Dirac
operator $\mathsf D=D+D^*$ on the direct sum of scalar $(0,q)$-forms
on $M_i$, allowing finitely many copies. All norms in the next lemma
are unweighted. The radii are fixed in the scale of \eqref{eq:cone}.

\begin{lemma}\label{lem:dirac}
Let $0<r<R<\infty$, $1\le j\le n+1$ and $L<\infty$.
Suppose a smooth tuple $b$ on $B_R$ satisfies the pointwise inequality
$|\mathsf D b|\le L|b|+F$, where $F\ge0$. Then
\begin{equation}\label{eq:dirac}
 \norm b_{L^{p_{j-1}}(B_r)}
 \le C\left(\norm b_{L^2(B_R)}+\norm F_{L^{p_j}(B_R)}\right).
\end{equation}
The constant depends on $n,r,R,L$ and the local volume bounds, uniformly
for all sufficiently large $i$.
\end{lemma}

\begin{proof}
Set $\nu=\max\{2n,3\}$ and $\chi=\nu/(\nu-2)$. The local scalar
Sobolev inequality \cite[Theorem~3.1]{SC}, Ricci lower bounds and
noncollapse give
$\norm v_{2\chi}^2\le C_R(\norm{dv}_2^2+\norm v_2^2)$ for $v$ supported
in $B_R$. For $2n=2$ use the same theorem with the auxiliary dimension
$\nu=3$. In all cases $P>\nu$.

Write $B=(|b|^2+\kappa^2)^{1/2}$, $\kappa>0$. On each scalar
$(0,q)$-summand, $2\mathsf D^2=\nabla^*\nabla+\Ric_i^{[q]}$, so
the curvature endomorphism is bounded below uniformly. For a compactly
supported real cutoff $0\le\eta\le1$ and $p\ge2$, test this identity
against $\eta^2 B^{p-2}b$, taking real parts. Differentiation of
$B^{p-2}$ on the connection side gives the nonnegative term
$(p-2)\int\eta^2 B^{p-2}|dB|^2$. The other term involving the cutoff
is bounded by $2\int\eta B^{p-1}|d\eta|\,|\nabla b|$. On the
Dolbeault--Dirac side integrate once by parts and use
\[
 |\mathsf D(\eta^2 B^{p-2}b)|
 \le C p\,\eta^2 B^{p-2}|\nabla b|+
             C\eta|d\eta| B^{p-1}.
\]
This follows from the symbol bound for $\mathsf D$ and
$|dB|\le|\nabla b|$. Young's inequality absorbs half of
$\int\eta^2 B^{p-2}|\nabla b|^2$. Applying the scalar Sobolev inequality
to $\eta B^{p/2}$ now gives
\begin{equation}\label{eq:diracenergy}
 \norm{\eta B^{p/2}}_{2\chi}^2\le C p^4
 \left[\int(\eta^2+|d\eta|^2)B^p\dV_i+
             \int \eta^2 B^{p-2}F^2\dV_i\right].
\end{equation}
No derivative of $F$ is involved.

First suppose $s=p_j\le\nu$, so $j\ge2$. By homogeneity normalize
$\norm b_{L^2(B_R)}+\norm F_{L^s(B_R)}=1$, the zero case being
immediate. For $0<\kappa\le1$ start with $a_0=2$ and put
\[
 t_\ell=\min\{a_\ell,\,2+(1-2/s)a_\ell\},\qquad
 a_{\ell+1}=\chi t_\ell .
\]
If $B$ is bounded in $L^{a_\ell}$ on an interior ball, apply
\eqref{eq:diracenergy} with $p=t_\ell$ and a cutoff to a smaller ball.
For $s>2$ the source integral is bounded by H\"older's inequality since
$(p-2)s/(s-2)\le a_\ell$. For $s=2$ we use $p=2$ directly.
Thus the next ball has a uniform $L^{a_{\ell+1}}$ bound. When $s=2$
the first step suffices. For $s>2$ these exponents grow geometrically
until they reach $s$, and then increase towards $\nu s/(\nu-s)$ if
$s<\nu$, or tend to infinity if $s=\nu$. Since
\[
 \frac{1}{p_{j-1}}=\frac1s-\frac1P>\frac1s-\frac1\nu ,
\]
finitely many steps suffice. Choose the radii for those steps between
$R$ and $r$ and let $\kappa\downarrow0$.

For $j=1$ put $\kappa=\norm F_{L^P(B_R)}+\epsilon$, $\epsilon>0$.
With $V=F^2/\kappa^2$ one has $\norm V_{P/2}\le1$, and the last
integral in \eqref{eq:diracenergy} is bounded by
$\int V|\eta B^{p/2}|^2\dV_i$. For $w=\eta B^{p/2}$, H\"older
and interpolation give
\[
 \int V|w|^2\dV_i\le \norm w_{2P/(P-2)}^2
       \le \norm w_{2\chi}^{2\gamma}\norm w_2^{2(1-\gamma)},
       \qquad \gamma=\nu/P<1.
\]
Absorb this term by Young's inequality. For $r\le r'<R'\le R$
the result is
\[
 \norm B_{L^{p\chi}(B_{r'})}
 \le \big[C p^{4/(1-\gamma)}(1+(R'-r')^{-2})\big]^{1/p}
       \norm B_{L^p(B_{R'})}.
\]
Moser iteration with $p=2\chi^\ell$ and radii
$r+(R-r)2^{-\ell}$ gives a finite product, since
$\sum_\ell(1+\ell)\chi^{-\ell}<\infty$.
Use the volume bound to control $\norm B_2$ and let $\epsilon\downarrow0$.
This proves the endpoint in \eqref{eq:dirac}.
\end{proof}

\begin{corollary}\label{cor:upgrade}
In Lemma~\ref{lem:solve} suppose the data are smooth and satisfy, on
every fixed ball,
\begin{equation}\label{eq:localinput}
 \norm{\alpha_i}_{p_q}\le C_R,\qquad
 \norm{D\alpha_i}_{p_{q+1}}\to0 .
\end{equation}
For the minimizers in that lemma and $e_i=\alpha_i-Du_i$, one then has
on every fixed ball
\begin{equation}\label{eq:localoutput}
 \norm{u_i}_{p_{q-1}}\le C_R,\qquad \norm{e_i}_{p_q}\to0.
\end{equation}
\end{corollary}

\begin{proof}
Set $A_i=D^*-D_{\phi_i}^*$. This is an operator of order zero with
$|A_i|\le C|d\phi_i|\le C_a$. The variational equations give
\begin{equation}\label{eq:coupled}
 \mathsf D u_i=\alpha_i-e_i+A_i u_i,\qquad
 \mathsf D e_i=D\alpha_i+\tau_i u_i+A_i e_i .
\end{equation}
Here $\mathsf D$ acts separately on the two entries, and $A_i$
acts in the corresponding degrees. On every fixed ball $\norm{u_i}_2$
is bounded and $\norm{e_i}_2\to0$
by \eqref{eq:solve} and comparison of the weights. Use three nested
pairs of balls, with the innermost one the prescribed ball.
First apply Lemma~\ref{lem:dirac} to the pair $(u_i,e_i)$ with
$j=q+1$ and source $|\alpha_i|+|D\alpha_i|$. Both forms are then bounded
in $L^{p_q}$. Next apply it to $e_i$ alone with $j=q+1$.
Its source $|D\alpha_i|+\tau_i|u_i|$ tends to zero in $L^{p_{q+1}}$,
so $e_i\to0$ in $L^{p_q}$. Finally apply it to $u_i$ with $j=q$ and
source $|\alpha_i|+|e_i|$. This gives the required bound in
$L^{p_{q-1}}$, including $L^\infty$ for $q=1$. For $q=n$ the term
$D\alpha_i$ vanishes and $p_{q+1}=2$.
\end{proof}

\subsection{Derivations of the Koszul complex}

On $\Omega_i=B_2(p_i)$ consider the graded tensor product of scalar
$(0,*)$-forms with $\Lambda^\bullet\C^N$. Write the forms to the
left of the exterior generators $e_j$. Each $e_j$ has degree $-1$,
so $\alpha e_I$ has total degree $q-|I|$ for a $(0,q)$-form $\alpha$.
The contraction $\iota_{f_i}$ vanishes on scalar forms, sends
$e_j$ to $f_{ij}$ and extends by the graded Leibniz rule. Extend $D$
by $De_j=0$ and put
\begin{equation}\label{eq:koszul}
 \DD_i=D+\iota_{f_i},\qquad
 \DD_i^2e_j=Df_{ij},\qquad \LL_i T=[\DD_i,T].
\end{equation}
Here and below the bracket is the graded commutator. We use derivations
$T$ vanishing on all scalar forms. They are determined by the values
$T(e_j)$, and $(\LL_iT)(e_j)=\DD_i(T(e_j))$. The square $\DD_i^2$
is a derivation vanishing on scalar forms. It measures the failure of
the Dolbeault differential and the Koszul contraction to anticommute.

With the exponents \eqref{eq:exponents}, for an algebra element $b$
and a derivation $T$ put
\begin{equation}\label{eq:norm}
 \norm b_*=\sum_{q=0}^n\norm{b_q}_{L^{P/q}},\qquad
 \norm T_*=\sum_{j=1}^N\norm{T(e_j)}_*,\qquad P/0=\infty ,
\end{equation}
where $b_q$ is the component of ordinary form degree $q$.
The norm of a tuple uses a fixed Euclidean norm on its exterior
coefficients. H\"older's inequality bounds products and brackets between
derivations vanishing on scalar forms by a constant times the product
of the norms. These brackets differentiate no coefficients. Set
\[
 \delta_i=\sum_{j=1}^N\norm{Df_{ij}}_{L^P(\Omega_i)}\to0.
\]
Then $\norm{\DD_i^2 b}_*\le C\delta_i\norm b_*$. Also
$\norm b_2\le C\norm b_*$ on the bounded balls in use, since $P/n>2$.
We write $o_*(1)$ for an error tending to zero in \eqref{eq:norm}.

\begin{proposition}\label{prop:linear}
For every $\theta>0$ there is $C_\theta<\infty$ such that for all large
$i$ and every smooth derivation $R$ of degree two on $\Omega_i$ there
is a smooth derivation $U$ of degree one on the same ball satisfying
\begin{equation}\label{eq:linear}
 \norm U_*\le C_\theta\norm R_*,\qquad
 \norm{R-\LL_i U}_*\le\theta\norm R_*+C_\theta\norm{\LL_i R}_* .
\end{equation}
The derivations vanish on scalar forms, and the two norms of the input
on the right are assumed finite.
\end{proposition}

\noindent\emph{Idea of the proof.}\enspace
The iteration in Lemma~\ref{cp:fixedlift} requires the estimate on
the same ball at every step. The local Dolbeault estimates lose a
boundary layer, but on an annulus away from the vertex the tuple
$f_i$ is bounded away from zero. There the Koszul contraction gives
an approximate homotopy. We use it twice, first to cut off the data
before solving in decreasing form degree, and then to correct the
remaining error near the boundary of the original ball.

\begin{proof}
Fix $0<\theta<1$, the case $\theta\ge1$ being immediate. If the
assertion fails, take increasing indices $i_\ell$ for which the estimate
fails with candidate constant $\ell$. Normalize the nonzero
inputs so that $\norm{R_{i_\ell}}_*=1$. The candidate $U=0$ fails,
so $\ell\norm{\LL_{i_\ell}R_{i_\ell}}_*<1-\theta$. Relabel this
subsequence by $i$, so that $\norm{\LL_iR_i}_*\to0$. Write $R_i$ also for the tuple of its
values on generators, of total degree one. We have
$\norm{\DD_i R_i}_*\to0$. It suffices to produce smooth tuples $U_i$
of total degree zero with $\sup_i\norm{U_i}_*<\infty$ and
$\norm{R_i-\DD_i U_i}_*\to0$. A bound along this one sequence suffices
because the candidate constants tend to infinity.

We make one extension of $f_i$ for all inputs. Choose $s_i\to\infty$
so that on $B_{4s_i}$ the tuple $f_i$ is harmonic and satisfies the polynomial
bounds following \eqref{eq:harmonic}, and
$1+2\rho_i\asymp1+r_i^2$. Put $\sigma_i=(1+r_i^2)^{1/2}$.
On $B_{2s_i}$ the local Cheng--Yau gradient estimate \cite{CY}
on balls of a fixed radius gives $|df_i|\le C \sigma_i^d$.
Indeed one adds constants to the real and imaginary parts to make them
positive on each such ball, where $\sigma_i$ is comparable to its central
value. Multiply by a smooth cutoff equal to one on $B_{s_i}$,
supported in $B_{2s_i}$, with gradient at most $C/s_i$, and extend
by zero. In this proof only, use $f_i$ also for the extension. Then
\[
 |f_i|+|df_i|\le C \sigma_i^d,\qquad
 \supp f_i\subset B_{2s_i},\qquad
 \norm{Df_i}_{L^P(B_R)}\to0 \quad\text{for every fixed }R.
\]
The extension agrees with the original tuple on $\Omega_i$.
It will remain fixed through all form degrees.

Let $\zeta_i$ equal one on $B_{1.7}$ and be supported in $B_{1.8}$ with
uniformly bounded gradient. We use smooth cutoffs with slightly smaller
transition regions if needed, obtained by smoothing distance cutoffs.
On $1/2<r_i<2$ we have $|f_i|\ge c>0$ for large $i$ by
\eqref{eq:hom}. On this annulus set
\begin{equation}\label{eq:b}
 h_i=|f_i|^{-2}\sum_j\overline{f_{ij}}e_j,\qquad
 b_i=h_i(1+Dh_i)^{-1}.
\end{equation}
The inverse is a finite geometric series in $Dh_i$. All coefficients
of $b_i$ are uniformly bounded by \eqref{eq:harmonic}, and
$\DD_i h_i=1+Dh_i$ gives
\[
 \DD_i b_i=1+h_i(1+Dh_i)^{-2}\DD_i^2h_i=1+O_*(\delta_i).
\]
Here $O_*(\delta_i)$ denotes a bound by $C\delta_i$ in
\eqref{eq:norm}. Define the smooth compactly supported tuple
\[
 A_i=\zeta_i R_i-b_i(D\zeta_i)R_i ,
\]
extending the second term by zero. Since $\DD_i(D\zeta_i)=0$,
\[
 \DD_i A_i=\zeta_i\DD_iR_i+(1-\DD_i b_i)(D\zeta_i)R_i
                    -b_i(D\zeta_i)\DD_iR_i.
\]
Consequently $\norm{A_i}_*\le C$, $\DD_i A_i=o_*(1)$ and $A_i=R_i$
on $B_{1.7}$.

We proceed in decreasing ordinary form degree. An element of
total degree one has $(0,q)$-component in $\Lambda^{q-1}\C^N$ for
$1\le q\le n$. We use the extended tuple in $\DD_i$ on $M_i$.
For a remainder $B_i$ of degrees at most $q$ we require both
\begin{equation}\label{eq:induct}
 \norm{w_i^{-1/2}B_i}_{\phi_{a,i}}\le C,\qquad
 \norm{\DD_i B_i}_{\phi_{a,i}}\longrightarrow0
\end{equation}
and, for every fixed $R<\infty$,
\begin{equation}\label{eq:inductloc}
 \norm{B_i}_{*,B_R}\le C_R,\qquad
 \norm{\DD_i B_i}_{*,B_R}\longrightarrow0 .
\end{equation}
Here the subscript $B_R$ restricts all integrals in \eqref{eq:norm}
to $B_R$. For $B_i=A_i$, $q=n$, $a=1$, these assertions follow from
the preceding estimates, the fixed support and $p_n>2$.
Take $\alpha_i=B_{i,q}$. Since $\iota_{f_i}$ preserves ordinary
form degree, $D\alpha_i=(\DD_i B_i)_{q+1}$, with both sides zero
for $q=n$. Lemma~\ref{lem:solve} and Corollary~\ref{cor:upgrade}
apply to the finite set of exterior coefficients. They give a smooth
$u_i$ of bidegree $(0,q-1)$ with values in $\Lambda^{q-1}\C^N$.
For $e_i=\alpha_i-Du_i$ we have
\[
 \norm{u_i}_{\phi_{a,i}}+\norm{u_i}_{L^{p_{q-1}}(B_R)}\le C_R,\qquad
 \norm{e_i}_{\phi_{a,i}}+\norm{e_i}_{L^{p_q}(B_R)}\to0
\]
for each fixed $R$. The global norm of $u_i$ is bounded independently
of $R$ by \eqref{eq:solve}. The local conclusion includes $p_0=\infty$ at the final step.

Suppose $q>1$ and write $B_i^-=B_i-\DD_i u_i-e_i$.
Thus $B_i^-=B_{i,<q}-\iota_{f_i}u_i$ has degrees at most $q-1$.
In particular $\supp B_i^-\subset\supp B_i\cup\supp f_i$.
Starting with $A_i$ each new remainder has compact support even
when $u_i$ does not. Since $De_i=D\alpha_i=(\DD_i B_i)_{q+1}$, the full identity is
\begin{equation}\label{eq:lowerdegree}
 \DD_i B_i^-=(\DD_i B_i)_{\le q}-\iota_{f_i} e_i-\DD_i^2u_i .
\end{equation}
Here the projection is by ordinary form degree. In particular the
last two terms have degree $q$, and no derivative of $e_i$ remains.
The degree $q$ component on the right tends to zero locally in
$L^{p_q}$. Indeed $f_i$ is bounded on each fixed ball and
\[
 \norm{\DD_i^2 u_i}_{L^{p_q}(B_R)}
 \le C\norm{Df_i}_{L^{p_1}(B_R)}
       \norm{u_i}_{L^{p_{q-1}}(B_R)}\longrightarrow0 ,
 \qquad \frac1{p_q}=\frac1{p_1}+\frac1{p_{q-1}} .
\]
All lower components are unchanged. This proves the second
assertion of \eqref{eq:inductloc} for $B_i^-$. The first follows from
$B_i^-=B_{i,<q}-\iota_{f_i}u_i$ and the bound for $u_i$.

Put $a'=a+d+2$. On the support of $f_i$ and its derivative,
$e^{-(\phi_{a',i}-\phi_{a,i})/2}\le C \sigma_i^{-d-2}$.
Since $w_i^{-1/2}=\sigma_i^2$, we obtain
\begin{equation}\label{eq:wshift}
 \norm{w_i^{-1/2}\iota_{f_i}u_i}_{\phi_{a',i}}
    \le C\norm{u_i}_{\phi_{a,i}},\qquad
 \norm{\iota_{f_i}e_i}_{\phi_{a',i}}\le C\norm{e_i}_{\phi_{a,i}} .
\end{equation}
Also $|\DD_i^2u_i|\le C|Df_i|\,|u_i|$. For each $R\ge1$,
\[
 \norm{\ind_{M_i\setminus B_R}\DD_i^2u_i}_{\phi_{a',i}}
 \le \frac{C}{1+R^2}\norm{u_i}_{\phi_{a,i}} .
\]
The constant here is independent of $R$ and $i$. On $B_R$ the
local $L^{p_q}$ convergence just proved implies weighted $L^2$
convergence by $p_q>2$ and volume comparison. First let $i\to\infty$,
then $R\to\infty$. Thus $\norm{\DD_i^2u_i}_{\phi_{a',i}}\to0$.
As $\phi_{a',i}\ge\phi_{a,i}$ everywhere, \eqref{eq:lowerdegree}
and \eqref{eq:wshift} prove both bounds of \eqref{eq:induct} for
$B_i^-$ with exponent $a'$. We may take $B_i^-$ itself as the next
remainder.

At $q=1$ the primitive has exterior degree zero, so
$\iota_{f_i}u_i=0$. Write $u_{i,q},e_{i,q}$ for the successive
primitives and errors. Summing the identities for the remainders gives
$A_i=\DD_i\sum_{q=1}^n u_{i,q}+\sum_{q=1}^n e_{i,q}$.
Since $A_i=R_i$ on $B_{1.7}$, we have
\begin{equation}\label{eq:U0}
 U_i^0=\sum_{q=1}^n u_{i,q},\qquad
 \norm{U_i^0}_{*,B_{1.7}}\le C,\qquad
 \norm{R_i-\DD_i U_i^0}_{*,B_{1.7}}\longrightarrow0 .
\end{equation}
In particular the interior ball has remained fixed through the
induction.

Finally take smooth cutoffs $\eta=1$ on $B_1$, supported in $B_{1.4}$,
and $\xi=0$ on $B_{0.6}$, equal to one outside $B_{0.9}$, with bounded
gradients. On $\Omega_i$ set
\[
 A_i'=R_i-\DD_i(\eta U_i^0),\qquad
 U_i=\eta U_i^0+\xi b_i A_i'.
\]
Then $\norm{A_i'}_*\le C$ and
$\DD_i A_i'=\DD_i R_i-\DD_i^2(\eta U_i^0)=o_*(1)$. Expanding,
\[
 R_i-\DD_iU_i=(1-\xi)A_i'-(D\xi)b_iA_i'
       +\xi(1-\DD_i b_i)A_i'+\xi b_i\DD_i A_i'.
\]
The first two terms are supported in $B_{0.9}$ up to its boundary,
where $A_i'=o_*(1)$ by \eqref{eq:U0} and $\eta=1$.
The others tend to zero by \eqref{eq:b} and the preceding estimates.
Thus $\norm{U_i}_*\le C$ and $\norm{R_i-\DD_iU_i}_*\to0$ on the
original ball. Extend these values on the generators as derivations.
For all sufficiently large $\ell$, the bound is at most $\ell$ and
the error is less than $\theta$, contradicting our choice of inputs.
\end{proof}

\subsection{Holomorphic approximation on a fixed ball}

\begin{lemma}\label{cp:fixedlift}
For the smooth sequence in \eqref{eq:cone}, assume the harmonic
approximations of Appendix~\ref{app:start} satisfy \eqref{eq:harmonic}
and converge locally uniformly to $f$ with $f^{-1}(0)=\{o\}$.
Use the extension and bounds of Appendix~\ref{app:start}. For some fixed
$b>0$ and $C$ and all sufficiently large $i$, there is a holomorphic
tuple $G_i$ on $B_b(p_i)$ with
$\|G_i-f_i\|_{L^\infty(B_b)}\le C\delta_i$, where $\delta_i$
is $\sum_j\|\dbar f_{ij}\|_{L^P(B_2)}$ as in Proposition~\ref{prop:linear}.
\end{lemma}
\begin{proof}
For polynomials $A(z)=\sum_\alpha A_\alpha z^\alpha$ in an auxiliary
parameter $z\in\C^N$ use the norm
\[
 \norm A_\rho=\sum_\alpha\rho^{|\alpha|}\norm{A_\alpha}_* .
\]
The product and bracket bounds hold by convolution. Use
Proposition~\ref{prop:linear} with $\theta=1/4$ on each coefficient.
Starting at $a_0=-\iota_z$, where $\iota_z e_j=z_j$, inductively put
\begin{equation}\label{eq:iteration}
 Q_k=\DD_i+a_k,\quad R_k=Q_k^2,\quad a_{k+1}=a_k-U_k,
\end{equation}
where $U_k$ is chosen by \eqref{eq:linear} for $R_k$. At every step
$Q_k$ restricts to $D$ on scalar forms and $R_k$ is a derivation of
degree two vanishing on them. The identity $[Q_k,R_k]=0$ gives
\[
 \LL_i R_k=-[a_k,R_k],\qquad
 R_{k+1}=R_k-\LL_i U_k-[a_k,U_k]+U_k^2 .
\]
Here $U_k^2=[U_k,U_k]/2$. All brackets on the right between derivations
vanishing on scalar forms differentiate no coefficients. In particular
the input norms for the next application of \eqref{eq:linear} are
finite. With constants independent of $k$ and of large $i$,
\begin{align}
 \norm{U_k}_\rho&\le C_0\norm{R_k}_\rho,\notag\\
 \norm{R_{k+1}}_\rho&\le
   (1/4+C\norm{a_k}_\rho+C\norm{R_k}_\rho)\norm{R_k}_\rho .
 \label{eq:iterationbound}
\end{align}
The choices of $U_k$ on different monomials need not come from a
linear solution operator. Each polynomial has finite support. Choose
zero on missing coefficients and sum \eqref{eq:linear} with the
weights $\rho^{|\alpha|}$. Thus the constants are independent of
the polynomial degree. Choose $\rho>0$ so small that
$C\norm{a_0}_\rho<1/8$, and then $i$ so large that
$C(2C_0+1)\delta_i<1/8$. Since $R_0(e_j)=Df_{ij}$, induction gives
$\norm{R_k}_\rho\le2^{-k}\delta_i$ and
$\norm{a_k-a_0}_\rho\le2C_0\delta_i$.

Let the ordinary form degree zero component of $Q_k(e_j)$ be
\[
 F_{kj}(x,z)=f_{ij}(x)-z_j+u_{kj}(x,z).
\]
For $|z|_\infty\le\rho/2$, the coefficient norm and Cauchy estimates give
\begin{equation}\label{eq:implicit}
 \norm{u_k}_\infty+\rho\norm{\partial_z u_k}_\infty\le C\delta_i .
\end{equation}
The sum of the differences of consecutive $u_k$ converges uniformly.
Choose $i$ sufficiently large that the first term is smaller than
$\rho/8$ and the parameter derivative has operator norm less than
$1/2$. For a fixed $b>0$ small enough the convergence to $f$ and
$f(o)=0$ give $|f_i|_\infty<\rho/4$ on $B_b$. The equation
$z=f_i(x)+u_k(x,z)$ has a unique solution $z=g_{ik}(x)$ in the
closed polydisc of radius $\rho/2$. The solutions are smooth by the
implicit function theorem and converge uniformly on $B_b$ to a map
$G_i$ by the uniform contraction bound.

Write
$Q_k(e_j)=F_{kj}+\sum_\ell B_{kj\ell}e_\ell+\cdots$, where
$B_{kj\ell}$ is a $(0,1)$-form. In ordinary degree one,
\[
 (R_k(e_j))_1=D_x F_{kj}-\sum_\ell B_{kj\ell}F_{k\ell}.
\]
At $z=g_{ik}(x)$ the sum vanishes. The parameter dependence is
holomorphic, so differentiating $F_k(x,g_{ik}(x))=0$ gives
\[
 (\partial_zF_k)(x,g_{ik}(x))\,Dg_{ik}
       =-(D_xF_k)(x,g_{ik}(x)).
\]
The inverse on the left has norm at most two. Evaluation of the
polynomial on the right is bounded in $L^P$ by the sum of the weighted
coefficient norms. Hence $\norm{Dg_{ik}}_P\le C\norm{R_k}_\rho\to0$
as $k\to\infty$ with $i$ fixed. Distributionally $DG_i=0$, so $G_i$
is holomorphic and
\begin{equation}\label{eq:small}
 \norm{G_i-f_i}_{L^\infty(B_b)}\le C\delta_i.
\end{equation}
Only the finite iterates were differentiated.
\end{proof}

\subsection{Approximation on larger balls by dilation}\label{app:large}

We explain the choice of scale because the constants in
Proposition~\ref{prop:linear} were obtained for a given sequence.
Take $L_i\to\infty$ sufficiently slowly and set
\[
 \wt g_i=L_i^{-2}g_i,\qquad
 \wt f_{ij}=L_i^{-d_j}f_{ij},\qquad
 \wt\delta_i=\sum_j L_i^{1-d_j-m/P}
          \norm{Df_{ij}}_{L^P(B_{2L_i},g_i)} .
\]
We can require $L_i^2\eps_i\to0$ and $L_i^d\wt\delta_i\to0$, with
the new sequence satisfying \eqref{eq:cone} and \eqref{eq:harmonic}
and converging to the same cone and tuple after the identification
by radial dilation.

In detail, first fix a positive integer $L$. On a ball of new radius
$R$ use the original convergence on the ball of radius $LR$.
Equation~\eqref{eq:hom} identifies the limit of the normalized tuple
with $f$. The harmonic gradient estimate on a slightly larger ball
bounds the new gradients in terms of the new radius and the bound
of the limiting tuple there. The error bounds follow from
\eqref{eq:harmonic} for fixed $L$. By volume convergence and conical
scaling, writing $\mu_C=\HH^m$ on the cone,
\[
 \Vol_{L^{-2}g_i}B^{L^{-2}g_i}_1(p_i)
 = L^{-m}\Vol_{g_i}B^{g_i}_L(p_i)
 \longrightarrow L^{-m}\mu_C(B_L(o))=\mu_C(B_1(o))>0 .
\]
For each $L$ take a tail on which this volume is at least
$\mu_C(B_1(o))/2$ and the errors of convergence
on the new balls of integer radii up to $L+2$ are below $1/L$,
$L^2\eps_i<1/L$, and $L^d\wt\delta_i<1/L$ with this fixed dilation.
Taking successive increasing starting indices and diagonalizing
over finite integer exponents in \eqref{eq:harmonic} gives the
claimed sequence. The polynomial bounds persist because
$L^{-d_j}(1+Lr)^{d_j}\le(1+r)^{d_j}$. Construct the weights anew
on the dilated sequence.

Apply \eqref{eq:small} once to this sequence. It gives fixed constants
$b>0$ and $C$ for that sequence. Multiplying the components back by
$L_i^{d_j}$ gives holomorphic tuples on the original $B_{bL_i}$ with
uniform error at most $CL_i^d\wt\delta_i\to0$ relative to $f_i$.
For each fixed $A$, eventually $A<bL_i$, and the unscaled $f_i$
already converge to $f$ there. Thus no comparison of the constants
for different dilation sequences is needed.

\subsection{Holomorphic approximation on the limit space}\label{app:pass}

\begin{proof}[Proof of Proposition~\ref{prop:lift}]
Let $r_j\downarrow0$, $d_j=r_j^{-1}d$, and $Z_j=(Z,d_j,x)$. By the tangent cone
theorem \cite[Theorem~5.2, p.~432]{CC} pass to a subsequence converging to $(C,o)$.
On the subsequence used for \eqref{eq:sheaf}, choose $x_k\in M_k$
converging to $x$ and $L$ with $d_{g_k}(p_k,x_k)\le L$ for large $k$.
Write $g_{j,k}=r_j^{-2}g_k$ and $M_{j,k}=(M_k,g_{j,k},x_k)$. For
fixed $j$ we have $M_{j,k}\to Z_j$ as $k\to\infty$. When $r_j\le1$,
\eqref{eq:pointedbg} yields
\[
 \Ric(g_{j,k})\ge-\Lambda r_j^2g_{j,k},\qquad
 \Vol_{g_{j,k}}B_1^{g_{j,k}}(x_k)
 =r_j^{-m}\Vol_{g_k}B_{r_j}^{g_k}(x_k)\ge c_L .
\]
Any diagonal converging to the cone therefore satisfies \eqref{eq:cone}.
For fixed $j$, a bounded family of holomorphic maps on a fixed ball in $M_{j,k}$ has
a subsequential limit on every smaller ball, by harmonic gradient
estimates. The limit belongs to $\OZ$ because the coordinate
expressions converge in every fixed converging chart of $R$.

We specify the charts on the cone before choosing the embedding to be
approximated. Cover its metric regular points by a countable collection
of inner balls of almost Euclidean balls with sufficient margin for
\cite[Theorem~1.4 and Proposition~2.4]{LS1}. The corresponding inner
balls of $Z_j$ can be taken inside the fixed set $R$ for large $j$.
Indeed, choose $\theta,\delta>0$ so small that
$(1-\delta)(1-\theta)^m>1-\eps$.
At a regular cone point choose a radius $s$ such that the volume
ratio at radius $(1-\theta)s$ exceeds $1-\delta$ and the larger ball
is sufficiently close to Euclidean for the chart construction.
For the corresponding centers $a_j\in Z_j$ and $d_j(b,a_j)<\theta s$,
\[
 B_{(1-\theta)s}(a_j)\subset B_s(b).
\]
Volume convergence, together with the lower Ricci bound
$-\Lambda r_j^2$ in this scale and Bishop--Gromov comparison, gives
density greater than $1-\eps$ at $b$. The density is unchanged by
the dilation defining $Z_j$. We take the retained balls small enough
to have this property while covering the regular points.

For fixed $j$, take limits as $k\to\infty$ of the smooth charts on the
first finitely many such balls, with their number increasing sufficiently
slowly with $j$. They agree with the fixed atlas on overlaps in the sense
that their transition maps are biholomorphic, by local uniform convergence
of the smooth transitions. Extract a subsequence in $j$ on which the
forward maps converge on compact subballs. These limits are charts on
smaller domains. In fact choose a smooth diagonal approximating all the
retained charts at scale $r_j$ to an error tending to zero and apply
\cite[Proposition~2.4]{LS1} to that diagonal. Inverse maps converge on
compact subcharts as well. Failure of equicontinuity would give two
sequences of coordinate values tending to the same point whose inverse
images stay a positive distance apart, contrary to limit injectivity.
The common inner coordinate balls are obtained by separation from the
boundary and the open mapping property on the smooth approximants, with fixed
interior margins in both limiting procedures.

Pass to a subsequence so that at least the first $j$ charts have
been retained at scale $r_j$. For fixed $j$ use the rescalings
of the identifications defining the atlas on $R$ to realize
$M_{j,k}\to Z_j$ in a common metric space on balls of radius at least $j+4$,
enlarged if necessary to contain the first $j$ retained compact
subcharts with their interior margins. Denote the positive errors
by $\Delta_{j,k}\to0$ as $k\to\infty$.

For every sufficiently large $k$, each integer $1\le a\le j$ and
each holomorphic function $u$ bounded by $j$ on $B_{a+1}(x_k)$ in
$M_{j,k}$, there exists a section $v$ on $B_{a+1/2}(x)$ in $Z_j$
such that
\[
 |u(y)-v(z)|\le 1/j \qquad
 (y\in B_{a+1}(x_k),\ z\in\overline B_a(x),\
                  d_{\rm amb}(y,z)<2\Delta_{j,k}),
\]
where $d_{\rm amb}$ denotes the ambient distance. The lower bound
on $k$ is independent of $u$. Otherwise fix
an integer $a$ for which the assertion fails along a subsequence.
The interior gradient estimate and compactness give a limit on the
closed $(a+3/4)$-ball. By convergence of the charts and their inverses
this limit is a section on the required open ball. For this section,
any sequence of pairs violating the inequality has a subsequence
converging to the same point, a contradiction.

Choose a single $k(j)$ late enough for that assertion, with
$\Delta_{j,k(j)}<1/j$, retaining the first $j$ chart convergences
to accuracy $1/j$ on compact subcharts chosen by exhaustion. With
the metric identifications glued through $Z_j$, apply
Appendix~\ref{app:start}--\ref{app:large} to this sequence.
The embedding given by \cite[Theorem~1]{LS2} uses charts compatible with the
retained charts by holomorphic transition convergence. On a further
subsequence obtain tuples $G_j$ converging to $f$ on expanding balls.
Choose integers $a(j)\le j$ tending so slowly to infinity that $G_j$
is defined and bounded by $j$ on the $(a(j)+1)$-ball. This is
possible by convergence on every fixed closed ball. Apply the preceding
estimate to each component of $G_j$. The resulting sections have error at
most $\sqrt N/j$ on matched pairs on the closed $a(j)$-ball.
Thus they converge to $f$ locally uniformly. Restriction gives each
fixed radius in the statement. In the retained charts the inverse
maps converge on compact subcharts, so the Cauchy estimates give
convergence of all derivatives of the coordinate expressions.
\end{proof}

\Needspace{14\baselineskip}
\section{Holomorphic separation on interior balls}\label{sec:interior}

We give the interior argument for Theorems~\ref{thm:onecone}
and~\ref{intro:chart}. We use the almost Euclidean chart theorem
\cite[Theorem~1.4]{LS1} in its stated local form. The homogeneous functions needed
for separation will be constructed on the limiting cone. No realization as a
tangent cone of a limit in \eqref{eq:hyp} is assumed.

\begin{proposition}\label{prop:interior-lift}
Let $B_{T_i}(p_i)\Subset M_i^n$ be relatively compact balls in smooth K\"ahler
manifolds. Suppose $T_i\to\infty$, $\Ric_i\ge-\varepsilon_i g_i$ on these balls
with $0\le\varepsilon_i\to0$, and $\inf_i\Vol B_1(p_i)>0$. Suppose the pointed
balls converge on every bounded set to a metric cone $(X,o)$. After passage to a
subsequence there is a full measure open set with convergent holomorphic charts
and the following assertions hold.

\begin{enumerate}[label=\textup{(\roman*)},leftmargin=2em]
\item Let $f$ be a finite tuple of continuous functions on $X$, holomorphic in the
retained charts and homogeneous of positive degrees, with common zero set $\{o\}$.
After further extraction there are holomorphic tuples on $B_{A_i}(p_i)$,
$A_i\to\infty$, converging to $f$ locally uniformly.
\item For every $0<\eta<1/2$ there is such a tuple of rank $n$ at a chart point in
$B_1(o)$ separating all pairs in $\overline B_1(o)$ at distance at least $\eta$.
\end{enumerate}
\end{proposition}

\noindent\emph{Proof of Proposition~\ref{prop:interior-lift}.}\enspace
We first establish the metric and analytic estimates on interior balls.
Section~\ref{int:8} proves (i) under a cutoff hypothesis which is immediate on
flat products. Theorem~\ref{charts} then gives product charts. They imply the
general cutoff hypothesis in Section~\ref{int:9}, completing (i). We prove (ii) by
constructing separating functions, then taking their homogeneous components.

\subsection{Volume ratios and an interior Poisson function}\label{int:1}
Set $m=2n$, $\Delta=\operatorname{div}\nabla$, $\omega=\ii  g_{a\bar b}\mathrm{d}
z^a\wedge\mathrm{d}\bar z^b$. The arguments through Section~\ref{int:5} apply to
any pointed measured limit of expanding relatively compact balls with
$\eps_i\to0$, noncollapse at the base, and with points arbitrarily far from the
base in the limit. All iterated tangents below are in this class by diagonal
extraction and rescaling volume by the inverse $m$-th power of the distance scale.

\noindent\emph{Interior tools.}\enspace
On each fixed ball use much larger fixed comparison balls, eventually inside the
controlled region. Bounded-distance pairs have minimizing geodesics there, by
compactness of a larger ball and the length bound on competitors. Bishop--Gromov
and Laplacian comparison use only these radial segments. The segment inequality on
$B_R$ follows by integrating the far half of each segment in polar coordinates
about one endpoint, comparing the Jacobians at $s$ and $t$ with $t/2\le s\le t\le
2R$, and reversing endpoints for the other half. These arguments give local
doubling, Poincar\'e and the local scalar Sobolev inequality by the usual ball
argument \cite{CCwarp,SC}, recalled below. We use the interior harmonic gradient
estimate, and its constant-source version by Bochner and iteration. There is no
boundary condition on the ambient manifold.

On compact sets there is measured precompactness by packing and weak compactness.
The limit is proper and geodesic. Ball volumes converge at continuity radii. The
annular bound from comparison, first at such radii, makes every sphere null. At
every $x$ in the limit,
\[
 c_R s^m\le\mu(B_s(x))\le\nu_m s^m,\quad
 \theta_s(x)=\frac{\mu(B_s(x))}{\nu_m s^m}\ \text{is nonincreasing in }s,\qquad
 \Theta(x)=\lim_{s\downarrow0}\theta_s(x).
\]
Here $x\in B_R$, $s\le R$, $\nu_m$ is Euclidean unit volume. Small-ball lower
bounds follow by comparison at moving centers. In particular $\Theta$ is lower
semicontinuous.

\noindent\emph{Sobolev constants on balls.}\enspace
For clarity, a non-endpoint exponent suffices everywhere. Normalize the working
radius to one. Assume the larger comparison balls have a uniform Ricci lower
bound, a fixed lower unit volume at the center and room for all segments.
Comparison transfers lower bounds to the other centers in use. The segment
inequality applied to $|\mathrm{d} u|$ gives
$\av_{B_t}|u-u_{B_t}|\le Ct\av_{B_{3t}}|\mathrm{d} u|$
with ordinary averages, by integrating the endpoint differences. The squared
version follows by integrating $|\mathrm{d} u|^2$ along segments. Balls here and
below can be taken within a fixed larger margin.

Set $\nu=m+1$, $f=|\mathrm{d} u|$ and $M f$ equal to the centered maximal average
over these local radii. At a Lebesgue point telescope the averages at radii
$2^{-j}$. The first average is bounded by $C\|u\|_2$. In the sum of the gradient
terms the scales below $s$ contribute at most $Cs M f(x)$. The others contribute
at most $C s^{1-\nu/2}\|f\|_2$, by the lower volume bound $c t^\nu$ at $t\le1$.
Choose $s=\min(1,(\|f\|_2/Mf(x))^{2/\nu})$, omitting the trivial zero cases. This
gives
\[
 |u(x)|\le C\|u\|_2+C\|f\|_2^{2/\nu} (Mf(x))^{1-2/\nu}.
\]
The local maximal operator is $L^2$ bounded by the fivefold covering lemma,
doubling and interpolation with $L^\infty$. Raising to $2\nu/(\nu-2)$ gives the
required inequality. For compactly supported cutoffs extend by zero inside the
larger ball. All norms on a fixed radius may equivalently be written in averages
with the corresponding powers of radius on gradients.

\noindent\emph{Constant-source gradients.}\enspace
If $\Delta u=c$ on a doubled ball, testing with a cutoff times $u$ bounds the mean
square gradient by $C(s^{-2}\sup|u|^2+s^2 c^2)$. Bochner gives $\Delta |\nabla
u|^2\ge-2\Lambda|\nabla u|^2$. The interior mean bound follows from the preceding
Sobolev inequality by iteration. For the $L^1$ version interpolate the $L^2$ mean
bound with a larger interior supremum and absorb on nested radii, exactly as in
Section~\ref{int:12}. Thus $\sup|\nabla u|\le C(s^{-1}\sup |u|+s|c|)$ when
$\Lambda s^2$ is bounded. This argument also applies to real and imaginary parts
of the harmonic lifts.

\noindent\emph{Equality case.}\enspace
Suppose $\theta_s(a)$ is constant for all $s>0$. For $a_i\to a$ put
$q_i=d(a_i,\cdot)^2/2$. On each fixed large ball, $\nu_i=(m+o(1))dV_i-\Delta q_i$
is a positive measure with mass tending to zero on smaller balls. Indeed, test
against $\zeta(q_i)$ equal to one there. The limit of
$\int((m+o(1))\zeta(q_i)+2q_i\zeta'(q_i))dV_i$ is zero by radial integration.

On a smooth intermediate domain $B_{4R}\subset\Omega_i\Subset B_{5R}$ about $a_i$ solve
$\Delta P_i=m$ with boundary data $q_i$. The solutions are uniformly bounded for
fixed $R$. For a lower barrier use $A d(z_i,\cdot)^{-m}-B$, $d(z_i,a_i)=10R$.
Laplacian comparison gives Laplacian at least $m$ on $\Omega_i$ for $A=A_R$ large,
then choose $B=B_R$. A constant is an upper barrier. Testing the difference
equation by $P_i-q_i$ gives
$\int_{\Omega_i}|\nabla(P_i-q_i)|^2=o(1)$, since the difference is bounded, has
zero trace and the absolute mass of its Laplacian tends to zero. One may
approximate the continuous zero-boundary test uniformly and in energy by interior
smooth tests, using truncation at heights $\pm h$ towards zero.

\subsection{From the Poisson equation to metric dilations}\label{int:2}
Zero extension and Poincar\'e, with an exterior ball as a zero set, give
$P_i-q_i\to0$ in $L^2$. Interior gradient bounds and noncollapse upgrade this to
uniform convergence on $B_{3R}$. For a cutoff $\xi=\zeta(P_i)$ supported there,
equal to one on $B_R$, Bochner gives
\[
 \int\xi|\nabla^2P_i-g_i|^2
 \le \tfrac12\int(\Delta\xi)(|\nabla P_i|^2-2P_i)+\eps_i\int\xi|\nabla P_i|^2=o(1).
\]
The cutoff is extended by zero past a collar. Its Laplacian is bounded and
$|\nabla P_i|^2-2P_i\to0$ in $L^1$. All integrals here are on the smooth
approximants. Increasing $R$ slowly, we obtain on expanding balls, after adding
constants tending to zero,
\begin{equation}
 \begin{gathered}P_i\ge0,\quad \Delta P_i=m,\quad |P_i-q_i|\le o(1),\quad
 |\nabla P_i|\le C(1+r_i),\\
 \|\nabla^2P_i-g_i\|_{2,K}+\|\mathrm{d} P_i-\mathrm{d} q_i\|_{2,K}\to0 .
 \end{gathered}\label{int:eq:poisson}
\end{equation}
Here $r_i=d(a_i,\cdot)$ and $K$ is any fixed bounded region. For the gradient use
balls of radius comparable to $1+r_i$ and the interior bound
$C(s^{-1}\sup|P_i|+ms)$ at radius $s$. Shrink the expanding domains to keep this
margin. The constant is independent of the radius by enforcing $\eps_i R^2\le1$ at
each stage. Indeed at each fixed $R$ the volume ratio at $a_i$ on
$B_{10R}$ tends to the same positive constant. Comparison transfers
a uniform lower ratio to the balls of radius comparable to $1+r_i$
used here. Impose these bounds before increasing $R$.

\noindent\emph{One moving endpoint.}\enspace
Let $F_t^i$ be the flow of $\nabla P_i$ for bounded starting points and bounded
times. The gradient estimate keeps all trajectories in a fixed larger ball. The
volume Jacobian is $e^{mt}$. Along trajectories $\frac{\mathrm{d}}{\mathrm{d}
t}P_i-2P_i=|\nabla P_i|^2-2P_i$, so $P_i(F_t^i x)-e^{2t}P_i(x)\to0$ in local $L^1$
of initial points, uniformly on bounded times. First variation with $z=F_t^i x$
gives
\[
 \frac{\mathrm{d}}{\mathrm{d} t} d_i(z,y)^2
   =d_i(z,y)^2+2(P_i(z)-P_i(y))+E_i(z,y),\qquad
 |E_i|\le 2d_i(z,y)\int_{[z,y]}|\nabla^2P_i-g_i|.
\]
Indeed, integrate the second derivative of $P_i$ on the segment from $z$ to $y$
with the linear Taylor remainder. The cut locus is immaterial by Fubini and the
Jacobian bound. The time integral of $|E_i|$ tends to zero in local $L^1$ of pairs
by the segment inequality. Solving the scalar equation, every pair
$(x,z)$ in the support of a limiting graph measure at fixed $s=e^t$
satisfies for every $y$
\begin{equation}
 d^2(z,y)=s\,d^2(x,y)+(s^2-s)r^2(x)+(1-s)r^2(y),\qquad r=d(a,\cdot).
 \label{int:eq:cos}
\end{equation}
To see the quantifiers, take weak limits of the graph measures on bounded starting
sets and multiply by the independent measure of $y$. The integrated absolute error
vanishes, and the right and left sides are continuous. Exhaust by balls and use
full support.

\subsection{Cone centers and a dimension estimate}\label{int:3}
Equation \eqref{int:eq:cos} characterizes $z$ uniquely by its distances. The first
marginal and compactness give such a $z=D_s x$ for every $x$. The map is
continuous. Taking $y=a$ gives $r(D_s x)=s r(x)$. Substitution twice gives
$D_sD_t=D_{st}$ and $d(D_s x,D_s y)=s d(x,y)$. Thus $D_s$ is onto. In particular
the graph limit is unique, so the flows converge in measure on bounded sets to
this map in common realizations. On the unit sphere define the angle by
$\cos\alpha=1-d^2/2$. Equation \eqref{int:eq:cos} gives the cosine rule at
arbitrary radii. The angle satisfies the triangle inequality. If two successive
angles sum to less than $\pi$, draw the two planar sectors consecutively and use
the radius at which the chord between the outer unit rays crosses the middle ray.
The metric triangle inequality gives the desired angle bound. Otherwise it is
automatic.

Every measured tangent at any point satisfies the equality case at its tip, by the
existence of $\Theta$. At such a tangent the set of points with the same density
as the tip consists of cone centers. Indeed the volume ratio at infinity is the
tip density at every center by inclusions of balls, so equality at zero forces
equality at every radius.

\noindent\emph{Two centers.}\enspace
For cone centers $a,b$ at distance one set $u=(r_a^2-r_b^2+1)/2$. Formula
\eqref{int:eq:cos} gives $u(D_s^a x)=s u(x)$ and $u(D_s^b x)=1+s(u(x)-1)$. For
$h<1$ put $T_h=D_{1-h}^b D_{1/(1-h)}^a$. Substitution gives
\[
 u(T_h x)=u(x)+h,\qquad
 d^2(T_h x,y)=d^2(x,y)+2h(u(x)-u(y))+h^2.
\]
These distance identities imply the translation law and extend to every $h$ by
iteration. They give the isometric product $\R\times\{u=0\}$, with a cone on the
second factor by restricting $D_s^a$. Repeat in the transverse factor. For
instance the first product map sends $(t,z)$ to $T_t z$. Its inverse sends $x$ to
$(u(x),T_{-u(x)}x)$. In a product $\R^k\times W$ with tip $(0,w)$ any further cone
center off the axis can be translated to $(0,w')$. Its dilations preserve the
transverse slice by \eqref{int:eq:cos} tested against the Euclidean axis. Thus all
centers lie on the axis of a maximal splitting. The splitting dimension is at most
$m$ by packing.

\noindent\emph{Dimension reduction.}\enspace
Let $S^k$ consist of points with no tangent splitting $\R^{k+1}$ as a pointed
cone. Then $\dim_{\HH}S^k\le k$. Indeed fix $0<\tau<1/8$. At each $x\in S^k$ there
are $h_x,r_x>0$ such that for $0<r<r_x$
\[
 B_r(x)\cap\{y:\Theta(y)\le\Theta(x)+h_x\}
 \quad\text{is covered by at most }C_m\tau^{-k}\text{ balls of radius }\tau r .
\]
Otherwise take $h\downarrow0$, $r\downarrow0$ violating the assertion and a
measured tangent. Every cluster point of the specified sets has density at most
$\Theta(x)$ by comparison at each fixed rescaled radius. It therefore lies on the
axis just described. A $\tau/3$-net there gives the contradiction. Split $S^k$
into countably many pieces with $h_x,r_x\ge1/l$ and density in one interval of
width $1/(2l)$. Recenter the covers on each piece, doubling radii. Iteration
bounds its dimension by $\log(C_m\tau^{-k})/\log(1/(2\tau))$. Send $\tau$ to zero.

\subsection{Normalization of the limiting volume}\label{int:4}
We apply \cite[Theorem~1.4]{LS1} on relatively compact almost Euclidean balls.
Only its chart with vanishing metric distortion, bounded coordinate functions on
inner balls and a bounded local K\"ahler potential are needed. If a Ricci bound on
the whole open manifold is desired in its statement, restrict first to a much
larger controlled open ball. Distances on the smaller balls are unchanged.

In \cite[Section~2]{LS1}, Proposition~2.1 uses an auxiliary conformally complete
Riemannian metric agreeing on a smaller ball. Proposition 2.3 makes a separate
extension inside a local chart to run a flow on projective space. Neither requires
completeness of the given K\"ahler manifold. We use the conclusion of
\cite[Theorem~1.4]{LS1} only at almost Euclidean scales. In particular we never
infer that arbitrary relatively compact balls admit a complete K\"ahler extension
with a uniform lower Ricci bound.

\noindent\emph{Euclidean tangents.}\enspace
If the pointed metric limit is $\R^m$, the limiting volume is Lebesgue measure. On
any fixed inner ball, \cite{LS1} gives injective holomorphic charts $z_i$ with
distance distortion tending to zero, using a larger ball and letting the accuracy
improve slowly. Center them at zero. Their real coordinates $u_i$ are harmonic
with bounded gradients. For each coordinate choose a $1$-Lipschitz function $v_i$
differing uniformly by $o(1)$, for example its infimum convolution with distance.
Write $u_i^a,v_i^a$ for these functions, $1\le a\le m$. Take $0\le\xi_i\le1$ equal
to one on $B_s$ and supported in $B_{s+h}$ with gradient bounded by $2/h$. With
the complex orientation,
\[
 \int\xi_i\,\mathrm{d} u_i^1\wedge\cdots\wedge\mathrm{d} u_i^m
 =\int\xi_i\,\mathrm{d} v_i^1\wedge\cdots\wedge\mathrm{d} v_i^m+o(1)
 \le \Vol_i B_{s+h}+o(1).
\]
Replace one differential at a time and integrate by parts. Only $\mathrm{d}\xi_i$
is differentiated and all other differentials are bounded. Smooth approximation on
compact support justifies Stokes for Lipschitz factors. The final inequality is
Hadamard's. The left side is at least the volume of the Euclidean ball of radius
$s-o(1)$ since the chart is open and its image of the boundary is outside this
ball. Let $i\to\infty$, then $h\downarrow0$ and use the comparison upper bound.
This works about any center.

\noindent\emph{Intrinsic limiting measure.}\enspace
Section~\ref{int:3} with $k=m-1$ gives a Euclidean tangent off a set of zero
$m$-measure. Indeed an additional nontrivial cone factor after splitting $\R^m$
would contradict packing. The preceding argument on a smooth diagonal gives
$\Theta=1$ at every point admitting a Euclidean tangent. Any two limiting measures
on the same metric limit are comparable to $\HH^m$ by the ball bounds. They agree
by differentiation of their ratio almost everywhere. More generally an isometry
preserves the measure, and every similarity of factor $s$ multiplies the measure
of sets by $s^m$, by the same differentiation argument. On Euclidean open patches
the measure is ordinary Euclidean volume. Consequently on any metric cone in our
class the tip has constant volume ratio. In particular \eqref{int:eq:poisson} now
holds on the original cone sequence.

\noindent\emph{Almost maximal density.}\enspace
A limit with $\Theta(a)=1$ has only Euclidean tangents at $a$. On such a tangent,
comparison at infinity and the upper bound force every point to be a center.
Section~\ref{int:3} then gives $\R^m$. Quantitatively, a normalized ball volume
sufficiently close to maximal with sufficiently small scaled Ricci error gives any
required Euclidean closeness on a sufficiently small concentric subball. Otherwise
take a sequence with ratios tending to one and inspect smaller scales tending to
zero relative to the tested radius. Every fixed radius in that blow-up has maximal
volume by comparison, so the limit is Euclidean. The same contradiction works at
any prescribed sequence of shrinking relative scales.

\subsection{The atlas and the transverse two-dimensional case}\label{int:5}
Take $\mathcal R_{\epsilon}=\{\Theta>1-\epsilon\}$ with $\epsilon>0$ sufficiently
small. This is open, has full measure, and is invariant under similarities. At its
points fix a sufficiently small ball with volume ratio $>1-\epsilon$.
Section~\ref{int:4} and comparison give the hypotheses of \cite[Theorem~1.4]{LS1}
on a smaller scale with space to spare. To see uniformity for subballs, if the
original ratios tend to one, restrict centers to $o(1)$ times the original radius.
Comparison of an almost full-radius ball there with the concentric ball gives
ratios tending to one at all smaller scales. Blow-up on any still smaller scales
gives $\R^m$ as above. This proves the needed fixed tolerances by contradiction.
In particular take the initial chart accurate on a ball much larger than the
working ball, and retain the almost Euclidean criterion at all subscales in the
working ball.

For clarity we give the injectivity argument of \cite[Proposition~2.4]{LS1} with
the pole order specified. Normalize so the large holomorphic chart contains a
common target ball whose Stein inverse contains the working ball with margin. This
follows from openness and the boundary distance gap. Extract limits by the
harmonic gradient estimate. If two distinct interior points coalesce in chart
coordinates, take disjoint balls of fixed radius $a$ about their approximants. In
the fine almost Euclidean coordinates $z_l$ there, centered at the two points, cut
off inside the balls and take weight
\[
 A(a)\varphi_i+n\sum_{l=1}^2\lambda(|z_l|^2/a^2)\log(|z_l|^2/a^2).
\]
Here $\ddc\varphi_i=\omega_i$ in the large chart, with bounded potential, and
$\lambda$ is one near zero with support well inside the chart. On the transition
annuli the negative part is bounded by $C(a)\omega_i$ by the gradient estimates.
Choose $A$ to absorb it and the Ricci error, leaving at least $\omega_i$. Solve
$\dbar u=\dbar\chi$ for a cutoff distinguishing the two points by the scalar
H\"ormander estimate on the Stein inverse (equivalently use $K^{-1}$-valued top
forms). Regularize the logarithms first. The right side has bounded weighted norm
away from the poles. Weak passage gives a uniformly $L^2$-bounded correction
vanishing at both centers since $|z|^{-2n}$ is not integrable there. The resulting
holomorphic functions have bounded interior suprema by the mean inequality, hence
bounded target derivatives by Cauchy. This contradicts coalescence. On smaller
target balls compactness now gives convergence of inverse charts and of
transitions. Extract a countable atlas. The potential limits are locally uniform
by the constant-source gradient estimate.

\noindent\emph{Flat patches.}\enspace
On a flat open ball the limiting charts are compatible with one parallel
orthogonal complex structure. To verify this, solve the Poisson problem of
Section~\ref{int:1} on smaller balls centered at several nearby points. Its proof
only needs Euclidean ball volumes on the radii used. Differences of the potentials
lift affine coordinates harmonically with bounded gradients and Hessians tending
to zero in $L^2$. They converge in gradient to any $1$-Lipschitz lifts of unit
affine coordinates in the sense described below.

\noindent\emph{Gradient comparison.}\enspace
For such a harmonic lift $h_i$, testing $\Delta h_i^2=2|\nabla h_i|^2$ against
radial profiles $\zeta(q_i)$ about every interior center gives $|\nabla
h_i|^2dV_i\rightharpoonup\mathrm{d} V_{\rm Eucl}$. Indeed the error in
$\Delta\zeta(q_i)$ tends to zero in total variation by Section~\ref{int:1} and
radial mollifiers determine measures. Test harmonicity against a cutoff times the
difference from the $1$-Lipschitz lift. The mixed integral tends to the same
energy, hence the difference tends to zero in gradient $L^2$. Polarization and the
Hessian bound give the ordinary Gram matrix tending to $I$ and the $J_i$-rotated
Gram matrix tending to a constant orthogonal complex structure by Poincar\'e. On
overlaps these constants agree by the same gradient comparison with affine lifts.
For chart functions, the radial tests give ordinary Euclidean harmonic limits and
identify mixed gradient pairings by testing products. Since the affine gradients
are asymptotically orthonormal and all gradients bounded, the chart
Cauchy--Riemann equations pass to this constant structure. Injectivity gives
biholomorphic charts.

A half-space cannot occur as an expanding limit. Use $1$-Lipschitz lifts of all
affine coordinates, and a test $\psi$ compactly supported up to the boundary,
composed with the lifts and cut off beyond its support. In the interior use the
preceding gradient comparison. The ignored strip has limiting volume tending to
zero because the boundary has zero $m$-measure. Thus $\int\langle J_i\nabla
u_i,\nabla\psi_i\rangle=0$ passes to the half-space for affine $u$. Taking $\nabla
u=-J\nu$ for the outward normal gives $\int_{\partial}\psi=0$, a contradiction.
The identity on the approximants holds also for Lipschitz lifts by approximation
and parallelism of $J_i$.

\noindent\emph{Low-dimensional links.}\enspace
For a tangent splitting $\R^{m-2}\times C(L)$, the residual link $L$ is compact,
locally geodesic for angular distances $<\pi$, and has packing numbers
$O(s^{-1})$. For the latter take products with separated nets in a Euclidean cube
and a radial interval $[1,2]$ and use $m$-dimensional packing. Local geodesicity
follows by taking a minimizing chord in the cone between unit vectors at angle
$<\pi$ and projecting radially. The planar cosine rule forces the intervening
angles to add. Isolated directions are excluded by the local dimension $m$. Three
geodesic arms meeting only at a common endpoint are impossible. They produce three
disjoint Euclidean half-ball interiors at the corresponding unit ray in the
product, contradicting the volume upper bound. Each copy has its Euclidean measure
since the ambient measure agrees with normalized $\HH^m$ on any such isometric
piece by differentiation on the piece, using $\Theta=1$ almost everywhere.

Consequently $L$ is locally an interval, possibly one-sided. Indeed the interior
of a short segment is open, since a nearby exterior point joined to its nearest
point on the segment would give three arms. At a point $p$ interior to no segment,
fix a short arm $[p,q]$. If arbitrarily near points lie outside it, a shortest
path from one such point to the arm must meet it first at $p$, since $q$ is too
far and the interior is excluded by the three-arm argument. This gives a second
arm. Their short initial pieces concatenate to a segment through $p$, since a
shortcut would have to leave an open interior through a far end. Hence $p$ has a
one-sided neighborhood.

\noindent\emph{Products and the measure on charts.}\enspace
Different components of $L$ would be at distance $\pi$. A one-sided endpoint gives
a half-space tangent away from the tip. Thus each component is a circle, of length
at least $2\pi$ if the angular metric is truncated before the intrinsic diameter
is reached. More explicitly, locally the metric is arclength and all distances
below $\pi$ are intrinsic. Each component contributes its circumference divided by
$2\pi$ to the density at the tip, by polar integration off the axis. The upper
bound gives total length at most $2\pi$. To exclude two shorter components, join
points in distinct components. All their transverse minimizing paths pass through
the tip. In the product this would force a positive family of minimizing segments
to cross a codimension-two axis, as shown below.

Choose two positive-volume compact sets with transverse radii in $[1,2]$ in
distinct components and bounded Euclidean coordinates. The segment inequality on
the approximants applied to the indicator of a $2s$-tube about the axis bounds the
average time there by $O(s^2)$. Use a fine net of the bounded axis to transfer the
tube, with an inner margin. The volume bound also follows from $O(s^{-(m-2)})$
balls of radius $4s$. For fixed $s$, every joining minimizing segment must enter
the $s/2$-tube for late indices by compactness of segments, hence spends at least
$s/2$ in the larger tube. Use open interior endpoint subsets, or closed balls with
interiors in the two chosen regions, to retain positive volumes. This
contradiction proves connectedness. We have obtained exactly $\R^{m-2}\times
C_\beta$, $0<\beta\le1$. If the maximal splitting is $m-1$, the residual
one-dimensional cone has a finite link by the same packing. Each ray contributes
$1/2$, so there are at most two rays. One gives a half-space, two give a line. A
zero-dimensional residual cone means the space is Euclidean. For $m=2$ the
preceding surface argument applies with no initial splitting.

\noindent\emph{Measure detail.}\enspace
On an isometric Euclidean piece $E$, the measures $\mu|_E$ and Euclidean measure
are equivalent with bounded density by the ball bounds. At $\mu$-almost every
interior point of this piece in its own coordinates, the complement of the piece
has relative measure tending to zero by differentiation in the ambient space. The
density of $\mu$ there is one by Section~\ref{int:4}. Differentiating within the
piece gives the claimed equality.

\noindent\emph{Chart density estimate.}\enspace
Write $W_i=dV_i/\mathrm{d} x$ in a retained chart. On compact subcharts $g_i\ge
cI$ by the coordinate gradient bound. Thus $W_i\ge c'>0$ and the volumes are
bounded. The functions $\psi_i=-\log W_i+\eps_i\varphi_i$ are psh, locally
uniformly bounded above and in $L^1$ since $\log^+ W_i\le W_i$. After extraction
they converge in $L^1_{\rm loc}$ and a.e. to $\psi$. Fatou gives $e^{-\psi}\in
L^1_{\rm loc}$. By strong openness and semicontinuity of singularity exponents
\cite{GZ,DK}, on smaller charts $\sup_i\|W_i\|_{1+\sigma}<\infty$ for some
$\sigma>0$. This estimate will be used for the vector fields in
Section~\ref{int:10}.

\subsection{Weighted estimates on open balls}\label{int:6}
Let smooth balls converge to a metric cone with vertex $o$. Use
\eqref{int:eq:poisson} at the vertex and set $Q=r^2/2$. Restrict to open balls
$U_i=B_{T'_i}$ with $T'_i\to\infty$ sufficiently slowly for \eqref{int:eq:poisson}
to hold. Put $D=\dbar$ on scalar forms with its maximal distributional domain and
let $D_a^*$ be its Hilbert adjoint for $e^{-aP_i}dV_i$, $a\ge1$ fixed. Write
$\|\cdot\|_a$ for this norm, $E_a(v)=\|Dv\|_a^2+\|D_a^*v\|_a^2$ and
$w_i=(1+r_i^2)^{-2}$. In degrees $1$ through $n$, on the joint domain, for each
fixed compact ball $K$,
\begin{align}
 a\|1_K v\|_a^2 &\le 3E_a(v)+o_{i,a,K}(1)\|v\|_a^2, \label{int:eq:gauss}\\
 a\|\sqrt{w_i}v\|_a^2 &\le 3E_a(v)+o_{i,a}(1)\|v\|_a^2. \label{int:eq:tail}
\end{align}
All small errors here are uniform in the form. The adjoint equals the formal
adjoint on the interior in the distributional sense. We never impose this equality
on the maximal domains at the boundary.

\noindent\emph{Proof of the estimates.}\enspace
Normalize $E_a(v)+\|v\|_a^2=1$. Multiply by $\xi_R$, one on $B_R$, supported in
$B_{2R}$ with $|\mathrm{d}\xi_R|\le C/R$. Then $V=\xi_Rv$ has
$E_a(V)\le2E_a(v)+C/R^2$. Its graph approximation by compactly supported smooth
forms is the interior Friedrichs lemma for the pair of first-order operators. The
K\"ahler formula $2\Box_{\dbar}=\nabla^*\nabla+\Ric^{[q]}$ on scalar $(0,q)$-forms
and bounded $\mathrm{d} P_i$ on this fixed ball bound $\|\nabla V\|_2$ by
$C_{a,R}$. Here the curvature acts on individual slots, since mixed two-slot terms
vanish by K\"ahler symmetry and alternation. Kato and Sobolev bound $V$ in some
$L^{2+\alpha}$.

The compact-support Bochner--Kodaira inequality on $K_{M_i}^{-1}$-valued $(n,q)$-forms gives
\[
 E_a(V)\ge\int\langle(\Ric_i+a\ddc P_i)^{[q]}V,V\rangle e^{-aP_i}dV_i.
\]
Replace $\ddc P_i$ by $\omega_i$. Below level $2L$ the error tends to zero for
fixed $L$ by \eqref{int:eq:poisson}. Above $L$ insert a smooth cutoff in $|V|/L$
and integrate the entire complex Hessian term once by parts. The absolute bound is
$C_{a,R}\int_{|V|>L}(|V||\nabla V|+|V|^2)=o_L(1)$ uniformly, including the
derivative of the cutoff. This uses $\nabla J_i=0$ and the Sobolev tail. The
comparison term obeys the same bound. Thus $E_a(V)\ge a\|V\|_a^2-o_{i,a,R}(1)$.
Outside $B_R$ the tail in \eqref{int:eq:tail} costs at most $a(1+R^2)^{-2}$. Let
$i\to\infty$ first and then $R\to\infty$. Undo normalization and absorb the small
energy term. This proves both estimates.

\subsection{Approximate primitives and their interior norms}\label{int:7}
For smooth or weak data $\alpha$ of degree $q\ge1$ minimize
$\|Du-\alpha\|_a^2+\tau\|u\|_a^2$ on $\operatorname{Dom} D$. The closed graph
gives a unique minimizer for $\tau>0$. For $e=\alpha-Du$ we have
\[
 D_a^*e=\tau u,\qquad De=D\alpha,\qquad D_a^*u=0,\qquad
 X=\|e\|_a^2+\tau\|u\|_a^2=\Re\langle e,\alpha\rangle_a .
\]
Indeed the maximal operators form a complex and $u$ is orthogonal to the kernel.
The third identity is vacuous for scalar $u$. If $\|w_i^{-1/2}\alpha\|_a\le A$ and
$\|D\alpha\|_a\to0$, choose $\tau\downarrow0$ slowly enough that
$\|D\alpha\|_a+\sqrt{\eta_i}\le\tau$, where $\eta_i$ is the error in
\eqref{int:eq:tail}. Then $X\le C A(\tau\|u\|_a+\tau+\sqrt{\eta_i}\|e\|_a)$, and
$\|e\|_a\le A$. Hence $\|u\|_a=O(1)$ and $\|e\|_a\to0$. The interior cutoff
estimate bounds the local $W^{1,2}$ norm of $u$. Smooth data give interior
smoothness by the elliptic equation $(\Box_a+\tau)u=D_a^*\alpha$.

\noindent\emph{Compactly supported exact data.}\enspace
For $\alpha=D\sigma$ supported in $K$, use \eqref{int:eq:gauss} and
$\eta_i\le3\tau$ instead. Then
\[
 X^2\le a^{-1}\|\alpha\|_a^2(3\tau^2\|u\|_a^2+\eta_i\|e\|_a^2)
       \le 3a^{-1}\|\alpha\|_a^2\tau X .
\]
In particular $\|u\|_a^2\le3\|\alpha\|_a^2/a$ and $\|e\|_a\to0$ for bounded data.

\noindent\emph{Interior bounds for the primitives.}\enspace
Use $P=2n+2$ and the exponents $p_j$ of \eqref{eq:exponents}. The proof of
Lemma~\ref{lem:dirac} uses compactly supported tests on fixed balls. The Sobolev
exponent $2\nu/(\nu-2)$ of Section~\ref{int:1} suffices, since $\nu=m+1<P=m+2$ and
the integrability gain in \eqref{eq:dirac} is $1/P$. More explicitly, for
$s=p_j\le\nu$ the recursion in \eqref{eq:diracenergy} with $\chi=\nu/(\nu-2)$
reaches every exponent below $\nu s/(\nu-s)$, including $p_{j-1}$. For the
endpoint $j=1$, the interpolation parameter is $\nu/P<1$. The coefficients
introduced by changing the adjoint are bounded on each fixed ball for fixed $a$,
by \eqref{int:eq:poisson}. Hence the three interior estimates in
Corollary~\ref{cor:upgrade} yield \eqref{eq:localoutput} whenever
\eqref{eq:localinput} holds. These arguments also justify the local derivative
estimate in \eqref{eq:solve}, by first inserting a cutoff.

\subsection{Lifting on expanding balls}\label{int:8}
Let $O\subset\mathcal R_{\epsilon}$ be open. Suppose $X\setminus O$
admits cutoffs of vanishing $2$-energy on compact sets, transferable to the
smooth balls, with removed volume tending to zero. If $f$ is continuous on
$X$ and holomorphic on $O$, it has
harmonic lifts with the bounds \eqref{eq:harmonic} and locally uniform
convergence. On $B_{4R}$ cut off near the complement and glue the lifted
holomorphic expressions by a finite Lipschitz partition on a compact collar in the
charts. Metric tents give partitions with uniformly bounded slopes for each fixed
cutoff. Differences of branches tend uniformly to zero on compact overlaps, and
the partition differentials sum to zero. The cutoff error in $L^2$ is bounded by
the sup norm times its energy to power $1/2$. Diagonalizing gives smooth or
Lipschitz $w_i$ converging in measured $L^2$ to $f$, with $\|Dw_i\|_2\to0$ on the
working ball. Here measured $L^2$ convergence to a continuous function means
convergence to its uniformly converging continuous lifts in $L^2$.

On $B_{3R}$ solve $\langle D\zeta,Dt_i\rangle=\langle D\zeta,Dw_i\rangle$ for
$t_i$ in $W^{1,2}_0$, testing in this space. The scalar K\"ahler identity
$2\|D\zeta\|^2=\|\mathrm{d}\zeta\|^2$ for zero trace and Poincar\'e give
existence. Then $h_i=w_i-t_i$ is harmonic, $\|t_i\|_2\le C_R\|Dw_i\|_2$ and
$\|Dh_i\|_2\le\|Dw_i\|_2$. Interior harmonic estimates give uniform convergence on
$B_R$ by full support, bounded gradients and hence $Dh_i\to0$ in every finite
local $L^p$. Increasing $R$ slowly proves the criterion.

\noindent\emph{Passage from harmonic to holomorphic tuples.}\enspace
For each component write $d_j$ for its degree of homogeneity. For the tuple in
(i), the preceding approximations satisfy \eqref{eq:harmonic} and have the
polynomial growth required there by homogeneity and slow exhaustion. On $B_2(p_i)$
use the Koszul complex \eqref{eq:koszul} with the norm \eqref{eq:norm}. We verify
that the proof of Proposition~\ref{prop:linear} on this fixed ball applies. The
extension by a cutoff on an expanding ball is made inside $U_i$, with
$|f_i|+|\mathrm{d} f_i|\le C(1+r_i)^d$, $d=\max d_j$, by the unit-scale harmonic
gradient bound. The annulus homotopy \eqref{eq:b} uses only $|f_i|\ge c>0$ on
$1/2<r_i<2$. It reduces the normalized data to a compactly supported remainder
satisfying \eqref{eq:induct}--\eqref{eq:inductloc}, now with $\varphi_{a,i}=aP_i$.
For the downward induction use Section~\ref{int:7} in place of
Lemma~\ref{lem:solve} and use the preceding interior bounds. The remainder
identity \eqref{eq:lowerdegree} is algebraic. In \eqref{eq:wshift} take $a'=a+1$,
since
\[
 (1+r_i^2)(|f_i|+|\mathrm{d} f_i|)e^{-P_i/2}
 \le C(1+r_i)^{d+2}e^{-r_i^2/4}.
\]
This bounds the weighted multiplication operators, with norm tending to zero on
the tails. On each fixed ball the term $\mathcal D_i^2u_i$ tends to zero by
\eqref{eq:harmonic}, \eqref{eq:localoutput} and H\"older as in
\eqref{eq:lowerdegree}. The last annulus correction uses no boundary condition.
This proves \eqref{eq:linear} for the present sequence.

Lemma~\ref{cp:fixedlift} now applies verbatim from the polynomial norm through
\eqref{eq:small}, since its iteration takes place on the same fixed ball and
requires only \eqref{eq:linear}, \eqref{eq:harmonic} and local uniform
convergence. For clarity, \eqref{eq:iterationbound} gives a summable geometric
bound on the corrections. Evaluating the residual on the graph of the zero of the
scalar component controls the $L^P$ norm of its $\dbar$ derivative. At fixed $i$
this tends to zero, so the uniform limit is holomorphic.

\noindent\emph{Radius recovery.}\enspace
For each fixed $L$ replace $g_i$ by $L^{-2}g_i$ and $f_{ij}$ by $L^{-d_j}f_{ij}$
\emph{before} the cutoff extension. The same limit tuple is obtained by
homogeneity. Diagonalize $L_i\to\infty$ slowly so $L_i^2\eps_i\to0$, available
radii divided by $L_i$ tend to infinity, and
\[
 L_i^d\sum_j L_i^{1-d_j-m/P}\|Df_{ij}\|_{P,B_{2L_i}}\to0 .
\]
Require the input convergence on each fixed ball in the new units as well. Rebuild
\eqref{int:eq:poisson} in those units. Apply the preceding argument once to this
new sequence. Multiplying back gives holomorphic approximations on $B_{bL_i}$ with
vanishing error on all fixed original balls. No comparison of the constants for
different sequences is involved.

\noindent\emph{Application before the general capacity estimate.}\enspace
On $\R^{m-2}\times C_\beta$ take $O$ to be the flat complement of the
axis, even when the density threshold would retain the axis as well.
Holomorphicity of the model tuple on this complement suffices. The cutoff
between transverse radii $a^2$ and $a$ is linear in the logarithm of transverse
distance. On every fixed bounded set transfer it by distances to a finite net of
the bounded axis with mesh $o(a^2)$, including a margin beyond the set. For each
fixed $a$, the tubes of dyadic radii $h$ between $a^2$ and $2a$ have volume at
most $Ch^2$ on late approximants, by covering the axis with $O(h^{-(m-2)})$ balls.
Their contribution to the energy is at most $C/|\log a|^2$ per dyadic scale. This
verifies the hypothesis used above. For this product sequence the proof of
Theorem~\ref{charts} from the proper mapping argument onwards now applies. The
volume convergence in that proof follows from Section~\ref{int:4}. In particular
all subsequent uses of these product charts are independent of (ii).

\subsection{Capacity for general cones and their tangents}\label{int:9}
Fix a bounded region in the product limit. Starting with any subsequence,
use Theorem~\ref{charts} on a larger ball and pass to the common target
charts there. On a smaller potential chart use the subsequence in the proof
of \eqref{eq:maxweight}. Then $\psi_i\to\psi$ in $L^1_{\rm loc}$ and a.e.,
and $\eps_i u_i\to0$ a.e. after extraction since the $u_i$ are bounded in
local $L^1$. In particular $W_i=e^{-\psi_i+\eps_i u_i}\to e^{-\psi}$ a.e.

Take $1<q'<q$ with $q(1-\beta)<1$. By \eqref{eq:maxweight},
$e^{-q\psi}\le W_C^q\in L^1_{\rm loc}$. Apply
\cite[Theorem~0.2(2)]{DK} with exponent $q'/2$ and use the local uniform
upper bound on $u_i$ to obtain a uniform local $L^{q'}$ bound on $W_i$.
Uniform integrability now gives $W_i\to e^{-\psi}$ in local $L^1$.
The weak volume limit identifies $e^{-\psi}=W_C$ a.e. The bound $W_i\ge c$
and $(\log^+ t)^{2p}\le C_p(1+t)$ give local $L^{2p}$ bounds on the
logarithms, hence $\log W_i\to\log W_C$ in local $L^p(\mathrm{d}x)$ for
each finite $p\ge1$. A finite cover suffices on every compact subdomain.

For a smooth compactly supported coordinate test $\chi$ in the common domain, with
$x_i$ the real chart components, real scalar curvature satisfies
\[
 \int\chi(x_i) S_{g_i}\dV_i
  =-\int\log W_i\sum_{a,b}\chi_{ab}
   \langle\nabla x_i^a,\nabla x_i^b\rangle W_i\mathrm{d} x
 \longrightarrow -\int\log W_C\,\Delta_C\chi\,\mathrm{d}\mu .
\]
This is integration by parts using harmonicity. Gradient pairings are bounded, and
converge weakly against volume off the axis by the flat radial tests of
Section~\ref{int:5}. A shrinking tube has vanishing limiting volume. Approximate
the logarithm in $L^{q'/(q'-1)}(\mathrm{d} x)$ to justify the limit. The conformal
density cancels the transverse inverse metric and
$\Delta_{\R^2}\log|w|^2=4\pi\delta_0$. Tangential derivatives integrate to zero.
Since the scalar curvature is bounded below by $-m\eps_i$, positive cutoff tests
also give bounded total variation, and by approximation
\begin{equation}
 S_{g_i}dV_i\rightharpoonup 4\pi(1-\beta)\,\HH^{m-2}|_{\rm axis}
 \label{int:eq:axis}
\end{equation}
on bounded regions in metric identifications. The normalization is independent of
the compatible flat frame, so the calculation holds on the original product
sequence.

\noindent\emph{From product tangents to small cutoffs.}\enspace
Return to a general limit. The closed set $S=X\setminus\mathcal R_{\epsilon}$ is
$\sigma$-finite for $\HH^{m-2}$. Indeed, outside $S^{m-3}$, null for this measure
by Section~\ref{int:3}, each point of $S$ has a product tangent of angle ratio
$\beta=\Theta(x)\le1-\epsilon$. For $m=2$ there is no lower stratum. Take witness
radii $s_l\downarrow0$ realizing the product, and put
$\nu_i=(S_{g_i}+m\eps_i)dV_i$. Then for all sufficiently large $l$ and all
sufficiently late $i$ depending on $l$,
\[
 c_\epsilon s_l^{m-2}\le\nu_i(B_{s_l}(x_i))\le C_m s_l^{m-2}.
\]
Failure would give a smooth diagonal converging on expanding balls to the product
and violating \eqref{int:eq:axis}. The unit sphere is uncharged, including for
$m=2$. The upper bound at one fixed witness radius gives a neighborhood with
bounded mass. Take a countable cover by smaller such neighborhoods.

\noindent\emph{Transfer of the capacity cutoff.}\enspace
In each neighborhood select disjoint doubled witness balls with arbitrarily small
radii by the fivefold covering lemma, staying inside the larger bounded-mass
neighborhood. The undoubled balls remain disjoint on the approximants for every
finite selection and all sufficiently late indices. The lower bound at a common
late index bounds the sum of radii to power $m-2$. The enlarged balls cover the
product points, proving the asserted $\sigma$-finiteness. This argument works
unchanged on any tangent obtained by a smooth diagonal.

On a bounded region, a compact piece of finite $\HH^{m-2}$ measure can be covered
by finitely many small balls with bounded sum of radii to power $m-2$. Take the
maximum of tents equal to one there and zero outside doubled balls. Its energy is
bounded by a constant times that sum. Nest each new layer strictly inside the
preceding plateau and average $N$ layers. Their gradients have disjoint supports,
giving energy $O(1/N)$. For $\sigma$-finite sets take countably many compact
pieces up to a Hausdorff-null remainder, using Borel hulls and regularity. Cover
the remainder by tents of arbitrarily small total cost. Allocate summable errors
and take a finite subcover of the compact set to remove by plateau interiors. Take
maxima, keeping all supports in a neighborhood of arbitrarily small volume. This
also removes a single point for $m=2$.

Strict containments and finite covers leave margins, so these very tents have the
same energy bounds up to a uniform factor on approaching smooth spaces by volume
comparison. They also work through an intermediate limit at fixed choices. The
support left after cutting off lies in the retained charts with a compact collar.
This verifies the hypothesis of the lifting criterion in Section~\ref{int:8} and
proves (i).

\subsection{The two vector fields on the retained charts}\label{int:10}
Use $W_i=\nabla P_i$, $V_i=J_i W_i$ on the smooth balls. Section~\ref{int:2}
identifies the limiting flow of $W_i$ with radial dilation. For $V_i$,
$\operatorname{div}V_i=0$, $V_iP_i=0$, and $\|\operatorname{sym}\nabla
V_i\|_{2,K}\to0$ by \eqref{int:eq:poisson}. For bounded times and starting points
the flow stays in a fixed larger ball. First variation with both endpoints moving
bounds absolute distance change by the time integral of the segment integrals of
$|\operatorname{sym}\nabla V_i|$. Volume preservation and the segment inequality
give vanishing mean distortion on pairs.

At each rational time take a limiting graph measure, exhausting by starting balls.
Its support preserves every pairwise distance by testing the product of this
measure with itself. The first marginal has full support, and the second does also
by the inverse flows and preservation of limiting radius. Thus we obtain an onto
isometry fixing the tip. Convergence to a continuous graph gives convergence in
measure on bounded sets. The composition law follows using preservation of volume
to compose the convergences in measure. The bounded speed on fixed balls extends
the action to real times. Denote it by $\sigma_t$. It commutes with dilations by
uniqueness of the radial segment from the tip.

\noindent\emph{Holomorphic vector fields.}\enspace
On a smaller retained chart with coordinates $z_i^\alpha$ write
$w_i^\alpha=\mathrm{d} z_i^\alpha(W_i)$. These are bounded. The $(0,1)$ derivative
of the $(1,0)$ part of $W_i$ is small in metric $L^2$ by \eqref{int:eq:poisson},
since the identity endomorphism preserves type. The holomorphic coordinate
differential has bounded metric norm, hence $\dbar w_i^\alpha\to0$ in metric
$L^2$. In the fixed coordinate domain this also holds in Lebesgue $L^2$ by
\[
 g_i\ge cI,\qquad (\det g_i)g_i^{-1}\ge c^{n-1}I.
\]
Solving scalar $\dbar$ on an interior Euclidean ball with the elementary Gaussian
weight gives holomorphic coefficients differing by $o(1)$ in Lebesgue $L^2$. The
coefficients converge smoothly on smaller balls after extraction by Cauchy
estimates. The differences are bounded there. With $W_i^{\rm vol}=dV_i/\mathrm{d}
x$, Section~\ref{int:5} gives
\[
 \int |e_i|^2 dV_i
 \le \|W_i^{\rm vol}\|_{1+\sigma}\|e_i\|_{2(1+\sigma)/\sigma,\mathrm{d} x}^2\to0.
\]
This second measure comparison goes in the reverse direction. The limits define a
real holomorphic field $W$ by convergence of transitions and their derivatives.
The $V_i$ coefficients have limits $\ii  w^\alpha$, giving $JW$.

Compare the actual flows to the limiting smooth coefficient flows on inner
coordinate balls for a common short time. The chart margin and bounded coordinate
speeds keep them inside. In these coordinates, with identical starting points, the
time derivative of the squared discrepancy is bounded above by a constant times
that discrepancy plus the squared coefficient error along the actual flow.
Gronwall and the Jacobian bounds $e^{mt},1$ respectively show convergence in mean
square in the starting volume. Since the charts and their inverses converge on
compact subcharts, the limiting flows already obtained by graph measures agree
with these holomorphic flows. Full support gives equality everywhere on the inner
charts. The retained set is invariant by Section~\ref{int:4}. By composition we
have
\[
 W=r\partial_r,\qquad \frac{\mathrm{d}}{\mathrm{d} t}\sigma_t\big|_{t=0}=JW
\]
on $\mathcal R_{\epsilon}\setminus\{o\}$, in the sense of the respective flows. In
particular neither direction of the Cauchy--Riemann comparison presupposes a
smooth limit metric.

\noindent\emph{Pluriharmonic potentials.}\enspace
On any inner retained chart let $\varphi$ be a limiting local K\"ahler potential
from Section~\ref{int:5}. Then $Q-\varphi$ is pluriharmonic. Indeed
$\ddc(P_i-\varphi_i)$ tends to zero in metric $L^2$ by \eqref{int:eq:poisson}.
Pair this against a fixed compactly supported smooth $(n-1,n-1)$-form in the
coordinates. Its metric norm is bounded by the coordinate gradient bound.
Integration by parts and uniform convergence in the coordinates give the
distributional identity. Apply the scalar Weyl lemma and then the mixed derivative
identity. This argument works also on a smooth diagonal defining a tangent.

\subsection{Weighted holomorphic projection on the limit}\label{int:11}
For fixed $k\ge1$ let $\sigma_i$ be compactly supported Lipschitz functions in a
fixed ball with locally uniform limit $\sigma$ and
$A=\limsup_i\|D\sigma_i\|_k<\infty$. Take $\alpha=D\sigma_i$, $a=k$ in
Section~\ref{int:7}. Then $w_i=\sigma_i-u_i$ has bounded local $L^2$ norm and
$\|Dw_i\|_{2,B_R}\to0$. The harmonic replacement of Section~\ref{int:8} on each
fixed ball gives harmonic $h_i$ with $w_i-h_i\to0$ locally in $L^2$ and $Dh_i\to0$
locally in $L^2$. They have uniform interior sup and gradient bounds for fixed
$R,k$. Their subsequential limits agree on overlaps by full support. Indeed along
a common diagonal their pairwise differences tend to zero in $L^2$ on each smaller
overlap, by comparison with the same $w_i$. On charts $Dh_i\to0$ in Euclidean
$L^2$ by the cofactor bound in Section~\ref{int:10}. Thus the locally uniform
limit $F$ is continuous on $X$, holomorphic on $\mathcal R_{\epsilon}$, and
exhaustion gives
\begin{equation}\label{int:eq:projection}
 \int_X|F-\sigma|^2e^{-kQ}\dm\le 3A^2/k .
\end{equation}
In passing to the estimate, $w_i-\sigma_i=-u_i$ converges in measured
$L^2$ on each fixed inner ball by harmonic replacement. There the weights
converge uniformly, so the bound follows first on that ball and then on $X$.
For the scalar replacement the projection uses only local $W^{1,2}$, which follows
by cutting off and using the scalar identity or interior ellipticity. The ordinary
harmonic mean bound passes to $F$ on all interior balls, including those centered
at the tip.

\subsection{A gradient bound in the Gaussian scale}\label{int:12}
Fix $x\ne o$, $\ell=k^{-1/2}$, and work in $g'_i=kg_i$ on $B_7(x_i)$ in these
units, $x_i\to x$. Use $s=h_i$ in the line metric $e^{-\phi}$, $\phi=kP_i$. In
this section $\nabla$ is the Chern connection coupled with the tensor connection.
Let $T=\nabla' s$, $H_{j\bar a}=\phi_{j\bar a}$, $A_0=\sum_a\nabla_a\nabla_{\bar
a}$, $B_0=\sum_a\nabla_{\bar a}\nabla_a$ in unitary normal frames. For each fixed
$k$, $s,T$ are bounded, their covariant derivatives are bounded in local $L^2$ by
scalar Bochner and \eqref{int:eq:poisson}, $H-I\to0$ in $L^2$, $\operatorname{tr}
H=n$ exactly. Put $E=-\sum_a\phi_a\partial_{\bar a}h_i$. Then $E\to0$ in $L^2$ and
\[
 A_0s=E,\quad B_0s=E-ns,\quad
 A_0T=\nabla' E-HT,\qquad B_0T=A_0T+\Ric^\#T-nT .
\]
For the third identity commute $\nabla_{\bar a}$ past $\nabla_j$ on $s$, use
commutation of two holomorphic derivatives and $\sum_a\nabla_aH_{j\bar
a}=\partial_j\operatorname{tr} H=0$. The line commutator in this order is
$-H_{j\bar a}$ and the traced cotangent commutator contributes positive Ricci.
Using
$\frac12\Delta |U|^2=|\nabla' U|^2+|\nabla'' U|^2+\Re\langle(A_0+B_0)U,U\rangle$
for $s,T$, put $W_i=|s|^2+|T|^2$ and obtain
\begin{equation}\label{int:eq:gradient}
 \Delta|s|^2\ge 2|T|^2-C|s|^2-e_i,\qquad
 \Delta W_i\ge-CW_i+4\Re\langle\nabla' E,T\rangle-e_i .
\end{equation}
Here $C$ is dimensional and $e_i\ge0$ tends to zero in local $L^1$ for fixed $k$.
Only the lower bound on Ricci occurs.

\noindent\emph{The order of limits in the local estimate.}\enspace
Testing the scalar inequality with a squared cutoff and using
$|\mathrm{d}|s|^2|\le C|s|(|T|+|\nabla''s|)$ and $\|\nabla''s\|_2\to0$ yields
\[
 \limsup_i\int_{B_5}W_i\dV_{g'_i}
 \le C\ell^{-m}\int_{B_{6\ell}(x)}|F|^2e^{-kQ}\dm .
\]
For every fixed $p\ge2$ and fixed interior cutoff $\xi$ the differentiated error
in \eqref{int:eq:gradient} after testing is bounded by
$C\|E\|_2\|\nabla(\xi^2 W_i^{p-1}T)\|_2=o(1)$
by integration by parts. The second factor is bounded for fixed $p,k,\xi$. The
other errors vanish by the fixed-$k$ sup bounds. Comparison and rescaling give
uniform Sobolev and Poincar\'e constants for all these scaled balls for large $k$,
taking $i$ late for each $k$. In particular their unit volume lower bound depends
only on a fixed bounded region of $X$ and the noncollapse data.

Write $M_p(b)=\limsup_i\|W_i\|_{L^p(B_b,g'_i)}$, $1\le p<\infty$. For $2\le a<b\le
5$ with $b-a\le1$, test \eqref{int:eq:gradient} by $\xi^2 W_i^{p-1}$ where $\xi=1$
on $B_a$ and $|\mathrm{d}\xi|\le C/(b-a)$. Young's inequality and the preceding
bounds give
\[
 \int|\mathrm{d}(\xi W_i^{p/2})|^2\dV_{g'_i}
 \le C p^2 (b-a)^{-2}\int_{B_b}W_i^p\dV_{g'_i}+o_{i,k,p,a,b}(1).
\]
By the uniform interior Sobolev estimate with some $\gamma>1$, including $m=2$,
taking the limsup at this fixed exponent gives
\[
 M_{\gamma p}(a)\le [Cp^2 (b-a)^{-2}]^{1/p}M_p(b).
\]
One must take the limsup before increasing the exponent. Set $N(a)=\sup_{2\le
p<\infty}M_p(a)$. Iteration with $p_j=2\gamma^j$ and gaps $2^{-j-1}(b-a)$ yields
$N(a)\le C(b-a)^{-d}M_2(b)$, since $\sum_j (j+1)/p_j<\infty$. Intermediate
exponents follow by H\"older on a bounded-volume ball. This estimate does not
exchange $\limsup_i$ and the supremum.

\noindent\emph{Removing the fixed-$k$ bound.}\enspace
Interpolation gives $M_2(b)\le M_1(5)^{1/2}N(b)^{1/2}$ by using any finite upper
exponent first, then sending it to infinity. With $a_j=4-2^{-j}$, choose
$B=2^{2d}$ and apply Young's inequality with coefficient $1/(2B)$ to $N(a_{j+1})$.
Thus
\[
 A_j=B^{-j}N(a_j)\le\tfrac12 A_{j+1}+ C M_1(5).
\]
For each fixed $k$, $(A_j)$ is bounded by the fixed-$k$ bounds on $s,T$. Iteration
removes its terminal term and gives $N(3)\le C M_1(5)$ uniformly in $k$.

\noindent\emph{Passing to actual point values.}\enspace
For $S_i=|s|$ the metric Kato inequality bounds $|\mathrm{d} S_i|$ by
$C(|T|+|\nabla''s|)$. The second term goes to zero in every finite $L^p$ by its
$L^2$ convergence and the fixed-$k$ bound. On a ball of scaled radius $r<1/8$
centered in $B_{3/2}$, Poincar\'e and H\"older bound the limiting mean oscillation
of $S=|F|e^{-kQ/2}$ by $Cr(cr^m)^{-1/p} M_1(5)^{1/2}$. First pass to $i\to\infty$,
then $p\to\infty$ at fixed $r$. Telescoping ball averages and comparing
overlapping balls gives a Lipschitz bound on $B_1$. The average controls the
remaining constant. Returning to original units, the initial integral bound gives
\begin{equation}\label{int:eq:moser}
 \sup_{B_\ell(x)}S+\ell\operatorname{Lip}_{B_\ell(x)}S
 \le C\left(\ell^{-m}\int_{B_{6\ell}(x)}S^2\dm\right)^{1/2}.
\end{equation}

\subsection{The tangent cone and its flat transition functions}\label{int:13}
Choose $x\ne y$ with $r(x)\ge r(y)$, so $x\ne o$. Take $\lambda_j\downarrow0$ with
$X_j=(X,\lambda_j^{-1}d,x)$ tending to a cone $(Y,v)$ of radius function $s$. Let
$U$ be the open high-density set in $Y$ with the vertex removed. Use a strictly
smaller density deficit than on $X$ so that inner patches lift into retained
charts of $X$ by volume comparison. For fixed $j$ we first take $i\to\infty$ on
the smooth balls scaled by $\lambda_j^{-1}$.

\noindent\emph{Cutoffs.}\enspace
For any $0<\delta<1$ put $G(s)=e^{-s^2/4}$. Choose $0\le\chi\le1$ with compact
support inside $U$ such that
\begin{equation}\label{int:eq:cutoff}
 \int_Y \big((1-\chi)^2+|\mathrm{d}\chi|^2\big)G^2\,\mathrm{d}\mu_Y\le\delta^2.
\end{equation}
We need the same upper bound up to a fixed factor after transfer. Choose the outer
shell first by Gaussian decay. Include the vertex in the removed set and use the
transferred tents of Section~\ref{int:9} on the remaining bounded region, with
room around each plateau. The support of the cutoff and its transition regions
then lie in a fixed compact subset of $U$. The construction controls the energies
at both approximating levels.

\noindent\emph{Charts.}\enspace
On a countable atlas of smaller patches in $U$, the almost Euclidean chart theorem
on the smooth sequence and diagonal extraction give compatible converging charts
of $X_j$ and $Y$ with local potentials $P_{j,a}\to P_{\infty,a}$.
For a compact patch of $U$ choose a finite cover in $Y$ by sufficiently
small balls whose slightly larger balls have volume ratios strictly above
$1-\epsilon$, the threshold used on $X$. By volume convergence and comparison, the same
strict inequality holds at all points of the inner balls of $X_j$ for
large $j$, using the moving-center argument of Section~\ref{int:5}.
For each such $j$ extract in $i$ within the fixed atlas sequence of $X$.
The new charts on $X_j$ are compatible with that atlas by convergence of
the transitions on compact overlaps. Then extract in $j$. To check
injectivity in this second limit, any two distinct points with coinciding
images would give the same failure on a smooth diagonal, taking $i=i(j)$
late enough to approximate both points and both coordinate values within
$1/j$ in the scaled units. Section~\ref{int:5} excludes this. The boundary
gap gives convergence of inverse charts on smaller target balls.
Exhaust $U$ and diagonalize over the countably many patches.
Local potentials have a uniform interior gradient bound in these
scaled units by their boundedness and the constant Laplacian equation.

\noindent\emph{Two pluriharmonic differences.}\enspace
On the preceding patches,
\[
 \lambda_j^{-2}Q-P_{j,a}\quad\text{and}\quad s^2/2-P_{\infty,a}
\]
are pluriharmonic on $X_j$ and $Y$, respectively. For the first assertion fix $j$,
lift to the smooth balls and test against a smooth compactly supported
$(n-1,n-1)$-form in an inner chart. The scaled complex Hessian error tends to zero
in $L^2$ on this compact annulus of $X$ since $x\ne o$. The norm of the test form
is bounded by the chart gradient estimates. Integration by parts gives the
distributional claim. For the second assertion use a smooth diagonal tending to
$Y$ and \eqref{int:eq:poisson} about the new vertex. Distributional
pluriharmonicity is classical by the scalar Weyl lemma in coordinates.

Shrink to simply connected coordinate patches. Choose nonvanishing holomorphic
$e_{j,a}$ with $\log|e_{j,a}|^2=\lambda_j^{-2}Q-P_{j,a}$. Multiply by a
holomorphic factor whose log squared modulus in the limiting chart is
$P_{\infty,a}-s^2/2$, transferred using the coordinate expression. Write the
result as $f_{j,a}$. Then
\[
 |f_{j,a}|e^{-Q/(2\lambda_j^2)}\longrightarrow G(s).
\]
Although the unweighted frames need not be bounded as $j$ grows, their ratios and
reciprocals are locally bounded. Extract the ratios on the countable atlas by
normal families. The limiting ratios $c_{ad}$ are holomorphic of modulus one,
hence locally constant. Their cocycle gives a flat unitary system on $U$.

\noindent\emph{Coarse cover first.}\enspace
In the desired final units choose finitely many inner patches covering a collar of
$\supp\chi$, with closures inside larger frame domains. Choose Lipschitz
partitions $p_a$ using metric tents and a denominator bounded below there. Fix $L$
bounding $\sum_a|\mathrm{d} p_a|$ also for the transferred tents. The compact
overlaps of their supports see only finitely many phases by local constancy and
compactness. No connectedness of a whole overlap is assumed.

Choose a tolerance $\zeta$ with $(1+L)\zeta\le\delta$. There is one integer $b>0$
with $|c_{ad}^b-1|<\zeta$ for all these values. Indeed in the finite product of
circles, consecutive terms of a convergent subsequence of positive powers have
quotient tending to the identity. Enlarge the compact supports slightly in advance
to allow for moving overlaps.

\noindent\emph{Radial transport.}\enspace
Use the patches pulled back to $Y$ by $z\mapsto\delta_{\sqrt b} z$. The set $U$ is
invariant under dilation. Parallel transport of the flat frames along the radial
homotopy preserves their transition values. This uses flatness on the whole swept
region. It does not require the dilation to have been proved holomorphic. In atlas
charts the transported parallel frames differ from the local flat frames by
locally constant unit factors.

\subsection{Gluing and separation of points}\label{int:14}
Set $k=b/\lambda_j^2$, $\ell=\lambda_j/\sqrt b$. The final distance is
$\ell^{-1}d$, and the new radius on the tangent is $\sqrt b\,s$. The powered
weighted frames therefore have limiting norm $G(s)^b=G(\sqrt b\,s)$. Identify
these final tangent units with $Y$ by dilation. The tents defining $\chi,p_a$ have
exactly their originally chosen scales in these units.

\noindent\emph{Refinement after fixing $b$.}\enspace
Cover the compact part of each transported patch by finitely many still smaller
atlas charts where its parallel frame is a constant rotation of the chart frame.
Lift those rotated frames and raise them to the $b$-th power. Denote the
holomorphic functions so obtained by $f_{a\alpha}$ and a subordinate fine
partition by $q_{a\alpha}$ with $\sum_\alpha q_{a\alpha}=1$ on a collar of the
coarse support. In the final metric we may have
\[
 \sup_a\sum_\alpha|\mathrm{d} q_{a\alpha}|\le L_b,\qquad L_b\ \text{arbitrarily large}.
\]
This bound is fixed before sending $j$ and $i$ to infinity. At fixed late $j$ the
functions on $X_j$ are lifted by their holomorphic expressions on still smaller
smooth charts. Use metric tents on both approximating levels.

Write $|\cdot|_h$ for the norm with squared metric $e^{-kP_i}$, and
$G_x=G(d_i(x_i,\cdot)/\ell)$, $x_i\to x$. On active overlaps the following errors
hold for any $\theta>0$ once $j$ is sufficiently large and then $i$ sufficiently
large depending on $j$.
\begin{equation}\label{int:eq:transitions}
 \begin{aligned}
 \big||f_{a\alpha}|_h-G_x\big|&\le\theta G_x,\\
 |f_{a\alpha}-f_{a\beta}|_h&\le\theta G_x,\\
 |f_{a\alpha}-f_{d\beta}|_h&\le(\zeta+\theta)G_x\qquad(a\ne d).
 \end{aligned}
\end{equation}
Indeed the first two follow from the norm and ratio limits after rotation. For the
third use the chosen power. Compact support inside larger charts prevents a moving
overlap from acquiring an uncontrolled phase. For fixed $b$ the power map is
continuous, and $G$ has positive minimum on the compact collar.

Put $U_a=\sum_\alpha q_{a\alpha}f_{a\alpha}$, $U_*=\sum_a p_aU_a$, $\sigma_i=\chi
U_*$. At a point use any active frame $v$ and one active frame $v_a$ within each
patch. The two cancellations give, almost everywhere,
\[
 DU_*=\sum_a (Dp_a)(U_a-v)
       +\sum_a p_a\sum_\alpha(Dq_{a\alpha})(f_{a\alpha}-v_a).
\]
Consequently $|DU_*|_{h,\ell^{-2}g_i}\le C[L(\zeta+\theta)+L_b\theta]G_x$. Indeed
$|U_a-v|_h\le(\zeta+\theta)G_x$ by convexity and \eqref{int:eq:transitions}, and
$|f_{a\alpha}-v_a|_h\le\theta G_x$. At a.e.\ point derivatives of the nonnegative
partitions vanish on their zero sets. The fine derivative multiplies only
$\theta$. A single estimate by $(L+L_b)\zeta$ would leave the choice of the power
unjustified.

\noindent\emph{Choice of parameters.}\enspace
For each $\delta$ the cutoff and coarse cover fix $L$. Choose $\zeta$, then $b$,
then the refinement and $L_b$. Choose $\theta$ so $(1+L+L_b)\theta\le\delta$. The
limits used to enforce \eqref{int:eq:transitions} are first $i\to\infty$ for fixed
$j$, then $j\to\infty$ at the fixed choices. In particular $k$ is fixed during
each smooth limiting argument. No rate of convergence depending uniformly on $b$
or $k$ is used.

\noindent\emph{Scaling check.}\enspace
Convexity and \eqref{int:eq:transitions} give $\big||U_*|_h-G_x\big|\le
C(\zeta+\theta)G_x$. Apply the product rule to $\chi U_*$, using
\eqref{int:eq:cutoff} and the preceding derivative estimate. The Gaussian squared
mass in final units is bounded uniformly by volume comparison. Integration of a
scalar in final units contributes $\ell^{-m}$, and that of a squared differential
contributes $\ell^{2-m}$. Thus for each sufficiently late $j$, with $\sigma$ the
fixed-$j$ limit,
\[
 \ell^{2-m}\limsup_i\|D\sigma_i\|_k^2\le C\delta^2,\qquad
 \ell^{-m}\!\int_X\big(|\sigma|e^{-kQ/2}-G_x\big)^2\dm\le C\delta^2 .
\]
Here $G_x$ on $X$ uses its own distance. Tents and frames converge uniformly on
their compact supports at fixed $j$. Outside the support the missing tail is
bounded by \eqref{int:eq:cutoff} and volume growth. The support stays in a fixed
annulus about $o$ for sufficiently late $j$. If finer covers or powers depend on
$\delta$, this only changes how late $j$ must be.

Use \eqref{int:eq:projection} and $k^{-1}=\ell^2$. Taking a sequence of targets
$\delta\downarrow0$ and choosing $j$ so also $\ell\downarrow0$, we obtain
continuous functions $F$ holomorphic in the retained charts with
\begin{equation}\label{int:eq:peak}
 S=|F|e^{-kQ/2},\qquad
 E_\ell=\left(\ell^{-m}\int_X|S-G_x|^2\dm\right)^{1/2}\le C\delta.
\end{equation}
\noindent\emph{Centers on one sphere.}\enspace
The scaled $L^2$ mass of $S$ is bounded. By \eqref{int:eq:moser} its scaled
Lipschitz constant is uniformly bounded on the unit ball about $x$, and about $y$
if $r(y)=r(x)$. The same is true of $G_x$ by its explicit formula. For $z$ either
such center, averaging over $B_{t\ell}(z)$ and using noncollapse gives
\[
 |S(z)-G_x(z)|\le C t+C t^{-m/2} E_\ell\qquad(0<t\le1).
\]
First let $E_\ell\to0$ at fixed $t$ and then let $t\downarrow0$. Thus $S(x)\to1$,
and for points on the same sphere $S(y)\to0$. In particular the two unweighted
values differ.

\noindent\emph{Different radii.}\enspace
If $r(y)<r(x)$, choose a fixed ball $B$ around $y$ on which $\sup_B Q<Q(x)$. The
ordinary mean estimate for the harmonic replacements and volume convergence give
\[
 |F(y)|e^{-kQ(x)/2}
 \le C_B e^{-k(Q(x)-\sup_B Q)/2}
      \left(\int_B |F|^2e^{-kQ}\dm\right)^{1/2}\longrightarrow0 .
\]
This includes $y=o$. The same normalization at $x$ tends to one by
\eqref{int:eq:peak}. Thus we have separation in every case.

\subsection{Characters and the finite tuple}\label{int:15}
Let $G$ be the closure on the compact link of the group $\sigma_t$ from
Section~\ref{int:10}. This is a compact abelian group, acting on the whole cone by
commuting with dilations. It preserves $\mathcal R_{\epsilon}$ by
Section~\ref{int:4}. Its action there is holomorphic by local uniform convergence
in inner charts, also for the inverses. At a retained tip use continuity and
removal of an isolated point in the coordinate domain.

For a continuous function $F$ on $X$ holomorphic in the retained charts
and a continuous character $\gamma$ of $G$, set
\[
 F_\gamma(z)=\int_G\overline{\gamma(g)}F(gz)\,\mathrm{d} g,\qquad
 \gamma(\sigma_t)=e^{\ii  d t}.
\]
These functions are continuous and holomorphic in the retained charts, by
compactness of the orbits and local uniform integration. They satisfy
$F_\gamma(\sigma_t z)=e^{\ii  d t}F_\gamma(z)$. On retained charts away from the
vertex, $JW F_\gamma=\ii  W F_\gamma$ with $W=r\partial_r$. Thus $W F_\gamma=d
F_\gamma$ and $F_\gamma(D_s z)=s^d F_\gamma(z)$ there. Extend the latter equality
by density and continuity. A nonzero coefficient cannot have negative degree.
Degree zero gives constants by taking $s\downarrow0$.

The family of all positive-degree coefficients separates points. Otherwise the
continuous function $g\mapsto F(gx)-F(gy)$ would have all Fourier coefficients
zero for every separating $F$, contradicting Fourier uniqueness on compact abelian
groups. The peak functions for different pairs may have been obtained by different
further subsequences. All are functions in the \emph{same} retained atlas, chosen
before the pair. Their harmonic lifts in Section~\ref{int:8} can consequently be
made simultaneously for any finite selection, along that atlas sequence.

Compactness of the pairs in $\overline B_1(o)^2$ at distance at least $\eta$ gives
a finite subtuple with a positive minimum separation. The pairs consisting of the
vertex and a link point imply that its only common zero is the vertex by
homogeneity. Include a finite subtuple of rank $n$ at some chart point inside
$B_1(o)$. Indeed, if the maximal rank achieved there by finite tuples were
smaller, work on a constant-rank neighborhood of a maximizing tuple. Every further
coefficient is constant on the connected local fibers, contradicting separation.

This proves (ii). Part (i) lifts the chosen tuple on the same sequence after extraction. \qed

\Needspace{10\baselineskip}
\section*{Funding}
\begingroup
\rightskip=0pt plus 1.5em\relax
\hyphenpenalty=10000
The second author is partially supported by National Key Research and
Development Program of China (No.~2022YFA1005502), NSFC No.~12071140,
Fundamental and Interdisciplinary Disciplines Breakthrough Plan of the
Ministry of Education of China, JYB2025XDXM112, the New Cornerstone
Science Foundation through the New Cornerstone Investigator Program and
the Xplorer Prize, and Science and Technology Commission of Shanghai
Municipality~(No.~22DZ2229014).
\par\endgroup

\linespread{1.00}\selectfont

\end{document}